\documentclass[11pt,a4paper]{article}
\usepackage[margin=23mm]{geometry}
\usepackage[T1]{fontenc}
\usepackage{lmodern,amsmath,amssymb,amsthm,mathtools,mathrsfs}
\usepackage{booktabs,longtable,array,enumitem,microtype,xurl}
\usepackage{xcolor}
\usepackage{placeins}
\usepackage[hidelinks]{hyperref}
\hypersetup{pdftitle={Degenerate Lusztig Integral Forms for Basic Classical Lie Superalgebras},pdfauthor={Michael Finkelberg, Roman Travkin, Jinkui Wan, Ruotao Yang},pdfsubject={Integral forms, PBW bases and quantum Frobenius}}
\allowdisplaybreaks
\makeatletter
\renewcommand\subsubsection{\@ifstar{\@s@subsubsection}{\@n@subsubsection}}
\newcommand{\@s@subsubsection}[1]{%
  \@startsection{subsubsection}{3}{\z@}%
    {2.0ex \@plus 0.5ex \@minus 0.2ex}%
    {-0.8em}%
    {\normalfont\normalsize\bfseries}*{#1\if\relax\detokenize{#1}\relax\else.\fi}}
\newcommand{\@n@subsubsection}[1]{%
  \if\relax\detokenize{#1}\relax
    \@startsection{subsubsection}{3}{\z@}%
      {2.0ex \@plus 0.5ex \@minus 0.2ex}%
      {-0.8em}%
      {\normalfont\normalsize\bfseries}{}%
  \else
    \@startsection{subsubsection}{3}{\z@}%
      {2.0ex \@plus 0.5ex \@minus 0.2ex}%
      {-0.8em}%
      {\normalfont\normalsize\bfseries}[#1]{#1.}%
  \fi}
\makeatother
\numberwithin{equation}{section}
\newtheorem{theorem}{Theorem}[section]
\newtheorem{proposition}[theorem]{Proposition}
\newtheorem{lemma}[theorem]{Lemma}
\newtheorem{corollary}[theorem]{Corollary}
\newtheorem{introthm}{Theorem}

\theoremstyle{definition}
\newtheorem{definition}[theorem]{Definition}
\theoremstyle{remark}
\newtheorem{remark}[theorem]{Remark}
\newtheorem{example}[theorem]{Example}
\newcommand{\A}{\mathcal A}
\newcommand{\F}{\mathcal F}

\newcommand{\T}{\mathcal T}
\newcommand{\Q}{\mathbb Q}
\newcommand{\Z}{\mathbb Z}
\newcommand{\C}{\mathbb C}
\newcommand{\N}{\mathbb N}
\newcommand{\g}{\mathfrak g}
\newcommand{\id}{\mathrm{id}}
\newcommand{\Span}{\operatorname{Span}}
\newcommand{\ad}{\operatorname{ad}}

\newcommand{\gdeg}{\mathfrak g^{\mathrm{deg}}}
\newcommand{\pt}{\tilde p}
\newcommand{\Tnorm}{\widetilde{\mathsf{T}}}
\newcommand{\anti}{\mathord{\dagger}}
\newcommand{\Dc}{\mathcal D}
\newcommand{\qbin}[2]{\genfrac{[}{]}{0pt}{}{#1}{#2}}
\newcommand{\hgt}{\operatorname{ht}}
\newcommand{\Fr}{\mathrm{Fr}}
\title{Degenerate Lusztig Integral Forms\\for Basic Classical Lie Superalgebras}
\author{Michael Finkelberg, Roman Travkin, Jinkui Wan, and Ruotao Yang}
\date{}
\begin{document}
\maketitle
\begin{abstract}
Let $\g=\g_{\bar0}\oplus\g_{\bar1}$ be a basic classical Lie superalgebra. For every ordered simple system of $\g$, we construct modified and unital Hopf integral forms of its quantum enveloping superalgebra. Each form is free over the coefficient ring, admits a triangular decomposition, and has Poincar\'e--Birkhoff--Witt (PBW) bases built from divided powers of root vectors. For the unital forms, after specializing all parameters to $1$ and setting the toral group-like elements to $1$, we obtain over $\Z[1/2]$ a Kostant form of the degenerate Lie superalgebra $\g_{\bar0}\ltimes\g_{\bar1}^{\mathrm{ab}}$; this identification is compatible with the coproduct after a finite Drinfeld twist. We normalize the Lusztig isomorphisms so that they preserve the integral forms and satisfy the braid relations strictly. We identify the graded duals of the positive and negative parts with forms of De Concini--Kac type and construct quantum Frobenius homomorphisms at roots of unity of arbitrary order, with targets governed by rescaled root data. We also compare the modified integral forms at $v$ and $-v$ and establish the integral Xu--Zhang correspondence between $B(m,n)$ and $B(n,m)$.
\end{abstract}
\setcounter{tocdepth}{2}
\begingroup\small\tableofcontents\endgroup

% ===============================================================
\section{Introduction}\label{main:introduction}

\subsection{Background}\label{intro:background}
Let $\g$ be a finite-dimensional complex semisimple Lie algebra. Lusztig's divided-power form of the quantum enveloping algebra $U_v(\g)$ is the $\Z[v,v^{-1}]$-subalgebra generated by the divided powers $E_i^n/[n]_{v_i}!$ and $F_i^n/[n]_{v_i}!$, where $v_i=v^{(\alpha_i,\alpha_i)/2}$, together with the group-like elements $K_i^{\pm1}$ \cite{L88,L89,L90,L}. It is a free Hopf $\Z[v,v^{-1}]$-form with a Poincar\'e--Birkhoff--Witt (PBW) basis formed by ordered products of negative divided powers, basis elements of the integral Cartan algebra, and positive divided powers. At $v=1$, imposing $K_i=1$ and extending scalars to $\C$ recovers $U(\g)$, while at roots of unity the specialized divided-power algebras admit Lusztig's quantum Frobenius homomorphisms.

Now let $\g=\g_{\bar0}\oplus\g_{\bar1}$ be a basic classical Lie superalgebra. Extending Lusztig's theory to this setting introduces two new features. First, $\g$ generally has several conjugacy classes of Borel subalgebras, so one must work with all ordered simple systems and with the odd reflections relating them. Second, an integral form must specify how the odd root vectors are normalized, and this choice is not forced by the even theory. Odd roots come in two kinds:
\begin{itemize}[leftmargin=2em,itemsep=2pt]
\item If an odd root $\beta$ is \emph{isotropic}, meaning $(\beta,\beta)=0$, then its root vector squares to zero and only the exponents $0$ and $1$ occur.
\item If $\beta$ is \emph{nonisotropic}, which occurs only in types $B(m,n)$ and $G(3)$, then $2\beta$ is an even root, and the divided powers at $\beta$ account for both $\beta$ and $2\beta$.
\end{itemize}
The normalization of the odd root vectors determines the classical specialization at $v=1$.

Our choice of normalization is motivated by the Gaiotto conjectures and the relative Langlands conjectures of Ben-Zvi, Sakellaridis and Venkatesh; see \cite[\S\S1.6--1.7]{BFGT} and \cite[Remark~7.6.6]{BZSV}. In this context, one expects a braided monoidal equivalence between the Gaiotto category and the category of representations of the Lusztig quantum supergroup, and this equivalence should hold integrally over $\Z[v,v^{-1}]$. In the untwisted Gaiotto equivalences, however, the spectral categories are representations of the \emph{degenerate} Lie superalgebra
\begin{equation}\label{intro:contraction}
 \gdeg=\g_{\bar0}\ltimes\g_{\bar1}^{\mathrm{ab}},
\end{equation}
whose even part and even--odd action coincide with those of $\g$, while the bracket of any two odd elements is zero \cite[\S1.5]{BFGT}, \cite[\S1.2]{TY}, \cite[\S1.1]{BFT2}. We therefore seek a Hopf integral form over $\Z[v,v^{-1}]$ (with no extra localization) whose specialization at $v=1$ produces $U(\gdeg)$ rather than $U(\g)$.

\subsection{The degenerate normalization}\label{intro:degenerate}
To realize the degeneration $\gdeg$ at $v=1$, we normalize the odd root vectors so that all pairwise odd--odd supercommutators vanish upon specializing the parameters to $1$. At an isotropic simple root $\alpha_i$, the generic generators $E_i,F_i$ and the toral element $K_i=K_{\alpha_i}$ satisfy
\[
 E_iF_i+F_iE_i=\frac{K_i-K_i^{-1}}{v-v^{-1}}.
\]
To cancel the denominator $v-v^{-1}$ over $\Z[v,v^{-1}]$, we rescale $E_i$ and $F_i$ by powers of $v-v^{-1}$ whose exponents sum to $1$.

We extend this rescaling coherently to the entire root lattice $Q$ of $\g$ as follows. Let $p\colon Q\to\{0,1\}$ denote the parity map, and choose an additive \emph{parity lift} $\pt\colon Q\to\Z$ satisfying $\pt(\gamma)\equiv p(\gamma)\pmod 2$ for all $\gamma\in Q$. Define the integer scaling exponent
\[
 \rho(\gamma)=\frac{\pt(\gamma)+p(\gamma)}2\in\Z\qquad(\gamma\in Q).
\]
By additivity of $\pt$, this exponent satisfies $\rho(\gamma)+\rho(-\gamma)=p(\gamma)$ and $\rho(\gamma)+\rho(\delta)-\rho(\gamma+\delta)=p(\gamma)p(\delta)$. The second identity records the extra factor of $v-v^{-1}$ relative to the scaling of the total root degree when both factors are odd. For each reduced root $\gamma$, let $X_\gamma$ be the root vector defined via Lusztig isomorphisms in Section~\ref{conv:lusztig}, and set
\[
 x_\gamma=(v-v^{-1})^{\rho(\gamma)}X_\gamma.
\]
Changing the choice of parity lift $\pt$ rescales each homogeneous component by a character of $Q$ and yields an isomorphic integral form (Lemma~\ref{conv:lift-change}).

For each reduced root $\gamma$, we denote by $P_{\gamma,n}$ the prescribed divided powers of $x_\gamma$ (see \eqref{conv:prescribed}):
\begin{itemize}[leftmargin=2em,itemsep=2pt]
\item At an even reduced root $\gamma$, $P_{\gamma,n}=x_\gamma^n/[n]_{v_\gamma}!$ uses the ordinary symmetric quantum factorial.
\item At an isotropic odd root $\gamma$, only $n\in\{0,1\}$ occur, with $P_{\gamma,0}=1$ and $P_{\gamma,1}=x_\gamma$.
\item At a nonisotropic odd root $\beta$, $P_{\beta,n}=x_\beta^n/[n]^-_{v_\beta}!$ uses the signed quantum factorial (Section~\ref{conv:qnumbers}), with $v_\beta=v^{-1}$ in our normalization.
\end{itemize}
Let us check the effect of this normalization in rank one at the specialization sending every Laurent parameter to $1$. At an isotropic simple root $\alpha_i$, setting $e_i=(v-v^{-1})^{\rho(\alpha_i)}E_i$ and $f_i=(v-v^{-1})^{\rho(-\alpha_i)}F_i$ gives
\[
 e_if_i+f_ie_i=K_i-K_i^{-1},
\]
since $\rho(\alpha_i)+\rho(-\alpha_i)=1$. Under this specialization, $K_i$ acts as $1$ on every integral weight, so the anticommutator vanishes. At a nonisotropic odd root $\beta$, the signed quantum integer $[2]^-_{v^{-1}}$ equals $v-v^{-1}$, so the definition of the second divided power gives
\begin{equation}\label{intro:odd-square}
 x_\beta^2=(v-v^{-1})P_{\beta,2}.
\end{equation}
Thus $x_\beta^2=0$ at $v=1$, while $P_{\beta,2}$ survives as an even PBW generator corresponding to the even root $2\beta$. These rank-one identities illustrate the desired degeneration. The identification of the full specialization with the modified Kostant form of $\gdeg$ over $\Z[1/2]$, together with its compatibility with the coproduct after a Drinfeld twist, is established in Theorem~\ref{intro:A}(3).

\subsection{Main results}\label{intro:results}
We use the notation fixed in Section~\ref{conv:section} and summarized in Table~\ref{conv:notationtable}. Fix a basic classical family from Section~\ref{conv:families}, with coefficient ring $\A$ and fraction field $\F$: explicitly, $\A=\Z[v^{\pm1}]$ and $\F=\Q(v)$ in all one-parameter families (including $D(2,1;\alpha)$ with $\alpha\in\Q\setminus\{0,-1\}$), while $\A=\Z[v^{\pm1},u^{\pm1}]$ and $\F=\Q(v,u)$ in the two-parameter construction covering $D(2,1;\alpha)$ for nonrational $\alpha$. Fix an ordered simple system $B$ of $\g$, let $U(B)$ be the generic quantum enveloping superalgebra over $\F$ attached to $B$ with positive and negative halves $U^\pm(B)$, and let $X$ be the weight lattice (Table~\ref{conv:cartantable}).

Ordered simple systems are connected by simple reflections (both even and odd), which generate the \emph{Weyl groupoid} on each connected component, and by relabelling the index set (Section~\ref{conv:roots}). Each ordered simple system $B$ is the source of a unique \emph{longest morphism} in the Weyl groupoid; every reduced expression of this longest morphism orders the positive reduced roots of $B$ and produces a corresponding set of root vectors $X_{\pm\beta}$ and divided powers $P_{\pm\beta,n}$.

We construct the \emph{modified} integral form first, and then recover the \emph{unital} integral form by adjoining an integral Cartan algebra in Section~\ref{core:torus}. Working with the modified form first separates the root-vector integrality and reflection theory from the choice of integral Cartan subalgebra. Recall from \cite[\S23.1.1]{L} that Lusztig's modified algebra replaces the Cartan generators by even weight idempotents $1_\mu$ ($\mu\in X$), which act on a weight module as projections onto the weight spaces; Cartan elements act on $1_\mu$ by the scalars prescribed by $\mu$. Applying this construction to $U(B)$ yields the modified quantum superalgebra $\dot U(B)$ (Section~\ref{conv:bg}).

\begin{introthm}[Integral form and specializations;
Theorems~\ref{main:theorem}, \ref{core:pbwfibre} and~\ref{dot:sign}]\label{intro:A} For every ordered simple system $B$, there are free $\A$-submodules $L^\pm_\A(B)\subset U^\pm(B)$, spanned by ordered products of prescribed divided powers of root vectors, with the following properties.
\begin{enumerate}[label=\textup{(\arabic*)}]
\item The $\A$-span
\[
 \dot\Dc_\A(B)=\bigoplus_{\mu\in X}L^-_\A(B)1_\mu L^+_\A(B)
                 \subset\dot U(B)
\]
is a free $\A$-form of $\dot U(B)$ admitting this triangular decomposition. Its coproduct maps, counit and antipode are all defined over $\A$.
\item For every reduced expression of the longest morphism in the Weyl groupoid with source $B$, the ordered products of the prescribed divided powers of the corresponding root vectors form an $\A$-basis of $L^+_\A(B)$, and similarly for $L^-_\A(B)$. In particular, $L^\pm_\A(B)$ and $\dot\Dc_\A(B)$ do not depend on the reduced expression.
\item Let $\varphi_1\colon\A\to\Z$ send every Laurent parameter to $1$, and set $R=\Z[1/2]$. There is a superalgebra isomorphism
\[
 \dot\Dc_{1,R}(B):=R\otimes_{\varphi_1,\A}\dot\Dc_\A(B)
                  \;\cong\;\dot{\mathcal K}_R(\gdeg),
\]
where $\dot{\mathcal K}_R(\gdeg)$ is the modified Kostant form for our weight data (Section~\ref{core:kostant}). This isomorphism preserves the weight idempotents and becomes compatible with the coproduct after a Drinfeld twist. After extending scalars to $\C$, the target is $\dot U(\gdeg)$.
\item For the weight data specified in Section~\ref{dot:sign-section} (using a double cover of the weight lattice in type $\mathfrak{sl}(M|N)$ with $M-N$ even), the parameter sign change $v\mapsto-v$ induces a semilinear superalgebra isomorphism of the modified integral forms. It fixes the weight idempotents and relates the coproducts by a diagonal Drinfeld twist. In particular, it identifies the specializations at opposite nonzero parameter values up to this twist.
\end{enumerate}
\end{introthm}

We call $\dot\Dc_\A(B)$ the \emph{modified degenerate Lusztig integral form} attached to $B$. In type $D(2,1;\alpha)$, its specialization at $1$ (including the tensor structure up to the Drinfeld twist in~(3)) is independent of $\alpha$ (Corollary~\ref{main:parameterindependence}). The sign comparison in~(4) is also natural from geometry: under the convention $v=\exp(\pi\mathrm i\kappa)$, the twisting monodromy is $\exp(2\pi\mathrm i\kappa)=v^2$ \cite[\S1.2]{TYtw}, so $v$ and $-v$ determine the same monodromy and are expected to yield equivalent tensor categories.

Next, we lift the simple reflections of the Weyl groupoid to integral Lusztig isomorphisms satisfying the braid relations on the nose.

\begin{introthm}[Lusztig isomorphisms;
Theorems~\ref{st:main} and~\ref{main:theorem}]\label{intro:B} For every ordered simple system $B$ and every $i\in I$, there is a superalgebra isomorphism
\[
 \Tnorm_{i,B}\colon\dot U(B)\longrightarrow\dot U(\mathbf{r}_iB)
\]
with the following properties.
\begin{enumerate}[label=\textup{(\arabic*)}]
\item $\Tnorm_{i,B}$ maps $\dot\Dc_\A(B)$ onto $\dot\Dc_\A(\mathbf{r}_iB)$ (equivalently, both $\Tnorm_{i,B}$ and $\Tnorm_{i,B}^{-1}$ preserve the integral forms) and fixes every weight idempotent $1_\mu$.
\item The maps $\Tnorm_{i,B}$ satisfy the braid relations of the Weyl groupoid as equalities of algebra isomorphisms. Consequently, the composite along a reduced expression depends only on the corresponding morphism of the Weyl groupoid, and $(B,i)\mapsto\Tnorm_{i,B}$ defines a functor from the Artin groupoid to the category of superalgebras.
\item Up to diagonal rescaling of the simple generators over $\F$, $\Tnorm_{i,B}$ is induced by Heckenberger's reflection isomorphism \cite[Theorem~6.11]{H}. To make the braid relations strict, our generic reflection maps $\mathsf{T}_{i,B}$ are further rescaled by sign characters $Q\to\{1,-1\}$; such a correction is necessary in general, since without it the two sides of a braid relation can differ by a sign (Example~\ref{ag:signwitness}).
\end{enumerate}
\end{introthm}

The isomorphisms $\Tnorm_{i,B}$ need not preserve the coproduct. At an isotropic odd reflection, however, the transported coproduct and the coproduct on $\dot\Dc_\A(\mathbf{r}_iB)$ differ by conjugation by an explicit integral twist (Proposition~\ref{core:isotropic-twist} and Corollary~\ref{core:hopf-transport}).

The skew Hopf pairing of the quantum double restricts to a nondegenerate degreewise pairing between $U^+(B)$ and $U^-(B)$. Taking the $\A$-dual of either divided-power half inside the opposite generic half yields an integral form of De Concini--Kac type.

\begin{introthm}[Graded duality; Theorem~\ref{dual:perfect} and
Proposition~\ref{dual:recognition}]\label{intro:C} For each $\eta\in Q^+(B)$, let $R^-_{\A,\eta}$ consist of all $y\in U^-(B)_{-\eta}$ whose pairings with $L^+_\A(B)_\eta$ lie in $\A$, and set $R^-_\A(B)=\bigoplus_\eta R^-_{\A,\eta}$. Define $R^+_\A(B)$ analogously with the signs interchanged.
\begin{enumerate}[label=\textup{(\arabic*)}]
\item Each $R^\mp_\A(B)$ is a braided Hopf algebra over $\A$, free of finite rank in each root degree, with an explicit PBW basis of ordered powers of rescaled root vectors (with exponents $0,1$ at isotropic roots). It does not depend on the reduced expression.
\item The skew pairing restricts to a perfect graded duality between $L^\pm_\A(B)$ and $R^\mp_\A(B)$ under the convention \eqref{dual:skew}, in which multiplication in $U^+(B)$ is transposed to the braided coopposite coproduct of $U^-(B)$. This duality remains perfect after arbitrary base change $\A\to A'$ to any ordinary commutative ring.
\item At an admissible root of unity, excluding $\mathfrak{gl}(1|1)$, the specialization of $R^\mp_\A(B)$ is the distinguished pre-Nichols algebra \cite{AngPre} for the specialized braiding of the corresponding half, and the specialization of $L^\pm_\A(B)$ is its graded dual, the Lusztig algebra.
\end{enumerate}
\end{introthm}

We call $R^\mp_\A(B)$ the \emph{De Concini--Kac forms} associated with the pairing. Here \emph{admissible} specializations are odd orders $\ell>3$ with $3\nmid\ell$ (together with the coprimality conditions of Definition~\ref{dfr:safe} in type $D(2,1;\alpha)$); these restrictions are needed only for Theorem~\ref{intro:C}(3) and the odd-order statements below, whereas our quantum Frobenius map applies at roots of unity of arbitrary order.

\begin{introthm}[Quantum Frobenius;
Theorem~\ref{dot:fr-main}]\label{intro:D} Let $\varphi\colon\A\to\C$ be any specialization sending the Laurent parameters to roots of unity, and put $\dot\Dc_\varphi(B)=\C\otimes_{\varphi,\A}\dot\Dc_\A(B)$. There is a surjective superalgebra homomorphism
\[
 \dot\Fr_\varphi\colon\dot\Dc_\varphi(B)
                 \longrightarrow\dot{\mathcal U}_\varphi
\]
compatible with the coproduct and antipode. Here $\dot{\mathcal U}_\varphi$ is the modified form of an enveloping algebra whose multiplication is twisted by signs determined by the specialized braiding (Section~\ref{dot:fr-target}). Its roots are $\beta^*=N_\beta\beta$ and its coroots are $\beta^\vee/N_\beta$, where $\beta$ ranges over the nonisotropic reduced roots, $v_\beta$ is the root parameter (Section~\ref{conv:doubles}; $v_\beta=v^{(\beta,\beta)/2}$ outside $D(2,1;\alpha)$), and
\[
 N_\beta=\operatorname{ord}
       \bigl((-1)^{p(\beta)}\varphi(v_\beta)^2\bigr).
\]
Its weight lattice is the subgroup $X_{\Fr}\subseteq X$ on which every $K_{2\gamma}$ ($\gamma\in Q$) acts as $1$ after specialization \eqref{dot:fr-weights}. Write $P^+_{\beta,n}$ and $P^-_{\beta,n}$ for the specializations of $P_{\beta,n}$ and $P_{-\beta,n}$.
\begin{enumerate}[label=\textup{(\arabic*)}]
\item $\dot\Fr_\varphi$ sends $1_\mu$ to $1_\mu$ for $\mu\in X_{\Fr}$ and to $0$ otherwise. Its kernel is generated by the idempotents outside $X_{\Fr}$, the isotropic root vectors $P^\pm_{\gamma,1}1_\mu$, and the divided powers $P^\pm_{\beta,r}1_\mu$ with $0<r<N_\beta$ at nonisotropic roots.
\item For $\mu\in X_{\Fr}$, set $\xi^\pm_\beta 1_\mu=\dot\Fr_\varphi(P^\pm_{\beta,N_\beta}1_\mu)$. For all $a\in\N$ and $0\le r<N_\beta$,
\[
 \dot\Fr_\varphi(P^\pm_{\beta,N_\beta a+r}1_\mu)=
 \begin{cases}
 \varphi(v_\beta)^{N_\beta^2\binom a2}
       (\xi^\pm_\beta)^a1_\mu/a!,&r=0,\\
 0,&r\ne0.
 \end{cases}
\]
\item At an admissible odd order $\ell$, the target is the modified enveloping algebra of $\g_{\bar0}$ on the rescaled weights. Here $N_\beta=\ell$ for every even root and $N_\beta=2\ell$ for every nonisotropic odd root, and the scalar $\varphi(v_\beta)^{N_\beta^2\binom a2}$ in \textup{(2)} equals $1$.
\end{enumerate}
\end{introthm}

At non-admissible orders, the target root datum can change type (for instance, swapping short and long roots); Table~\ref{fr:target-types} lists the underlying ordinary reductive Lie algebra types across all orders.

Finally, we show that the Xu--Zhang correspondence \cite{XZ} between types $B(m,n)$ and $B(n,m)$ ($m+n>0$) is compatible with our integral forms. This is also suggested by the spherical Gaiotto conjectures of Braverman--Finkelberg--Travkin \cite[Conjecture~3.1.1 and Remarks~3.1.2--3.1.3]{BFT2}. Here we extend scalars to $\Z[\mathrm i,v^{\pm1}]$, use the coordinate parity lifts of Section~\ref{b:maps}, and apply the Xu--Zhang parity change and coproduct twist on the source (Section~\ref{xz:hopf-structure}).

\begin{introthm}[Xu--Zhang correspondence; Theorem~\ref{xz:main}
and Corollaries~\ref{xz:strict-maps} and~\ref{xz:frobenius}]\label{intro:E} For every pair of corresponding ordered simple systems of $B(m,n)$ and $B(n,m)$, the Xu--Zhang correspondence restricts, after a diagonal rescaling (Section~\ref{conv:chars}), to a superalgebra isomorphism between the modified integral forms. It is compatible with the coproduct and antipode, and is semilinear for the ring isomorphism $v\mapsto\mathrm i/t$ fixing $\Z[\mathrm i]$ (where $t$ is the target parameter). Moreover:
\begin{enumerate}[label=\textup{(\arabic*)}]
\item For corresponding reduced expressions, it matches the root divided powers up to a unit in the target coefficient ring and a weight-dependent sign.
\item The integral Lusztig isomorphisms and their conjugates under the correspondence satisfy the strict braid relations.
\item At every root-of-unity specialization $v=\zeta$, $t=\mathrm i/\zeta$, the correspondence identifies the kernels of the modified Frobenius maps and induces an isomorphism of their targets.
\end{enumerate}
\end{introthm}

\paragraph{Unital forms.}
Inserting an integral Cartan algebra $\T_\A(B)$, built by Laurent Newton interpolation, between the two halves gives a free unital Hopf $\A$-form $\Dc_\A(B)=L^-_\A(B)\T_\A(B)L^+_\A(B)$ of $U(B)$ whose modified form is $\dot\Dc_\A(B)$ (Theorem~\ref{unital:main}). The normalized Lusztig isomorphisms preserve $\Dc_\A(B)$, and $X$-weight $\Dc_\A(B)$-modules coincide with unital $\dot\Dc_\A(B)$-modules (Corollary~\ref{unital:weight-modules}). Moreover, the twist of Theorem~\ref{intro:A}(3) identifies the specialization at one (with $K_\lambda=1$) with $\mathcal K_{\Z[1/2]}(\gdeg)$ (Corollary~\ref{unital:classical}). Quantum Frobenius exists on $\Dc_\A(B)$ at every order (Theorem~\ref{fr:general}), and at an admissible odd order it gives an exact sequence of Hopf superalgebras
\[
 \C\longrightarrow u_\zeta\longrightarrow\Dc_\zeta(B)
 \xrightarrow{\Fr}U(\g_{\bar0})\longrightarrow\C
\]
with $u_\zeta$ finite dimensional and $\Fr$ cocentral (Theorem~\ref{fr:main} and Corollary~\ref{fr:cocentral}). Finally, the Xu--Zhang correspondence extends to unital forms after forming the smash product with $G=(\Z/2\Z)^{m+n}$ and enlarging the Cartan algebra identically on both sides (Section~\ref{xz:cartan-section}).
\subsection{Strategy and organization}\label{intro:strategy}
\label{intro:organization}
Section~\ref{conv:section} fixes conventions. The modified forms of Theorem~\ref{intro:A}(1)--(2) are the common input to everything else, and their construction occupies Sections~\ref{core:gluing}--\ref{st:section}.

\emph{The general construction} (Section~\ref{core:gluing}). The Construction Theorem~\ref{core:construction} reduces the main theorem to local statements: invertibility over $\A$ of the rank-two transition matrices between divided-power PBW bases (H1), which makes the PBW modules independent of the reduced expression by the word theorem of Heckenberger--Yamane; generation of the positive half at one convenient \emph{seed} by the integral halves of a few Levi subsystems of rank at most two, the remaining root vectors being reached through rank-two root planes (H2); triangular closure at the seed (H3); compatibility with the even Weyl group (H4); and a divisibility property of the weights (H5). The Hopf structure is transported from the seed along isotropic reflections, at which the transported and native coproducts differ by an explicit integral twist, and along even Weyl symmetries, which suffice to reach every simple system; the remaining reflections are integral by a rank-one Gaussian computation. Section~\ref{fam:section} verifies the hypotheses family by family, using the rank-one and rank-two calculations of Appendix~\ref{local:section}, summarized in Table~\ref{core:rank-two-table}.

\emph{Braid relations} (Section~\ref{st:section}). Before normalization, the two composites in a braid relation differ by a sign character of $Q$. We rescale every reflection map by the sign character that makes it the identity in the classical limit of the formal quantum supergroup (Appendix~\ref{uniform:formal-fibre}); since the defects are signs, they are then detected at $v=1$ and vanish.

\emph{Consequences of the modified forms.} With matching root orders, PBW monomials in the two halves are orthogonal for the skew pairing; this identifies the graded duals with the De Concini--Kac forms and produces the canonical tensor $\Theta$ (Section~\ref{dual:section}, Theorem~\ref{intro:C}(1)--(2)). At $v=1$, odd--odd brackets vanish but even--even brackets agree with those of $\g_{\bar0}$ only modulo quadratic expressions in odd generators; over $\Z[1/2]$ the antipode correction $x^\sharp=(x-Sx)/2$ removes this error without changing the integral form, and the square root of the specialized canonical tensor is a Drinfeld twist removing the remaining coproduct defect (Section~\ref{core:fibre}, Theorem~\ref{intro:A}(3)--(4)). Section~\ref{core:torus} inserts integral Cartan algebras, built by Laurent Newton interpolation, between the two halves. For quantum Frobenius we divide the specialized unital form by the ideal generated by the low-degree image of the De Concini--Kac forms, and identify the quotient through its PBW basis, its primitive elements and a rank-one bracket computation; the modified version follows by restricting to weights (Section~\ref{fr:section}, Theorems~\ref{intro:C}(3) and~\ref{intro:D}). Section~\ref{xz:section} matches root divided powers and reflection maps for $B(m,n)$ and $B(n,m)$ across the semilinear change $v\mapsto\mathrm i/t$ (Theorem~\ref{intro:E}).

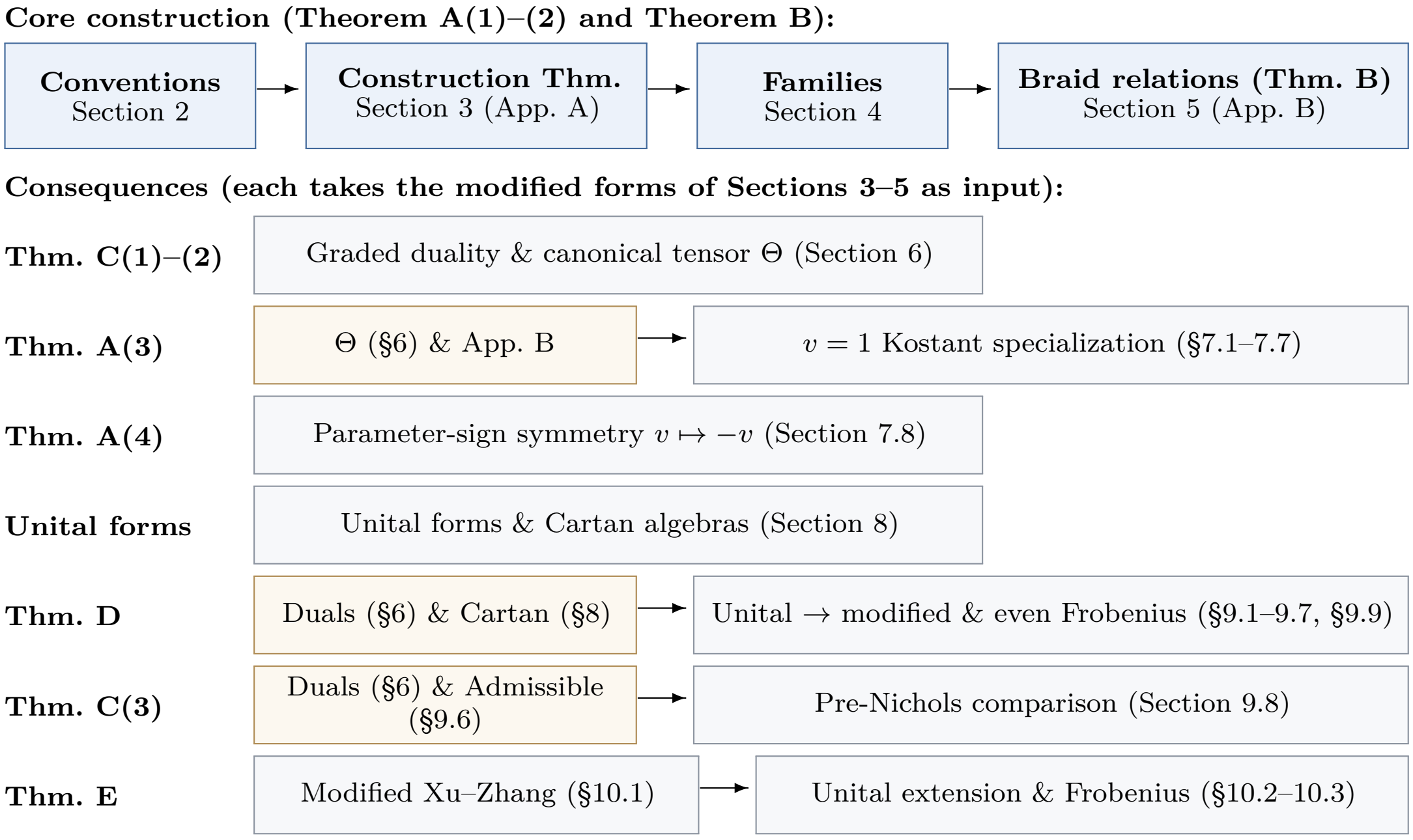
\begin{figure}[ht]
\centering
\definecolor{spinebg}{RGB}{236,242,250}
\definecolor{spinebd}{RGB}{65,105,155}
\definecolor{branchbg}{RGB}{247,248,250}
\definecolor{branchbd}{RGB}{140,148,160}
\definecolor{suppbg}{RGB}{252,248,240}
\definecolor{suppbd}{RGB}{175,140,85}
\setlength{\unitlength}{1pt}
\begin{picture}(410,232)(0,0)
% --- TOP ROW: Core construction (Thm A(1)-(2) & Thm B) ---
\put(0,222){\scriptsize\textbf{Core construction (Theorem~\ref{intro:A}(1)--(2) and Theorem~\ref{intro:B}):}}
\put(0,190){\fcolorbox{spinebd}{spinebg}{\parbox[b][24pt][c]{66pt}{\centering\scriptsize\setlength{\baselineskip}{8.5pt}\textbf{Conventions}\\Section~\ref{conv:section}}}}
\put(73,204){\vector(1,0){12}}
\put(87,190){\fcolorbox{spinebd}{spinebg}{\parbox[b][24pt][c]{92pt}{\centering\scriptsize\setlength{\baselineskip}{8.5pt}\textbf{Construction Thm.}\\Section~\ref{core:gluing} (App.~\ref{local:section})}}}
\put(186,204){\vector(1,0){12}}
\put(200,190){\fcolorbox{spinebd}{spinebg}{\parbox[b][24pt][c]{66pt}{\centering\scriptsize\setlength{\baselineskip}{8.5pt}\textbf{Families}\\Section~\ref{fam:section}}}}
\put(273,204){\vector(1,0){12}}
\put(287,190){\fcolorbox{spinebd}{spinebg}{\parbox[b][24pt][c]{112pt}{\centering\scriptsize\setlength{\baselineskip}{8.5pt}\textbf{Braid relations (Thm.~\ref{intro:B})}\\Section~\ref{st:section} (App.~\ref{uniform:formal-fibre})}}}

% --- SEPARATOR & BRANCHES ---
\put(0,173){\scriptsize\textbf{Consequences (each takes the modified forms of Sections~\ref{core:gluing}--\ref{st:section} as input):}}

% Row 1: Thm C(1)-(2)
\put(0,153){\scriptsize\textbf{Thm.~\ref{intro:C}(1)--(2)}}
\put(72,148){\fcolorbox{branchbd}{branchbg}{\parbox[b][16pt][c]{204pt}{\centering\scriptsize Graded duality \& canonical tensor $\Theta$ (Section~\ref{dual:section})}}}

% Row 2: Thm A(3)
\put(0,127){\scriptsize\textbf{Thm.~\ref{intro:A}(3)}}
\put(72,122){\fcolorbox{suppbd}{suppbg}{\parbox[b][16pt][c]{104pt}{\centering\scriptsize $\Theta$ (\S\ref{dual:section}) \& App.~\ref{uniform:formal-fibre}}}}
\put(183,132){\vector(1,0){14}}
\put(199,122){\fcolorbox{branchbd}{branchbg}{\parbox[b][16pt][c]{200pt}{\centering\scriptsize $v=1$ Kostant specialization (\S\ref{core:kostant}--\ref{core:evensection})}}}

% Row 3: Thm A(4)
\put(0,101){\scriptsize\textbf{Thm.~\ref{intro:A}(4)}}
\put(72,96){\fcolorbox{branchbd}{branchbg}{\parbox[b][16pt][c]{204pt}{\centering\scriptsize Parameter-sign symmetry $v\mapsto -v$ (Section~\ref{dot:sign-section})}}}

% Row 4: Unital forms
\put(0,75){\scriptsize\textbf{Unital forms}}
\put(72,70){\fcolorbox{branchbd}{branchbg}{\parbox[b][16pt][c]{204pt}{\centering\scriptsize Unital forms \& Cartan algebras (Section~\ref{core:torus})}}}

% Row 5: Thm D
\put(0,49){\scriptsize\textbf{Thm.~\ref{intro:D}}}
\put(72,44){\fcolorbox{suppbd}{suppbg}{\parbox[b][16pt][c]{104pt}{\centering\scriptsize Duals (\S\ref{dual:section}) \& Cartan (\S\ref{core:torus})}}}
\put(183,54){\vector(1,0){14}}
\put(199,44){\fcolorbox{branchbd}{branchbg}{\parbox[b][16pt][c]{200pt}{\centering\scriptsize Unital $\to$ modified \& even Frobenius (\S\ref{fr:rescaled-roots}--\ref{fr:even-target}, \S\ref{fr:consequences})}}}

% Row 6: Thm C(3)
\put(0,23){\scriptsize\textbf{Thm.~\ref{intro:C}(3)}}
\put(72,18){\fcolorbox{suppbd}{suppbg}{\parbox[b][16pt][c]{104pt}{\centering\scriptsize Duals (\S\ref{dual:section}) \& Admissible (\S\ref{dual:good})}}}
\put(183,28){\vector(1,0){14}}
\put(199,18){\fcolorbox{branchbd}{branchbg}{\parbox[b][16pt][c]{200pt}{\centering\scriptsize Pre-Nichols comparison (Section~\ref{fr:prenichols})}}}

% Row 7: Thm E
\put(0,-3){\scriptsize\textbf{Thm.~\ref{intro:E}}}
\put(72,-8){\fcolorbox{branchbd}{branchbg}{\parbox[b][16pt][c]{122pt}{\centering\scriptsize Modified Xu--Zhang (\S\ref{xz:hopf-structure})}}}
\put(201,2){\vector(1,0){14}}
\put(217,-8){\fcolorbox{branchbd}{branchbg}{\parbox[b][16pt][c]{182pt}{\centering\scriptsize Unital extension \& Frobenius (\S\ref{xz:cartan-section}--\ref{xz:specialization})}}}
\end{picture}
\vspace{8pt}
\caption{Logical dependencies among the main results. Appendices~\ref{local:section} and~\ref{uniform:formal-fibre} supply the local rank-two calculations and the formal quantum supergroups, respectively. The unital extension of Xu--Zhang (Theorem~\ref{xz:unital-main}) combines Section~\ref{core:torus} with the Cartan enlargement of Section~\ref{xz:cartan-section}.}\label{intro:dep-graph}
\end{figure}

The local calculations of Appendix~\ref{local:section} and the identities of Section~\ref{core:genericpbw} may be taken on trust at first reading. Figure~\ref{intro:dep-graph} summarizes the logical dependencies among the main results.

\subsection{Relation to other work}\label{intro:literature}

\paragraph{Restricted versus degenerate integral forms.}
For $\mathfrak{gl}(M|N)$, our integral form differs from the restricted integral form of \cite{ZhangRes,DuGu,DuLinZhou} in its normalization of the odd root vectors. In the restricted form, the anticommutator of opposite odd generators specializes to a Cartan element, yielding $U(\g)$ at $v=1$. Our rescaling by powers of $v-v^{-1}$ (Section~\ref{intro:degenerate}) is invertible over $\F$ but not over $\A$, and forces the odd--odd bracket to vanish at $v=1$, yielding $U(\gdeg)$ after the appropriate toral quotient and scalar extension to $\C$.

\paragraph{Odd reflections and Weyl groupoids.}
Serganova's work on odd reflections and Weyl groupoids \cite[Section~3]{Serganova} provides a foundational perspective on changes of simple system. Gorelik--Hinich--Serganova develop a related root-groupoid framework \cite{GHS}; its relation to the Heckenberger--Yamane approach is discussed in \cite[Section~1.11]{GHS}.

\paragraph{Nichols algebras, PBW theory, and quantum Frobenius.}
Our construction builds on the generic reflection and PBW theory of Nichols algebras of diagonal type: the Weyl groupoid and its Matsumoto-type theorem \cite{HY}, Drinfeld doubles and their PBW bases and straightening \cite{HYDouble}, Lusztig isomorphisms \cite{H}, and right coideal subalgebras \cite{HS}. We use the presentations of \cite{A}, identified with quantum supergroups as in \cite{AAY}. For distinguished simple systems we also use Yamane's construction and PBW theorem \cite{Yamane}, and in type $B(0,2)$ we use the anisotropic PBW theorem of Clark--Hill--Wang \cite{CHW}. Even divided-power identities follow \cite[\S41.1.2, Propositions~41.1.4 and~41.1.7]{L}.

At admissible roots of unity, we identify our dual forms with Angiono's distinguished pre-Nichols algebras \cite{AngPre} using the specialization results of Andruskiewitsch--Angiono--Yakimov \cite{AAYPoisson}, with the corresponding Lie algebras described by Andruskiewitsch--Angiono--Rossi~Bertone \cite{AARLie}. For ordinary quantum groups, Lentner constructs Frobenius maps on the positive half at arbitrary roots of unity with a possibly braided enveloping-algebra target \cite[Theorem~6.1]{Len}, and Negron studies Lusztig's Frobenius functor at arbitrary roots of unity and the associated toral twists \cite[Sections~8--9]{Neg}.

\paragraph{Quantum covering groups and twistors.}
Quantum covering groups carry a parameter $\pi$ with $\pi^2=1$; at $\pi=-1$ they yield quantum supergroups without isotropic simple roots, which among the basic classical families with nonzero odd part means type $B(0,n)$. Chung--Sale--Wang construct Frobenius--Lusztig homomorphisms on their half and modified algebras \cite[Theorems~4.7--4.8]{CSW}. For $B(0,n)$ and $B(n,0)$, the twistor of Clark--Fan--Li--Wang identifies the modified quantum algebras, their divided-power forms, and an enlarged-Cartan version after adjoining $\mathrm i$ and changing the parameter \cite[Theorems~4.3--4.4 and Proposition~4.12]{CFLW}. Theorem~\ref{intro:D} constructs quantum Frobenius homomorphisms for all basic classical families considered here, including simple systems with isotropic odd roots, while Theorem~\ref{intro:E} establishes an integral Xu--Zhang correspondence between $B(m,n)$ and $B(n,m)$ for all corresponding ordered simple systems.

\paragraph{Relation to the work of Angiono and Vay \cite{AV}.}
During the preparation of this paper, we became aware of closely related work by Angiono and Vay \cite{AV}, who construct divided-power quantum groups from one-parameter families of Nichols algebras of diagonal type, obtaining PBW bases, integral Lusztig isomorphisms, and a Frobenius extension with an enveloping-algebra quotient \cite[Proposition~3.2 and Theorems~3.16 and~4.10]{AV}; their framework also covers Nichols types beyond the basic classical superalgebras. Our work differs from and complements \cite{AV} in four ways:
\begin{enumerate}[label=\textup{(\roman*)},leftmargin=2.2em,itemsep=2pt]
\item \emph{No extra localization.} The coefficient rings of \cite{AV} invert type-dependent polynomials \cite[Table~1]{AV}, whereas our coefficient rings are pure Laurent polynomial rings over $\Z$ ($\Z[v^{\pm1}]$, or $\Z[v^{\pm1},u^{\pm1}]$ for $D(2,1;\alpha)$), so specialization at $1$ remains defined.
\item \emph{Strict braid relations.} We normalize the Lusztig isomorphisms so that braid composites agree on the nose (Theorem~\ref{intro:B}), making the composite attached to a Weyl-groupoid morphism independent of its reduced expression.
\item \emph{Arbitrary-order Frobenius.} Rather than imposing the centrality assumption \cite[(2.21)]{AV}, our Frobenius homomorphisms are constructed at every finite order, with the target root datum and braiding determined explicitly by the specialization (Theorem~\ref{intro:D}).
\item \emph{Geometric applications.} Motivated by the Gaiotto conjectures, we also establish the $v=1$ specialization to $U(\gdeg)$ up to a Drinfeld twist, the $v\mapsto -v$ comparison, and the integral Xu--Zhang correspondence (Theorems~\ref{intro:A} and~\ref{intro:E}).
\end{enumerate}

\paragraph{Acknowledgements.}
We thank Hiroyuki Yamane for bringing Nichols algebras and related literature to our attention, and Vera Serganova, Weiqiang Wang for their helpful comments and suggestions. The research of M.F.\ was supported by the Israel Science Foundation (grant No.~994/24). The research of J.W.\ was supported by the National Natural Science Foundation of China (grant No.~12671038). The research of R.Y.\ was supported by the National Key R\&D Program of China (No.~2025YFA1018000) and the National Natural Science Foundation of China (grant No.~12288201).

\paragraph{AI disclosure.}
AI tools were used extensively in the preparation of this manuscript: GPT (versions~5.4--6.2) produced the initial computations and proofs throughout the paper, while Claude and Gemini assisted with structural simplifications, verification, and revisions. We read the manuscript and provided comments to improve the exposition. We take full responsibility for the contents of the paper.

% ===============================================================
\section{Conventions and the integral form}\label{conv:section}

This section fixes conventions. Most of it is standard; the conventions specific to this paper are the reflection coefficients \eqref{conv:reflection-coefficients}, the parity-lift rescaling \eqref{conv:prescribed}, and the PBW module \eqref{conv:pbwmodule}. The most frequently used symbols are listed in Table~\ref{conv:notationtable} at the end of the section.
\subsection{Superalgebras}\label{conv:super}
Unless stated otherwise, vector spaces and modules are $\Z/2\Z$-graded, ``algebra'' means associative superalgebra, and homomorphisms preserve parity. By default, Hopf algebras are understood in the category of super vector spaces. We use ``ordinary'' for structures without a parity grading, and ``underlying ordinary algebra'' when forgetting parity. Coefficient rings and Cartan algebras are purely even.

The parity of a homogeneous element $x$ is $p(x)\in\{0,1\}$, regarded as an integer whenever it appears in an exponent. For a superspace $V$, its parity reversal $\Pi V$ has components $(\Pi V)_{\bar a}=V_{\bar a+\bar1}$. Tensor products of superalgebras follow the Koszul sign rule,
\[
 (a\otimes b)(c\otimes d)=(-1)^{p(b)p(c)}ac\otimes bd,
\]
and the super flip is $c_{\mathrm s}(a\otimes b)=(-1)^{p(a)p(b)}b\otimes a$. For a scalar $c$ and homogeneous elements $x,y$, we write
\[
 [x,y]_c=xy-c\,yx,\qquad [x,y]=[x,y]_{(-1)^{p(x)p(y)}}.
\]
Thus $[x,y]$ always denotes the supercommutator; it reduces to the ordinary commutator whenever $x$ or $y$ is even.

For a Hopf superalgebra we write $\Delta$, $\varepsilon$, and $S$ for the coproduct, counit, and antipode, and use Sweedler notation $\Delta(x)=\sum x_{(1)}\otimes x_{(2)}$. Unadorned tensor products $\otimes$ are algebraic, whereas $\widehat\otimes$ denotes the completed tensor product in the $\hbar$-adic topology, where $\hbar=v-1$ (Section~\ref{conv:families}). We set $\N=\{0,1,2,\ldots\}$, take an empty product to be $1$, and write $\delta_{ij}$ for the Kronecker symbol.

\subsection{Integral forms}\label{conv:forms}
Let $\A$ be an integral domain with fraction field $\F$, and let $U$ be an $\F$-superalgebra. An \emph{$\A$-form} of $U$ is an $\A$-subsuperalgebra $U_\A\subseteq U$ for which the natural map $\F\otimes_\A U_\A\to U$ is an isomorphism. If $U$ is a Hopf superalgebra, a \emph{Hopf $\A$-form} is an $\A$-form satisfying
\[
 \Delta(U_\A)\subseteq U_\A\otimes_\A U_\A,\qquad
 \varepsilon(U_\A)\subseteq\A,\qquad S(U_\A)\subseteq U_\A.
\]
For modified algebras we use the same definition of an $\A$-form, requiring in addition that all weight idempotents belong to it; the modified tensor structure is specified in Section~\ref{conv:bg}. All forms constructed in this paper are free $\A$-modules. Since a free $\A$-module is flat, the natural map $U_\A\otimes_\A U_\A\to U\otimes_\F U$ is injective, and we view $U_\A\otimes_\A U_\A$ as an $\A$-submodule of $U\otimes_\F U$.

In this paper, an \emph{$\A$-lattice} in an $\F$-vector space $V$ means a free $\A$-submodule $M\subseteq V$ with $\F M=V$. For a ring homomorphism $\varphi\colon\A\to k$ to an ordinary commutative ring, the \emph{specialization} of $U_\A$ at $\varphi$ is $k\otimes_{\varphi,\A}U_\A$; when $k$ is a field, we also call this algebra the \emph{fibre} at $\varphi$. For submodules $M,N$ of an $\A$-algebra, $MN$ denotes the $\A$-span of all products $mn$ with $m\in M$ and $n\in N$. A \emph{triangular decomposition} $U_\A=L^-\T L^+$ means that multiplication induces an isomorphism of $\A$-modules
\[
 L^-\otimes_\A\T\otimes_\A L^+\xrightarrow{\ \sim\ }U_\A;
\]
the three factors are the \emph{negative}, \emph{Cartan}, and \emph{positive parts}. A \emph{Laurent unit} is a signed Laurent monomial in the parameters of the coefficient ring, namely $\pm v^a$ in the one-parameter ring and $\pm v^au^b$ in the two-parameter ring of Section~\ref{conv:families}, with $a,b\in\Z$.

\subsection{Roots, simple systems and the Weyl groupoid}
\label{conv:roots}
For each family we fix (in Section~\ref{conv:families} or in its dedicated section) a lattice containing the roots, equipped with a symmetric bilinear form $(\cdot,\cdot)$ induced by an invariant form on $\g$. We write $\Phi=\Phi_{\bar0}\sqcup\Phi_{\bar1}$ for the root system and $Q=\Z\Phi$ for the root lattice (for instance, in type $A$, $Q$ is the coordinate-difference lattice of $\mathfrak{gl}(M|N)$ from Section~\ref{ag:fields}). Root parity extends to an additive map $p\colon Q\to\Z/2\Z$, whose values we represent by $0$ and $1$.

We grade all algebras below by $Q$. For a homogeneous element $x$, we call $|x|\in Q$ its \emph{root degree}. For a $Q$-graded algebra $U=\bigoplus_{\gamma\in Q}U_\gamma$, an $\A$-submodule $M\subseteq U$ is \emph{homogeneous} if $M=\bigoplus_{\gamma\in Q}(M\cap U_\gamma)$. Separately, the \emph{toral lattice} $\Lambda$ indexes the group-like elements $K_\lambda$, and we fix a homomorphism $Q\to\Lambda$; for $\alpha\in Q$, we write $K_\alpha$ for the group-like element indexed by the image of $\alpha$ in $\Lambda$.

A root $\beta\in\Phi$ is \emph{isotropic} if $(\beta,\beta)=0$; every isotropic root is odd. For a nonisotropic root $\alpha$, we set
\[
 \alpha^\vee=\frac{2\alpha}{(\alpha,\alpha)},\qquad
 \langle\alpha^\vee,\beta\rangle=\frac{2(\alpha,\beta)}{(\alpha,\alpha)}.
\]
If $\beta$ is a nonisotropic odd root, then $2\beta\in\Phi_{\bar0}$; this occurs only in types $B(m,n)$ and $G(3)$. The \emph{reduced root system} $\Phi^{\mathrm{red}}$ is obtained from $\Phi$ by omitting $2\beta$ for every nonisotropic odd root $\beta$, as in \cite[Example~9]{HY}. In the positive and negative halves, PBW root vectors are indexed by the positive and negative reduced roots, respectively, which are pairwise nonparallel within each half; the divided powers at a nonisotropic odd root $\beta$ account for both $\beta$ and $2\beta$.

An \emph{ordered simple system} is a tuple $B=(\alpha_i)_{i\in I}$ of simple roots indexed by a finite totally ordered set $I$. We write $p_i=p(\alpha_i)$, $\Phi^+(B)$ for the corresponding set of positive roots, and
\[
 Q^+(B)=\sum_{i\in I}\N\alpha_i,\qquad
 \hgt_B\Bigl(\sum_{i\in I}n_i\alpha_i\Bigr)=\sum_{i\in I}n_i.
\]
For $\gamma\in Q^+(B)$, homogeneous elements of root degree $\gamma$ or $-\gamma$ are assigned height $\hgt_B(\gamma)$, so height is nonnegative on both halves and Cartan elements have height zero.

The even roots $\Phi_{\bar0}$ form the root system of the reductive Lie algebra $\g_{\bar0}$ (Table~\ref{main:pairs}). For every ordered simple system $B$, the set $\Phi^+_{\bar0}(B)=\Phi_{\bar0}\cap\Phi^+(B)$ is a positive system of $\Phi_{\bar0}$; we write $\Pi_{\bar0}(B)$ for its simple roots. Every even simple root of $B$ belongs to $\Pi_{\bar0}(B)$, but in general $\Pi_{\bar0}(B)$ also contains roots that are not simple in $B$ (for instance, sums of two isotropic simple roots). For $i\in I$, the \emph{reflected system} $\mathbf{r}_iB=(\alpha_j')_{j\in I}$ is given by
\[
 \alpha_i'=-\alpha_i,\qquad \alpha_j'=\alpha_j+m_{ij}\alpha_i\quad(j\ne i),
\]
where
\[
 m_{ij}=
 \begin{cases}
 -2(\alpha_i,\alpha_j)/(\alpha_i,\alpha_i),&\alpha_i\text{ nonisotropic (even or odd)},\\
 1,&\alpha_i\text{ isotropic and }(\alpha_i,\alpha_j)\ne0,\\
 0,&\alpha_i\text{ isotropic and }(\alpha_i,\alpha_j)=0.
 \end{cases}
\]
When the simple system changes, the ambient lattices $Q$ and $\Lambda$ and the homomorphism $Q\to\Lambda$ remain fixed. For a permutation $\pi$ of $I$, the relabelled system $\pi B$ is defined by $(\pi B)_{\pi(i)}=\alpha_i$ (Section~\ref{core:relabelling}).

The ordered simple systems form a graph, the \emph{reflection graph}, with an edge joining $B$ to $\mathbf{r}_iB$ for each $i\in I$. On each connected component of this graph we use the \emph{Weyl groupoid} of \cite{HY}. Its objects are the ordered simple systems in that component, and its morphisms are generated by the simple reflections $\mathbf{r}_i\colon B\to \mathbf{r}_iB$; a morphism records its source, its target, and the associated labelled lattice map.

A \emph{reduced expression} of a morphism is a factorization of minimal length into simple reflections (isotropic odd reflections included). Each ordered simple system $B$ is the source of a unique \emph{longest morphism}. Given a reduced expression $(i_1,\ldots,i_t)$ of this longest morphism, set $B^{(0)}=B$ and $B^{(k)}=\mathbf{r}_{i_k}B^{(k-1)}$; then the roots
\[
 \beta_k=\bigl(B^{(k-1)}\bigr)_{i_k}\in Q\qquad(1\le k\le t)
\]
are precisely the positive reduced roots of $B$, each occurring once \cite{HY}. Any two reduced expressions of the same morphism are related by rank-two braid moves \cite[Theorem~29]{HY}.

These braid moves are encoded in the \emph{Artin groupoid}. It has the same objects as the Weyl groupoid and one invertible generator for each pair $(B,i)$. For $i\ne j$, let $m$ be the number of positive reduced roots in $\Phi\cap(\Z\alpha_i+\Z\alpha_j)$. The two alternating words of length $m$ starting at $B$, one beginning with $i$ and one with $j$, define the same Weyl-groupoid morphism (same source, target, and labelled lattice map); the rank-two \emph{braid relation} at $(B,i,j)$ identifies the corresponding words in the Artin groupoid.

\subsection{Quantum numbers}\label{conv:qnumbers}
Let $q$ and $z$ be indeterminates. All quantum integers, factorials, and Gaussian coefficients below are Laurent polynomials, so they may be evaluated at units in any commutative ring. We define the symmetric quantum numbers by
\[
 \{n\}_q=q^n-q^{-n},\qquad
 [n]_q=\frac{q^n-q^{-n}}{q-q^{-1}},\qquad
 [n]_q!=\prod_{j=1}^n[j]_q,
\]
and abbreviate $\{n\}=\{n\}_v$ and $[n]=[n]_v$. In particular,
\[
 \{1\}=v-v^{-1},\qquad [2]=v+v^{-1},\qquad \{2\}=\{1\}[2]=v^2-v^{-2}.
\]
For nonisotropic odd roots we use the \emph{signed} quantum integers and factorials \cite[Section~2.4]{CHW}:
\[
 [n]^-_q=\frac{(-q)^n-q^{-n}}{-q-q^{-1}},\qquad
 [n]^-_q!=\prod_{j=1}^n[j]^-_q.
\]
They satisfy
\[
 [2j]^-_q=-\{1\}_q\,[j]_{q^2},\qquad
 [2j+1]^-_q=\frac{q^{2j+1}+q^{-2j-1}}{q+q^{-1}},\qquad
 [n]^-_{q^{-1}}=(-1)^{n-1}[n]^-_q;
\]
in particular $[2]^-_q=-\{1\}_q$ and $[n]^-_{q^{-1}}!=(-1)^{\binom n2}[n]^-_q!$. The nonsymmetric quantum integers and factorials are
\[
 (n)_z=\frac{1-z^n}{1-z}=1+z+\cdots+z^{n-1},\qquad
 (n)_z!=\prod_{j=1}^n(j)_z,
\]
related to the symmetric and signed versions by
\[
 [n]_q=q^{1-n}(n)_{q^2},\qquad [n]^-_q=q^{1-n}(n)_{-q^2},\qquad
 [n]_q!=q^{-\binom n2}(n)_{q^2}!,\qquad
 [n]^-_q!=q^{-\binom n2}(n)_{-q^2}!.
\]
For $m\in\Z$ and $t\in\N$, the symmetric and nonsymmetric Gaussian coefficients are
\[
 \qbin mt_q=\prod_{j=1}^t\frac{q^{m-j+1}-q^{-m+j-1}}{q^j-q^{-j}},
 \qquad
 \binom mt_z=\prod_{j=1}^t\frac{1-z^{m-j+1}}{1-z^j},
\]
which satisfy $\qbin mt_q=q^{-t(m-t)}\binom mt_{q^2}$. Both are Laurent polynomials (in $q$ and in $z$, respectively) for every $m\in\Z$.

\subsection{Families and coefficient rings}\label{conv:families}
We describe the basic classical Lie superalgebras below over $\C$; each admits a split form over $\Q$, or over $\Q(\alpha)$ in type $D(2,1;\alpha)$. For background, see \cite[Chapters~2 and~4]{Musson}. With $m,n\ge0$, $M=m+1$, and $N=n+1$, we set
\[
 A(m,n)=\mathfrak{sl}(M|N)\quad(M\ne N),\qquad
 A(m,m)=\mathfrak{psl}(M|M)\quad(M\ge2).
\]
The orthosymplectic families are $B(m,n)$ ($m,n\ge0$, $m+n>0$), $C(n)$ ($n\ge2$), and $D(m,n)$ ($m\ge2$, $n\ge1$); the nonsimple cases $A(0,0)$ and $C(1)$ are excluded. The exceptional families are $F(4)$, $G(3)$, and $D(2,1;\alpha)$ with $\alpha\in\C\setminus\{0,-1\}$. In type $A$, we first construct the integral form for $\mathfrak{gl}(M|N)$; the modified forms for $\mathfrak{sl}(M|N)$ and $\mathfrak{psl}(M|M)$ use the same root divided powers together with the weight lattices in Table~\ref{conv:cartantable} (Proposition~\ref{dot:type-a}).

Set
\[
 \A_0=\Z[v^{\pm1}],\qquad \F_0=\Q(v),\qquad \hbar=v-1.
\]
Except in type $D(2,1;\alpha)$ with $\alpha\notin\Q$, we take $\A=\A_0$ and $\F=\F_0$.\footnote{Both the rational and nonrational cases of $D(2,1;\alpha)$ arise from a common two-parameter integral form over $\Z[v^{\pm1},u^{\pm1}]$; see Proposition~\ref{d:basechange}.} In type $D(2,1;\alpha)$, the parameters at the three even root pairs $\pm2w_a$ are denoted by $v_1,v_2,v_3$, with $v_1v_2v_3=1$. If $\alpha=a/b\in\Q\setminus\{0,-1\}$ in lowest terms with $b>0$, we set
\[
 (v_1,v_2,v_3)=(v^b,v^a,v^{-a-b}).
\]
If $\alpha\notin\Q$, we take algebraically independent indeterminates $v,u$ and set
\begin{equation}\label{main:gaussian}
 \A=\A_{\mathrm{nr}}=\Z[v^{\pm1},u^{\pm1}],\qquad
 \F=\F_{\mathrm{nr}}=\Q(v,u),\qquad
 (v_1,v_2,v_3)=(v,u,(vu)^{-1}).
\end{equation}
The same two-parameter algebra serves all nonrational $\alpha$: the assignments $v\mapsto e^z$, $u\mapsto e^{\alpha z}$ embed its parameter field into $\C((z))$ and yield the relative even-root parameters $1,\alpha,-1-\alpha$ (Lemma~\ref{d:character}).

We denote specializations of $\A$ by $\varphi$. Specifically, $\varphi_1\colon\A\to\Z$ denotes evaluation at $v=1$ in the one-parameter case and at $v=u=1$ in the two-parameter case; we keep the same notation after extending scalars to $\Z[1/2]$, $\Q$, or $\C$. We write $\varphi_\zeta$ for a root-of-unity specialization sending $v\mapsto\zeta$, where $\zeta$ has finite order $\ell$.

Table~\ref{main:pairs} lists the even part $\g_{\bar0}$ and the odd part $\g_{\bar1}$ as a $\g_{\bar0}$-module. Here $\C^d_+$ and $\C^{2r}_-$ denote the natural $\mathfrak{so}_d$- and $\mathfrak{sp}_{2r}$-modules (with subscripts indicating symmetric and alternating forms), $\mathrm{Spin}_7$ is the eight-dimensional spin module of $\mathfrak{so}_7$, and $V_7$ is the seven-dimensional fundamental $\mathfrak g_2$-module. Tensor products carry the action of the direct sum of the corresponding factors, and
\[
 \mathfrak s(\mathfrak{gl}_M\oplus\mathfrak{gl}_N)
 =\{(A,B):\operatorname{tr}A-\operatorname{tr}B=0\}.
\]
In type $A$, the actions on the two odd summands are $X\mapsto AX-XB$ and $Y\mapsto BY-YA$; for $M=N$ the two copies of $\operatorname{Hom}(\C^M,\C^M)$ correspond to the two opposite directions between the natural modules, and for $M\ne N$ the same formulas give the action of the centre.

\begin{table}[ht]
\centering\small
\renewcommand{\arraystretch}{1.15}
\begin{tabular}{lll}
\toprule
Family & $\g_{\bar0}$ & $\g_{\bar1}$\\\midrule
$A(m,n),\ M\ne N$ & $\mathfrak s(\mathfrak{gl}_M\oplus\mathfrak{gl}_N)$
 & $\operatorname{Hom}(\C^N,\C^M)\oplus\operatorname{Hom}(\C^M,\C^N)$\\
$A(m,m),\ M\ge2$ & $\mathfrak{sl}_M\oplus\mathfrak{sl}_M$
 & $\operatorname{Hom}(\C^M,\C^M)\oplus\operatorname{Hom}(\C^M,\C^M)$\\
$B(m,n)$ & $\mathfrak{so}_{2m+1}\oplus\mathfrak{sp}_{2n}$ & $\C^{2m+1}_+\otimes\C^{2n}_-$\\
$C(n)$ & $\mathfrak{so}_2\oplus\mathfrak{sp}_{2n-2}$ & $\C^2_+\otimes\C^{2n-2}_-$\\
$D(m,n)$ & $\mathfrak{so}_{2m}\oplus\mathfrak{sp}_{2n}$ & $\C^{2m}_+\otimes\C^{2n}_-$\\
$F(4)$ & $\mathfrak{so}_7\oplus\mathfrak{sl}_2$ & $\mathrm{Spin}_7\otimes\C^2$\\
$G(3)$ & $\mathfrak g_2\oplus\mathfrak{sl}_2$ & $V_7\otimes\C^2$\\
$D(2,1;\alpha)$ & $\mathfrak{sl}_2^{\oplus3}$ & $\C^2\otimes\C^2\otimes\C^2$\\\bottomrule
\end{tabular}
\caption{The even Lie algebra and its odd module.}\label{main:pairs}
\end{table}
\FloatBarrier

\subsection{Quantum doubles}\label{conv:doubles}
Fix an ordered simple system $B=(\alpha_i)_{i\in I}$. The positive and negative parts of $U(B)$ are Nichols algebras, whose construction we recall first.

\subsubsection{Nichols algebras}
We fix a symmetric bicharacter $b\colon\Lambda\times\Lambda\to\F^\times$. In the one-parameter families, $b(\lambda,\mu)=v^{(\lambda,\mu)}$ for the chosen bilinear form; in type $D(2,1;\alpha)$ we use \eqref{d:bichar}. For $\gamma,\eta\in Q$, we write $b(\gamma,\eta)$ for the value of $b$ on their images under $Q\to\Lambda$, and set
\[
 \chi(\gamma,\eta)=(-1)^{p(\gamma)p(\eta)}b(\gamma,\eta)
 \qquad(\gamma,\eta\in Q).
\]
Consider the category $\mathrm{sVect}^{Q}_{\F}$ of $Q$-graded super vector spaces over $\F$ in which the component of degree $\gamma$ has parity $p(\gamma)$ and morphisms preserve the $Q$-grading. Its tensor product carries the total $Q$-grading and has unit object $\F$ in degree zero. The bicharacter $\chi$ equips $\mathrm{sVect}^{Q}_{\F}$ with a braiding
\[
 c(x\otimes y)=\chi(|x|,|y|)\,y\otimes x
\]
on homogeneous elements $x,y$.

With $p_i=p(\alpha_i)$, consider the object
\[
 V=\bigoplus_{i\in I}(\Pi^{p_i}\F)_{\alpha_i},
\]
where $\Pi$ is the parity reversal of Section~\ref{conv:super} and the subscript indicates the $Q$-degree. Writing $x_i$ for the basis vector of the $i$-th summand (so $|x_i|=\alpha_i$ and $p(x_i)=p_i$), the tensor algebra $T(V)$ is a braided Hopf algebra in $\mathrm{sVect}^{Q}_{\F}$ with primitive generators
\[
 \underline\Delta(x_i)=x_i\otimes1+1\otimes x_i\qquad(i\in I),
\]
where $T(V)\otimes T(V)$ carries the braided multiplication
\[
 (x\otimes y)(x'\otimes y')=\chi(|y|,|x'|)\,xx'\otimes yy'
\]
for homogeneous $x,y,x',y'\in T(V)$. The \emph{Nichols algebra} of $V$ is the quotient of $T(V)$ by the largest braided Hopf ideal that is homogeneous for tensor length and meets $\F\oplus V$ trivially \cite[Definition~5.1]{H}.

Set $\chi_{ij}=\chi(\alpha_i,\alpha_j)$. The generalized Cartan matrix of $\chi$ has entries
\begin{equation}\label{conv:cartan-entries}
 c_{ii}(\chi)=2,\qquad
 c_{ij}(\chi)=-\min\{n\ge0:
 (n+1)_{\chi_{ii}}(1-\chi_{ii}^{n}\chi_{ij}\chi_{ji})=0\}
 \quad(i\ne j).
\end{equation}
These minima exist in all finite-root cases used here \cite[Section~3.3]{H}. Two distinct vertices $i,j\in I$ are called \emph{disconnected} if $c_{ij}(\chi)=0$.

\subsubsection{The generic algebra \texorpdfstring{$U(B)$}{U(B)}}
For each root $\gamma\in\Phi$, let $v_\gamma$ be the Laurent monomial with coefficient $1$ satisfying $v_\gamma^2=b(\gamma,\gamma)$. Outside type $D(2,1;\alpha)$, we have $(\gamma,\gamma)/2\in\Z$ and $v_\gamma=v^{(\gamma,\gamma)/2}$: in particular, $v_\gamma=1$ if $\gamma$ is isotropic odd, while every nonisotropic odd root (occurring only in types $B(m,n)$ and $G(3)$) satisfies $(\gamma,\gamma)=-2$ and $v_\gamma=v^{-1}$ (Sections~\ref{b:normalization} and~\ref{ag:g3}). For $D(2,1;\alpha)$, we have $v_{\pm2w_a}=v_a$ with $v_a$ as in Section~\ref{conv:families} (covering both the rational and two-parameter cases) and $v_\gamma=1$ at odd roots. At a nonisotropic simple root $\alpha_i$, we abbreviate $v_i=v_{\alpha_i}$. Define
\begin{equation}\label{conv:generic-mixed}
 \kappa_i=\begin{cases}
 v_i-v_i^{-1},&\alpha_i\text{ even},\\
 \{1\},&\alpha_i\text{ isotropic odd},\\
 \{1\}(v_i+v_i^{-1}),&\alpha_i\text{ nonisotropic odd}.
 \end{cases}
\end{equation}
For a nonisotropic odd simple root, the third value is $\{2\}$.

Let $U^+(B)$ and $U^-(B)$ be the Nichols algebras of the $Q$-graded super vector spaces
\[
 V^+=V,\qquad
 V^-=\bigoplus_{i\in I}(\Pi^{p_i}\F)_{-\alpha_i},
\]
with braidings $\chi$ and $\chi^{-1}$, respectively, and denote the generators corresponding to their $i$-th summands by $E_i$ and $F_i$. Thus $|E_i|=\alpha_i$, $|F_i|=-\alpha_i$, and $p(E_i)=p(F_i)=p_i$. Forming the quantum double of $U^+(B)$ and $U^-(B)$ via the skew pairing of Section~\ref{conv:pairing} and identifying the two toral copies \cite[Section~3]{HYDouble} produces the Hopf superalgebra $U(B)$, generated by $E_i$, $F_i$ ($i\in I$), and even group-like elements $K_\lambda$ ($\lambda\in\Lambda$). Writing $K_i=K_{\alpha_i}$, the defining relations beyond those of $U^\pm(B)$ and $K_\lambda K_\mu=K_{\lambda+\mu}$, $K_0=1$ are
\begin{equation}\label{conv:defining-relations}
\begin{gathered}
 K_\lambda E_iK_\lambda^{-1}=b(\lambda,\alpha_i)E_i,\qquad
 K_\lambda F_iK_\lambda^{-1}=b(\lambda,\alpha_i)^{-1}F_i,\\
 [E_i,F_j]=\delta_{ij}\frac{K_i-K_i^{-1}}{\kappa_i}.
\end{gathered}
\end{equation}
We call the relations between $E_i$ and $F_j$ the \emph{mixed relations}. The coproduct is
\begin{equation}\label{conv:generator-coproducts}
\begin{gathered}
 \Delta(E_i)=E_i\otimes1+K_i\otimes E_i,\qquad
 \Delta(F_i)=F_i\otimes K_i^{-1}+1\otimes F_i,\\
 \Delta(K_\lambda)=K_\lambda\otimes K_\lambda,
\end{gathered}
\end{equation}
with counit $\varepsilon(E_i)=\varepsilon(F_i)=0$, $\varepsilon(K_\lambda)=1$, and antipode $S(E_i)=-K_i^{-1}E_i$, $S(F_i)=-F_iK_i$, $S(K_\lambda)=K_\lambda^{-1}$. Multiplication gives the generic triangular decomposition $U^-(B)\otimes_\F\F[\Lambda]\otimes_\F U^+(B)\cong U(B)$.

The elements $K_\lambda$ have root degree zero. The two Nichols algebras carry braided coproducts $\underline\Delta_+$ and $\underline\Delta_-$ (for the braidings $\chi$ and $\chi^{-1}$, respectively), in which $E_i$ and $F_i$ are primitive:
\begin{equation}\label{conv:braided-coproducts}
 \underline\Delta_+(E_i)=E_i\otimes1+1\otimes E_i,\qquad
 \underline\Delta_-(F_i)=F_i\otimes1+1\otimes F_i.
\end{equation}
Writing $\underline\Delta_+(x)=\sum x_{(1)}\otimes x_{(2)}$ and $\underline\Delta_-(y)=\sum y_{(1)}\otimes y_{(2)}$ for homogeneous $x\in U^+(B)$ and $y\in U^-(B)$, the relation to $\Delta$ on $U(B)$ is
\begin{equation}\label{conv:braided-unital-coproducts}
 \Delta(x)=\sum x_{(1)}K_{|x_{(2)}|}\otimes x_{(2)},\qquad
 \Delta(y)=\sum y_{(1)}\otimes K_{|y_{(1)}|}y_{(2)}.
\end{equation}
We denote the braided antipodes of $U^+(B)$ and $U^-(B)$ by $\underline S_+$ and $\underline S_-$ (or simply $\underline S$ when the half is clear from context). They satisfy
\begin{equation}\label{conv:braided-unital-antipodes}
 S(x)=K_{-|x|}\underline S_+(x),\qquad
 S(y)=\underline S_-(y)K_{-|y|}.
\end{equation}
Whereas $S(ab)=(-1)^{p(a)p(b)}S(b)S(a)$, the braided antipodes reverse products with the corresponding braiding coefficient.

\subsubsection{Nichols ideals and shuffle multiplication}
We also use the quantum-symmetrizer and shuffle descriptions of the Nichols ideal. Let $V$ have diagonal braiding $c(x_i\otimes x_j)=\chi(\alpha_i,\alpha_j)\,x_j\otimes x_i$. On $V^{\otimes r}$, let $c_a$ act by $c$ on factors $a$ and $a+1$ and by the identity elsewhere. For $\pi\in\mathfrak S_r$ with reduced expression $\pi=\boldsymbol{\tau}_{a_1}\cdots\boldsymbol{\tau}_{a_l}$ in adjacent transpositions $\boldsymbol{\tau}_a=(a,a+1)$, put $c_\pi=c_{a_1}\cdots c_{a_l}$; by the braid relations this is independent of the reduced expression. The \emph{quantum symmetrizer} is
\[
 \mathcal S_{\chi,r}=\sum_{\pi\in\mathfrak S_r}c_\pi
 \qquad(\text{for example, }\mathcal S_{\chi,2}=\id+c),
\]
and $\mathcal S_\chi=\bigoplus_{r\ge0}\mathcal S_{\chi,r}$ has kernel equal to the Nichols ideal \cite[Section~1.7]{AAY}.

The \emph{quantum shuffle algebra} has underlying space $\bigoplus_{r\ge0}V^{\otimes r}$, with basis tensor $x_{i_1}\otimes\cdots\otimes x_{i_r}$ denoted by the word $i_1\cdots i_r$ ($i_a\in I$); see \cite[Section~3.1]{CHW}. The shuffle product $\star$ of two words sums over all ways of interleaving the second word into the first while preserving the internal order of each word, multiplying by $\chi(\alpha_i,\alpha_j)$ whenever a letter $j$ of the second word is placed before a letter $i$ of the first. For example,
\[
 ij\star k=ijk+\chi(\alpha_j,\alpha_k)\,ikj
              +\chi(\alpha_i,\alpha_k)\chi(\alpha_j,\alpha_k)\,kij.
\]
The empty word is the unit. The algebra homomorphism from $T(V)$ to the quantum shuffle algebra sending $x_i$ to the one-letter word $i$ has degree-$r$ component $\mathcal S_{\chi,r}$, so its image is the Nichols algebra of $V$.

Finally, to compare graded dimensions (as in type $D(2,1;\alpha)$, Section~\ref{d:coefficient-ring}), for any $Q^+(B)$-graded vector space $W$ with finite-dimensional homogeneous components we write
\[
 \operatorname{Hilb}W=\sum_{\nu\in Q^+(B)}(\dim_\F W_\nu)\,e^\nu,
 \qquad e^\nu e^\mu=e^{\nu+\mu},
\]
for its Hilbert series in the positive-height completion of $\Z[Q^+(B)]$.

\subsection{Bosonization and comparison with ordinary doubles}
\label{conv:bosonization}
To apply the generic PBW and Lusztig-isomorphism results of \cite{H,HYDouble}, we compare the defining relations and coproduct of the bosonization of $U(B)$ with those of the ordinary doubles studied there. Adjoin to $U(B)$ an even element $\mathsf{z}$ satisfying
\[
 \mathsf{z}^2=1,\qquad \mathsf{z} x\mathsf{z}^{-1}=(-1)^{p(x)}x
 \quad\text{for homogeneous }x\in U(B).
\]
Equipped with the ordinary coproduct $\Delta_{\mathrm{bos}}$ below, this is an ordinary Hopf algebra, the \emph{bosonization} of $U(B)$ \cite[Section~1.4]{AAY}. Define
\[
 \mathsf E_i=\kappa_iE_i,\qquad
 \mathsf F_i=F_i\mathsf{z}^{p_i},\qquad
 \mathsf K_i=K_i\mathsf{z}^{p_i},\qquad
 \mathsf L_i=K_i^{-1}\mathsf{z}^{p_i},
\]
where $\kappa_i$ is given by \eqref{conv:generic-mixed}. With $\chi_{ij}=\chi(\alpha_i,\alpha_j)$, the toral action and ordinary commutator become
\[
 \mathsf K_i\mathsf E_j\mathsf K_i^{-1}=\chi_{ij}\mathsf E_j,\qquad
 \mathsf K_i\mathsf F_j\mathsf K_i^{-1}=\chi_{ij}^{-1}\mathsf F_j,
\]
\[
 \mathsf E_i\mathsf F_j-\mathsf F_j\mathsf E_i
       =\delta_{ij}(\mathsf K_i-\mathsf L_i),\qquad
 \mathsf L_i=\mathsf K_i^{-1}.
\]
Under $\Delta_{\mathrm{bos}}$, the elements $K_\lambda$ and $\mathsf{z}$ are group-like and
\begin{equation}\label{conv:bosonized-coproduct}
 \Delta_{\mathrm{bos}}(\mathsf E_i)
   =\mathsf E_i\otimes1+\mathsf K_i\otimes\mathsf E_i,\qquad
 \Delta_{\mathrm{bos}}(\mathsf F_i)
   =1\otimes\mathsf F_i+\mathsf F_i\otimes\mathsf L_i.
\end{equation}
These relations and coproducts agree with \cite[Proposition~4.6 and (4.7)]{H} after imposing $\mathsf L_i=\mathsf K_i^{-1}$.

The positive halves of $U(B)$ and of the double in \cite{H} share the same braiding $\chi$. Our negative half uses $\chi^{-1}$, whereas \cite[(4.3)]{H} uses $\chi$; because $\chi$ is symmetric, the quantum symmetrizers show that $\chi$ and $\chi^{-1}$ define the same Nichols ideal. Since the Nichols relations are homogeneous in root degree, the assignments $E_i\mapsto\mathsf E_i$ and $F_i\mapsto\mathsf F_i$ preserve them.

\subsection{The skew pairing}\label{conv:pairing}
Write $U^+=U^+(B)$ and $U^-=U^-(B)$. We use the skew Hopf pairing
\[
 \langle\ ,\ \rangle\colon
 U^{\ge0}\times U^{\le0}\longrightarrow\F,\qquad
 U^{\ge0}=\F[\Lambda]U^+,\quad U^{\le0}=U^-\F[\Lambda],
\]
normalized on generators by
\[
 \langle E_i,F_j\rangle=-\delta_{ij}/\kappa_i,\qquad
 \langle K_\lambda,K_\mu\rangle=b(\lambda,\mu)^{-1},\qquad
 \langle E_i,K_\mu\rangle=\langle K_\lambda,F_j\rangle=0,
\]
where $\kappa_i$ is defined in \eqref{conv:generic-mixed} and $b$ is the toral bicharacter of Section~\ref{conv:doubles}. Pairing with $1$ in either argument returns the counit of the other. On products, the pairing satisfies
\[
 \langle xx',y\rangle=\langle x\otimes x',\Delta^{\rm op}y\rangle,\qquad
 \langle x,yy'\rangle=\langle\Delta x,y\otimes y'\rangle,
\]
where $\Delta^{\rm op}=c_{\mathrm s}\Delta$ uses the super flip $c_{\mathrm s}$ of Section~\ref{conv:super}, and tensor evaluation on homogeneous elements is
\begin{equation}\label{conv:tensor-pairing}
 \langle x\otimes x',y\otimes y'\rangle
 =(-1)^{p(x')p(y)}\langle x,y\rangle\langle x',y'\rangle.
\end{equation}
These are the Drinfeld-double conventions of \cite[Proposition~3.5]{HYDouble} after our toral identification.

The pairing vanishes between root degrees whose sum is nonzero. When working with graded duality, we index both halves by $\eta\in Q^+(B)$: for a negative half $V\subseteq U^-$, we set $V_\eta=V\cap U^-_{-\eta}$, which pairs with $U^+_\eta$.

In terms of the braided coproducts $\underline\Delta_+$ and $\underline\Delta_-$ of \eqref{conv:braided-coproducts}, the pairing identities restrict on $U^+\times U^-$ to
\begin{equation}\label{dual:skew}
 \langle x,yy'\rangle=\langle \underline\Delta_+x,y\otimes y'\rangle,\qquad
 \langle xx',y\rangle=\langle x\otimes x',c_\chi \underline\Delta_-y\rangle,
\end{equation}
where $c_\chi(a\otimes b)=\chi(|a|,|b|)\,b\otimes a$ (recall that $\chi$ already incorporates the parity sign). Thus multiplication in $U^+(B)$ is dual to the braided coopposite coproduct $c_\chi \underline\Delta_-$ on $U^-(B)$. The braided antipodes $\underline S_+$ and $\underline S_-$ satisfy
\begin{equation}\label{conv:paired-antipodes}
 \langle\underline S_+x,y\rangle=\langle x,\underline S_-^{-1}y\rangle,
 \qquad
 \langle\underline S_+^{-1}x,y\rangle=\langle x,\underline S_-y\rangle,
\end{equation}
as follows from the skew-pairing and antipode axioms with the braidings in \eqref{dual:skew}; compare \cite[(3.16)--(3.17)]{HYDouble}.

\subsection{Lusztig isomorphisms and root vectors}\label{conv:lusztig}

\subsubsection{Generic reflection isomorphisms}
For each simple reflection at $i\in I$, we denote our generic reflection isomorphism and its inverse by
\[
 \mathsf{T}_{i,B}\colon U(B)\longrightarrow U(\mathbf{r}_iB),\qquad
 \mathsf{T}_{i,B}^{-1}\colon U(\mathbf{r}_iB)\longrightarrow U(B).
\]
Each map fixes every $K_\lambda$ ($\lambda\in\Lambda$) in the fixed toral lattice. It is convenient to write the explicit formulas for the reflection map $\mathsf{T}_{i,\mathbf{r}_iB}\colon U(\mathbf{r}_iB)\to U(B)$ (which has the same source and target as $\mathsf{T}_{i,B}^{-1}$, though the two maps need not coincide; their relation is given in Lemma~\ref{core:inverse}).

Denote the simple root generators of $U(\mathbf{r}_iB)$ by $E_j'$ and $F_j'$, while the roots and parameters below are those of the target $B$. Put $m=m_{ij}$, $b_{ij}=b(\alpha_i,\alpha_j)$, and define inductively
\[
 \Sigma_0=E_j,\qquad
 \Sigma_{r+1}=E_i\Sigma_r-\chi(\alpha_i,\alpha_i)^r
                       \chi(\alpha_i,\alpha_j)\Sigma_rE_i.
\]
The positive images of $\mathsf{T}_{i,\mathbf{r}_iB}$ are
\begin{equation}\label{conv:reflection}
 \mathsf{T}_{i,\mathbf{r}_iB}\colon\quad
 E_i'\longmapsto -F_iK_i,\qquad
 E_j'\longmapsto r_{ij}\Sigma_m\quad(j\ne i),
\end{equation}
where $r_{ij}=1$ if $m=0$, and for $m>0$ the coefficient $r_{ij}$ is specified by
\begin{equation}\label{conv:reflection-coefficients}
\begin{array}{c|c}
\text{condition}&r_{ij}\\\hline
\alpha_i\text{ even}&1/[m]_{v_i}!\\
\alpha_i,\alpha_j\text{ isotropic odd}
       &\{1\}/(b_{ij}-b_{ij}^{-1})\\
\alpha_i\text{ isotropic odd},\ \alpha_j\text{ even},\
 \alpha_j'\text{ nonisotropic odd}&1/(v_{\alpha_j'}+v_{\alpha_j'}^{-1})\\
\text{otherwise}&1
\end{array}
\end{equation}
To express the negative images uniformly, define the $\F$-linear superalgebra automorphism $\Omega\colon U(B)\to U(B)$ (whose well-definedness is verified in Lemma~\ref{ag:diagonal}) by
\begin{equation}\label{conv:omega}
 \Omega(E_j)=-F_jK_j,\qquad
 \Omega(F_j)=(-1)^{p_j+1}K_j^{-1}E_j,\qquad
 \Omega(K_\lambda)=K_{-\lambda}.
\end{equation}
Then $\mathsf{T}_{i,\mathbf{r}_iB}$ sends $F_i'$ to $(-1)^{p_i+1}K_i^{-1}E_i$, and for $j\ne i$ sends $F_j'$ to $-\Omega(Z_j)K_{-\alpha_j'}$, where $Z_j$ is the image of $E_j'$ in \eqref{conv:reflection}.

\begin{proposition}[Generic reflection isomorphisms]\label{conv:generic-reflection-prop}
The assignments above define a superalgebra isomorphism $\mathsf{T}_{i,\mathbf{r}_iB}\colon U(\mathbf{r}_iB)\to U(B)$, obtained from Heckenberger's reflection isomorphism $T^H_{i,\mathbf{r}_iB}$ \cite[Theorem~6.11]{H} by a diagonal rescaling over $\F$.
\end{proposition}
\begin{proof}
We first express Heckenberger's isomorphism $T^H_{i,\mathbf{r}_iB}\colon U(\mathbf{r}_iB)\to U(B)$ \cite[Lemma~6.6 and Theorem~6.11]{H} in our notation. Write $\kappa_j'=\kappa_{\alpha_j'}$ using \eqref{conv:generic-mixed} for the source simple root $\alpha_j'$, and for $j\ne i$ put
\[
 d_{ij}=\frac{\chi_{ii}^{m(m-1)/2}\chi_{ji}^m}
 {(m)_{\chi_{ii}}!\prod_{r=0}^{m-1}(1-\chi_{ii}^r b_{ij}^2)}.
\]
By Section~\ref{conv:bosonization} and \cite[Lemma~3.17, (4.42) and (4.47)]{H}, $T^H_{i,\mathbf{r}_iB}$ fixes every $K_\lambda$ and acts on root generators by
\[
 T^H_{i,\mathbf{r}_iB}\colon\quad
 \begin{aligned}
 E_i'&\longmapsto \kappa_i^{-1}F_iK_i,
 &F_i'&\longmapsto (-1)^{p_i}\kappa_iK_i^{-1}E_i,\\
 E_j'&\longmapsto \frac{\kappa_i^m\kappa_j}{\kappa_j'}\Sigma_m,
 &F_j'&\longmapsto -d_{ij}\Omega(\Sigma_m)K_{-\alpha_j'}
 \quad(j\ne i).
 \end{aligned}
\]
Now rescale over $\F$ by multiplying the image of $E_j'$ by $a_j$ and dividing the image of $F_j'$ by $a_j$, where
\[
 a_i=-\kappa_i,\qquad
 a_j=\frac{r_{ij}\kappa_j'}{\kappa_i^m\kappa_j}\quad(j\ne i).
\]
By \cite[Proposition~4.9(1)]{H}, these rescaled assignments still define an algebra isomorphism, and they give the prescribed images of all $E_j'$ and of $F_i'$. For $j\ne i$, the negative images agree with $-\Omega(r_{ij}\Sigma_m)K_{-\alpha_j'}$ if and only if $d_{ij}/a_j=r_{ij}$, which is equivalent to
\begin{equation}\label{conv:reflection-square}
 r_{ij}^2=\frac{\kappa_i^m\kappa_j}{\kappa_j'}d_{ij}.
\end{equation}
We verify \eqref{conv:reflection-square} case by case. If $m=0$, then $d_{ij}=1$ and $\kappa_j'=\kappa_j$, so \eqref{conv:reflection-square} holds with $r_{ij}=1$. Suppose $m>0$:
\begin{itemize}[leftmargin=2em,itemsep=2pt]
\item If $\alpha_i$ is even, then $b_{ij}=v_i^{-m}$, and the right-hand side of \eqref{conv:reflection-square} reduces to $[m]_{v_i}!^{-2}$.
\item If $\alpha_i$ and $\alpha_j$ are isotropic odd, the right-hand side equals $\{1\}^2/(b_{ij}-b_{ij}^{-1})^2$.
\item If $\alpha_i$ is isotropic odd, $\alpha_j$ is even, and $\alpha_j'$ is nonisotropic odd, it equals $[2]^{-2}$.
\item The remaining connected cases (an isotropic reflecting root with $\alpha_j$ nonisotropic odd or $\alpha_j'$ isotropic odd, or a nonisotropic odd reflecting root with $m=2$) all yield $1$.
\end{itemize}
In every case the right-hand side equals the square of $r_{ij}$ in \eqref{conv:reflection-coefficients}. Thus the negative images agree as well, and each image has the same root degree as its source generator, so $\mathsf{T}_{i,\mathbf{r}_iB}$ preserves parity.
\end{proof}

In Section~\ref{st:section}, we further rescale the maps $\mathsf{T}_{i,B}$ by sign characters of $Q$ so that the braid relations hold strictly; the resulting normalized isomorphisms are denoted $\Tnorm_{i,B}$.

\subsubsection{Root vectors and divided powers}
Given a reduced expression $\mathbf{i}=(i_1,\ldots,i_t)$ of the longest morphism with source $B$, with intermediate systems $B^{(k)}$ and positive reduced roots $\beta_1,\ldots,\beta_t$ as in Section~\ref{conv:roots}, we define the positive root vectors by
\begin{equation}\label{conv:rootvectors}
 X_{\beta_k}=
 \mathsf{T}_{i_1,B}^{-1}\mathsf{T}_{i_2,B^{(1)}}^{-1}\cdots
 \mathsf{T}_{i_{k-1},B^{(k-2)}}^{-1}(E_{i_k})
 \qquad(1\le k\le t),
\end{equation}
where the rightmost map acts first and the composite maps $U(B^{(k-1)})$ to $U(B)$. Explicit formulas for the inverse maps are derived in Lemma~\ref{core:inverse}. Applying the same composites to $F_{i_k}$ defines the negative root vectors $X_{-\beta_k}$, so that positive and negative root vectors come in pairs. In the family sections we occasionally compute with Laurent-unit multiples, whose divided powers span the same $\A$-modules; from Section~\ref{dual:section} on we always use the paired representatives \eqref{conv:rootvectors}.

For any reduced root $\beta$ (positive or negative) and root vector $X_\beta$ of degree $\beta$, we define the generic divided powers (for $n\in\N$) by
\begin{equation}\label{conv:divided}
 X_\beta^{(n)}=\frac{X_\beta^n}{[n]_{v_\beta}!}\quad(\beta\text{ even}),
 \qquad
 X_\beta^{[n]}=\frac{X_\beta^n}{[n]^-_{v_\beta}!}
 \quad(\beta\text{ nonisotropic odd}),
\end{equation}
using the same factorial for positive and negative root vectors; at an isotropic odd root only $n\in\{0,1\}$ occur. At a nonisotropic odd root $\beta$, we have $v_\beta=v^{-1}$, so \eqref{conv:divided} and Section~\ref{conv:qnumbers} give
\[
 X_\beta^2=[2]^-_{v^{-1}}\,X_\beta^{[2]}=\{1\}\,X_\beta^{[2]},
\]
which becomes \eqref{intro:odd-square} after the degree rescaling of Section~\ref{conv:scaling}.

\subsection{Parity lifts and degree rescaling}\label{conv:scaling}
We now make precise the degenerate normalization sketched in Section~\ref{intro:degenerate}. Regard the parity map of Section~\ref{conv:roots} as a function $p\colon Q\to\{0,1\}$. We seek an integer exponent $\rho(\gamma)$ of $\{1\}=v-v^{-1}$ in each root degree $\gamma\in Q$ such that exponents add unless both factors are odd, in which case their sum exceeds the exponent of the product degree by $1$:
\[
 \rho(\gamma)+\rho(\eta)-\rho(\gamma+\eta)=p(\gamma)p(\eta).
\]
Since $p(\gamma)+p(\eta)-p(\gamma+\eta)=2p(\gamma)p(\eta)$, this condition is equivalent to the additivity of $\pt=2\rho-p\colon Q\to\Z$, which reduces to $p$ modulo $2$. Conversely, any additive homomorphism $\pt\colon Q\to\Z$ lifting $p$, called a \emph{parity lift}, determines a \emph{scaling exponent}
\[
 \rho(\gamma)=\frac{\pt(\gamma)+p(\gamma)}2\in\Z\qquad(\gamma\in Q),
\]
satisfying $\rho(0)=0$ and $\rho(\gamma)+\rho(-\gamma)=p(\gamma)$. Because the simple roots form a $\Z$-basis of $Q$, the assignments $\pt(\alpha_i)=p_i$ define one such lift.

For each reduced root $\gamma$ of either sign, we define the rescaled root vector $x_\gamma$ and its \emph{prescribed divided powers} $P_{\gamma,n}$ by
\begin{equation}\label{conv:prescribed}
 x_\gamma=\{1\}^{\rho(\gamma)}X_\gamma,\qquad
 P_{\gamma,n}=\frac{x_\gamma^n}{f_\gamma(n)},
\end{equation}
where $f_\gamma(n)=[n]_{v_\gamma}!$ if $\gamma$ is even, $f_\gamma(n)=[n]^-_{v_\gamma}!$ if $\gamma$ is nonisotropic odd, and $f_\gamma(n)=1$ (with $n\in\{0,1\}$) if $\gamma$ is isotropic odd. In every case $P_{\gamma,0}=1$.

For a simple root $\alpha_i$, we write $e_i=\{1\}^{\rho(\alpha_i)}E_i$ and $f_i=\{1\}^{\rho(-\alpha_i)}F_i$; thus $e_i=P_{\alpha_i,1}$ and $f_i=P_{-\alpha_i,1}$ for any reduced expression beginning with $i$. Since $\rho(\alpha_i)+\rho(-\alpha_i)=p_i$, the mixed relations \eqref{conv:defining-relations} become
\begin{equation}\label{conv:uniform-mixed}
 [e_i,f_j]=\delta_{ij}\frac{K_i-K_i^{-1}}{\kappa_i^{\rm int}},\qquad
 \kappa_i^{\rm int}=\begin{cases}
 v_i-v_i^{-1},&\alpha_i\text{ even},\\
 1,&\alpha_i\text{ isotropic odd},\\
 v_i+v_i^{-1},&\alpha_i\text{ nonisotropic odd}.
 \end{cases}
\end{equation}
For any reduced root $\beta$, we define $\kappa_\beta^{\rm int}$ by the same rule; equivalently, $\kappa_\beta^{\rm int}=\{1\}^{-p(\beta)}\kappa_\beta$, where $\kappa_\beta$ is given by \eqref{conv:generic-mixed} with $\alpha_i$ replaced by $\beta$. In particular,
\begin{equation}\label{conv:bg-isotropic}
 e_if_i+f_ie_i=K_i-K_i^{-1}
 \qquad(\alpha_i\text{ isotropic odd}).
\end{equation}

\begin{lemma}[Independence of the parity lift]\label{conv:lift-change}
If $\pt'$ is another parity lift, the Hopf superalgebra automorphism
\[
 x\longmapsto\{1\}^{(\pt'(\gamma)-\pt(\gamma))/2}x
 \qquad(x\text{ homogeneous of root degree }\gamma)
\]
identifies the corresponding $\A$-spans of divided-power monomials and fixes the Cartan algebra.
\end{lemma}
\begin{proof}
Because $\pt'-\pt$ is additive and takes even values on $Q$, the exponent $(\pt'(\gamma)-\pt(\gamma))/2$ is an integer-valued additive function on $Q$, so the scalars define a character of $Q$. By \eqref{conv:prescribed}, the displayed map multiplies each divided power by the exact ratio between the two normalizations, sending every divided-power monomial for $\pt$ to the corresponding monomial for $\pt'$ and giving an $\A$-linear isomorphism of their spans. Since the coproduct preserves total root degree, the map commutes with the coproduct and antipode.
\end{proof}

\subsection{The modified integral form}\label{conv:bg}
The divided powers $P_{\pm\beta,r}$ of \eqref{conv:prescribed} lie in $U^\pm(B)$. To assemble them into the $\A$-module $\dot\Dc_\A(B,\mathbf{i})$, we first recall Lusztig's modified algebra $\dot U(B)$, in which the Cartan generators are replaced by weight idempotents.

\subsubsection{Weight modules}
For an algebraic supergroup with maximal torus $T$, the \emph{weight lattice} is the character lattice $X=X^*(T)=\operatorname{Hom}(T,\mathbb G_m)$ \cite[Section~5.4]{FG}. We consider weight modules $M=\bigoplus_{\mu\in X}M_\mu$, where each weight space $M_\mu$ may have both parities.

Each weight $\mu\in X$ determines an algebra homomorphism $\operatorname{ev}_\mu\colon\F[\Lambda]\to\F$, and the Cartan algebra acts on $M_\mu$ by
\[
 tm=\operatorname{ev}_\mu(t)m
 \qquad(t\in\F[\Lambda],\ m\in M_\mu).
\]
In the one-parameter families, $\operatorname{ev}_\mu(K_\lambda)=v^{(\lambda,\mu)}$, so a Laurent polynomial $f(K_\lambda)$ acts on $M_\mu$ by $f(v^{(\lambda,\mu)})$; we refer to this as evaluation at $\mu$. In type $D(2,1;\alpha)$, we set $\operatorname{ev}_\mu(K_\lambda)=b(\lambda,\mu)$ using \eqref{d:bichar}.

Let $j\colon Q\to X$ send each root to its weight; an element of root degree $\gamma$ maps $M_\mu$ into $M_{\mu+j(\gamma)}$. We retain the full root grading $Q$ even when $j$ has a kernel, and parity is always defined on $Q$. Additivity of weights on tensor products and the Cartan relations \eqref{conv:defining-relations} require
\begin{equation}\label{dot:weight-data}
 \operatorname{ev}_{\mu+\nu}(K_\lambda)
 =\operatorname{ev}_\mu(K_\lambda)\operatorname{ev}_\nu(K_\lambda),
 \qquad
 \operatorname{ev}_{\mu+j(\gamma)}(K_\lambda)
 =b(\lambda,\gamma)\operatorname{ev}_\mu(K_\lambda).
\end{equation}
We require $\operatorname{ev}_\mu(K_\lambda)\in\A^\times$ for all $\mu\in X$ and $\lambda\in\Lambda$, so that $K_\lambda^{\pm1}$ act by scalars in $\A$. Table~\ref{conv:cartantable} specifies $\Lambda$ and $X$ for every family.

\begin{table}[ht]
\centering\small
\begin{tabular}{lll}
\toprule
Type&$\Lambda$&$X$\\\midrule
$\mathfrak{gl}(M|N)$&$P$&$P$\\
$\mathfrak{sl}(M|N)$, $M\ne N$&$Q$&$P/\Z\gamma$\\
$\mathfrak{psl}(M|M)$&$Q/\Z\gamma$&$Q/\Z\gamma$\\
$B,C,D,F(4),G(3)$&$Q$&$Q$\\
$D(2,1;\alpha)$&$Q$&$Q$\\\bottomrule
\end{tabular}
\caption{Toral and weight lattices. In type $A$, $P$ is the
coordinate lattice and $\gamma=\sum_i\varepsilon_i-\sum_a\delta_a$.}
\label{conv:cartantable}
\end{table}

\subsubsection{The modified algebra}
For each $\mu\in X$, we introduce an even idempotent $1_\mu$ representing projection onto $M_\mu$, so that $t1_\mu=\operatorname{ev}_\mu(t)1_\mu$ for all $t\in\F[\Lambda]$. Algebraically, we set
\[
 U(B)1_\mu=
 U(B)\Big/\sum_{\lambda\in\Lambda}
 U(B)\bigl(K_\lambda-\operatorname{ev}_\mu(K_\lambda)\bigr),
\]
where $1_\mu$ denotes the class of $1$; we call $\mu$ the \emph{right weight} of $x1_\mu$. The \emph{modified algebra} $\dot U(B)=\bigoplus_{\mu\in X}U(B)1_\mu$ has multiplication determined by
\begin{equation}\label{dot:idempotents}
 1_\mu1_\nu=\delta_{\mu,\nu}1_\mu,
 \qquad x1_\mu=1_{\mu+j(\gamma)}x
 \quad(x\in U(B)_\gamma).
\end{equation}
In particular, for $y\in U(B)_\delta$, $(x1_\mu)(y1_\nu)=0$ unless $\mu=\nu+j(\delta)$. The generic triangular decomposition yields a PBW basis of each summand $U(B)1_\mu$; this is Lusztig's modified-algebra construction \cite[\S23.1.1]{L}.

The idempotents span the Cartan part $\bigoplus_{\mu\in X}\F1_\mu$, and over $\F$ the algebra $\dot U(B)$ is generated by these even idempotents together with $E_i1_\mu,F_i1_\mu$ (of parity $p_i$), subject to the relations of $U^\pm(B)$ and the evaluated mixed relations
\[
 (E_iF_j-(-1)^{p_ip_j}F_jE_i)1_\mu
 =\delta_{ij}
 \frac{\operatorname{ev}_\mu(K_i)-\operatorname{ev}_\mu(K_i^{-1})}
      {\kappa_i}\,1_\mu.
\]

\subsubsection{Tensor products of weight modules}
On a tensor product $M\otimes N$ of weight modules, $1_\lambda$ acts on $M_\mu\otimes N_\nu$ by $\delta_{\lambda,\mu+\nu}$. Following \cite[\S23.1.5]{L}, the generic coproduct of $U(B)$ therefore induces a family of maps
\begin{equation}\label{dot:coproduct}
 \begin{aligned}
 \Delta_{\mu,\nu}\colon\dot U(B)
 &\longrightarrow U(B)1_\mu\otimes_\F U(B)1_\nu,\\
 x1_\lambda&\longmapsto
 \delta_{\lambda,\mu+\nu}\Delta(x)(1_\mu\otimes1_\nu),
 \end{aligned}
\end{equation}
called the \emph{components of the coproduct} indexed by the input weights $(\mu,\nu)$. Throughout the paper, the coproduct of a modified form refers to this family of maps $\Delta_{\mu,\nu}$. Coassociativity follows from that of $\Delta$ on $U(B)$, the counit vanishes off weight zero, and the antipode is
\[
 S(x1_\mu)=1_{-\mu}S(x)=S(x)1_{-\mu-j(\gamma)}\qquad(x\in U(B)_\gamma).
\]
Finite sums of idempotents provide local units (there is usually no global unit), and $\Delta(1_\lambda)=\sum_{\mu+\nu=\lambda} 1_\mu\otimes1_\nu$ is interpreted via \eqref{dot:coproduct}.

Several of our results compare two coproducts on the same modified algebra. For this we use \emph{Drinfeld twists}: invertible even operators $J$ on tensor products of weight modules that have finitely many terms on each pair of input weights, preserve the total weight (while possibly changing the two weights separately), and satisfy the counit and cocycle identities. We use the convention $\Delta^J(x)=J\Delta(x)J^{-1}$.

\subsubsection{The integral PBW module}
Fix an ordered simple system $B$ and a reduced expression $\mathbf{i}$ of the longest morphism with source $B$, with root sequence $\beta_1,\ldots,\beta_t$. In $U^+(B)$ and $U^-(B)$, consider the ordered divided-power monomials
\begin{equation}\label{conv:pbwmonomials}
 P^+_{\mathbf{n}}=P_{\beta_1,n_1}\cdots P_{\beta_t,n_t},\qquad
 P^-_{\mathbf{m}}=P_{-\beta_1,m_1}\cdots P_{-\beta_t,m_t},
\end{equation}
where each exponent $n_k,m_k$ ranges over $\{0,1\}$ when $\beta_k$ is isotropic odd and over $\N$ otherwise. Let $L^+_\A(B,\mathbf{i})$ and $L^-_\A(B,\mathbf{i})$ be their respective $\A$-spans, and define
\begin{equation}\label{conv:pbwmodule}
 \dot\Dc_\A(B,\mathbf{i})
 =\bigoplus_{\mu\in X}L^-_\A(B,\mathbf{i})1_\mu L^+_\A(B,\mathbf{i})
 \subset\dot U(B).
\end{equation}
Equivalently, $1_\mu$ may be placed on the right of each triangular monomial. At this point $\dot\Dc_\A(B,\mathbf{i})$ is merely an $\A$-submodule of $\dot U(B)$. In Theorem~\ref{main:theorem} we will show that these modules do not depend on $\mathbf{i}$ and that $\dot\Dc_\A(B,\mathbf{i})$ is a free $\A$-form whose coproduct maps, counit, and antipode are defined over $\A$. Once this independence is proved, we drop $\mathbf{i}$ and write $L^\pm_\A(B)$ and $\dot\Dc_\A(B)$.

At specialization, we keep the idempotents $1_\mu$ indexed by the same lattice $X$, even when distinct weights yield the same $K_\lambda$-eigenvalues. The unital form $\Dc_\A(B)=L^-_\A(B)\T_\A(B)L^+_\A(B)$ will be constructed in Section~\ref{core:torus}; it accommodates additional Cartan characters and recovers $\dot\Dc_\A(B)$ on the integral weights.

\subsection{Characters, diagonal automorphisms and symmetries}
\label{conv:chars}
For any character $c\colon Q\to\F^\times$, let $\psi_c$ be the diagonal automorphism
\[
 \psi_c(x)=c(\gamma)\,x\qquad(x\text{ homogeneous of root degree }\gamma).
\]
We call composition with $\psi_c$ a \emph{diagonal rescaling}. Since the coproduct preserves total root degree, $\psi_c$ fixes the Cartan algebra and is an automorphism of Hopf superalgebras. If $c$ takes values in $\A^\times$, then $\psi_c$ preserves every homogeneous integral form.

To transport results between the positive and negative halves, we define
\begin{equation}\label{conv:exchange}
 \varpi(E_i)=F_i,\qquad \varpi(F_i)=(-1)^{p_i}E_i,\qquad
 \varpi(K_\lambda)=K_{-\lambda},\qquad
 \varpi_{\pt}(z)=\{1\}^{-\pt(\gamma)}\varpi(z)
 \quad(z\in U(B)_\gamma).
\end{equation}

\begin{lemma}[Exchange of the two halves]\label{conv:linear-exchange}
The maps $\varpi$ and $\varpi_{\pt}$ are $\F$-linear superalgebra automorphisms of $U(B)$. They act on modified weight idempotents by $1_\mu\mapsto1_{-\mu}$ and satisfy
\begin{equation}\label{conv:exchange-coproduct}
 \Delta\varpi_{\pt}=(\varpi_{\pt}\otimes\varpi_{\pt})c_{\mathrm s}\Delta,
 \qquad \varpi_{\pt}^{\,2}(z)=(-1)^{p(\gamma)}z
 \quad(z\in U(B)_\gamma).
\end{equation}
On the braided coproducts $\underline\Delta_\pm$ of $U^\pm(B)$, they satisfy
\begin{equation}\label{conv:exchange-braided}
 c_\chi \underline\Delta_-\varpi_{\pt}=(\varpi_{\pt}\otimes\varpi_{\pt})\underline\Delta_+.
\end{equation}
\end{lemma}
\begin{proof}
The assignments preserve parity and satisfy the defining relations of $U(B)$ (using Section~\ref{conv:bosonization} for the Nichols relations). They also give $\varpi^2(z)=(-1)^{p(\gamma)}z$ for $z\in U(B)_\gamma$, so $\varpi$ is an algebra automorphism. Because $\pt$ is additive, the factor $\{1\}^{-\pt(\gamma)}$ is multiplicative in root degree, so $\varpi_{\pt}$ is likewise an algebra automorphism.

Identity \eqref{conv:exchange-coproduct} is verified directly on the generators $E_i,F_i,K_\lambda$ using \eqref{conv:generator-coproducts}, and \eqref{conv:exchange-braided} then follows from \eqref{conv:braided-unital-coproducts}. Finally, both maps send $K_\lambda\mapsto K_{-\lambda}$; since $\operatorname{ev}_{-\mu}(K_\lambda)=\operatorname{ev}_\mu(K_\lambda)^{-1}$, they extend to $\dot U(B)$ via $1_\mu\mapsto1_{-\mu}$.
\end{proof}

Lemma~\ref{core:exchange-factors} will show that $\varpi_{\pt}$ maps $L^+_\A(B,\mathbf{i})$ onto $L^-_\A(B,\mathbf{i})$. Consequently, once the positive PBW module is an $\A$-subalgebra, so is the negative one.

\subsection{Notation}\label{conv:notation}
Table~\ref{conv:notationtable} lists the symbols used throughout the paper; notation used in only one section is introduced where it appears. For maps, boldface symbols ($\mathbf{r}_i$, $\mathbf{R}_Q$, $\mathbf{R}_D$, $\boldsymbol{\tau}_a$) denote permutations and maps on lattices and root data, while sans-serif symbols ($\mathsf{T}_{i,B}$, $\Tnorm_{i,B}$, $\mathsf{R}_{\pi,B}$) denote the induced algebra isomorphisms; a tilde marks the normalized reflection maps of Section~\ref{st:section}, and a hat the coordinate versions used in type~$B$. In reflection formulas, primes mark the generators, roots and parameters of the reflected system $\mathbf{r}_iB$.

\begin{table}[ht]
\centering\small
\renewcommand{\arraystretch}{1.15}
\begin{tabular}{>{\raggedright\arraybackslash}p{.27\linewidth}
                >{\raggedright\arraybackslash}p{.53\linewidth}
                >{\raggedright\arraybackslash}p{.12\linewidth}}
\toprule
Symbol&Meaning&Where\\\midrule
$\A$, $\F$; $\varphi_1$, $\varphi_\zeta$&coefficient ring and fraction
 field; specializations at one and at a root of unity&\S\ref{conv:families}\\
$[n]_q$, $[n]^-_q$, $(n)_z$&symmetric, signed and nonsymmetric quantum
 integers&\S\ref{conv:qnumbers}\\
$Q$, $\Lambda$, $X$, $j$&root, toral and weight lattices; root weights
 $j\colon Q\to X$&\S\ref{conv:roots}, \S\ref{conv:bg}\\
$B$, $p_i$, $\mathbf{r}_iB$, $\hgt_B$&ordered simple system, parities,
 reflected system, height&\S\ref{conv:roots}\\
$b$, $\chi$, $v_\gamma$, $\kappa_i$&toral bicharacter, braiding,
 root parameter, mixed denominator&\S\ref{conv:doubles}\\
$U(B)$, $U^\pm(B)$, $\underline\Delta_\pm$&generic quantum double, its halves and
 their braided coproducts&\S\ref{conv:doubles}\\
$\mathsf{T}_{i,B}$, $\Tnorm_{i,B}$, $\Omega$&reflection maps before and after
 normalization; the automorphism \eqref{conv:omega}&\S\ref{conv:lusztig},
 \S\ref{st:section}\\
$X_\beta$, $P_{\beta,n}$, $\kappa^{\rm int}_\beta$&root vectors,
 prescribed divided powers, integral mixed denominator
 &\eqref{conv:rootvectors}, \eqref{conv:prescribed}\\
$\pt$, $\rho$, $x_\gamma$&parity lift, scaling exponent,
 rescaled root vector&\S\ref{conv:scaling}\\
$\psi_c$; $\varpi_{\pt}$&diagonal automorphism; exchange of the
 halves&\S\ref{conv:chars}\\
$L^\pm_\A(B)$, $\dot\Dc_\A(B)$, $\Dc_\A(B)$&integral halves; modified
 and unital integral forms&Thms.~\ref{main:theorem}, \ref{unital:main}\\
$R^\pm_\A(B)$, $\Theta$&De Concini--Kac forms; canonical
 tensor&\S\ref{dual:section}\\
$\gdeg$, $\T_\A(B)$&degenerate Lie superalgebra; integral Cartan
 algebra&\eqref{intro:contraction}, \S\ref{core:torus}\\
\bottomrule
\end{tabular}
\caption{Frequently used notation.}\label{conv:notationtable}
\end{table}
\FloatBarrier
% ===============================================================
\section{The modified integral forms: the general construction}\label{core:gluing}

This section states the main theorem on modified integral forms and reduces it to the Construction Theorem~\ref{core:construction}, whose hypotheses are local and are verified family by family in Section~\ref{fam:section}; strictness of the braid relations is proved in Section~\ref{st:section}. Throughout, $\A$ is an integral domain with fraction field $\F$, and the bicharacters $b$ and $\chi$ of Section~\ref{conv:doubles} are symmetric with values in $\A^\times$. We use the generic PBW and straightening theorems \cite[Theorems~4.5, 4.8 and~4.9]{HYDouble}, Heckenberger's reflection isomorphisms \cite[Theorem~6.11]{H}, and the word theorem \cite[Theorem~29]{HY}. Supporting identities for the generic reflection maps are collected in Section~\ref{core:genericpbw} and may be taken on trust at first reading.
\subsection{The main theorem}\label{core:main-statement}
Recall from Section~\ref{conv:bg} the $\A$-modules $L^\pm_\A(B,\mathbf{i})$ spanned by ordered products of prescribed divided powers, and the triangular $\A$-module $\dot\Dc_\A(B,\mathbf{i})\subset\dot U(B)$. The normalized reflection isomorphisms $\Tnorm_{i,B}$ are the maps $\mathsf{T}_{i,B}$ of Section~\ref{conv:lusztig} rescaled by $\A^\times$-valued characters of $Q$; the characters are specified in Section~\ref{st:section}.

\begin{theorem}[The modified integral form]\label{main:theorem}
For every family of Section~\ref{conv:families}, with the weight data of Table~\ref{conv:cartantable}, and every ordered simple system $B$, the $\A$-module
\begin{equation}\label{main:order}
 \dot\Dc_\A(B)=\bigoplus_{\mu\in X}L^-_\A(B)1_\mu L^+_\A(B)
\end{equation}
does not depend on the longest reduced expression used to define it, and it is a free $\A$-form of $\dot U(B)$ with the following properties.
\begin{enumerate}[label=\textup{(\roman*)}]
\item Every longest reduced expression gives an $\A$-basis $P^-_{\mathbf{m}}P^+_{\mathbf{n}}1_\mu$ ($\mu\in X$, allowed root exponents). The halves $L^\pm_\A(B)$ are braided Hopf integral forms, and the coproduct maps, counit and antipode of Section~\ref{conv:bg} preserve $\dot\Dc_\A(B)$.
\item The normalized reflection isomorphisms $\Tnorm_{i,B}$ map $\dot\Dc_\A(B)$ onto $\dot\Dc_\A(\mathbf{r}_iB)$, fix every weight idempotent $1_\mu$, and satisfy the braid relations of the Weyl groupoid strictly. At an isotropic reflection, the coproducts of source and target are related by the integral twist of Proposition~\ref{core:isotropic-twist}.
\item The algebras $\dot\Dc_\A(B)$ act on modules graded by the lattice $X$, and the coproduct of $\dot\Dc_\A(B)$ gives rise to a tensor structure on these modules, with the $X$-grading of the tensor product of two modules being the tensor product of the gradings of the two factors. Changing the parity lift (Lemma~\ref{conv:lift-change}) identifies the integral forms together with their tensor structures.
\end{enumerate}
\end{theorem}

Part (i) and the integrality assertions in (ii) follow from the Construction Theorem~\ref{core:construction}, whose hypotheses are verified in Section~\ref{fam:section}; strictness of the braid relations is Theorem~\ref{st:main}, and the proof is assembled in Section~\ref{main:proof}.
\subsection{PBW modules and independence of the reduced expression}\label{core:spans}
Fix an ordered simple system $B$. By the generic PBW theorem (Section~\ref{core:genericpbw}), for every reduced expression $\mathbf{i}$ of the longest morphism at $B$, the ordered monomials in the root vectors \eqref{conv:rootvectors} form an $\F$-basis of $U^+(B)$, and likewise for $U^-(B)$. The question is therefore how the $\A$-spans $L^\pm_\A(B,\mathbf{i})$ depend on $\mathbf{i}$.

A \emph{braid move} replaces an alternating subword in two indices by the other alternating subword of the same length; the roots occurring at those positions form the \emph{rank-two interval} of the move.
\begin{proposition}[Independence of the reduced expression]\label{core:word}
Assume that the following two conditions hold in both halves for every rank-two braid move between reduced expressions of the longest morphism with source $B$:
\begin{enumerate}[label=\textup{(\roman*)}]
\item In each root degree, the monomials supported on the rank-two interval for one expression are $\A$-linear combinations of the interval monomials for the other, with transition matrix invertible over $\A$.
\item For each root outside the interval and every allowed exponent, the prescribed divided powers attached to the two expressions differ by a unit of $\A$.
\end{enumerate}
Then $L^+_\A(B,\mathbf{i})$ and $L^-_\A(B,\mathbf{i})$ do not depend on $\mathbf{i}$; we denote them by $L^+_\A(B)$ and $L^-_\A(B)$. Moreover, the triangular products $P^-_{\mathbf{m}}P^+_{\mathbf{n}}1_\mu$ (with $P^\pm_{\mathbf{n}}$ as in \eqref{conv:pbwmonomials}) form an $\A$-basis of $\dot\Dc_\A(B)$, independent of the reduced expression used for either half.
\end{proposition}
\begin{proof}
Fix a braid move and fix the exponents outside its rank-two interval. By (i), the product over the interval expands in the other interval basis with coefficients in $\A$; by (ii), the factors before and after the interval only acquire factors in $\A^\times$. This gives one inclusion of PBW spans, and the inverse transition gives the reverse inclusion. By the word theorem \cite[Theorem~29]{HY}, any two reduced expressions are linked by rank-two braid moves, so $L^\pm_\A(B,\mathbf{i})$ are independent of $\mathbf{i}$. Linear independence of the triangular products follows from the generic PBW theorem over $\F$.
\end{proof}

In applications, condition (i) is checked by taking a rank-two change-of-basis identity and applying the composite of inverse reflection maps attached to the prefix before the braid move, as in \eqref{conv:rootvectors}. For a root after the interval, the two root vectors differ by a sign by Lemma~\ref{ag:diagonal}; since the scalar in \eqref{conv:prescribed} depends only on the root and the exponent, the divided powers differ by units, which is (ii). At this stage $\dot\Dc_\A(B)$ is only an $\A$-module; closure under multiplication is the subject of Sections~\ref{core:generation-section} and~\ref{dot:closure-section}. Once a PBW module is known to be an $\A$-algebra, keeping the root vectors fixed and permuting their divided-power factors arbitrarily still produces an $\A$-basis.

\begin{lemma}[Changing the order of fixed PBW factors]\label{core:reorder}
Fix the Lusztig root vectors $X_1,\ldots,X_t$ of a convex PBW basis in $U^+(B)$ or $U^-(B)$, and write $P_{a,n}$ for the divided powers of $X_a$ in \eqref{conv:prescribed}. Suppose that for one permutation $\pi$ of $\{1,\ldots,t\}$, the products
\[
 P_{\pi(1),n_{\pi(1)}}\cdots P_{\pi(t),n_{\pi(t)}}
\]
(over all allowed exponents) form an $\A$-basis of an $\A$-algebra $M$. Then these products form an $\A$-basis of $M$ for every permutation $\pi$.
\end{lemma}
\begin{proof}
Over $\F$, the PBW straightening relations \cite[Theorems~4.8--4.9]{HYDouble} have the form
\[
 X_jX_i=u_{ij}X_iX_j+R_{ij}\qquad(i<j,\ u_{ij}\in\A^\times),
\]
where $R_{ij}$ is an $\F$-linear combination of products in $X_{i+1},\ldots,X_{j-1}$. Interchanging $P_{j,b}$ past $P_{i,a}$ therefore produces $u_{ij}^{ab}P_{i,a}P_{j,b}$ (since the divided-power denominators cancel in the leading term) plus terms that strictly decrease the exponent at the earlier position. Ordering exponent tuples $(n_1,\ldots,n_t)$ lexicographically from the left, the change of basis from any factor ordering to the convex ordering is triangular over $\F$ with diagonal entries in $\A^\times$; hence the same holds between any two factor orderings.

Now use that $M$ is an $\A$-algebra: each individual divided power lies in the given basis of $M$, so every reordered product lies in $M$ and its expansion in the given basis has coefficients in $\A$. In each root degree, the resulting transition matrix is finite, triangular, and has invertible diagonal entries in $\A^\times$, so its inverse also has entries in $\A$.
\end{proof}

Replacing $X_a$ by $u_aX_a$ ($u_a\in\A^\times$) scales $P_{a,n}$ by $u_a^n$ and does not affect the conclusion. We apply Lemma~\ref{core:reorder} only after proving that the PBW module is closed under multiplication.

\subsection{Relabelling and isomorphisms of root data}\label{core:relabelling}
For a permutation $\pi$ of the ordered index set $I$ and an ordered simple system $B=(\alpha_i)_{i\in I}$, the relabelled system $\pi B$ has $(\pi B)_{\pi(i)}=\alpha_i$ (Section~\ref{conv:roots}), keeping the ambient root lattice $Q$ fixed. Relabelling the presentation defines
\begin{equation}\label{core:relabel-map}
 \begin{aligned}
 \mathsf{R}_{\pi,B}\colon U(B)&\longrightarrow U(\pi B),\\
 E_i^B&\longmapsto E_{\pi(i)}^{\pi B},\qquad
 F_i^B\longmapsto F_{\pi(i)}^{\pi B},\qquad
 K_\mu^B\longmapsto K_\mu^{\pi B},
 \end{aligned}
\end{equation}
where superscripts indicate the simple system and all root scalars are unchanged.

\begin{lemma}[Relabelling]\label{core:relabel}
The map \eqref{core:relabel-map} is a Hopf superalgebra isomorphism. It identifies the Cartan algebras and the $\A$-spans of ordered products of divided powers with relabelled indices: a reduced expression $(i_1,\ldots,i_t)$ at $B$ corresponds to $(\pi(i_1),\ldots,\pi(i_t))$ at $\pi B$. If $\mathsf{T}_{i,B}\colon U(B)\to U(\mathbf{r}_iB)$ ($i\in I$) are elementary maps on a connected component of the reflection graph (such as the Lusztig isomorphisms of Section~\ref{conv:lusztig}), set
\begin{equation}\label{core:relabel-reflection}
 \mathsf{T}_{\pi(i),\pi B}=\mathsf{R}_{\pi,\mathbf{r}_iB}\,\mathsf{T}_{i,B}\,\mathsf{R}_{\pi,B}^{-1}.
\end{equation}
Then integrality of these maps and their inverses, as well as equality of composites along reduced expressions of the same morphism, transfers to the relabelled maps.
\end{lemma}
\begin{proof}
Relabelling preserves parities, bicharacters, and root scalars, hence preserves the Nichols ideals, Hopf formulas, and divided powers; the inverse of $\mathsf{R}_{\pi,B}$ is $\mathsf{R}_{\pi^{-1},\pi B}$. Because $\pi(\mathbf{r}_iB)=\mathbf{r}_{\pi(i)}(\pi B)$, \eqref{core:relabel-reflection} maps $U(\pi B)$ to $U(\mathbf{r}_{\pi(i)}(\pi B))$ and conjugates any reflection path $\mathsf{T}_{\rm path}$ from $B$ to $B''$ to $\mathsf{R}_{\pi,B''}\mathsf{T}_{\rm path}\mathsf{R}_{\pi,B}^{-1}$, yielding both assertions.
\end{proof}

We choose one relabelling for each component obtained in this way and use \eqref{core:relabel-reflection} throughout that component. The same argument extends to general isomorphisms of root data.

\begin{corollary}[Isomorphisms of root data]\label{core:rootdata}
Let $\mathbf R_Q\colon Q\to Q'$ and $\mathbf R_\Lambda\colon\Lambda\to\Lambda'$ identify two root data over the same coefficient ring, preserving parity, the bicharacter, the denominators $\kappa_i$ in \eqref{conv:generic-mixed}, and the root factorials, and sending an ordered simple system $B$ to $C$. Let $\mathsf{R}\colon U(B)\to U(C)$ be the induced map on generators, with $\mathsf{R}(K_\lambda)=K_{\mathbf R_\Lambda\lambda}$. Suppose an isomorphism $\mathbf R_X\colon X\to X'$ satisfies $\mathbf R_Xj=j'\mathbf R_Q$ and $\operatorname{ev}'_{\mathbf R_X\mu}(\mathsf{R}K_\lambda)=\operatorname{ev}_\mu(K_\lambda)$. For parity lifts $\pt_B,\pt_C$, the map
\begin{equation}\label{core:rootdata-map}
 \begin{aligned}
 {\mathsf{R}'}\colon U(B)&\longrightarrow U(C),\\
 z_\gamma&\longmapsto
 \{1\}^{(\pt_C(\mathbf R_Q\gamma)-\pt_B(\gamma))/2}\mathsf{R}(z_\gamma)
 \qquad(z_\gamma\in U(B)_\gamma)
 \end{aligned}
\end{equation}
is a Hopf superalgebra isomorphism identifying the prescribed PBW modules. It extends to the modified algebras via $1_\mu\mapsto1_{\mathbf R_X\mu}$, identifying their integral PBW modules and coproduct maps, and these maps compose according to the underlying root-data maps.
\end{corollary}
\begin{proof}
By the argument of Lemma~\ref{core:relabel}, $\mathsf{R}$ is a Hopf superalgebra isomorphism identifying the weight evaluations and reflection formulas, so it carries the prescribed PBW modules to those for the parity lift $\pt_B\circ \mathbf R_Q^{-1}$ (local Laurent-unit multiples of root vectors span the same modules). Lemma~\ref{conv:lift-change} then changes this parity lift to $\pt_C$ and yields \eqref{core:rootdata-map}. Under composition, the scaling exponents add to the exponent for the composite.
\end{proof}

\begin{lemma}[Connectivity]\label{core:connectivity}
Let $W_0$ be the Weyl group of the even root system $\Phi_{\bar0}$, acting on $Q$. Every ordered simple system is obtained from a fixed ordered simple system $B_s$ by a sequence of isotropic reflections, followed by an element of $W_0$ and a relabelling.
\end{lemma}
\begin{proof}
We use the chamber realization of the Weyl groupoid \cite[Theorem~5.4]{Cuntz} in $V=\operatorname{Hom}_\Z(Q,\mathbb R)$, whose walls are the root hyperplanes: chambers correspond to unordered simple systems, and crossing a wall of a chamber corresponds to the simple reflection at the root defining that wall. If $\beta$ is a nonisotropic odd root, then $2\beta$ is even and $\ker\beta=\ker 2\beta$. Hence every wall that is not the hyperplane of an even root is the hyperplane of an isotropic root, and the chambers refine the Weyl chambers of $\Phi_{\bar0}$.

Let $C_s$ and $C$ be the chambers of $B_s$ and of a given simple system. Since $W_0$ preserves $\Phi$ and acts transitively on the Weyl chambers of $\Phi_{\bar0}$, there is $w\in W_0$ such that $w^{-1}C$ and $C_s$ lie in the same Weyl chamber $C_0$. Join interior points of $C_s$ and $w^{-1}C$ by a segment in the convex cone $C_0$, in general position with respect to the root hyperplanes. It crosses the walls one at a time and crosses no hyperplane of an even root, so every crossing is an isotropic simple reflection. Applying $w$ and relabelling gives the assertion.
\end{proof}
\subsection{Generation by divided powers}\label{core:generation-section}
Proposition~\ref{core:word} makes $L^+_\A(B)$ well defined as an $\A$-module, but it does not show that $L^+_\A(B)$ is closed under multiplication. We prove closure by identifying $L^+_\A(B)$ with the $\A$-algebra generated by the integral halves of a few small Levi subsystems (Proposition~\ref{core:levi-generation}); the reduced expressions needed for this are supplied by Lemma~\ref{core:chamber}. To produce the reduced expressions we need, we use rank-two subsystems. A \emph{root plane} is a two-dimensional subspace $W\subset Q\otimes_\Z\mathbb R$ spanned by roots. For an ordered simple system $B$, the set $\Phi^+(B)\cap W$ is the positive system of a rank-two root system, and we call its two indecomposable elements the \emph{simple roots of $W$ at $B$}. For a subset $J\subseteq I$ of simple nodes, the \emph{Levi subsystem} of $J$ consists of the roots in $\sum_{j\in J}\Z\alpha_j$.

\begin{lemma}[Rank-two intervals]\label{core:chamber}
Let $B$ be an ordered simple system.
\begin{enumerate}[label=\textup{(\alph*)}]
\item For every root plane $W$, there is a reduced expression of the longest morphism with source $B$ in which the positive reduced roots lying in $W$ occur consecutively. Before this interval, the reduced expression reaches an ordered simple system at which the two simple roots of $W$ at $B$ are simple.
\item For every subset $J\subseteq I$, there is a reduced expression of the longest morphism with source $B$ that begins with a reduced expression of the longest element of the Levi subsystem of $J$.
\end{enumerate}
\end{lemma}
\begin{proof}
We use the chamber realization of the finite Weyl groupoid \cite[Theorem~5.4]{Cuntz} in $\operatorname{Hom}_\Z(Q,\mathbb R)$, whose walls are the root hyperplanes: each chamber determines a simple system, crossing a wall corresponds to a simple reflection, and a path crossing every wall exactly once from the chamber of $B$ to the opposite chamber gives a reduced expression of the longest morphism.

For (a), choose a functional vanishing on $W$ and on no root outside $W$, and perturb it to a generic functional $\xi_0$ that is positive on the two simple roots of $W$ at $B$. Build a path in three pieces: a generic segment from the chamber of $B$ to the chamber of $\xi_0$, which crosses no wall of a root in $W$; then, near the chosen functional, cross the walls of the roots in $W$ one at a time while staying on the same side of every other wall; and finally a generic segment to the opposite chamber, which crosses only the remaining walls. Every wall is crossed once, so the path is reduced, and the middle piece is the required interval. At the chamber of $\xi_0$, the two simple roots of $W$ at $B$ are simple.

For (b), apply the same argument to the subspace spanned by $\{\alpha_j:j\in J\}$, starting at the chamber of $B$, where these roots are already simple.
\end{proof}

By Lemma~\ref{core:chamber}(a) and \eqref{conv:rootvectors}, the root vectors at the roots of $W$ along such a reduced expression are the images of the root vectors of a rank-two quantum supergroup under one composite of inverse reflection maps. Since this composite is an algebra homomorphism over $\F$, every polynomial identity among rank-two root vectors (for instance, an expression of one divided power in terms of others) transports to $U^+(B)$. Similarly, in the reduced expression of Lemma~\ref{core:chamber}(b), the initial PBW factors span the positive integral half $L^+_J$ of the Levi subsystem of $J$.

We say that a root plane $W$ is \emph{generated} if, in the rank-two quantum supergroup of $W$, the prescribed divided powers at every positive reduced root lie in the $\A$-algebra generated by the prescribed divided powers at the two simple roots. The generated rank-two types are listed in Table~\ref{core:rank-two-table}.

\begin{proposition}[Generation from Levi subsystems and root planes]\label{core:levi-generation}
Assume the hypotheses of Proposition~\ref{core:word} at $B$. Let $\mathscr J$ be a set of subsets $J\subseteq I$ such that for every $J\in\mathscr J$ the positive integral half $L^+_J$ of the Levi subsystem of $J$ is an $\A$-algebra, and put
\[
 G^+=\A\Bigl\langle\bigcup_{J\in\mathscr J}L^+_J\Bigr\rangle.
\]
Suppose that every positive reduced root $\beta$ that is not a root of a Levi subsystem in $\mathscr J$ lies in a generated root plane in which $\beta$ is not simple. Then $G^+=L^+_\A(B)$; in particular, $L^+_\A(B)$ is an $\A$-algebra.
\end{proposition}
\begin{proof}
Write $L^+=L^+_\A(B)$, and for a reduced expression $\mathbf{i}$ of the longest morphism with source $B$ write $P^{\mathbf{i}}_{\beta,n}$ for the prescribed divided power attached to $(\beta,n)$ by $\mathbf{i}$.

\emph{The inclusion $G^+\subseteq L^+$.} Fix $J\in\mathscr J$ and a reduced expression as in Lemma~\ref{core:chamber}(b). Its PBW monomials have the form $ab$, where $a\in L^+_J$ is the product of the initial factors. Since $L^+_J$ is an algebra, $xab\in L^+$ for every $x\in L^+_J$. Thus left multiplication by $L^+_J$ preserves $L^+$, and since $1\in L^+$, we get $G^+\subseteq L^+$.

\emph{The inclusion $L^+\subseteq G^+$.} It suffices to show that $P^{\mathbf{i}}_{\beta,n}\in G^+$ for all $\beta$, $n$ and $\mathbf{i}$. We argue by induction on $d=n\hgt_B(\beta)$, the case $d=0$ being $P^{\mathbf{i}}_{\beta,0}=1$. Let $d>0$.

First we find one reduced expression $\mathbf{i}$ with $P^{\mathbf{i}}_{\beta,n}\in G^+$. If $\beta$ is a root of a Levi subsystem $J\in\mathscr J$, take $\mathbf{i}$ as in Lemma~\ref{core:chamber}(b); then $P^{\mathbf{i}}_{\beta,n}\in L^+_J$. Otherwise let $W$ be a generated plane in which $\beta$ is not simple, with simple roots $\beta',\beta''$ at $B$, so that $\beta=a\beta'+b\beta''$ with $a,b\ge1$, and take $\mathbf{i}$ as in Lemma~\ref{core:chamber}(a). Transporting the generation identity of the rank-two quantum supergroup of $W$ writes $P^{\mathbf{i}}_{\beta,n}$ as an $\A$-linear combination of products of divided powers $P^{\mathbf{i}}_{\beta',u}$ and $P^{\mathbf{i}}_{\beta'',w}$ of total degree $n\beta$, so $u\le an$ and $w\le bn$. Since $\hgt_B(\beta'')>0$,
\[
 u\hgt_B(\beta')\le an\hgt_B(\beta')<n\hgt_B(\beta)=d,
\]
and similarly for $\beta''$; by induction all factors lie in $G^+$.

Now let $\mathbf{j}$ be any reduced expression and expand $P^{\mathbf{j}}_{\beta,n}$ in the PBW basis of $\mathbf{i}$; the coefficients lie in $\A$ by Proposition~\ref{core:word}, and every monomial has degree $n\beta$. A monomial with at least two nonconstant factors has factors of height less than $d$, which lie in $G^+$ by induction. A monomial with exactly one nonconstant factor is $P^{\mathbf{i}}_{\beta,n}$, because the positive reduced roots are pairwise nonparallel. Hence $P^{\mathbf{j}}_{\beta,n}\in G^+$.
\end{proof}
\subsection{Hopf structure and triangular closure}\label{dot:closure-section}
Once $L^+_\A(B)$ is an algebra with integral braided coproduct, the half-exchanging automorphism transfers both properties to $L^-_\A(B)$ (Lemma~\ref{core:exchange-factors}). Two further points remain: the braided antipodes, and the products of positive and negative divided powers, which must be put in triangular order with Cartan coefficients that evaluate in $\A$ at every weight.

\begin{lemma}[Antipodes of the root halves]\label{uniform:antipode}
Let $L$ be a connected, height-graded braided $\A$-bialgebra in one of the halves of Section~\ref{conv:doubles}, where connected means $L_0=\A\cdot1$. Then its braided antipode $\underline S$ and inverse $\underline S^{-1}$ preserve $L$. Adjoining the Laurent toral algebra $\A[\Lambda]$ yields the corresponding integral Borel algebra.
\end{lemma}
\begin{proof}
For homogeneous $x\in L$ of positive height, write $\underline\Delta(x)=x\otimes1+1\otimes x+\sum a_r\otimes b_r$ with each $a_r,b_r$ of smaller height. The antipode axiom $\underline S(x)=-x-\sum\underline S(a_r)b_r$ shows by induction on height that $\underline S(L)\subseteq L$. The same argument for the braided opposite coproduct, whose braiding coefficients lie in $\A^\times$, gives $\underline S^{-1}(L)\subseteq L$. The toral factors in the Borel coproduct and antipode lie in $\A[\Lambda]^\times$.
\end{proof}

Putting a product of positive and negative elements into triangular order produces Cartan coefficients, which must be evaluated at the right weight. For homogeneous $x\in U(B)_\gamma$, the Cartan relations give
\begin{equation}\label{dot:shift}
 x t=\operatorname{sh}_\gamma(t)x,
 \qquad \operatorname{sh}_\gamma(K_\lambda)=b(\lambda,\gamma)^{-1}K_\lambda,
 \qquad \operatorname{ev}_\mu\operatorname{sh}_\gamma
       =\operatorname{ev}_{\mu-j(\gamma)}.
\end{equation}
We call $\operatorname{sh}_\gamma$ the \emph{weight shift} of $\gamma$. In particular, for $y\in U^-(B)$, $t\in\F[\Lambda]$ and $x\in U^+(B)_\gamma$,
\begin{equation}\label{dot:shifted-coefficient}
 yt x1_\mu
 =\operatorname{ev}_{\mu+j(\gamma)}(t)\,yx1_\mu,
\end{equation}
so a Cartan coefficient is evaluated at the weight reached after the positive factor acts.

\begin{proposition}[Triangular closure and Hopf structure]\label{dot:closure}
Suppose that $L^\pm=L^\pm_\A(B)$ are $\A$-algebras with integral braided coproducts $\underline\Delta_\pm$, and put $\dot\Dc=\bigoplus_{\mu\in X}L^-1_\mu L^+$.
\begin{enumerate}[label=\textup{(\alph*)}]
\item Choose homogeneous algebra generators of $L^+$ and of $L^-$. Suppose that every product of a positive and a negative generator admits a triangular expansion whose Cartan coefficients evaluate in $\A$ at every $\mu\in X$ and whose correction terms have strictly smaller positive and negative heights. Then $\dot\Dc$ is closed under multiplication.
\item If $\dot\Dc$ is closed under multiplication, then it is an $\A$-form of $\dot U(B)$, free on the triangular PBW products with weight idempotents, and the coproduct maps, counit and antipode preserve it.
\end{enumerate}
\end{proposition}
\begin{proof}
(a) Applying \eqref{dot:shifted-coefficient} in each triangular expansion (the shifted weights stay in $X$), induction on the pair of heights and then on the number of positive factors preceding negative ones reorders any product with coefficients in $\A$.

(b) Freeness follows from generic PBW independence. By \eqref{conv:braided-unital-coproducts}, the coproduct on either half is its braided coproduct with toral monomials inserted, and these monomials evaluate to units of $\A$. Hence every coproduct component $\Delta_{\mu,\nu}$ of \eqref{dot:coproduct} is integral on $L^\pm$ and on the idempotents, which generate $\dot\Dc$; coassociativity and the counit axioms follow from the generic identities. Lemma~\ref{uniform:antipode} shows that the braided antipodes of $L^\pm$ are integral, and the toral factors in \eqref{conv:braided-unital-antipodes} give integrality of the antipode and its inverse.
\end{proof}

\subsection{Integral reflection isomorphisms and the isotropic twist}\label{core:transportsection}
We next show how an integral form at $B$ produces one at $B'=\mathbf{r}_iB$. Proposition~\ref{ag:endpoint} transports the algebra structure across any simple reflection. A reflection does not preserve the coproduct, but at an isotropic reflection the two coproducts differ by an explicit integral twist (Proposition~\ref{core:isotropic-twist}); this is why the Hopf structure is transported along isotropic reflections only. Let $B=(\alpha_j)_{j\in I}$ be an ordered simple system, fix $i\in I$, and set $B'=\mathbf{r}_iB$. By \cite[Corollaries~22 and~26]{HY}, there exists a reduced expression $\mathbf{j}=(j_1,\ldots,j_t)$ of the longest morphism with source $B$ whose root sequence ends in $\beta_t=\alpha_i$. Starting at $B'$, reflecting at $i$ back to $B$, and following the first $t-1$ steps of $\mathbf{j}$ produces two longest reduced expressions and root sequences:
\begin{equation}\label{core:reflection-words}
\begin{array}{c|c|c}
 \text{source}&\text{reduced expression}&\text{root sequence}\\\hline
 B&(j_1,\ldots,j_t)&(\beta_1,\ldots,\beta_{t-1},\alpha_i)\\
 B'&(i,j_1,\ldots,j_{t-1})&(-\alpha_i,\beta_1,\ldots,\beta_{t-1}).
\end{array}
\end{equation}
For these expressions, let $D^\pm\subset U^\pm(B)$ and $C^\pm\subset U^\pm(B')$ be the $\A$-spans of the PBW monomials whose exponent at the reflecting-root factor is zero (retaining only the ordered factors indexed by $\beta_1,\ldots,\beta_{t-1}$). Write $x_n\in U^+(B)$ and $y_n\in U^-(B)$ for the prescribed $n$-th divided powers at the reflecting root $\pm\alpha_i$ (the last factor of $\mathbf{j}$), and $x'_n\in U^+(B')$ and $y'_n\in U^-(B')$ for those at $\mp\alpha_i$ (the first factor of $(i,j_1,\ldots,j_{t-1})$). We use the same weight lattice $X$ at source and target.

\begin{proposition}[Integral reflection isomorphisms]\label{ag:endpoint}
Let $\mathsf{T}\colon U(B)\to U(B')$ be a reflection isomorphism in the conventions of Section~\ref{conv:lusztig}, extended by $\mathsf{T}(1_\mu)=1_\mu$. With the two expressions in \eqref{core:reflection-words}, suppose that the source modified PBW span $\dot\Dc_\A(B)$ and both halves $L^\pm_\A(B,\mathbf{j})$ are $\A$-algebras, and assume:
\begin{enumerate}[label=\textup{(\alph*)}]
\item $\mathsf{T}(D^\pm)=C^\pm$.
\item $\mathsf{T}$ exchanges the reflecting-root divided powers $x_n,y_n$ with $y'_n,x'_n$, up to toral monomials and units of $\A$.
\item At every weight $\mu\in X$ and for all allowed exponents $r,s$, the products $x'_ry'_s1_\mu$ and $y'_sx'_r1_\mu$ can be reordered in the opposite order with coefficients in $\A$.
\end{enumerate}
Then $\mathsf{T}(\dot\Dc_\A(B))=\dot\Dc_\A(B')$. In particular, the target modified PBW span is an $\A$-algebra and $\mathsf{T}^{-1}$ is integral.
\end{proposition}
\begin{proof}
By Lemma~\ref{core:reorder}, we may move the positive reflecting-root factor to the front in the source half. Conditions (a) and (b), with all toral monomials evaluated at their weights, then yield
\[
 \mathsf{T}(\dot\Dc_\A(B))
 =\bigoplus_{\mu\in X}\Span_\A\{C^-x'_s1_\mu y'_rC^+\}
 =\bigoplus_{\mu\in X}\Span_\A\{C^-y'_r1_\mu x'_sC^+\},
\]
where the second equality uses (c) in both directions. Since $\dot\Dc_\A(B)$ is an algebra, so is its image $\mathsf{T}(\dot\Dc_\A(B))$. For each right weight $\mu$, generic PBW independence identifies the part with no negative factors as $\Span_\A\{x'_sC^+\}$ and the part with no positive factors as $\Span_\A\{C^-y'_r\}$; multiplying elements with matching weight idempotents shows that both spans are $\A$-algebras. Applying Lemma~\ref{core:reorder} to move the negative reflecting-root factor to the front yields the exact target PBW span for the ordering in \eqref{core:reflection-words}.
\end{proof}

\paragraph{Verification of \textup{(a)--(c)}.}
Once the PBW modules are independent of the reduced expression, take $\mathsf{T}=\mathsf{T}_{i,B'}^{-1}$ (or $\psi_c\mathsf{T}_{i,B'}^{-1}$ for a character $c\colon Q\to\A^\times$). Condition (a) holds by definition \eqref{conv:rootvectors}, since root degrees, factorials and scaling factors are unchanged. For (b), comparing $\mathbf{j}$ with a reduced expression beginning at $i$ shows that $x_n$ is a unit multiple of the simple divided power (both span the same rank-one $\A$-module in degree $n\alpha_i$), and similarly for $y_n$; the reflection formulas at $i$ then give (b), toral commutations contributing only Laurent units. For (c): at an isotropic root, $\rho(\alpha_i')+\rho(-\alpha_i')=1$ gives $P_{\alpha_i',1}P_{-\alpha_i',1}+P_{-\alpha_i',1}P_{\alpha_i',1} =K_i'-(K_i')^{-1}$, which together with $P_{\pm\alpha_i',1}^2=0$ gives (c) in both directions; at a nonisotropic root, (c) is the Gaussian integrality of Lemma~\ref{local:rankone}, available under hypothesis~(H5) below. Khoroshkin--Tolstoy constructed twists relating the coproducts at different simple systems \cite[Theorem~5.3]{KT}. We now record the isotropic formula in our normalization and verify its integrality.

\begin{proposition}[The twist at an isotropic reflection]\label{core:isotropic-twist}
Let $\mathsf{T}=\mathsf{T}_{i,B}\colon U(B)\to U(B')$ be the reflection map of Section~\ref{conv:lusztig}, with $B'=\mathbf{r}_iB$ and $\alpha_i$ isotropic. Set $E:=E_i'$, $F:=F_i'$, $K:=K_i'$, and $c:=\{1\}$ in $U(B')$, and define $Z:=K^{-1}E\otimes FK$ and $J:=1-cZ$. Then $J$ is invertible with $J^{-1}=1+cZ$, and the transported coproduct $\Delta_{\rm tr}=(\mathsf{T}\otimes \mathsf{T})\Delta_B\mathsf{T}^{-1}$ satisfies
\begin{equation}\label{core:odd-twist}
 \Delta_{B'}=J\Delta_{\rm tr}J^{-1}.
\end{equation}
The tensor $J$ is counital and satisfies the cocycle identity
\[
 (J\otimes1)(\Delta_{\rm tr}\otimes\id)J
   =(1\otimes J)(\id\otimes\Delta_{\rm tr})J.
\]
For transport along $\mathsf{T}^{-1}$, the corresponding twist in $U(B)$ is
\begin{equation}\label{core:odd-reverse-twist}
 J_{\rm rev}=1-cF_i\otimes E_i.
\end{equation}
\end{proposition}
\begin{proof}
Since $\chi(\alpha_i',\alpha_i')=-1$, the Cartan-matrix formula \eqref{conv:cartan-entries} gives $m_{ij}=1$ at every connected neighbour $j$. Put $X=E_j'$, $Y=F_j'$, $L=K_j'$, $q=b(\alpha_i',\alpha_j')$, $\eta=(-1)^{p_j'}$, and let $r_{ij}$ be the coefficient in \eqref{conv:reflection-coefficients} evaluated at $B'$. The images of $E_j,F_j$ under $\mathsf{T}$ are
\[
 P=r_{ij}(EX-\eta qXE),\qquad
 N=r_{ij}(\eta YF-q^{-1}FY),
\]
with transported coproducts $Y_P=P\otimes1+KL\otimes P$ and $Y_N=N\otimes(KL)^{-1}+1\otimes N$. Because $Z$ is even, the brackets below are ordinary commutators; using $E^2=F^2=0$ together with the mixed and toral relations gives
\begin{align*}
 \Delta_{B'}P-Y_P&=r_{ij}(1-q^2)EL\otimes X=-c[Z,Y_P],\\
 \Delta_{B'}N-Y_N&=r_{ij}\eta(q-q^{-1})Y\otimes FL^{-1}=-c[Z,Y_N],\\
 ZY_PZ&=0=ZY_NZ,
\end{align*}
which verify $\Delta_{B'}=J\Delta_{\rm tr}J^{-1}$ on both neighbouring generators. For any disconnected node $j$, the images are $E_j',F_j'$, whose coproducts are unchanged and commute with $Z$ because $b(\alpha_i',\alpha_j')=1$. At the reflecting root,
\[
 \Delta_{\rm tr}(E)=E\otimes K^2+K\otimes E,\qquad
 \Delta_{\rm tr}(F)=F\otimes K^{-1}+K^{-2}\otimes F,
\]
and conjugation by $J$ recovers $\Delta_{B'}(E)$ and $\Delta_{B'}(F)$, while $J$ commutes with every toral coproduct.

For the cocycle identity, set $a=K^{-1}E$ and $b=FK$. Then
\[
 \Delta_{\rm tr}(a)=a\otimes K+1\otimes a,\quad
 \Delta_{\rm tr}(b)=b\otimes1+K^{-1}\otimes b,\quad
 ab+ba=(K-K^{-1})/c.
\]
Using $a^2=b^2=0$, the difference between the two sides of the cocycle identity reduces to
\[
 -c\,a\otimes(K-K^{-1})\otimes b
 +c^2a\otimes(ba+ab)\otimes b=0.
\]
Applying $\mathsf{T}^{-1}\otimes \mathsf{T}^{-1}$ to $J^{-1}$ yields \eqref{core:odd-reverse-twist}.
\end{proof}

\paragraph{Integrality of the twist.}
At an isotropic simple root, $\rho(\alpha_i')+\rho(-\alpha_i')=1$, so
\[
 cZ=(K^{-1}P_{\alpha_i',1})\otimes(P_{-\alpha_i',1}K).
\]
Hence both $J$ and $J^{-1}$ act integrally on $\dot\Dc_\A(B')1_\mu\otimes_\A\dot\Dc_\A(B')1_\nu$ for all weights $\mu,\nu\in X$. Likewise, for transport along $\mathsf{T}_{i,B'}^{-1}\colon U(B)\to U(B')$, \eqref{core:odd-reverse-twist} with source and target interchanged gives the twist $1-cF_i'\otimes E_i'$ and its inverse $1+cF_i'\otimes E_i'$, both integral because $cF_i'\otimes E_i'=P_{-\alpha_i',1}\otimes P_{\alpha_i',1}$.

\begin{corollary}[Tensor structure after an isotropic reflection]
\label{core:hopf-transport}
Under the hypotheses of Proposition~\ref{ag:endpoint}, suppose in addition that the source has integral coproduct maps and that the reflection is isotropic. Then the target has integral coproduct maps and antipodes, and its positive and negative parts $L^\pm_\A(B')$ are braided Hopf integral forms. The same assertion holds after rescaling by $\psi_c$ for any character $c\colon Q\to\A^\times$.
\end{corollary}
\begin{proof}
Conjugation by the integral operators of Proposition~\ref{core:isotropic-twist} gives integrality of the target coproduct on every weight pair. Expanding its restriction to either root half in the triangular PBW basis, the only Cartan factor attached to a pair of root monomials is a toral monomial, which evaluates to a unit in $\A^\times$; hence the braided coproduct has coefficients in $\A$. Lemma~\ref{uniform:antipode} then yields the antipodes. Finally, any degree character $c$ fixes the twists, because the two tensor factors in their nonconstant terms have opposite root degrees.
\end{proof}

\subsection{The Construction Theorem}\label{core:construction-section}

\begin{theorem}[Construction Theorem]\label{core:construction}
Fix one of the families of Section~\ref{conv:families}, with weight lattice $X$, and assume the following.
\begin{enumerate}[label=\textup{(H\arabic*)},leftmargin=2.6em]
\item \emph{Rank two.} For every ordered simple system $B$, every rank-two braid move between reduced expressions of the longest morphism with source $B$ satisfies conditions \textup{(i)} and \textup{(ii)} of Proposition~\ref{core:word}.
\item \emph{Seed halves.} There is an ordered simple system $B_s$, the \emph{seed}, such that $L^+_\A(B_s)$ is an $\A$-subalgebra of $U^+(B_s)$ on which the braided coproduct $\underline\Delta_+$ is integral.
\item \emph{Seed mixed products.} The module $\bigoplus_{\mu\in X}L^-_\A(B_s)1_\mu L^+_\A(B_s)$ is closed under multiplication.
\item \emph{Even Weyl symmetry.} Every element of the even Weyl group $W_0$ is an isomorphism of root data in the sense of Corollary~\ref{core:rootdata}, for a suitable automorphism of $X$.
\item \emph{Rank-one integrality.} For every ordered simple system $B$, every nonisotropic simple root $\alpha_i$ of $B$ and every $\mu\in X$,
\[
 \operatorname{ev}_\mu(K_i)\in
 \begin{cases}v_i^\Z,&\alpha_i\text{ even},\\
              v_i^{2\Z},&\alpha_i\text{ odd}.\end{cases}
\]
\end{enumerate}
Then for every ordered simple system $B$:
\begin{enumerate}[label=\textup{(\alph*)}]
\item $L^\pm_\A(B)$ does not depend on the reduced expression, and is a braided Hopf $\A$-form of $U^\pm(B)$ with bijective antipode;
\item $\dot\Dc_\A(B)$ is a free $\A$-form of $\dot U(B)$ with the triangular PBW basis of Proposition~\ref{core:word}, preserved by the coproduct maps, counit and antipode;
\item for every $i\in I$ and every character $c\colon Q\to\A^\times$, the maps $\psi_c\mathsf{T}_{i,B}$ and their inverses identify $\dot\Dc_\A(B)$ with $\dot\Dc_\A(\mathbf{r}_iB)$ and fix every $1_\mu$;
\item if $\alpha_i$ is isotropic, the coproducts of $\dot\Dc_\A(B)$ and $\dot\Dc_\A(\mathbf{r}_iB)$ are related by the integral twist of Proposition~\ref{core:isotropic-twist}.
\end{enumerate}
\end{theorem}

At a nonisotropic simple root, put $\eta=(-1)^{p_i}$ and $q=v_i$. By \eqref{conv:uniform-mixed},
\begin{equation}\label{core:rankone-unit}
 \frac{\eta q^2-1}{\kappa_i^{\rm int}}=\eta q\in\A^\times,
\end{equation}
Thus (H5) ensures that the Gaussian Cartan coefficients of Lemma~\ref{local:rankone} evaluate in $\A$ at every weight. In the applications, (H4) is immediate because $W_0$ acts by isometries of the coordinate lattices preserving parity and $X$.

\begin{proof}
\emph{Step 1: Independence of the reduced expression.} By (H1) and Proposition~\ref{core:word}, $L^\pm_\A(B)$ and $\dot\Dc_\A(B)$ are well defined at every $B$.

\emph{Step 2: The seed.} By (H2), Lemma~\ref{core:exchange-factors} and \eqref{conv:exchange-braided}, $L^-_\A(B_s)$ is an algebra with integral braided coproduct, and Lemma~\ref{uniform:antipode} gives the braided antipodes of both halves. By (H3) and Proposition~\ref{dot:closure}(b), $\dot\Dc_\A(B_s)$ is a free modified Hopf $\A$-form.

\emph{Step 3: Transport.} If $\dot\Dc_\A(B)$ is a modified Hopf $\A$-form and $\alpha_i$ is isotropic, conditions (a)--(c) of Proposition~\ref{ag:endpoint} hold for $\mathsf{T}=\mathsf{T}_{i,\mathbf{r}_iB}^{-1}$, so $\mathsf{T}(\dot\Dc_\A(B))=\dot\Dc_\A(\mathbf{r}_iB)$, and Corollary~\ref{core:hopf-transport} transports the Hopf structure. Isomorphisms of root data and relabellings transport the whole structure by Corollary~\ref{core:rootdata} and Lemma~\ref{core:relabel}. By Lemma~\ref{core:connectivity} and (H4), (a) and (b) hold at every $B$, and (d) holds at every isotropic reflection by Proposition~\ref{core:isotropic-twist} and the integrality statement following it.

\emph{Step 4: All reflections.} Both $\dot\Dc_\A(B)$ and $\dot\Dc_\A(\mathbf{r}_iB)$ are now algebras. Conditions (a) and (b) of Proposition~\ref{ag:endpoint} hold as before, and at a nonisotropic root (H5) and \eqref{core:rankone-unit} give (c) by Lemma~\ref{local:rankone}. Hence $\mathsf{T}_{i,\mathbf{r}_iB}^{-1}$ identifies the two forms for every $B$ and $i$; applied to $\mathbf{r}_iB$ in place of $B$, this says that $\mathsf{T}_{i,B}$ does as well. Diagonal rescalings by $\A^\times$-valued characters preserve every homogeneous integral form (Section~\ref{conv:chars}), which gives (c).
\end{proof}
\subsection{Summary of the rank-two inputs}\label{core:local-summary}
The rank-two calculations are proved in Appendix~\ref{local:section} (for $B(0,2)$, in Section~\ref{b:B02}) and summarized in Table~\ref{core:rank-two-table}. In each listed type, the divided-power PBW monomials for the two convex orders span the same braided Hopf $\A$-algebra with bijective antipode, with a transition matrix invertible over $\A$ (Corollary~\ref{local:inverse-convention} checks compatibility with \eqref{conv:rootvectors}); thus (H1) holds as soon as every rank-two subsystem of a family has a listed type. The column ``generated'' is the input to Proposition~\ref{core:levi-generation}; non-generated subsystems whose composite roots are needed are put into the Levi input $\mathscr J$, and for them the appendix gives the mixed commutation formulas used for (H3).
\begin{table}[ht]
\centering\small
\renewcommand{\arraystretch}{1.2}
\begin{tabular}{>{\raggedright\arraybackslash}p{.27\linewidth}
                >{\centering\arraybackslash}p{.11\linewidth}
                >{\raggedright\arraybackslash}p{.52\linewidth}}
\toprule
Rank-two type & generated & Reference \\\midrule
disconnected & yes & the generators supercommute\\
$A_2$, $B_2$, $G_2$ (both roots even) & yes &
 \cite[Lemma~1.6]{L90}, \cite[\S41.1.2, Propositions~41.1.4
 and~41.1.7]{L}\\
$A(1,0)$, one even and one isotropic simple root & yes &
 Lemma~\ref{local:even-isotropic}\\
$B(0,2)$ & yes & Section~\ref{b:B02}, after \cite{CHW}\\
$A(1,0)$, two isotropic simple roots & no &
 Lemmas~\ref{local:isotropic} and~\ref{local:isotropic-mixed}\\
$B(1,1)$, isotropic root next to a short root & no &
 Lemmas~\ref{local:short} and~\ref{local:short-mixed}\\
rank one & --- & Lemma~\ref{local:rankone}\\
\bottomrule
\end{tabular}
\caption{Rank-two subsystems and the local calculations that handle
them.}\label{core:rank-two-table}
\end{table}
\FloatBarrier

\subsection{Supporting identities for the reflection maps}\label{core:genericpbw}
This subsection collects identities for the generic reflection maps $\mathsf{T}_{i,B}$ over $\F$.
\begin{lemma}[Reflection maps, $\Omega$ and braid relations]\label{ag:diagonal}
For the reflection maps $\mathsf{T}_{i,B}$ of Section~\ref{conv:lusztig}, the assignments \eqref{conv:omega} define an $\F$-linear superalgebra automorphism $\Omega_B$ of $U(B)$ satisfying
\begin{equation}\label{core:reflection-omega}
 \mathsf{T}_{i,B}\Omega_B=\Omega_{\mathbf{r}_iB}\mathsf{T}_{i,B}.
\end{equation}
The analogous identity holds for the inverse maps $\mathsf{T}_{i,B}^{-1}$, with source and target interchanged. Moreover, any two composites of the maps $\mathsf{T}_{i,B}$ related by a braid move differ by $\psi_c$ for a character $c\colon Q\to\{1,-1\}$, and therefore have the same image on every homogeneous $\A$-lattice.
\end{lemma}
\begin{proof}
We first verify that $\Omega_B$ in \eqref{conv:omega} is a well-defined superalgebra automorphism of $U(B)$. Because $b$ is symmetric, moving the toral factors to the right in the image of a homogeneous Nichols relation produces a nonzero scalar times the corresponding relation in the opposite half, followed by a toral monomial; this vanishes by Section~\ref{conv:bosonization}. The assignments also preserve the Cartan and mixed relations in \eqref{conv:defining-relations}, so they define a superalgebra endomorphism. Applying the assignments twice gives
\begin{equation}\label{core:omega-square}
 \Omega_B^2(z)=(-1)^{p(\gamma)}K_{-\gamma}zK_{-\gamma}
 \qquad(z\in U(B)_\gamma),
\end{equation}
which holds on generators and extends to products by the Cartan relations and symmetry of $b$. The right-hand side is invertible on each root-degree component, so $\Omega_B$ is an automorphism.

We next verify \eqref{core:reflection-omega} on the generators $E_j,F_j,K_\lambda$. Put $B'=\mathbf{r}_iB$ and $\mathsf{T}=\mathsf{T}_{i,B}$. Both $\mathsf{T}\Omega_B$ and $\Omega_{B'}\mathsf{T}$ send $K_\lambda$ to $K_{-\lambda}$. On $E_j$, the reflection formulas of Section~\ref{conv:lusztig} give
\[
 \mathsf{T}\Omega_B(E_j)=-\mathsf{T}(F_j)K_{\alpha_j}=\Omega_{B'}\mathsf{T}(E_j).
\]
For $F_j$, write $F_j=-\Omega_B(E_j)K_{-\alpha_j}$. Since $\mathsf{T}$ preserves root degrees and fixes every $K_\lambda$, \eqref{core:omega-square} implies $\mathsf{T}\Omega_B^2=\Omega_{B'}^2\mathsf{T}$, and hence
\[
 \mathsf{T}\Omega_B(F_j)
 =-\Omega_{B'}^2\mathsf{T}(E_j)K_{\alpha_j}
 =\Omega_{B'}\mathsf{T}(F_j).
\]
This proves \eqref{core:reflection-omega}, and the identity for $\mathsf{T}^{-1}$ follows immediately.

Finally, we compare the two composites in a braid relation. For Heckenberger's reflection maps, the two composites differ by a diagonal automorphism on all generators, including those outside the reflecting pair \cite[Theorem~6.19]{H}. This diagonal automorphism fixes both toral families; extending it by $\mathsf{z}\mapsto\mathsf{z}$, it descends through the relations $\mathsf L_i=\mathsf K_i^{-1}$ of Section~\ref{conv:bosonization}. Our maps $\mathsf{T}_{i,B}$ differ from Heckenberger's by diagonal rescalings over $\F$ (Proposition~\ref{conv:generic-reflection-prop}), and conjugating a diagonal rescaling by a reflection yields another diagonal rescaling. Hence our two composites differ by $\psi_c$ for some character $c\colon Q\to\F^\times$. Since both composites commute with $\Omega$, so does $\psi_c$; evaluating $\psi_c\Omega=\Omega\psi_c$ on $E_j$ gives $c(\alpha_j)^{-1}=c(\alpha_j)$, whence $c(\alpha_j)\in\{1,-1\}$. Thus $\psi_c$ preserves every homogeneous $\A$-lattice, so the two composites have the same image on any such lattice.
\end{proof}

For a fixed reduced expression, the next lemma compares the positive and negative root vectors and shows that $\varpi_{\pt}$ of \eqref{conv:exchange} identifies their divided powers up to units of $\A$.

\begin{lemma}[Positive and negative root vectors]\label{core:exchange-factors}
Fix an ordered simple system $B$, a reduced expression $\mathbf{i}$ of the longest morphism with source $B$, and a parity lift $\pt$. Let $\beta$ lie in the root sequence of $\mathbf{i}$, and let $X_\beta$ and $Y_\beta=X_{-\beta}$ be the root vectors defined by \eqref{conv:rootvectors}. Then
\begin{equation}\label{core:opposite-pair}
 Y_\beta=-\Omega(X_\beta)K_{-\beta},\qquad
 [X_\beta,Y_\beta]=\frac{K_\beta-K_{-\beta}}{\kappa_\beta},
\end{equation}
where $\kappa_\beta$ is given by \eqref{conv:generic-mixed} with $\alpha_i$ replaced by $\beta$.

Moreover, for the divided powers $P_{\beta,r}$ and $P_{-\beta,r}$ defined by \eqref{conv:prescribed} using $\pt$, there exists a unit $u_\beta\in\A^\times$, depending only on $B$ and $\beta$, such that
\begin{equation}\label{core:exchange-divided}
 \varpi_{\pt}(P_{\beta,r})=u_\beta^r P_{-\beta,r}
\end{equation}
for every allowed exponent $r$.
\end{lemma}
\begin{proof}
Write $\beta=\beta_k$. By \eqref{core:reflection-omega}, the composite of inverse reflection maps in \eqref{conv:rootvectors} commutes with $\Omega$. Applying this composite to $F_{i_k}=-\Omega(E_{i_k})K_{-\beta}$ and to the mixed relation \eqref{conv:defining-relations} for $[E_{i_k},F_{i_k}]$ in $U(B^{(k-1)})$ yields \eqref{core:opposite-pair}.

To compare $\varpi(X_\beta)$ with $Y_\beta$, move the toral factors in $\Omega(E_i)=-F_iK_i$ to the right and apply the first identity in \eqref{core:opposite-pair}. Writing $\beta=\sum_i n_i\alpha_i$, we obtain $\varpi(X_\beta)=u_\beta Y_\beta$, where
\[
 u_\beta=(-1)^{\hgt_B(\beta)+1}
  \prod_i b(\alpha_i,\alpha_i)^{\binom{n_i}{2}}
  \prod_{i<j}b(\alpha_i,\alpha_j)^{n_in_j}\in\A^\times.
\]
Because $b$ is symmetric, $u_\beta$ depends only on $B$ and $\beta$. By \eqref{conv:exchange}, we have $\varpi_{\pt}(X_\beta)=\{1\}^{-\pt(\beta)}\varpi(X_\beta) =\{1\}^{-\pt(\beta)}u_\beta Y_\beta$. Since $\rho(-\beta)=\rho(\beta)-\pt(\beta)$ and $P_{\beta,r},P_{-\beta,r}$ use the same factorial $f_\beta(r)$, multiplying by $\{1\}^{r\rho(\beta)}/f_\beta(r)$ yields \eqref{core:exchange-divided}.
\end{proof}

Because $u_\beta\in\A^\times$, applying \eqref{core:exchange-divided} factor by factor shows that $\varpi_{\pt}$ maps $L^+_\A(B,\mathbf{i})$ onto $L^-_\A(B,\mathbf{i})$ while preserving the order of PBW factors. Consequently, one PBW module is an $\A$-algebra if and only if the other is; by \eqref{conv:exchange-coproduct}, integrality of the coproduct on one Borel algebra implies integrality on the other, and the identity $S\varpi_{\pt}=\varpi_{\pt}S^{-1}$ yields the same implication for the antipodes and their inverses. Note also that replacing $X_\beta,Y_\beta$ by $a_+X_\beta,a_-Y_\beta$ with $a_\pm\in\A^\times$ scales the bracket in \eqref{core:opposite-pair} by $a_+a_-$ and the coefficient in \eqref{core:exchange-divided} by $(a_+/a_-)^r$, leaving the PBW modules $L^\pm_\A(B,\mathbf{i})$ unchanged.

To express $\mathsf{T}_{i,B}^{-1}$ in terms of $\mathsf{T}_{i,\mathbf{r}_iB}$ (Lemma~\ref{core:inverse}), we next relate ordinary word reversal to the braided antipode $\underline S$.

\begin{lemma}[Reversal of products]\label{core:reversal}
Write $\operatorname{rev}$ for reversal of words in the simple generators, without a sign:
\[
 \operatorname{rev}(E_{i_1}\cdots E_{i_r})=E_{i_r}\cdots E_{i_1}.
\]
Let $L\subset U^+(B)$ be a $Q$-graded $\A$-submodule preserved by the braided antipode $\underline S_+$ of Section~\ref{conv:doubles}. Then $L$ is preserved by $\operatorname{rev}$ and by $\underline S_+^{-1}$. The same assertions hold in $U^-(B)$. For the corresponding braided coproduct $\underline\Delta$ and the ordinary flip $\tau(a\otimes b)=b\otimes a$,
\begin{equation}\label{core:reversal-coproduct}
 \underline\Delta\mathrm{rev}=\tau(\mathrm{rev}\otimes\mathrm{rev})\underline\Delta.
\end{equation}
\end{lemma}
\begin{proof}
For a word $w=E_{i_1}\cdots E_{i_r}$ of root degree $\gamma$,
\[
 \underline S_+(w)=(-1)^r
 \prod_{a<b}\chi(\alpha_{i_a},\alpha_{i_b})
 E_{i_r}\cdots E_{i_1}.
\]
Since $\chi$ is symmetric and takes values in $\A^\times$, the scalar coefficient is a unit $u_\gamma\in\A^\times$ depending only on $\gamma$. Thus $\operatorname{rev}$ preserves the Nichols ideal and equals $u_\gamma^{-1}\underline S_+$ on degree $\gamma$. Since $\operatorname{rev}^2=1$, we also have $\underline S_+^{-1}=u_\gamma^{-2}\underline S_+$ on degree $\gamma$, which proves both claims for $L$. Expanding the braided coproduct of a word and reversing both tensor factors establishes \eqref{core:reversal-coproduct}, since symmetry of $\chi$ preserves every crossing coefficient. The negative half follows identically with $\chi^{-1}$.
\end{proof}

\begin{lemma}[Inverse reflection isomorphisms]\label{core:inverse}
For the generic doubles with the reflection coefficients \eqref{conv:reflection-coefficients}, the ordinary algebra anti-automorphism $\anti_B\colon U(B)\to U(B)$ given by
\[
 \anti_B(E_j)=E_j,\qquad
 \anti_B(F_j)=(-1)^{p_j}F_j,\qquad
 \anti_B(K_\mu)=K_{-\mu}
\]
satisfies $\anti_B^2=1$ and
\begin{equation}\label{dual:inverse-reflection}
 \mathsf{T}_{i,B}^{-1}=\anti_B \mathsf{T}_{i,\mathbf{r}_iB}\anti_{\mathbf{r}_iB}.
\end{equation}
\end{lemma}
\begin{proof}
By the word formula in Lemma~\ref{core:reversal}, ordinary word reversal preserves the Nichols ideals, and the additional parity sign on the negative generators also preserves them. The assignments preserve the Cartan relations and multiply both sides of every mixed relation in \eqref{conv:defining-relations} by the same sign. Thus $\anti_B$ is well defined, and $\anti_B^2=\id$ on every generator.

Put $B'=\mathbf{r}_iB$. Since $\mathsf{T}_{i,B}$ is already an isomorphism, to prove \eqref{dual:inverse-reflection} it suffices to verify
\[
 \mathsf{T}_{i,B}\anti_B \mathsf{T}_{i,B'}\anti_{B'}
 =\id_{U(B')}.
\]
We check this composite on the generators of $U(B')$. At the reflecting root and at every disconnected node, the identity follows from the formulas of Section~\ref{conv:lusztig}. For a connected neighbour $j\ne i$, write $E=E_i'$, $F=F_i'$, $K=K_i'$, and $X=E_j'$ in $U(B')$. We examine the three types of reflecting root.

\emph{Even reflecting root.} Put $q=v_i$ and $m=m_{ij}$. The relevant relations are
\[
 [E,F]=\frac{K-K^{-1}}{q-q^{-1}},\quad
 KE=q^2EK,\quad KF=q^{-2}FK,\quad KX=q^{-m}XK,\quad FX=XF.
\]
Set $\Sigma_0=X$, $\Sigma_{r+1}=E\Sigma_r-q^{2r-m}\Sigma_rE$, and $D_r=\Sigma_r/[r]_q!$. Using the identity $[r]_q[m-r+1]_q+[m-2r]_q=[r+1]_q[m-r]_q$, induction on $r$ yields
\[
 FD_r-D_rF=[m-r+1]_qD_{r-1}K^{-1}.
\]
Setting $H_0=D_m$ and $H_{r+1}=FH_r-q^{-2r}H_rF$, induction gives $H_r=[r]_q!D_{m-r}K^{-r}$, and expanding $H_m$ yields
\[
 \sum_{r+s=m}(-1)^sq^{-(m-1)s}F^{(r)}D_mF^{(s)}=XK^{-m}.
\]
The map $\anti_B$ reverses the products in $\mathsf{T}_{i,B'}(E_j')$, while $\mathsf{T}_{i,B}$ sends $E_i$ to $-FK$. Since $\anti_{B'}$ fixes $X=E_j'$, collecting the toral factors on the right shows that the composite image of $X$ is the displayed sum multiplied on the right by $K^m$, and hence equals $X$.

\emph{Isotropic odd reflecting root.} Every connected string has length $1$. Put $q=b(\alpha_i',\alpha_j')$, $\eta=(-1)^{p_j'}$, and let $r_{ij}(B),r_{ij}(B')$ be the coefficients in \eqref{conv:reflection-coefficients} in the two directions of the reflection. Using $E^2=F^2=0$ and the mixed and toral relations, the composite sends $X$ to
\[
 -\eta r_{ij}(B)r_{ij}(B')\frac{q-q^{-1}}{\{1\}}\,X=X,
\]
where the scalar equals $1$ by \eqref{conv:reflection-coefficients}.

\emph{Nonisotropic odd reflecting root.} Every connected string has length $2$. Put $R=v^2$ and $\eta=(-1)^{p(X)}$, so that
\[
 EF+FE=\frac{K-K^{-1}}{R-R^{-1}},\quad FX=\eta XF,
 \quad KE=R^{-1}EK,\quad KX=RXK.
\]
Setting $C=EX-\eta RXE$ and $D=E^2X-\eta(R-1)EXE-RXE^2$, we compute
\[
 FD=\eta DF-CK^{-1},\qquad FC+\eta CF=XK^{-1},
\]
and therefore
\[
 RDF^2-\eta(R-1)FDF-F^2D=XK^{-2}.
\]
As in the even case, collecting the toral factors on the right shows that the composite image of $X$ is the left-hand side multiplied on the right by $K^2$, hence equals $X$.

Thus the composite fixes every $E_j'$ and every $K_\lambda$ in $U(B')$. The identities $\anti\Omega\anti=\Omega^{-1}$ and \eqref{core:reflection-omega} show that this composite commutes with $\Omega_{B'}$. Since $F_j'=-\Omega_{B'}(E_j')K_{-\alpha_j'}$, it also fixes every $F_j'$. This proves \eqref{dual:inverse-reflection}.
\end{proof}

\paragraph{Generic PBW bases.}
We recall the generic PBW theorem in our conventions. For the finite root systems considered here, each reduced expression of the longest morphism with source $B$ gives an $\F$-basis of $U^\pm(B)$ consisting of the ordered monomials in the root vectors of \eqref{conv:rootvectors}, with the allowed exponents of Section~\ref{conv:scaling} \cite[Theorems~4.5 and~4.9]{HYDouble}. The prescribed divided powers are nonzero scalar multiples of ordinary powers over $\F$; their ordered monomials therefore also form an $\F$-basis and are, in particular, linearly independent over $\A$.

Moreover, the straightening relations imply that the ordered monomials involving only the first $j$ roots form a basis of the subalgebra generated by those root vectors \cite[Theorem~4.8]{HYDouble}.

% ===============================================================
\section{Verification for the individual families}\label{fam:section}

In this section we verify the hypotheses (H1)--(H5) of the Construction Theorem~\ref{core:construction} family by family. In each family the work consists of listing the rank-two types (H1), choosing a seed and a Levi input $\mathscr J$ for Proposition~\ref{core:levi-generation} (H2), commuting the seed generators past their opposites (H3), and checking a divisibility property of the weights (H5). Hypothesis (H4) is immediate in every family: the even Weyl group acts by signed permutations of orthogonal coordinates (by $W(G_2)\times W(A_1)$ in type $G(3)$), which preserve the bilinear form, the parity and the weight lattice $X$. The comparison with Yamane's formal quantum supergroups, used in Sections~\ref{st:section} and~\ref{core:fibre}, is in Appendix~\ref{ag:formal}.

\subsection{Types \texorpdfstring{$A,C,D$ and $F(4)$}{A, C, D and F(4)}}\label{ag:acdf}
We treat $\mathfrak{gl}(M|N)$, $C(n)$ ($n\ge2$), $D(m,n)$ ($m\ge2$, $n\ge1$) and $F(4)$, and deduce the forms for $\mathfrak{sl}(M|N)$ and $\mathfrak{psl}(M|M)$ by changing the weight lattice. In these families every odd root is isotropic, so odd PBW exponents lie in $\{0,1\}$, and only rank-two types of Table~\ref{core:rank-two-table} without nonisotropic odd roots occur. Throughout, $\A=\Z[v^{\pm1}]$ and $\F=\Q(v)$.
\subsubsection{Root data}\label{ag:fields}

\paragraph{Lattices and root systems.}
For each family we fix the root lattice $Q$, the toral lattice $\Lambda$, the weight lattice $X$ (as in Table~\ref{conv:cartantable}), and the symmetric bilinear form $(\cdot,\cdot)$.
\begin{itemize}[leftmargin=2em,itemsep=2pt]
\item \emph{Type $\mathfrak{gl}(M|N)$.} Let $P$ be the lattice with orthogonal basis $\varepsilon_1,\ldots,\varepsilon_M,\delta_1,\ldots,\delta_N$, where $(\varepsilon_i,\varepsilon_i)=1$ and $(\delta_a,\delta_a)=-1$. We set $X=\Lambda=P$, and $Q\subset P$ is the lattice generated by the differences of distinct basis vectors; the roots are these differences, and $\varepsilon_i-\delta_a$, $\delta_a-\varepsilon_i$ are odd. Any ordering $w_1,\ldots,w_{M+N}$ of the basis defines the ordered simple system $(w_i-w_{i+1})_{i=1}^{M+N-1}$.
\item \emph{Types $C(n)$ and $D(m,n)$.} Set $(r,s)=(1,n-1)$ for $C(n)$ and $(r,s)=(m,n)$ for $D(m,n)$. Take $r$ orthogonal coordinates $\varepsilon_i$ of square $1$ and $s$ orthogonal coordinates $\delta_a$ of square $-1$, and set $X=\Lambda=Q$, where
\begin{align}
 Q&=\{\textstyle\sum x_i\varepsilon_i+\sum y_a\delta_a:
                     \sum x_i+\sum y_a\equiv0\pmod2\},\notag\\
 \Phi_{\bar0}&=\{\pm\varepsilon_i\pm\varepsilon_j:i<j\}
 \cup\{\pm\delta_a\pm\delta_b:a<b\}\cup\{\pm2\delta_a\},\notag\\
 \Phi_{\bar1}&=\{\pm\varepsilon_i\pm\delta_a\}.\label{ag:cdroots}
\end{align}
Any ordering $w_1,\ldots,w_{r+s}$ of signed coordinates (one sign for each coordinate) defines an ordered simple system: the differences $w_i-w_{i+1}$ ($1\le i<r+s$), followed by $2w_{r+s}$ if $w_{r+s}$ is a $\delta$-coordinate, or by $w_{r+s-1}+w_{r+s}$ if $w_{r+s}$ is an $\varepsilon$-coordinate (in which case the two terminal roots $w_{r+s-1}\pm w_{r+s}$ keep distinct labels).
\item \emph{Type $F(4)$.} Take orthogonal coordinates $\varepsilon_1,\varepsilon_2,\varepsilon_3,\delta$ with $(\varepsilon_i,\varepsilon_i)=2$ and $(\delta,\delta)=-6$, and set
\begin{equation}\label{ag:froots}
 \Phi_{\bar0}=\{\pm\varepsilon_i,\ \pm\varepsilon_i\pm\varepsilon_j,
                 \ \pm\delta\},\qquad
 \Phi_{\bar1}=\{(\pm\delta\pm\varepsilon_1\pm\varepsilon_2
                                    \pm\varepsilon_3)/2\},
\end{equation}
with $1\le i<j\le3$, and $X=\Lambda=Q=\Z\Phi$.
\end{itemize}
In each case $\Lambda$ carries an integral nondegenerate bilinear form. As the simple system varies, $Q$, $\Lambda$ and $X$ stay fixed, and every root and toral element keeps its lattice label. For $\mathfrak{gl}(M|N)$ we have $Q\subsetneq\Lambda=X=P$; the special-linear and projective weight lattices are treated in Section~\ref{dot:type-a-section}.

\paragraph{The even root system.}
In every family above, the even roots form the root system $\Phi_{\bar0}$ of the reductive Lie algebra $\g_{\bar0}$ of Table~\ref{main:pairs}. Its simple components are
\[
\begin{array}{c|c|c}
 \text{family}&\text{components spanned by $\varepsilon$-coordinates}
       &\text{components spanned by $\delta$-coordinates}\\\hline
 \mathfrak{gl}(M|N)&A_{M-1}&A_{N-1}\\
 C(n)&\text{---}&C_{n-1}\\
 D(m,n)&D_m&C_n\\
 F(4)&B_3&A_1
\end{array}
\]
Every odd root, on the other hand, has a nonzero component along both the $\varepsilon$-coordinates and the $\delta$-coordinates. Hence:
\begin{equation}\label{ag:even-planes}
 \text{a root plane spanned by two roots of one simple component of
 $\Phi_{\bar0}$ contains no odd root.}
\end{equation}
For an ordered simple system $B$, recall from Section~\ref{conv:roots} the positive system $\Phi^+_{\bar0}(B)=\Phi_{\bar0}\cap\Phi^+(B)$ of $\Phi_{\bar0}$ and its set of simple roots $\Pi_{\bar0}(B)$. An even simple root of $B$ lies in $\Pi_{\bar0}(B)$, but $\Pi_{\bar0}(B)$ may contain roots that are not simple in $B$.

\subsubsection{Quantum doubles and reflection maps}\label{ag:reflections}
For an ordered simple system $B=(\alpha_i)$ set $p_i=p(\alpha_i)$ and $d_i=(\alpha_i,\alpha_i)/2$. At an even simple root, the parameter in \eqref{conv:generic-mixed} is $v_i=v^{d_i}$ (also when $d_i<0$). For $i\ne j$ the reflection integers of Section~\ref{conv:roots} are
\[
 m_{ij}=0\ \text{ if }(\alpha_i,\alpha_j)=0;\qquad
 m_{ij}=1\ \text{ if }d_i=0\ne(\alpha_i,\alpha_j);\qquad
 m_{ij}=-(\alpha_i,\alpha_j)/d_i\ \text{ otherwise}.
\]
We work with the quantum double $U(B)$ of Section~\ref{conv:doubles}, where $\chi(\alpha_i,\alpha_j)=(-1)^{p_ip_j}v^{(\alpha_i,\alpha_j)}$, $\kappa_i=\{d_i\}$ at an even root and $\kappa_i=\{1\}$ at an isotropic root. Since each reduced root system is finite and $\chi(\beta,\beta)\ne1$ for every reduced root (a nontrivial power of $v$ at even roots, $-1$ at isotropic roots), the generic PBW, reflection and word theorems of \cite{H,HY,HYDouble} apply.

Explicitly, abbreviate $\mathsf{T}_{i,B}\colon U(B)\to U(\mathbf{r}_iB)$ to $\mathsf{T}_i$, and mark generators of $U(\mathbf{r}_iB)$ with primes (so $K_i'=K_{-\alpha_i}$, while $\mathsf{T}_i(K_\mu)=K_\mu$ for every $\mu\in\Lambda$). On $E_i,F_i$, and on $E_j,F_j$ with $(\alpha_i,\alpha_j)\ne0$ when $p_i=0$,
\begin{align}
 \mathsf{T}_i(E_i)&=-F_i'K_i',&\mathsf{T}_i(F_i)&=-(-1)^{p_i}K_i'^{-1}E_i',\notag\\
 \mathsf{T}_i(E_j)&=\sum_{r+s=m_{ij}}(-1)^rq^{-r}E_i'{}^{(s)}E_j'E_i'{}^{(r)},&
 \mathsf{T}_i(F_j)&=\sum_{r+s=m_{ij}}(-1)^rq^rF_i'{}^{(r)}F_j'F_i'{}^{(s)}
                     &&(p_i=0),\label{ag:evenmap}
\end{align}
where $q=v_i=v^{d_i}$ and $E^{(n)}=E^n/[n]_q!$. For $j\ne i$ with $(\alpha_i,\alpha_j)=0$, $\mathsf{T}_i(E_j)=E_j'$ and $\mathsf{T}_i(F_j)=F_j'$. For $(\alpha_i,\alpha_j)\ne0$ and $p_i=1$: if $p_j=1$ and $a=(\alpha_i,\alpha_j)$, then
\begin{equation}\label{ag:oddoddmap}
 \mathsf{T}_i(E_j)=E_i'E_j'-v^{-a}E_j'E_i',\qquad
 \mathsf{T}_i(F_j)=F_j'F_i'-v^aF_i'F_j';
\end{equation}
if $p_j=0$, then $(\alpha_i,\alpha_j)=-d_j$ and
\begin{equation}\label{ag:oddevenmap}
 \mathsf{T}_i(E_j)=\frac{E_i'E_j'+v^{d_j}E_j'E_i'}{[d_j]_v},\qquad
 \mathsf{T}_i(F_j)=-\frac{F_j'F_i'+v^{-d_j}F_i'F_j'}{[d_j]_v},
\end{equation}
keeping the sign of $d_j$ in $[d_j]_v$. Under the bosonization of Section~\ref{conv:bosonization}, these are the generic reflection formulas of Section~\ref{conv:lusztig}. By Lemma~\ref{ag:diagonal}, two composites in a braid relation can differ by signs; this does not affect the PBW modules, and the signs are removed in Section~\ref{st:section} (Example~\ref{ag:signwitness}). Root vectors are defined by \eqref{conv:rootvectors} with the same index order in both halves.

\subsubsection{Rank-two subsystems: hypothesis (H1)}\label{ag:local}
Fix a parity lift $\pt$ and the prescribed divided powers \eqref{conv:prescribed}. Every rank-two subsystem that occurs is of one of the following types:
\begin{itemize}[leftmargin=2em,itemsep=2pt]
\item \emph{disconnected}: the transition is a supercommutation sign times a Laurent unit;
\item \emph{ordinary $A_2$ or $B_2$} (two even roots): Lusztig's transitions apply, a negative squared length replacing the parameter by its inverse;
\item \emph{$A(1,0)$ with one even and one isotropic simple root}: the scaling exponent $\rho$ is additive on the pair, and Lemma~\ref{local:even-isotropic} applies;
\item \emph{$A(1,0)$ with two isotropic simple roots}: by \eqref{local:isotropic-factors}, the prescribed divided powers are Laurent-unit multiples of those of Lemma~\ref{local:isotropic}.
\end{itemize}
By Table~\ref{core:rank-two-table} and Corollary~\ref{local:inverse-convention}, each rank-two interval satisfies condition (i) of Proposition~\ref{core:word}; Lemma~\ref{core:exchange-factors} transfers the transitions to the negative half. Condition (ii) holds by Lemma~\ref{ag:diagonal}. Hence (H1) holds.

\subsubsection{The seed: hypotheses (H2), (H3) and (H5)}\label{ag:seed}

\paragraph{Choice of the seed.}
The divided powers at a sum of two connected isotropic simple roots are not generated by the simple divided powers (Table~\ref{core:rank-two-table}), so we include these pairs among the Levi subsystems in $\mathscr J$. We choose the seed so that these pairs, together with the even simple roots, account for all simple roots of the even root system.

\begin{lemma}[The seed systems]\label{ag:seed-lemma}
For the ordered simple systems $B_s$ below, every root of $\Pi_{\bar0}(B_s)$ is either an even simple root of $B_s$ or the sum of two connected isotropic simple roots of $B_s$.
\begin{itemize}[leftmargin=2em,itemsep=2pt]
\item \emph{Type $\mathfrak{gl}(M|N)$}, $M\le N$: the coordinate order $(\delta_1,\varepsilon_1,\ldots,\delta_M,\varepsilon_M, \delta_{M+1},\ldots,\delta_N)$; the case $M>N$ is symmetric.
\item \emph{Types $C(n)$ and $D(m,n)$}: the unmatched coordinates first, followed by alternating coordinates ending with $(\delta_s,\varepsilon_r)$.
\item \emph{Type $F(4)$}: $B_s=(x,y,z,a)$ with
\[
 x=\tfrac12(\varepsilon_1-\varepsilon_2+\varepsilon_3-\delta),\quad
 y=\tfrac12(\varepsilon_1-\varepsilon_2-\varepsilon_3+\delta),\quad
 z=\tfrac12(-\varepsilon_1+\varepsilon_2+\varepsilon_3+\delta),\quad
 a=\varepsilon_2-\varepsilon_3.
\]
\end{itemize}
\end{lemma}
\begin{proof}
In type $A$, the simple roots of $\Phi^+_{\bar0}(B_s)$ are the differences of consecutive coordinates of the same type (in the chosen order); in types $C$ and $D$, one adjoins $2\delta_s$ and, when $r\ge2$, $\varepsilon_{r-1}+\varepsilon_r$. In the chosen orders, two consecutive coordinates of the same type are either adjacent or separated by exactly one coordinate of the other type; in the first case their difference is an even simple root, and in the second it is the sum of the two isotropic simple roots on either side of the separating coordinate. Similarly $2\delta_s=\alpha_{r+s-1}+\alpha_{r+s}$ is the sum of the isotropic roots $\delta_s-\varepsilon_r$ and $\delta_s+\varepsilon_r$, and $\varepsilon_{r-1}+\varepsilon_r=\alpha_{r+s-2}+\alpha_{r+s}$. In type $F(4)$, the roots $x,y,z$ are isotropic, $a$ is even, the pairings $(x,y)=2$, $(x,z)=1$, $(y,z)=-3$ are nonzero, and $\Pi_{\bar0}(B_s)=\{x+y,\ a,\ x+z,\ y+z\}$.
\end{proof}

\paragraph{Generation: hypothesis (H2).}
We apply Proposition~\ref{core:levi-generation} at $B_s$, with $\mathscr J$ consisting of all simple nodes and all pairs of connected isotropic simple nodes. For each $J\in\mathscr J$, the integral half $L_J^+$ is an algebra: for an even simple node it is spanned by the divided powers $e_i^{(n)}$, for an isotropic simple node it is the exterior algebra $\A\oplus\A e_i$, and for an isotropic pair it is the algebra of Lemma~\ref{local:isotropic}, generated by $e_i$, $e_j$, and the divided powers $p_{ij}^{(n)}=p_{ij}^n/[n]_{b_{ij}}!$ of $p_{ij}=(e_ie_j+b_{ij}^{-1}e_je_i)/(b_{ij}-b_{ij}^{-1})$ (with $b_{ij}=b(\alpha_i,\alpha_j)$, and analogously $n_{ij}=(f_if_j+b_{ij}^{-1}f_jf_i)/(b_{ij}-b_{ij}^{-1})$ on the negative half; see Lemma~\ref{local:isotropic-mixed}). It remains to find, for every other positive reduced root $\beta$, a generated root plane in which $\beta$ is not simple. In each case we write $\beta$ as a sum of two positive roots of smaller height lying in a generated plane.

\emph{Even roots.} Let $\beta\in\Phi^+_{\bar0}(B_s)$ be outside every Levi subsystem in $\mathscr J$. By Lemma~\ref{ag:seed-lemma}, $\beta$ is not in $\Pi_{\bar0}(B_s)$, so there is $\eta\in\Pi_{\bar0}(B_s)$ with $\langle\eta^\vee,\beta\rangle>0$, and then $\beta-\eta$ is a positive even root. The roots $\eta$ and $\beta-\eta$ lie in the same simple component of $\Phi_{\bar0}$, so by \eqref{ag:even-planes} the plane they span contains only even roots. It is therefore of type $A_2$ or $B_2$, which is generated, and $\beta=\eta+(\beta-\eta)$ is not simple in it.

\emph{Odd roots.} Every nonsimple positive odd root $\beta$ is the sum $\beta=a+x$ of a positive even root $a$ and a positive odd root $x$ whose plane is of type $A(1,0)$ with simple roots $a$ and $x$; this type is generated. In types $A$, $C$, $D$ such a decomposition is obtained by splitting at an intermediate coordinate: a difference $w_a-w_b$ ($a<b$) of coordinates of different types is $(w_a-w_c)+(w_c-w_b)$ for any $a<c<b$, one summand being even and the other odd; a sum of an $\varepsilon$- and a $\delta$-coordinate decomposes as
\[
 \varepsilon_i+\delta_j
   =(\varepsilon_i-\varepsilon_r)+(\varepsilon_r+\delta_j)
       \quad(i<r),\qquad
 \varepsilon_r+\delta_j
   =(\delta_j-\delta_s)+(\varepsilon_r+\delta_s)
       \quad(j<s),
\]
and $\varepsilon_r+\delta_s$ is simple. In each case the three roots involved are the positive roots of a $\mathfrak{gl}(2|1)$- or $\mathfrak{gl}(1|2)$-subsystem on three coordinates. In type $F(4)$, the positive odd roots are $x,y,z$ and the five roots below, written in the basis $(x,y,z,a)$ together with a decomposition into an even and an odd positive root; in each row the two summands and their sum are the positive roots of their plane, which is of type $A(1,0)$:
\[
\begin{array}{c|c}
 \text{root}&\text{summands}\\\hline
 (1,0,0,1)&x,\ a\\
 (1,1,1,0)&y,\ x+z\\
 (1,1,1,1)&x+y+z,\ a\\
 (2,0,1,1)&x+z,\ x+a\\
 (2,1,2,1)&x+z,\ x+y+z+a
\end{array}
\]
By Proposition~\ref{core:levi-generation}, $L^+_\A(B_s)$ is the $\A$-algebra generated by the $e_i$ (odd $i$), the $e_i^{(n)}$ (even $i$) and the $p_{ij}^{(n)}$ (connected isotropic pairs). Its braided coproduct is integral on these generators: the odd $e_i$ are primitive, the even divided powers have the usual Gaussian coproduct, and the $p_{ij}^{(n)}$ are given by \eqref{local:pairDelta}. This proves (H2).

\paragraph{Rank-one integrality: hypothesis (H5).}
\begin{lemma}[Divisibility]\label{ag:divisibility}
For every even root $\eta$, with $d_\eta=(\eta,\eta)/2$, we have $(\eta,X)\subseteq d_\eta\Z$.
\end{lemma}
\begin{proof}
The only cases with $|d_\eta|>1$ are $\eta=\pm2\delta_a$ in types $C$ and $D$ ($d_\eta=-2$), and in type $F(4)$ the roots $\pm\varepsilon_i\pm\varepsilon_j$ ($d_\eta=2$) and $\pm\delta$ ($d_\eta=-3$). In each case the divisibility holds on the coordinate generators of $X$ and on the half-integral odd roots of $F(4)$.
\end{proof}
At an even simple root $\alpha_i$, Lemma~\ref{ag:divisibility} gives $\operatorname{ev}_\mu(K_i)=v^{(\alpha_i,\mu)}\in v_i^\Z$, and $(v_i^2-1)/\kappa_i^{\rm int}=(v_i^2-1)/(v_i-v_i^{-1})=v_i\in\A$. There are no nonisotropic odd roots, so (H5) holds.

\paragraph{Mixed products: hypothesis (H3).}
We verify Proposition~\ref{dot:closure}(a) at $B_s$ for the generators of (H2) and their images under $\varpi_{\pt}$. At isotropic simple roots the mixed relations are $e_if_j+f_je_i=\delta_{ij}(K_i-K_i^{-1})$ with toral parameters $b_{ij}=v^{(\alpha_i,\alpha_j)}$, so Lemma~\ref{local:isotropic-mixed} (and $\varpi_{\pt}$ for the opposite order) covers all products involving the pair generators $p_{ij}^{(r)}$, $n_{kl}^{(s)}$ and the odd simple generators; the Cartan coefficients of $p_{ij}^{(r)}n_{ij}^{(s)}$ are those of \eqref{ag:rankone}, and all other coefficients are signed Laurent monomials. For even simple divided powers at the same index we use Lemma~\ref{local:rankone}; at distinct indices the simple mixed relations give supercommutation, and an even simple generator commutes with an opposite pair vector because its index differs from both odd indices. All Cartan coefficients that occur are Gaussian elements in a toral variable $K_\eta$ with $\eta$ an even root, of the form treated in Lemma~\ref{local:rankone}; by Lemma~\ref{ag:divisibility} they evaluate in $\A$ at every $\mu\in X$. Every correction term lowers both heights, so Proposition~\ref{dot:closure}(a) gives (H3).

\subsubsection{The integral forms}\label{ag:connectivity}

\begin{proposition}[Integral forms for $\mathfrak{gl}(M|N)$, $C(n)$, $D(m,n)$ and $F(4)$]\label{ag:integral-forms}
The hypotheses of the Construction Theorem~\ref{core:construction} hold for these families. Hence for every ordered simple system $B$, $\dot\Dc_\A(B)$ is a free modified $\A$-form with integral coproduct maps and antipodes, every reduced expression gives a PBW basis of each half, and the reflection isomorphisms $\mathsf{T}_{i,B}$ and their inverses identify the integral forms at adjacent simple systems.
\end{proposition}
\begin{proof}
Hypotheses (H1), (H2), (H3) and (H5) were verified above. For (H4), the even Weyl group is $\mathfrak S_M\times\mathfrak S_N$ in type $\mathfrak{gl}(M|N)$, $W(D_m)\times W(C_n)$ or $W(C_{n-1})$ in types $D(m,n)$ and $C(n)$, and $W(B_3)\times\{\pm1\}$ in type $F(4)$; in each case it acts by signed permutations of the orthogonal coordinates, preserving the bilinear form, the parity and $X$.
\end{proof}
\subsubsection{Special-linear and projective weights}\label{dot:type-a-section}
The same root calculations give the modified integral forms for $\mathfrak{sl}(M|N)$ and $\mathfrak{psl}(M|M)$; only the weight lattice changes. Write $P=\bigoplus_i\Z w_i$ with $(w_i,w_j)=s_i\delta_{ij}$, and set
\[
 Q=\Bigl\{\sum_i c_iw_i:\sum_i c_i=0\Bigr\},\qquad
 \gamma=\sum_i s_iw_i,
\]
so that $(Q,\gamma)=0$.

\begin{proposition}[Type $A$ weight data]\label{dot:type-a}
The halves $L^\pm_\A(B)$ of Proposition~\ref{ag:integral-forms} define modified integral forms for $\mathfrak{sl}(M|N)$ ($M\ne N$) on $X=P/\Z\gamma$, and for $\mathfrak{psl}(M|M)$ on $X=Q/\Z\gamma$. Their PBW bases use the same root monomials with the new weight idempotents, their coproduct maps are integral, and all reflection maps and their inverses preserve these forms.
\end{proposition}
\begin{proof}
Every Cartan coefficient in a root commutation formula is a rational function of the elements $K_\alpha$ ($\alpha\in Q$). Because $(\alpha,\gamma)=0$, its evaluation at $\mu+\gamma$ equals its evaluation at $\mu$, also after any shift by a root. Thus all scalar formulas in Proposition~\ref{ag:integral-forms} descend to $P/\Z\gamma$. If $M=N$, then $\gamma\in Q$, and we first restrict weights to $Q$ and then descend to $Q/\Z\gamma$. The coproduct maps descend because weight addition does, generic triangular PBW independence gives the bases, and the reflection maps fix root degrees and weight labels.
\end{proof}

We keep $Q$ as the root grading: distinct root degrees can map to the same projective weight.
\subsection{Type \texorpdfstring{$B(m,n)$}{B(m,n)}}\label{b:chapter}
We treat $B(m,n)=\mathfrak{osp}(2m+1|2n)$ ($m,n\ge0$, $m+n>0$), with $\A=\Z[v^{\pm1}]$ and $\F=\Q(v)$. Three features distinguish type $B$ from the families above.
\begin{itemize}[leftmargin=2em,itemsep=2pt]
\item When $n>0$ there are nonisotropic odd roots $\pm\delta_a$, whose even-index divided powers account for the even roots $\pm2\delta_a$.
\item Two new rank-two types occur: $B(1,1)$ (an isotropic root next to a short root, handled in Appendix~\ref{local:section}) and $B(0,2)$ (two nonisotropic roots, one of them odd, handled in Section~\ref{b:B02} using the PBW theorem of Clark--Hill--Wang).
\item For $B(0,2)$ we do not have closed mixed commutation formulas in the full quantum supergroup, so (H3) is proved by commuting each Levi subalgebra past the negative half by means of the longest reflection of that Levi subsystem (Lemma~\ref{b:levi-closure}).
\end{itemize}
For explicit calculations we use coordinate presentations, in which simple systems are encoded by sign sequences and the reflection maps are written directly in the rescaled generators (Section~\ref{b:maps}).
\subsubsection{The algebra and its divided powers}\label{b:normalization}
Let $N=m+n>0$. Choose signs and an ordering for the coordinates $\varepsilon_1,\ldots,\varepsilon_m$ and $\delta_1,\ldots,\delta_n$, and denote the resulting list by $w_1,\ldots,w_N$. They are mutually orthogonal with $(w_i,w_i)=2s_i$, where $s_i=1$ on $\varepsilon$-coordinates and $s_i=-1$ on $\delta$-coordinates. The simple roots are $\alpha_i=w_i-w_{i+1}$ for $1\le i<N$ and $\alpha_N=w_N$. Writing $B_{ij}=(\alpha_i,\alpha_j)$ and $p_i=p(\alpha_i)$, the symmetric Gram matrix and parities are
\begin{equation}\label{b:gram}
 B_{ii}=2(s_i+s_{i+1}),\quad B_{NN}=2s_N,\quad
 B_{i,i+1}=-2s_{i+1},\qquad
 p_i=\mathbf1_{s_i\ne s_{i+1}},\quad p_N=\mathbf1_{s_N=-1},
\end{equation}
where $B_{ii},p_i$ apply to $i<N$ and all remaining off-diagonal entries vanish. Put $\chi_{ij}=(-1)^{p_ip_j}v^{B_{ij}}$. The sequence $s=(s_1,\ldots,s_N)$ records the parity type of each coordinate $w_i$; we denote by $U(s)$ the quantum double of Section~\ref{conv:doubles} for this root datum.

For the calculations in this subsection we fix the coordinate parity lift $\pt(\varepsilon_i)=0$, $\pt(\delta_a)=-1$ and work with the rescaled simple generators $e_i=\{1\}^{\rho(\alpha_i)}E_i$, $f_i=\{1\}^{\rho(-\alpha_i)}F_i$ of Section~\ref{conv:scaling} (other parity lifts are covered by Lemma~\ref{conv:lift-change}). The mixed relations \eqref{conv:uniform-mixed} become
\begin{equation}\label{b:native}
 [e_i,f_j]=\delta_{ij}\frac{K_i-K_i^{-1}}{\kappa_i^{\rm int}},\qquad
 \kappa_i^{\rm int}=\begin{cases}
 1&i<N,\ p_i=1,\\
 s_i\{2\}&i<N,\ p_i=0,\\
 \{1\}&i=N,\ s_N=1,\\
 [2]&i=N,\ s_N=-1.
 \end{cases}
\end{equation}
The coproduct and antipode are
\[
 \Delta e_i=e_i\otimes1+K_i\otimes e_i,\qquad
 \Delta f_i=f_i\otimes K_i^{-1}+1\otimes f_i,\qquad
 S(e_i)=-K_i^{-1}e_i,\quad S(f_i)=-f_iK_i.
\]
We write $\underline\Delta_+,\underline\Delta_-$ for the braided coproducts of Section~\ref{conv:doubles}.

For root-vector calculations we use the quantum shuffle algebra of Section~\ref{conv:doubles}. With the empty word as unit, its product is given recursively by
\begin{equation}\label{b:shuffle}
 (iu)\star(jw)=i\bigl(u\star(jw)\bigr)
       +\chi(|iu|,\alpha_j)\,j\bigl((iu)\star w\bigr),
\end{equation}
where $u,w$ are words, $i,j$ are simple-root indices, and $|u|$ denotes root degree. Because the Nichols ideal is homogeneous, the rescaled generators $e_i$ may be sent to the one-letter words $i$.

The positive reduced roots are $w_i$ ($1\le i\le N$) and $w_i\pm w_j$ ($1\le i<j\le N$). For an integral root vector $X$, we write $X^{(r)}=X^r/[r]_{v^2}!$ at a long even root and $X^{(r)}=X^r/[r]_v!$ at a short even root. At a nonisotropic odd root we set
\begin{equation}\label{b:oddpacket}
 X^{[r]}=\frac{X^r}{[r]^-_{v^{-1}}!},\qquad
 [r]^-_{v^{-1}}=\frac{(-v^{-1})^r-v^r}{-v^{-1}-v}.
\end{equation}
At an isotropic odd root only the exponents $0,1$ occur; there is no separate factor for $2\delta$, which is represented by the even-index divided powers at $\delta$.

To compute negative root vectors and reflection images, we use the semilinear anti-automorphism $\omega$ of the underlying ordinary algebra of $U(s)$ defined by
\begin{equation}\label{b:omega}
 \omega(v)=v^{-1},\quad\omega(e_i)=f_i,\quad
 \omega(f_i)=(-1)^{p_i}e_i,\quad\omega(K_i)=K_i^{-1},
 \qquad\omega(ab)=\omega(b)\omega(a).
\end{equation}
For the ordinary flip $\tau(a\otimes b)=b\otimes a$, the simple coproducts and the Koszul sign rule give $\Delta\omega=\tau(\omega\otimes\omega)\Delta$. For $Y=\omega(X)$ we use the same factorial as for $X$, so that
\begin{equation}\label{b:omega-divided}
 Y^{[r]}=(-1)^{\binom r2}\omega(X^{[r]})
\end{equation}
at a nonisotropic odd root, and $Y^{(r)}=\omega(X^{(r)})$ at an even root.

The toral and weight lattices are $\Lambda=X=Q$. Writing $\operatorname{ev}_\mu(K_i)=v^{2z_i}$ in simple-root coordinates, the tuple $z=(z_i)$ ranges over $\Z^N$ (the coordinate matrix is unimodular), and root shifts change $z$ by integer vectors.

\subsubsection{Reflection isomorphisms in coordinates}\label{b:maps}
We now specify the inverse reflection isomorphisms directly in the rescaled generators $e_i,f_i$. These maps preserve fixed root labels when source and target are viewed inside $Q$. When coordinate presentations are identified by their indices, we use in each coordinate lattice the coordinate lift $\pt(w_i)=0$ for $s_i=1$ and $\pt(w_i)=-1$ for $s_i=-1$; the formulas below incorporate this change of lift.

Write $\widehat{\mathsf{T}}_{i,s}^{-1}\colon U(\mathbf{r}_is)\to U(s)$ for the inverse reflection isomorphism in coordinates (the hat distinguishes it from the map $\mathsf{T}_{i,B}^{-1}$ of Section~\ref{conv:lusztig}, to which it is compared in Lemma~\ref{b:generic-comparison}), marking source generators with primes. Define
\[
 \widehat{\mathsf{T}}_{i,s}^{-1}(e'_i)=f_iK_i^{-1},\quad
 \widehat{\mathsf{T}}_{i,s}^{-1}(f'_i)=(-1)^{p_i}K_ie_i,\quad
 \widehat{\mathsf{T}}_{i,s}^{-1}(K'_j)=K_jK_i^{-c_{ij}},
\]
where $c_{ii}=2$, all adjacent off-diagonal entries are $-1$ except $c_{N,N-1}=-2$ when $N>1$, and all other entries are $0$ (for $N=1$ the matrix is $(2)$). For $i<N$, reflection exchanges $s_i$ and $s_{i+1}$; the terminal reflection $i=N$ preserves the sequence $s$. On the remaining positive generators we set
\begin{equation}\label{b:rootmaps}
 \widehat{\mathsf{T}}_{i,s}^{-1}(e'_j)=\begin{cases}
 e_j&|i-j|>1,\\
 \lambda_{ij}[e_j,e_i]_{\chi_{ji}}&|i-j|=1,\ i<N,\\
 \lambda_{Nj}[[e_j,e_N]_{\chi_{jN}},e_N]_{\chi_{jN}\chi_{NN}}
                                      &i=N,\ j=N-1,
 \end{cases}
\end{equation}
with coefficients
\begin{equation}\label{b:rootmap-coefficients}
 \lambda_{ij}=\begin{cases}
 \{2\}^{-1}&p_i=p_j=1,\ j<N,\\
 \{1\}^{-1}&p_i=p_j=1,\ j=N,\\
 [2]^{-1}&p_i=1,\ p_j=0,\ j=N,\\
 1&\text{otherwise}
 \end{cases}\quad(i<N),
\end{equation}
and
\begin{equation}\label{b:terminal-coefficient}
 \lambda_{N,N-1}=\begin{cases}
 v^2/[2]&p_N=0,\\
 (-1)^{p_{N-1}+1}/(v^2\{1\})&p_N=1.
 \end{cases}
\end{equation}
For $j\ne i$ we set $\widehat{\mathsf{T}}_{i,s}^{-1}(f'_j)=\omega \widehat{\mathsf{T}}_{i,s}^{-1}(e'_j)$. These maps commute with the anti-automorphisms $\omega$ of \eqref{b:omega} on source and target.

\begin{lemma}[Comparison of reflection maps]\label{b:generic-comparison}
Fix the root labels and one parity lift on $Q$, and write $(\widehat{\mathsf{T}}_{i,s}^{-1})_{\rm fix}$ for the assignments above in the integral generators defined by this fixed lift on both presentations. For a target simple system $B$ with sequence $s$, let $\mathsf{T}_{i,B}^{-1}$ be the inverse reflection map of Section~\ref{conv:lusztig}. Then $(\widehat{\mathsf{T}}_{i,s}^{-1})_{\rm fix}=\mathsf{T}_{i,B}^{-1}\psi_{u^{s,i}}$ for a character $u^{s,i}\colon Q\to\A^\times$ whose values on the source simple roots are
\begin{equation}\label{b:comparison-character}
 u_j^{s,i}=u^{s,i}(\alpha'_j)=
 \begin{cases}
 -\chi_{ii}^{-1} & j=i,\\
 -s_{\max(i,j)} & i,j<N,\ |i-j|=1,\ p_i=p_j=1,\\
 v^2 & i=N,\ j=N-1,\ p_N=0,\\
 (-1)^{p_{N-1}+1}v^{-2} & i=N,\ j=N-1,\ p_N=1,\\
 1 & \text{otherwise},
 \end{cases}
\end{equation}
where signs and parities refer to the target. Consequently, the prescribed divided powers produced by these two fixed-lift maps in \eqref{conv:rootvectors} differ by Laurent units.
\end{lemma}
\begin{proof}
For a neighbour $j$ of $i$, let $m=m_{ij}=-c_{ij}$ be the reflection integer of Section~\ref{conv:roots} and put $\gamma=\alpha_j+m\alpha_i$. Passing from $e_k=\{1\}^{\rho(\alpha_k)}E_k$ to the generic generators multiplies $\lambda_{ij}$ in \eqref{b:rootmaps} by
\[
 \{1\}^{-\delta\rho},\qquad
 \delta\rho=\frac{p(\gamma)-mp_i-p_j}{2},
\]
since the additive parity lift cancels. By Lemma~\ref{core:inverse}, $\mathsf{T}_{i,B}^{-1}(E'_j)$ is the same iterated commutator with coefficient $r_{ij}$ from \eqref{conv:reflection-coefficients}, so $u_j^{s,i}=\lambda_{ij}\{1\}^{-\delta\rho}/r_{ij}$. For two interior isotropic neighbours, the numerator is $1/[2]$ and $r_{ij}=-s_{\max(i,j)}/[2]$; for $i=N>1$, $r_{N,N-1}$ equals $1/[2]$ if $p_N=0$ and $1$ if $p_N=1$. Comparing with \eqref{b:rootmap-coefficients}--\eqref{b:terminal-coefficient} gives \eqref{b:comparison-character} at every neighbour, while both maps fix all disconnected nodes.

For the negative generators, the ratio between the negative scaling factor and the image under $v\mapsto v^{-1}$ (denoted by a bar) of the positive one is
\[
 \frac{\{1\}^{\rho(-\eta)}}{\overline{\{1\}^{\rho(\eta)}}}
 =(-1)^{\rho(\eta)}\{1\}^{-\pt(\eta)}.
\]
Since $-\pt(\eta)$ is additive, its contribution matches on a source generator and on every monomial in its image. Reversal contributes $(-1)^{p_i\binom m2+p_ip_jm}$, and $\delta\rho+p_i\binom m2+p_ip_jm$ is even in every connected case here; hence the ratio on $F_j'$ is $(u_j^{s,i})^{-1}$. At the reflecting root $j=i$, the two ratios are $-\chi_{ii}^{-1}$ and $-\chi_{ii}$. This establishes the comparison on all generators and on the torus, and successive application gives the root-vector statement since the factorial at each root is unchanged.
\end{proof}

In coordinate presentations, let $\mathbf{R}\colon Q_a\to Q_s$ be the coordinate lattice map of a composite reflection, with coordinate lifts $\pt_a,\pt_s$. The induced change of generic generators is the degree character
\begin{equation}\label{b:new-map}
 c_{\mathbf{R}}(\eta)=\{1\}^{(\pt_s(\eta)-\pt_a(\mathbf{R}^{-1}\eta))/2},
\end{equation}
whose exponent is additive and integral. For a single reflection, put $a=\mathbf{r}_is$ and let $\mathbf{R}_i\colon Q_a\to Q_s$ be its coordinate lattice map. Applying Lemma~\ref{conv:lift-change} (identifying the source forms for $\pt_a$ and $\pt_s\circ \mathbf{R}_i$) before Lemma~\ref{b:generic-comparison} gives
\begin{equation}\label{b:coordinate-comparison}
 \widehat{\mathsf{T}}_{i,s}^{-1}=\psi_{c_{\mathbf{R}_i}}\mathsf{T}_{i,B}^{-1}\psi_{u^{s,i}}.
\end{equation}
For a composite, the parity-lift corrections combine to $c_{\mathbf{R}}$; they are trivial when a single fixed lift is kept on $Q$. Note that $c_{\mathbf{R}}$ need not take values in $\A^\times$---for instance, at the terminal odd reflection it takes the value $\{1\}^{-1}$ on the last coordinate---since it identifies the integral forms for two different parity lifts as in Lemma~\ref{conv:lift-change}, whereas the fixed-lift character $u^{s,i}$ in \eqref{b:coordinate-comparison} always takes values in $\A^\times$.

For a reduced expression $\mathbf{i}=(i_1,\ldots,i_{N^2})$ of the longest morphism, we form positive root vectors by \eqref{conv:rootvectors} starting from the rescaled simple generators, take their divided powers as in Section~\ref{b:normalization}, and obtain the negative root vectors via $\omega$ in the same index order; Lemmas~\ref{b:generic-comparison} and~\ref{core:exchange-factors} show that their divided powers agree with the $\varpi_{\pt}$-images of the positive divided powers up to Laurent units.

\subsubsection{Rank-two integral forms: \texorpdfstring{$B(1,1)$}{B(1,1)}}\label{b:B11}
Lemmas~\ref{local:short} and~\ref{local:short-mixed} apply directly to the rescaled simple generators $e_1,e_2,f_1,f_2$ and toral elements $K_1=K_{\alpha_1}$, $K_2=K_{\alpha_2}$ of $B(1,1)$. The two parities $p_2=p(\alpha_2)\in\{0,1\}$ give the two representative simple systems. Recall from Lemma~\ref{local:short} that $\eta_2=(-1)^{p_2}$, $q=v^{\eta_2}$, $z=\eta_2 q^2$, and $a=f_{\alpha_2}(2)=q^{-1}(1+z)$. Under the anti-automorphism $\omega$ of \eqref{b:omega},
\[
 \omega e_1=f_1,\qquad \omega U=\eta_2 V,\qquad
 \omega W=\eta_2 Z,\qquad \omega e_2=f_2.
\]

To verify triangular closure on $X=Q$, note that the rank-one parameters for $K_2$ and $K_U=K_1K_2$ are $q$ and $q^{-1}$, respectively, while both toral variables evaluate in $v^{2\Z}$ and $q=v^{\pm1}$. Their values are therefore even powers of the corresponding parameter, as required by Lemma~\ref{local:rankone}, so all rank-one coefficients are integral; all other coefficients in Lemma~\ref{local:short-mixed} lie in $\A[K_1^{\pm1},K_2^{\pm1}]$. Together with the braided coproducts of Lemma~\ref{local:short}, Proposition~\ref{dot:closure} yields the modified integral form at both simple systems.

\paragraph{Explicit reflection maps on $B(1,1)$.}
Let $s$ denote the system with parity $p_2$, so $\mathbf{r}_1s$ has parity $1-p_2$, and let $\check U,\check W$ be the alternative positive root vectors of Lemma~\ref{local:short}. The isotropic reflection $\widehat{\mathsf{T}}_{1,s}^{-1}$ (from $1-p_2$ to $p_2$) acts by
\[
 e_1'\mapsto f_1K_1^{-1},\quad e_2'\mapsto\check U,
 \quad U'\mapsto e_2,\quad W'\mapsto\check W,
 \quad(K_1',K_2')\mapsto(K_1^{-1},K_1K_2),
\]
with inverse $e_1\mapsto-K_1'f_1'$, $e_2\mapsto U'$. The terminal reflection $\widehat{\mathsf{T}}_{2,s}^{-1}$ (which preserves $p_2$) acts by
\[
 e_2'\mapsto f_2K_2^{-1},\quad e_1'\mapsto q^2W,
 \quad\check U'\mapsto-\eta_2 U,
 \quad\check W'\mapsto q^{-2}e_1,
 \quad(K_1',K_2')\mapsto(K_1K_2^2,K_2^{-1}),
\]
with inverse $e_2\mapsto\eta_2 K_2'f_2'$, $e_1\mapsto q^2\check W'$; here $q^2=a\lambda_{2,1}$ by \eqref{b:terminal-coefficient} (where $a=f_{\alpha_2}(2)$). Negative images are obtained by $\omega$. Composing each map with its stated inverse fixes the simple generators, verifying the inverses. Every prescribed divided power maps to one of the displayed root divided powers up to a toral monomial and a unit in $\A^\times$; since $\check W$ and all divided powers of $\check U$ belong to the positive integral form by Lemma~\ref{local:short}, both reflection maps and their inverses are integral.

\subsubsection{Rank-two integral forms: \texorpdfstring{$B(0,2)$}{B(0,2)}}\label{b:B02}
Take $(\alpha,\beta)=(\delta_1-\delta_2,\delta_2)$, so $s=(-,-)$. Write $a=e_1$, $t=e_2$, $f=f_1$, $u=f_2$, $K=K_\alpha$, $L=K_\beta$, and set
\[
 b=ta-v^2at,\qquad c=(bt+tb)/\{1\},\qquad
 b^-=\omega b,\quad c^-=\omega c.
\]
The Gram matrix is $\left(\begin{smallmatrix}-4&2\\2&-2\end{smallmatrix}\right)$.
The simple mixed relations are
\[
 [a,f]=(K^{-1}-K)/\{2\},\qquad
 tu+ut=(L-L^{-1})/[2],\qquad [a,u]=[t,f]=0,
\]
and the positive Serre relations are
\begin{align*}
 a^2t-(v^2+v^{-2})ata+ta^2&=0,\\
 t^3a+at^3-(v^2-1+v^{-2})(t^2at+tat^2)&=0.
\end{align*}
We show that the monomials $a^{(i)}b^{[j]}c^{(k)}t^{[l]}$ ($i,j,k,l\ge0$) form an $\A$-basis of the positive integral form and are generated by the divided powers of $a$ and $t$.

\paragraph{Comparison with Clark--Hill--Wang and triangular closure.}
We match with the PBW root vectors $E_w$ of Clark--Hill--Wang \cite{CHW} indexed by Lyndon words $w$. Their Gram matrix is the negative of ours; setting their parameter $q=v$, reversing the letters of each word turns their shuffle recursion \cite[(3.3)]{CHW} into \eqref{b:shuffle} with the two factors in the same order. Sending $1,2$ to $a,t$, \eqref{b:shuffle} gives shuffle images $-v^2\{2\}(21)$ for $b$ and $-v^2\{2\}^2(221)/\{1\}$ for $c$. Since $[2]^-_v=-\{1\}$, comparison with \cite[Corollary~6.7]{CHW} gives
\begin{equation}\label{b:CHWdictionary}
 (E_1,E_{12},E_{122},E_2)\longmapsto(a,b,-c,t).
\end{equation}
The even factorials agree and $[r]^-_{v^{-1}}!=(-1)^{\binom r2}[r]^-_v!$, so the ordered PBW monomial of \cite[(5.2)]{CHW} with exponents $(i,j,k,l)$ maps to $(-1)^{\binom j2+k+\binom l2}a^{(i)}b^{[j]}c^{(k)}t^{[l]}$. By \cite[Propositions~7.1 and~7.4]{CHW}, these monomials form an $\A$-basis and satisfy
\begin{equation}\label{b:oddgeneration}
 \Span_\A\{a^{(i)}b^{[j]}c^{(k)}t^{[l]}:i,j,k,l\ge0\}
 =\A\langle a^{(i)},t^{[j]}:i,j\ge0\rangle.
\end{equation}

Gaussian expansion shows that $\underline\Delta_+$ is integral on $a^{(r)},t^{[r]}$, hence on their $\A$-algebra \eqref{b:oddgeneration}, and Lemma~\ref{uniform:antipode} gives the positive braided Hopf form. For the negative half, the half-exchanging automorphism $\varpi_{\pt}$ of \eqref{conv:exchange} satisfies
\[
 \varpi_{\pt}(b)=-v^2b^-,\qquad
 \varpi_{\pt}(c)=v^2c^-,
\]
so the negative PBW products use the same root order and factorials. Let $\anti$ be the ordinary algebra anti-automorphism of the positive half fixing $a,t,v$; it preserves \eqref{b:oddgeneration} because it fixes its generators. Applying $\anti$ to $b,c$ yields
\begin{equation}\label{b:B02opposite}
 \anti b=(1-v^4)at-v^2b,\qquad
 \anti c=-v^2\bigl(c+[2]bt+(v^2+1)[2]at^2\bigr).
\end{equation}
Since $\anti^2=1$, the ordered divided-power monomials in $(t,\anti c,\anti b,a)$ likewise form an $\A$-basis of the positive integral form.

For mixed multiplication, positive and negative simple divided powers at distinct nodes commute, while at the same node we apply Lemma~\ref{local:rankone} with $(\eta,q,d)=(1,v^{-2},-\{2\})$ and $(-1,v^{-1},[2])$. The integrality quotients are
\[
 \frac{v^{-4}-1}{-\{2\}}=v^{-2},\qquad
 \frac{-v^{-2}-1}{[2]}=-v^{-1},
\]
and the toral variables evaluate at the required powers at every weight in $X$. By Proposition~\ref{dot:closure}, this gives the modified integral form of $B(0,2)$ with integral coproduct maps and antipodes.

\paragraph{Reflection maps and PBW identification.}
Specialized to $B(0,2)$, the reflection isomorphisms of Section~\ref{b:maps} (identifying reflected presentations by their indices) are
\begin{equation}\label{b:B02maps}
\begin{array}{c|cccc}
 &a&t&K&L\\\hline
 \widehat{\mathsf{T}}_a&fK^{-1}&b&K^{-1}&KL\\
 \widehat{\mathsf{T}}_t&c+[2]bt+(v^2+1)[2]at^2&uL^{-1}&KL^2&L^{-1},
\end{array}
\end{equation}
with negative images given by $\omega$; in particular, $\widehat{\mathsf{T}}_t(a)=-v^{-2}\anti c$. Extending $\anti$ by $f\mapsto f$, $u\mapsto-u$, and toral inversion, direct check on simple generators gives
\[
 \widehat{\mathsf{T}}_t\anti \widehat{\mathsf{T}}_t\anti=\anti \widehat{\mathsf{T}}_t\anti \widehat{\mathsf{T}}_t=1,\qquad
 \widehat{\mathsf{T}}_a\anti \widehat{\mathsf{T}}_a\anti=\anti \widehat{\mathsf{T}}_a\anti \widehat{\mathsf{T}}_a=\psi_g,
 \qquad g(\alpha)=1,\quad g(\beta)=-v^4.
\]
Applying \eqref{b:B02maps} and the simple commutation relations to the recursion \eqref{conv:rootvectors} produces the Lusztig root vectors:
\begin{equation}\label{b:B02pbw}
\begin{array}{c|cccc}
 \text{reduced expression}&\multicolumn{4}{c}{\text{ordered root vectors}}\\\hline
 1212&a&b&v^2c&-v^4t\\
 2121&t&-v^{-2}\anti c&\anti b&-v^4a.
\end{array}
\end{equation}
To verify \eqref{b:B02pbw}, set $V=v^2$, $\tilde f=fK^{-1}$, and $D(L)=(L-L^{-1})/[2]$. From $[f,b]=-VtK$ we get $\tilde fb=Vb\tilde f-V^2t$, so $\widehat{\mathsf{T}}_a(\anti b)=\tilde fb-Vb\tilde f=-V^2t$. Writing $\anti c=(at^2+(1-V)tat-Vt^2a)/\{1\}$ gives
\[
 \widehat{\mathsf{T}}_a(\anti c)=\frac{\tilde fb^2+(1-V)b\tilde fb-Vb^2\tilde f}{\{1\}}=-V^2c.
\]
Using $ut+tu=D(L)$ and $ua=au$, we compute
\[
 [u,\anti c]=\frac{at\bigl(D(V^{-1}L)-VD(L)\bigr)
                +ta\bigl(VD(VL)-D(L)\bigr)}{\{1\}}
          =-\anti(b)L,
\]
whence $\widehat{\mathsf{T}}_t(b)=V[u,\widehat{\mathsf{T}}_t(a)]L^{-1}=\anti b$, and $\widehat{\mathsf{T}}_t\anti \widehat{\mathsf{T}}_t\anti=1$ gives $\widehat{\mathsf{T}}_t(c)=-Va$. Combining with $\widehat{\mathsf{T}}_a(t)=b$ and $\widehat{\mathsf{T}}_t(a)=-V^{-1}\anti c$ yields the remaining entries:
\[
 \widehat{\mathsf{T}}_a\widehat{\mathsf{T}}_t(a)=Vc,\qquad \widehat{\mathsf{T}}_a\widehat{\mathsf{T}}_t\widehat{\mathsf{T}}_a(t)=-V^2t,\qquad
 \widehat{\mathsf{T}}_t\widehat{\mathsf{T}}_a(t)=\anti b,\qquad \widehat{\mathsf{T}}_t\widehat{\mathsf{T}}_a\widehat{\mathsf{T}}_t(a)=-V^2a.
\]
Since all comparison factors are Laurent units, Lemma~\ref{b:generic-comparison} shows that both prescribed positive PBW modules coincide with the integral form \eqref{b:oddgeneration}, and Lemma~\ref{core:exchange-factors} gives the same for the negative PBW modules in the same root order. Because the images of simple divided powers under $\widehat{\mathsf{T}}_a,\widehat{\mathsf{T}}_t$ lie in the integral form (including the toral factors at the reflecting root), the $\anti$-identities above show that both reflection maps and their inverses preserve the integral form.

\subsubsection{The remaining rank-two subsystems: hypothesis (H1)}\label{b:endpoint}
Together with $B(1,1)$ and $B(0,2)$, the cases below exhaust the rank-two subsystems of $B(m,n)$. We deduce (H1), and record two facts used in Section~\ref{b:seed}: the full modified algebra for two isotropic simple roots (which occurs as a Levi subsystem) and the images of the reflecting-root divided powers.

\paragraph{Remaining rank-two changes of basis.}
\begin{itemize}[leftmargin=2em,itemsep=2pt]
\item \emph{An even root and an isotropic odd root:} let $a$ be even and $x$ isotropic odd, and set $y=xa-q^{-1}ax$ and $z=ax-q^{-1}xa$ with $q=v^{\pm2}$. Lemma~\ref{local:even-isotropic} applies with parameter $q^{-1}$ and composite vectors $-qy,-qz$; parameter inversion leaves the factorials unchanged and multiplies the composite vectors by units, yielding the integral transition.
\item \emph{Two connected isotropic simple roots:} with $q=v^{\pm2}$, our composite vectors
\[
 P=(yx+qxy)/\{2\},\qquad
 P'=qP+\frac{1-q^2}{\{2\}}xy
\]
are the vectors $P,P'$ of Lemma~\ref{local:isotropic} multiplied by $q(q-q^{-1})/\{2\}$ (which equals $q$ for $q=v^2$ and $-q$ for $q=v^{-2}$). Thus Lemma~\ref{local:isotropic} gives algebra closure, integral coproducts, and the basis transition for every exponent.
\item \emph{Ordinary $A_2$ (interior) and $B_2$ (terminal):} Lusztig's finite-type PBW and braid theorems apply over $\A$ with parameter $v^{\pm1}$ or $v^{\pm2}$ \cite[Theorem~39.4.3, \S41.1.2, Propositions~41.1.4 and~41.1.7]{L}.
\item \emph{Disconnected nodes:} the divided powers supercommute and each reflection fixes the other node's generators, giving the transition for $ij\leftrightarrow ji$.
\end{itemize}
By Lemmas~\ref{ag:diagonal} and~\ref{b:generic-comparison} and Proposition~\ref{core:word}, the two PBW modules at each ordered simple system $s$ are therefore independent of the reduced expression; we denote them by $L^+_\A(s)$ and $L^-_\A(s)$. This proves (H1).

\paragraph{Modified integral form for two isotropic simple roots.}
The Levi factors used in Section~\ref{b:seed} also include the full $A_2$ algebra with two isotropic simple roots. Put $q=v^{-2}$, $f=\omega x$, $g=\omega y$, $P=(yx+qxy)/\{2\}$, and $N=\omega P$. In Lemmas~\ref{local:isotropic} and~\ref{local:isotropic-mixed} with $(e_i,e_j,f_i,f_j)=(x,y,f,g)$, we have $P=-qp$ and $N=n$, so the divided-power lattices coincide (since $[r]_q!=[r]_{q^{-1}}!$ and $(-q)^r\in\A^\times$). These lemmas supply all mixed products involving an odd generator and the Borel coproducts. For $P,N$, we apply Lemma~\ref{local:rankone} with $(\eta,q,d)=(1,v^{-2},-\{2\})$ and toral variable $K_1K_2$, which evaluates in $q^\Z$ at every weight $\mu\in X$. Proposition~\ref{dot:closure} then gives the modified integral form (and parameter inversion gives the $q=v^2$ convention). Passing to the other simple systems via Proposition~\ref{ag:endpoint} with \eqref{core:reflection-words} (using that the opposition permutation of $A_2$ swaps the two nodes) and \eqref{b:allactive} below yields all rank-two reflection maps and their integral inverses.

\paragraph{Reflecting-root divided powers.}
At any reflecting root, once a form is an algebra, it is generated by the weight idempotents, the complementary PBW factors, and the divided powers at that root. Marking source generators with primes (as in Section~\ref{b:maps}) and recalling the prescribed factorial $f_{\alpha_i}(r)$ of \eqref{conv:prescribed},
\begin{equation}\label{b:allactive}
 \begin{aligned}
 \widehat{\mathsf{T}}_{i,s}^{-1}\bigl(e_i'^r/f_{\alpha_i}(r)\bigr)&=v^{B_{ii}r(r-1)/2}
                         \bigl(f_i^r/f_{\alpha_i}(r)\bigr)K_i^{-r},\\
 \widehat{\mathsf{T}}_{i,s}^{-1}\bigl(f_i'^r/f_{\alpha_i}(r)\bigr)&=(-1)^{rp_i}v^{-B_{ii}r(r-1)/2}
                         K_i^r\bigl(e_i^r/f_{\alpha_i}(r)\bigr).
 \end{aligned}
\end{equation}
The coefficients are units. In rank one, Lemma~\ref{local:rankone} gives mixed multiplication and the Gaussian formula gives the coproduct.

\subsubsection{The seed and the integral forms in arbitrary rank}\label{b:seed}
We take as seed the \emph{alternating} system given by the ordered coordinate list (omitting empty subsequences)
\begin{equation}\label{b:alternating}
 \begin{cases}
 \varepsilon_1,\ldots,\varepsilon_{m-n},
  (\varepsilon_{m-n+1},\delta_1),\ldots,(\varepsilon_m,\delta_n),&m\ge n,\\
 \delta_1,\ldots,\delta_{n-m},
  (\varepsilon_1,\delta_{n-m+1}),\ldots,(\varepsilon_m,\delta_n),&n>m.
 \end{cases}
\end{equation}
As in Lemma~\ref{ag:seed-lemma}, two consecutive coordinates of the same type in this list are either adjacent or separated by one coordinate of the other type, so their difference is an even simple root or the sum of two connected isotropic simple roots.

\paragraph{Generation: hypothesis (H2).}
Let $\mathscr J$ consist of the following subsets of simple nodes of the seed:
\begin{enumerate}[label=\textup{(\alph*)},leftmargin=2.2em,itemsep=2pt]
\item each even simple node;
\item each pair $\{i,i+1\}$ with $i+1<N$ and $p_i=p_{i+1}=1$, which spans an isotropic $A(1,0)$ subsystem;
\item the terminal subset
\[
 \begin{array}{c|l}
 \text{parameters}&\text{terminal Levi subset}\\\hline
 m>0,\ n>0&B(1,1)\text{ on the last two nodes}\\
 m=0,\ n\ge2&B(0,2)\text{ on the last two nodes}\\
 m=0,\ n=1&\text{one nonisotropic odd node}\\
 n=0&\text{none.}
 \end{array}
\]
\end{enumerate}
The terminal $B(1,1)$ is genuinely needed when $m,n>0$: in degree $\varepsilon_m$, products of simple divided powers span only $\A e_1e_2\oplus\{1\}\A U$ by \eqref{local:short-rules} (notation of Section~\ref{b:B11}), so the root vector $U$ must be supplied by the Levi subsystem.

For $J\in\mathscr J$, the restricted Nichols pairing embeds the corresponding Levi quantum algebra in $U(s)$; let $L^\pm_J$ be its prescribed integral halves. By Sections~\ref{b:B11}, \ref{b:B02} and~\ref{b:endpoint}, each $L^\pm_J$ is an $\A$-algebra with integral braided coproduct, and each modified Levi algebra $\bigoplus_\mu L^-_J1_\mu L^+_J$ is closed under multiplication. Its bijective integral antipode reverses products and sends $\mu\mapsto-\mu$, so the Levi algebras also have the opposite triangular order (positive--Cartan--negative) integrally.

Every positive reduced root that is not a root of a Levi subsystem in $\mathscr J$ lies in one of the following generated root planes, in which it is not simple; the two roots listed are the simple roots of the plane.
\begin{itemize}[leftmargin=2em,itemsep=2pt]
\item Differences $u_i-u_j$ of non-consecutive coordinates of the same type: $(u_i-u_{i+1},u_{i+1}-u_j)$, of type $A_2$.
\item $\varepsilon_i$ and $\varepsilon_i+\varepsilon_j$: $(\varepsilon_i-\varepsilon_{i+1},\varepsilon_{i+1})$ and $(\varepsilon_i-\varepsilon_j,\varepsilon_j)$, of type $B_2$.
\item $\delta_i$ and $\delta_i+\delta_{i+1}$ ($i<n$): $(\delta_i-\delta_{i+1},\delta_{i+1})$, of type $B(0,2)$; by \eqref{b:oddgeneration}, all divided powers at $\delta_i$ and at $\delta_i+\delta_{i+1}$ are generated.
\item $\delta_i+\delta_j$ ($i+1<j$): $(\delta_i-\delta_{i+1}, \delta_{i+1}+\delta_j)$, of type $A_2$.
\item Differences of an $\varepsilon$- and a $\delta$-coordinate that are not simple: split at an intermediate coordinate into a positive even root and a positive isotropic root, as in Section~\ref{ag:seed}; the plane is of type $A(1,0)$ with one even and one isotropic simple root.
\item Sums of an $\varepsilon$- and a $\delta$-coordinate not covered by the terminal Levi subsystem:
\[
 \varepsilon_i+\delta_a=
 \begin{cases}
 (\varepsilon_i-\varepsilon_{i+1})+(\varepsilon_{i+1}+\delta_a),&i<m,\\
 (\delta_a-\delta_{a+1})+(\varepsilon_m+\delta_{a+1}),&i=m,\ a<n,
 \end{cases}
\]
again in a plane of type $A(1,0)$ with one even and one isotropic simple root.
\end{itemize}
Here the reflection maps used to transport rank-two identities are the coordinate maps $\widehat{\mathsf{T}}_{i,s}^{-1}$ of \eqref{b:rootmaps}, which give the prescribed divided powers up to Laurent units by Lemma~\ref{b:generic-comparison}. Proposition~\ref{core:levi-generation} therefore gives
\[
 L^+_\A(s)=\A\Bigl\langle\bigcup_{J\in\mathscr J}L^+_J\Bigr\rangle,
\]
and $\underline\Delta_+$ is integral on these generators, which proves (H2). By Lemmas~\ref{core:exchange-factors} and~\ref{b:generic-comparison}, $\varpi_{\pt}$ carries this to $L^-_\A(s)$ in the same root order.

\paragraph{Mixed products: hypothesis (H3).}
For the $B(0,2)$ Levi subsystem we know the triangular closure of the Levi algebra itself (Section~\ref{b:B02}), but not closed formulas for commuting its nonsimple root vectors past arbitrary negative root vectors. We avoid such formulas by moving each positive Levi half to the negative side with the longest reflection of that Levi subsystem.

\begin{lemma}[Triangular closure via Levi reflections]\label{b:levi-closure}
Put $\dot H^-=\bigoplus_{\mu\in X}L^-_\A(s)1_\mu$ and $\dot H^\pm_J=\bigoplus_{\mu\in X}L^\pm_J1_\mu$ for $J\in\mathscr J$. Then $\dot H^+_J\dot H^-\subseteq\dot H^-\dot H^+_J$ for every $J\in\mathscr J$. Consequently, $\bigoplus_{\mu\in X}L^-_\A(s)1_\mu L^+_\A(s)$ is closed under multiplication.
\end{lemma}
\begin{proof}
Fix $J\in\mathscr J$, and let $\widehat{\mathsf{T}}_J$ be the longest reflection composite of the Levi subsystem of $J$, with lattice map $w_J$ (source and target are identified via the ordered coordinate list). It permutes integral weights and exchanges $L_J^+$ with $L_J^-$ up to Laurent toral factors.

Write $w_0=-\id$ for the longest type-$B_N$ morphism and $w^J=w_0w_J=w_Jw_0$, and let $D_J^-$ be the $\A$-span of the negative divided-power monomials for a reduced expression $\mathbf{d}$ of $w^J$. The two reduced factorizations $w_0=w^Jw_J=w_Jw^J$ give
\[
 L^-_\A(s)=D_J^-L_J^-=L_J^-\widehat{\mathsf{T}}_J(D_J^-).
\]
Indeed, in rank one and in a terminal $B$-type subsystem, $w^J$ fixes the final Levi labels and acts by a unit on each simple root vector, hence on each homogeneous component; for an isotropic $A(1,0)$ subsystem, $w^J$ swaps its two labels and Lemma~\ref{local:isotropic} identifies the two integral PBW spans. Choosing a reduced expression $\mathbf{j}$ for $w_J$, the PBW basis for $\mathbf{j}\mathbf{d}$ has initial block $L_J^-$ and complementary block $\widehat{\mathsf{T}}_J(D_J^-)$ (up to Laurent units by \eqref{conv:rootvectors}); since $L^-_\A(s)$ is an $\A$-algebra, Lemma~\ref{core:reorder} allows us to reverse the two blocks, giving $L^-_\A(s)=\widehat{\mathsf{T}}_J(D_J^-)L_J^-$.

Put $C_J^-=\widehat{\mathsf{T}}_J(D_J^-)$. The factorization just obtained gives $\dot H^-=C_J^-\dot H_J^-$. Applying $\widehat{\mathsf{T}}_J$ to $L^-_\A(s)=D_J^-L_J^-$, and using that $\widehat{\mathsf{T}}_J$ maps $L_J^-$ onto $L_J^+$ up to toral factors that evaluate to units on $X$, gives $\widehat{\mathsf{T}}_J(\dot H^-)=C_J^-\dot H_J^+$. Since $\widehat{\mathsf{T}}_J(\dot H^-)$ is an algebra (the image of an algebra) and contains both $\dot H_J^+$ and $C_J^-1_\mu$, we get $\dot H_J^+C_J^-\subseteq C_J^-\dot H_J^+$. As both triangular orders hold integrally on the modified Levi algebra,
\[
 \dot H_J^+\dot H^-
 =\dot H_J^+C_J^-\dot H_J^-
 \subseteq C_J^-\dot H_J^+\dot H_J^-
 =C_J^-\dot H_J^-\dot H_J^+
 =\dot H^-\dot H_J^+.
\]
Since the $L_J^+$ generate $L^+_\A(s)$ by (H2), every product of a positive and a negative element can be put in triangular order with coefficients in $\A$.
\end{proof}

\paragraph{Rank-one integrality: hypothesis (H5).}
Let $\alpha_i$ be a nonisotropic simple root of some simple system, and put $\eta=(-1)^{p_i}$ and $q=v_i=v^{B_{ii}/2}$; thus $q=v^{2s_i}$ at an interior even root, $q=v$ at a short even terminal root, and $q=v^{-1}$ at a nonisotropic odd terminal root. By \eqref{b:native}, $(\eta q^2-1)/\kappa_i^{\rm int}=\eta q\in\A$ in each case. Since all pairings $(w_a,w_b)$ are even, $\operatorname{ev}_\mu(K_i)\in v^{2\Z}$ for every $\mu\in X=Q$, which lies in $q^\Z$ at an even root and in $q^{2\Z}$ at an odd root. This proves (H5).

\paragraph{The integral forms.}
\begin{proposition}[The integral form in arbitrary rank]\label{b:new-global}
The hypotheses of the Construction Theorem~\ref{core:construction} hold for $B(m,n)$. Hence for every ordered simple system $B$, the prescribed PBW modules are independent of the reduced expression, and $\dot\Dc_\A(B)$ is a free modified integral form with integral coproduct maps and antipodes. Moreover, the coordinate reflection maps \eqref{b:rootmaps} and their inverses identify these forms at adjacent simple systems.
\end{proposition}
\begin{proof}
Hypotheses (H1), (H2), (H3) and (H5) were verified above. For (H4), the even Weyl group acts by signed permutations of the coordinates of each type, which preserve the root data and $X=Q$ (with the lift correction \eqref{b:new-map}). By \eqref{b:coordinate-comparison}, a coordinate map $\widehat{\mathsf{T}}_{i,s}^{-1}$ differs from $\mathsf{T}_{i,B}^{-1}$ by the $\A^\times$-valued diagonal automorphism $\psi_{u^{s,i}}$ and by the parity-lift identification $\psi_{c_{\mathbf R}}$ of Lemma~\ref{conv:lift-change}, both of which identify the corresponding integral forms; this gives the last assertion.
\end{proof}
\subsection{The exceptional Lie superalgebra \texorpdfstring{$G(3)$}{G(3)}}\label{ag:g3}
Throughout, $\A=\Z[v^{\pm1}]$ and $\F=\Q(v)$. The only nonisotropic odd roots are $\pm\delta$, whose even-index divided powers account for $\pm2\delta$. The seed is a simple system $B^{(3)}$ containing $\delta$, at which the odd simple roots form a $B(1,1)$ Levi subsystem with a nonisotropic odd short root; the distinguished system $B_0$ is reached from it by three isotropic reflections.
\subsubsection{Root data and weights}\label{ag:g3coordinates}

\paragraph{Root system and parity lift.}
Fix the distinguished ordered basis $B_0=(\alpha_1,\alpha_2,\alpha_3)$ of the root lattice $Q=\Z\alpha_1\oplus\Z\alpha_2\oplus\Z\alpha_3$, with Gram matrix and parities
\[
 G=\begin{pmatrix}0&-1&0\\-1&2&-3\\0&-3&6\end{pmatrix},
 \qquad (p_1,p_2,p_3)=(1,0,0).
\]
Set $\delta=\alpha_1+2\alpha_2+\alpha_3$ (the nonisotropic odd root) and $k=K_\delta$. For $\eta=\sum_{i=1}^3 m_i\alpha_i$, write $\operatorname{deg}_1\eta=m_1$. We fix the parity lift $\pt(\eta)=-\operatorname{deg}_1\eta$ (Section~\ref{conv:scaling}), with scaling exponent
\[
 \rho(\eta)=\frac{p(\eta)-\operatorname{deg}_1\eta}2.
\]
In the orthogonal direct-sum coordinates $Q=\Z\delta\oplus\Z\alpha_2\oplus\Z\alpha_3$, we have $(\delta,\delta)=-2$ and
\[
 \big((\alpha_i,\alpha_j)\big)_{i,j=2,3}
       =\begin{pmatrix}2&-3\\-3&6\end{pmatrix}.
\]
Writing $(a,b,c)$ for $a\alpha_1+b\alpha_2+c\alpha_3$, we order the seven positive odd roots as
\begin{equation}\label{ag:g3oddroots}
 (\gamma_1,\ldots,\gamma_7)
 =((1,0,0),(1,1,0),(1,1,1),(1,2,1),(1,3,1),(1,3,2),(1,4,2)).
\end{equation}
Besides $2\delta$, the positive even roots are those of the $G_2$ subsystem on $\alpha_2,\alpha_3$, ordered as
\begin{equation}\label{ag:g3evenroots}
 (\beta_1,\ldots,\beta_6)=
 (\alpha_3,\alpha_2+\alpha_3,3\alpha_2+2\alpha_3,
              2\alpha_2+\alpha_3,3\alpha_2+\alpha_3,\alpha_2).
\end{equation}
The full root system also contains their negatives; the reduced root system omits $\pm2\delta$, whose integral vectors are represented by the second divided powers at $\pm\delta$.

For every ordered simple system we use the quantum double of Section~\ref{conv:doubles}, where both halves are the full Nichols algebras and the mixed-relation denominators \eqref{conv:generic-mixed} are
\[
 \kappa_\gamma=\begin{cases}
 \{(\gamma,\gamma)/2\},&p(\gamma)=0,\\
 \{1\},&p(\gamma)=1,\ (\gamma,\gamma)=0,\\
 \{2\}=\{1\}[2],&p(\gamma)=1,\ (\gamma,\gamma)=-2.
 \end{cases}
\]
At $B_0$ these are $\kappa_1=\kappa_2=\{1\}$ and $\kappa_3=\{3\}$.

\paragraph{Weights and \texorpdfstring{$W_0$}{W0}-orbits of simple systems.}
The toral and weight lattices are $\Lambda=X=Q$. Writing
\[
 \mu=-r\delta+(2m+3t)\alpha_2+(m+2t)\alpha_3
 \qquad(r,m,t\in\Z),
\]
as $r,m,t$ run independently through $\Z$, the evaluations of $(K_\delta,K_2,K_3)$ at $\mu$ run through $(v^{2r},v^m,v^{3t})$.

Under the even Weyl group $W_0=W(G_2)\times W(A_1)$ (generated on $Q$ by $\mathbf{r}_{\alpha_2}$, $\mathbf{r}_{\alpha_3}$, and $\mathbf{r}_{2\delta}$), there are four orbits of simple root sets, linked by three isotropic reflections. Write $B^{(j)}=(b_1^{(j)},b_2^{(j)},b_3^{(j)})$ for row $j$ below (in $B_0$-coordinates, so $B^{(0)}=B_0$), where an entry $k$ in column $\mathbf{r}_i$ records that $\mathbf{r}_iB^{(j)}\in W_0B^{(k)}$:
\[
\begin{array}{c|ccc|ccc}
j&b_1^{(j)}&b_2^{(j)}&b_3^{(j)}&\mathbf{r}_1&\mathbf{r}_2&\mathbf{r}_3\\ \hline
0&(1,0,0)&(0,1,0)&(0,0,1)&1&0&0\\
1&(-1,0,0)&(1,1,0)&(0,0,1)&0&2&1\\
2&(0,1,0)&(-1,-1,0)&(1,1,1)&2&1&3\\
3&(1,2,1)&(0,0,1)&(-1,-1,-1)&3&3&2
\end{array}
\]
Applying Section~\ref{conv:roots} gives $B^{(1)}=\mathbf{r}_1B^{(0)}$, $B^{(2)}=\mathbf{r}_2B^{(1)}$, and $B^{(3)}=\mathbf{r}_3B^{(2)}$, with an isotropic reflecting root at each step. Their Gram matrices are, in order,
\begin{equation}\label{ag:g3-gram-matrices}
\begin{gathered}
\begin{pmatrix}0&-1&0\\-1&2&-3\\0&-3&6\end{pmatrix},\qquad
\begin{pmatrix}0&1&0\\1&0&-3\\0&-3&6\end{pmatrix},\\[4pt]
\begin{pmatrix}2&-1&-2\\-1&0&3\\-2&3&0\end{pmatrix},\qquad
\begin{pmatrix}-2&0&2\\0&6&-3\\2&-3&0\end{pmatrix}.
\end{gathered}
\end{equation}
To see that these four representatives exhaust all $W_0$-orbits, take a real linear functional $\xi$ on $Q$ and put $u=\xi(\delta)$, $x=\xi(\alpha_2)$, and $y=\xi(\alpha_3)$. Inside the even Weyl chamber $u,x,y>0$, the seven odd roots \eqref{ag:g3oddroots} evaluate to
\[
 u-2x-y,\quad u-x-y,\quad u-x,\quad u,\quad
 u+x,\quad u+x+y,\quad u+2x+y,
\]
so their hyperplanes divide this even chamber into four subchambers:
\[
 u>2x+y,\qquad x+y<u<2x+y,\qquad x<u<x+y,\qquad 0<u<x,
\]
with positive simple systems $B^{(0)},B^{(1)},B^{(2)},B^{(3)}$, respectively. Since $W_0$ acts simply transitively on its Weyl chambers, the four systems above represent all $W_0$-orbits of simple root sets.

\subsubsection{Reflection maps and rank-two subsystems: hypothesis (H1)}
\label{ag:g3words}
For an ordered simple system $B=(b_1,b_2,b_3)$, we use the generic reflection maps $\mathsf{T}_{i,\mathbf{r}_iB}\colon U(\mathbf{r}_iB)\to U(B)$ of Section~\ref{conv:lusztig} (where the root data in \eqref{conv:reflection-coefficients} are those of $B$). Specifically, at two connected isotropic roots $r_{ij}=\{1\}/\{(b_i,b_j)\}$ with $(b_i,b_j)\in\{1,3\}$, and when reflection at an isotropic root maps an even neighbour to a nonisotropic odd root, $r_{ij}=1/[2]$. Lemma~\ref{ag:diagonal} applies to these maps. We use the root vectors $X_{\pm\eta}$ of \eqref{conv:rootvectors} and the prescribed divided powers $P_{\pm\eta,n}$ of \eqref{conv:prescribed} (by Lemma~\ref{core:exchange-factors}, $X_{-\eta}=-\Omega(X_\eta)K_{-\eta}$ coincides with the image of $F_i$ under the same inverse composite \eqref{conv:rootvectors}).

We now show that $L^\pm_\A(B,\mathbf{i})$ do not depend on the reduced expression $\mathbf{i}$ (with increasing root order in both halves; Lemma~\ref{core:exchange-factors} transports every positive PBW transition to the negative half). By \eqref{ag:g3-gram-matrices}, up to $W_0$-action and relabelling, every rank-two subsystem falls into one of five cases:
\begin{itemize}[leftmargin=2em,itemsep=2pt]
\item \emph{Even $G_2$ subsystem:} the integral divided-power bases and transitions are given by \cite[Propositions~41.1.4 and~41.1.7(a)]{L}.
\item \emph{Two connected isotropic roots:} \eqref{local:isotropic-factors} identifies the prescribed divided powers with Laurent-unit multiples of those in Lemma~\ref{local:isotropic}, and Corollary~\ref{local:inverse-convention} gives the transitions for the inverse maps $\mathsf{T}_{i,B}^{-1}$.
\item \emph{An even root $a$ and an isotropic root $x$ with $(a,x)=-(a,a)/2$:} we set $q=v^{(a,a)/2}$. Then $\chi(a,a)=q^2$ and $\chi(a,x)=q^{-1}$, and $\rho$ is additive on this pair. Lemma~\ref{local:even-isotropic} and Corollary~\ref{local:inverse-convention} therefore give the transitions for $\mathsf{T}_{i,B}^{-1}$.
\item \emph{Disconnected roots:} the generators supercommute.
\item \emph{An isotropic root adjacent to a short root (even or nonisotropic odd):} Lemma~\ref{local:short} applies with $p_2=p(\beta)$, $q=v^{(-1)^{p_2}}$, $z=(-1)^{p_2}q^2$, and $a=f_\beta(2)$. Choosing the parity lift with values $(-1,0)$ for $p_2=0$ and $(1,-1)$ for $p_2=1$ (other lifts follow by Lemma~\ref{conv:lift-change}), the prescribed simple generators are $e_1=E_\alpha$, $e_2=E_\beta$ for $p_2=0$ and $e_1=\{1\}E_\alpha$, $e_2=E_\beta$ for $p_2=1$, and Lemma~\ref{local:short} identifies the prescribed root vectors for the reduced expressions $1212$ and $2121$. It therefore supplies all integral transitions and product reversals in every degree, and Lemma~\ref{core:exchange-factors} transfers them to the negative half.
\end{itemize}
Because Lemma~\ref{ag:diagonal} gives unit factors outside every rank-two braid interval and \cite[Theorem~29]{HY} connects all reduced expressions by braid moves, Proposition~\ref{core:word} yields well-defined PBW modules $L^\pm_\A(B)$ independent of the reduced expression. This proves (H1).

\subsubsection{The seed and the integral forms}\label{ag:g3allobjects}
At the seed $B^{(3)}$ of Section~\ref{ag:g3coordinates}, write
\[
 B^{(3)}=(d,b,c),\qquad
 d=\delta,\quad b=\alpha_3,\quad c=\alpha_2-\delta,\quad
 \beta=c+d=\alpha_2,\quad w=c+2d.
\]
The odd pair $(c,d)$ has Gram matrix
$\left(\begin{smallmatrix}0&2\\2&-2\end{smallmatrix}\right)$ and parity
lifts $\pt(c)=1$, $\pt(d)=-1$; it spans a Levi subsystem of type $B(1,1)$ with a nonisotropic odd short root. When citing Lemmas~\ref{local:short} and~\ref{local:short-mixed} we use local indices $(1,2)$ for $(c,d)$ (reflection indices still refer to $B^{(3)}=(d,b,c)$): then $e_1=\{1\}E_c$ and $e_2=E_d$ are the rescaled simple generators of Lemma~\ref{local:short} with $q=v^{-1}$, and $U,W$ are its nonsimple root vectors at $\beta,w$.

\paragraph{Generation: hypothesis (H2).}
We apply Proposition~\ref{core:levi-generation} with $\mathscr J=\{\{c,d\},\{b\}\}$. The two Levi halves are the integral algebra of Lemma~\ref{local:short} on $(c,d)$ (generated by $e_1$, the divided powers of $U$ and the signed divided powers of $e_2$; note $W=Ue_2-e_2U$) and the span of the $E_b^{(n)}$. The remaining positive reduced roots lie in the following generated root planes, in which they are not simple:
\begin{equation}\label{ag:g3-generation}
\begin{array}{c|c|l}
 \text{simple roots of the plane}&\text{type}
        &\text{remaining positive reduced roots}\\ \hline
 \beta,b   &G_2&\beta+b,\ 2\beta+b,\ 3\beta+b,\ 3\beta+2b\\
 b,c       &A(1,0)&b+c\\
 b,w       &A(1,0)&b+w\\
 \beta,b+c &A(1,0)&\beta+b+c\\
 \beta,b+w &A(1,0)&\beta+b+w
\end{array}
\end{equation}
In the first row, $\beta=\alpha_2$ and $b=\alpha_3$ form the even $G_2$ simple system (they are simple at $B_0$, which is reached from $B^{(3)}$ by the reflections at $3,2,1$, and $\pt=0$ on both). In the other rows, each pair consists of an even root of parity lift $0$ and an isotropic root, with inner product $-3$ (for $b$, parameter $v^3$) or $-1$ (for $\beta$, parameter $v$), so the plane is of type $A(1,0)$ with one even and one isotropic simple root. Together with $b,c,d$ and the roots $\beta,w$ of the Levi subsystem $\{c,d\}$, this accounts for all $13$ positive reduced roots. Proposition~\ref{core:levi-generation} gives $L^+_\A(B^{(3)})=\A\langle e_1,U^{\{n\}},e_2^{\{n\}},E_b^{(n)}\rangle$. The braided coproduct is integral on these generators by Lemma~\ref{local:short} (for $(c,d)$, including all divided powers at $\beta$) and by the rank-one Gaussian formula (for $b$). This proves (H2), and Lemma~\ref{core:exchange-factors} transports it to $L^-_\A(B^{(3)})$.

\paragraph{Rank-one integrality: hypothesis (H5).}
Recall that the evaluations of $(K_\delta,K_2,K_3)$ at weights run through $(v^{2r},v^m,v^{3t})$ with $r,m,t\in\Z$. Every even reduced root is $W(G_2)$-conjugate to $\alpha_2$ (parameter $v$) or $\alpha_3$ (parameter $v^3$), so its toral evaluations are integer powers of its parameter, and $(q^2-1)/\kappa^{\rm int}=q\in\A$. At $\pm\delta$ we have $\eta=-1$, $q=v^{-1}$, $\kappa^{\rm int}=[2]$ and $(-v^{-2}-1)/[2]=-v^{-1}$, and the toral evaluations are even powers of $v$. This proves (H5).

\paragraph{Mixed products: hypothesis (H3).}
On $(c,d)$, the negative simple generators are $F_c$ and $\{1\}F_d$, with denominators $1$ and $[2]$ in \eqref{conv:uniform-mixed}, so Lemma~\ref{local:short-mixed} applies with
\[
 \begin{gathered}
 \eta_2=-1,\quad q=v^{-1},\quad a=\{1\},\quad b_{\rm loc}=[2],\\
 e_1=\{1\}E_c,\quad e_2=E_d,\quad f_1=F_c,\quad f_2=\{1\}F_d,\quad
 K_1=K_c,\quad K_2=K_d,
 \end{gathered}
\]
where $b_{\rm loc}$ denotes the scalar called $b$ in Lemma~\ref{local:short-mixed} (we reserve $b=\alpha_3$). For positive and negative divided powers at the same root we use Lemma~\ref{local:rankone}; the table records the data, with $D$ the denominator in $[E,F]=(K-K^{-1})/D$ and the pair $(U,V)$, with $K_U=K_1K_2=K_\beta$, at $\beta$:
\[
\begin{array}{c|rrcc|c}
 \text{root}&\eta&q&D&(\eta q^2-1)/D&\text{toral values}\\ \hline
 d&-1&v^{-1}&[2]&-v^{-1}&v^{2\Z}\\
 \beta&1&v&-\{1\}&-v&v^\Z\\
 b&1&v^3&\{3\}&v^3&v^{3\Z}
\end{array}
\]
All other mixed coefficients on $(c,d)$ lie in $\A[K_c^{\pm1},K_d^{\pm1}]$ by Lemma~\ref{local:short-mixed}. Since $b$ is even, $E_b$ commutes with $F_c,F_d$ and $F_b$ commutes with $E_c,E_d$, so divided powers at $b$ commute with every opposite factor supported on $(c,d)$. Every correction term lowers both heights, so Proposition~\ref{dot:closure}(a) gives (H3).

\paragraph{The integral forms.}
\begin{proposition}[The integral form of $G(3)$]\label{ag:g3integral-forms}
The hypotheses of the Construction Theorem~\ref{core:construction} hold for $G(3)$. Hence for every ordered simple system $B$, $\dot\Dc_\A(B)$ is a free modified integral form with integral coproduct maps and antipodes, every reduced expression gives a PBW basis of each half, and each $\mathsf{T}_{i,B}$ and its inverse identify the integral forms at adjacent simple systems.
\end{proposition}
\begin{proof}
Hypotheses (H1), (H2), (H3) and (H5) were verified above, and every $g\in W_0$ preserves parity, the denominators $\kappa_\gamma$, the root factorials and $X=Q$, which is (H4).
\end{proof}
\subsection{Type \texorpdfstring{$D(2,1;\alpha)$}{D(2,1;alpha)}}\label{d:section}
Let $\alpha\in\C\setminus\{0,-1\}$. Every odd root is isotropic, so the divided powers and rank-two calculations are those of Section~\ref{ag:acdf}. Two features are new: the three pairs of even roots carry parameters $v_1,v_2,v_3$ with $v_1v_2v_3=1$, which for nonrational $\alpha$ are two independent indeterminates; and the Weyl groupoid is small enough to describe completely (Lemma~\ref{d:geometry}). We take $X=\Lambda=Q$ and evaluate $K_\nu$ at $\mu\in Q$ by $b(\nu,\mu)$. At the end we show that the two-parameter form specializes to the one-parameter forms for rational $\alpha$ (Proposition~\ref{d:basechange}) and identify the case $\alpha=1$ with $\mathfrak{osp}(4|2)$.
\subsubsection{The coefficient ring and the root system}\label{d:coefficient-ring}

\paragraph{Coefficient rings.}
For $\alpha\notin\Q$ we use the two-parameter ring $\A=\A_{\mathrm{nr}}=\Z[v^{\pm1},u^{\pm1}]$ with $(v_1,v_2,v_3)=(v,u,(vu)^{-1})$, as in \eqref{main:gaussian}; for $\alpha=a/b\in\Q\setminus\{0,-1\}$ in lowest terms with $b>0$ we use $\A=\Z[v^{\pm1}]$ with $(v_1,v_2,v_3)=(v^b,v^a,v^{-a-b})$, obtained from the two-parameter construction by the base change of Proposition~\ref{d:basechange}. We set
\begin{equation}\label{d:scalars}
 \{1\}=v-v^{-1},\qquad
 c_a=(v_a-v_a^{-1})/\{1\}\in\F^\times;
\end{equation}
the scalars $c_a$ occur in generic root-vector formulas and disappear after the rescaling of Section~\ref{d:local}.

\begin{lemma}[Formal realization]\label{d:character}
For nonrational $\alpha$, the assignments $v\mapsto e^z$, $u\mapsto e^{\alpha z}$ extend to an embedding $\F_{\mathrm{nr}}\hookrightarrow\C((z))$, and taking constant terms induces the specialization $\varphi_1\colon v,u\mapsto1$ on $\A$.
\end{lemma}
\begin{proof}
The numbers $m+n\alpha$ ($(m,n)\in\Z^2$) are pairwise distinct, so a linear relation among finitely many $e^{(m+n\alpha)z}$ reduces, by repeated differentiation at $z=0$, to a Vandermonde system; hence the map is injective on Laurent polynomials and extends to $\F_{\mathrm{nr}}$. Every Laurent monomial has constant term $1$.
\end{proof}
\paragraph{Root system, bicharacter, and simple systems.}
Let $P=\bigoplus_{a=1}^3\Z w_a$. The root lattice and its even and odd roots are
\begin{equation}\label{d:roots}
 \begin{gathered}
 Q=\{(n_1,n_2,n_3)\in\Z^3:n_1\equiv n_2\equiv n_3\pmod2\},\\
 \Phi_{\bar0}=\{\pm2w_1,\pm2w_2,\pm2w_3\},\qquad
 \Phi_{\bar1}=\{\pm w_1\pm w_2\pm w_3\}.
 \end{gathered}
\end{equation}
For an even root $\beta=\pm2w_a$, we write $v_\beta=v_a$. For a current simple root $\beta_i$, we use $v_{\beta_i}$. Set $(d_1^{\mathrm{D}},d_2^{\mathrm{D}},d_3^{\mathrm{D}})=(b,a,-a-b)$ in the rational case and $(1,\alpha,-1-\alpha)$ otherwise, with invariant bilinear form $(w_a,w_b)=\delta_{ab}d_a^{\mathrm{D}}/2$. For rational $\alpha$, this form is integer-valued on $Q$ and the bicharacter below coincides with $v^{(\nu,\mu)}$.

Define root parity on $Q$ by $p(\nu)=\nu_1\bmod 2\in\{0,1\}$. Separating the toral bicharacter from the parity sign, we set
\begin{equation}\label{d:bichar}
 b(\nu,\mu)=v_1^{(\nu_1\mu_1-\nu_3\mu_3)/2}v_2^{(\nu_2\mu_2-\nu_3\mu_3)/2},\qquad
 \chi(\nu,\mu)=(-1)^{p(\nu)p(\mu)}b(\nu,\mu).
\end{equation}
Because $\nu_1\mu_1\equiv\nu_2\mu_2\equiv\nu_3\mu_3\pmod 2$ for all $\nu,\mu\in Q$, both exponents in \eqref{d:bichar} are integers. In particular, $b(2w_a,\mu)=v_a^{\mu_a}$, $b(2w_a,2w_a)=v_a^2$, and every odd root is isotropic.

The all-odd system $B_0$ and the three systems $B_1,B_2,B_3$ below represent the connected component of $B_0$ in the reflection graph (Section~\ref{conv:roots}) modulo coordinate sign changes:
\begin{equation}\label{d:frames}
 \begin{split}
 x&=w_1+w_2-w_3,\quad y=w_1-w_2+w_3,\quad z=-w_1+w_2+w_3,\\
 B_0&=(x,y,z),\quad B_1=(-x,2w_1,2w_2),\\
 B_2&=(2w_1,-y,2w_3),\quad B_3=(2w_2,2w_3,-z).
 \end{split}
\end{equation}
On any ordered simple system $B=(\beta_1,\beta_2,\beta_3)$ (including all coordinate sign translates of \eqref{d:frames}), reflection at $i$ gives $(\mathbf{r}_iB)_i=-\beta_i$ and $(\mathbf{r}_iB)_j=\beta_j+m_{ij}\beta_i$ ($j\ne i$), with $m_{ij}=-2(\beta_i,\beta_j)/(\beta_i,\beta_i)$ for even $\beta_i$ and $m_{ij}=\mathbf1_{(\beta_i,\beta_j)\ne0}$ for odd $\beta_i$ (Section~\ref{conv:roots}); here only $m_{ij}\in\{0,1\}$ occur.

\begin{lemma}[Simple systems and reduced expressions]\label{d:geometry}
The roots in \eqref{d:roots}, together with the simple systems above and their reflections, form a finite root system in the sense of \cite{HY}. Each positive system has three even and four odd roots; a connected rank-two subsystem has three positive roots and a disconnected one has two. Every reduced expression of a longest morphism has length seven, and any two reduced expressions for the same longest morphism are connected by these rank-two braid moves.
\end{lemma}
\begin{proof}
Let $\mathbf{r}_{2w_a}$ negate $w_a$. Direct reflection gives the transition table below, with all other transitions determined by $\mathbf{r}_i(gB)=g(\mathbf{r}_iB)$ for coordinate sign changes $g$:
\[
\begin{array}{c|ccc}
 &\mathbf{r}_1&\mathbf{r}_2&\mathbf{r}_3\\\hline
 B_0&B_1&B_2&B_3\\
 B_1&B_0&\mathbf{r}_{2w_1}B_1&\mathbf{r}_{2w_2}B_1\\
 B_2&\mathbf{r}_{2w_1}B_2&B_0&\mathbf{r}_{2w_3}B_2\\
 B_3&\mathbf{r}_{2w_2}B_3&\mathbf{r}_{2w_3}B_3&B_0
\end{array}
\]
Thus the set is closed under the involutions $\mathbf{r}_i$. The four representatives are distinguished by the positions of their even roots, and each has eight sign translates, yielding $32$ ordered systems. At $B_0=(x,y,z)$, the positive roots are $x,y,z,x+y,x+z,y+z,x+y+z$; at $B_1=(\beta_1,\beta_2,\beta_3)$, they are $\beta_1,\beta_2,\beta_3,\beta_1+\beta_2,\beta_1+\beta_3, \beta_1+\beta_2+\beta_3,2\beta_1+\beta_2+\beta_3$ (and similarly for $B_2,B_3$ by permuting indices). In every case reflection changes the sign of only the reflecting root, verifying the sign axiom and showing that every rank-two positive system has two or three roots. Between distinct simple roots, the pairing is $0$ at disconnected pairs and $\pm d_a^{\mathrm{D}}$ at connected pairs; since each $d_a^{\mathrm{D}}\ne0$, the table holds for every allowed $\alpha$. The length of a morphism equals its number of inversions, so every longest morphism has length $7$, and \cite[Theorem~29]{HY} gives the braid moves. Crossing separating walls reaches every chamber, so permutations of the displayed tuples yield all ordered systems, with Lemma~\ref{core:relabel} covering the remaining labelled components.
\end{proof}

\paragraph{The generic quantum double.}
For $B=(\beta_1,\beta_2,\beta_3)$, we use the quantum double $U(B)$ of Section~\ref{conv:doubles} with bicharacter \eqref{d:bichar}, torus $\F[Q]$, $K_i=K_{\beta_i}$, and $p_i=p(\beta_i)$. In \eqref{conv:generic-mixed}, $\kappa_i=\{1\}$ for an odd root and $\kappa_i=v_a-v_a^{-1}$ for $\beta_i=\pm2w_a$.

The Nichols algebra presentation \cite[Theorem~4.9 and Propositions~5.1--5.2]{A}, identified with this super type in \cite[Theorem~2.6, diagrams~(2.20)--(2.21), and Remarks~2.7 and~2.11]{AAY}, yields the Hilbert series
\begin{equation}\label{d:hilbert}
 \operatorname{Hilb}U^+(B)
 =\prod_{\beta\in\Phi^+_{\bar0}(B)}(1-e^\beta)^{-1}
  \prod_{\gamma\in\Phi^+_{\bar1}(B)}(1+e^\gamma).
\end{equation}
At $B_0$, the three off-diagonal braiding products are $v_1^2,v_2^2,v_3^2$, each of infinite order with product $1$; the PBW exponents are unrestricted at even roots and lie in $\{0,1\}$ at odd roots, and the Hilbert series descends degree by degree from an algebraic closure to $\F$. By Lemma~\ref{d:geometry}, the generic results of Section~\ref{core:genericpbw} apply to \eqref{d:bichar}; in particular, multiplication gives
\begin{equation}\label{d:generictriangular}
 U^-(B)\otimes_\F\F[Q]\otimes_\F U^+(B)\simeq U(B)
 \simeq U^+(B)\otimes_\F\F[Q]\otimes_\F U^-(B).
\end{equation}

\subsubsection{Reflection isomorphisms and root vectors}\label{d:reflection-maps}
Write $B'=\mathbf{r}_iB$ and mark its generators with primes. The reflection isomorphism $\mathsf{T}_{i,B}\colon U(B)\to U(B')$ of Section~\ref{conv:lusztig} fixes $K_\nu$ for all $\nu\in Q$, so $\mathsf{T}_{i,B}(K_i)=(K_i')^{-1}$ and $\mathsf{T}_{i,B}(K_j)=K_j'(K_i')^{m_{ij}}$. At the reflecting root,
\begin{equation}\label{d:endpoint}
 \mathsf{T}_{i,B}(E_i)=-F_i'K_i',\qquad
 \mathsf{T}_{i,B}(F_i)=-(-1)^{p_i}(K_i')^{-1}E_i'.
\end{equation}
At a disconnected simple root, $\mathsf{T}_{i,B}$ sends $E_j\mapsto E_j'$ and $F_j\mapsto F_j'$. At a connected neighbour $j\ne i$,
\begin{align}
 p_i=0:\quad \mathsf{T}_{i,B}(E_j)&=E_i'E_j'-q^{-1}E_j'E_i',&
 \mathsf{T}_{i,B}(F_j)&=F_j'F_i'-qF_i'F_j',\quad q=v_{\beta_i};\label{d:evenmap}\\
 p_i=p_j=1:\quad \mathsf{T}_{i,B}(E_j)&=E_i'E_j'-b_{ij}^{-1}E_j'E_i',&
 \mathsf{T}_{i,B}(F_j)&=F_j'F_i'-b_{ij}F_i'F_j',\quad b_{ij}=b(\beta_i,\beta_j);\label{d:oomap}\\
 p_i=1,\ p_j=0:\quad \mathsf{T}_{i,B}(E_j)&=(E_i'E_j'+qE_j'E_i')/c,&
 \mathsf{T}_{i,B}(F_j)&=-(F_j'F_i'+q^{-1}F_i'F_j')/c,\label{d:oemap}
\end{align}
where in \eqref{d:oemap} we set $q=v_{\beta_j}$ and $c=(q-q^{-1})/\{1\}$ (that is, $c=c_a$ of \eqref{d:scalars} when $\beta_j=\pm2w_a$). Indeed, the coefficients in \eqref{conv:reflection-coefficients} use the target parities and bicharacter: for an even reflecting root $m_{ij}=1$ gives $1$; for two odd source roots the target neighbour is even and the coefficient is $1$; for an odd reflecting root and an even source neighbour, both target roots are isotropic odd with $b(\beta_i',\beta_j')=q$, giving $\{1\}/(q-q^{-1})=c^{-1}$. The negative images follow from \eqref{conv:omega}. Thus \eqref{d:endpoint}--\eqref{d:oemap} realize the maps $\mathsf{T}_{i,B}$ of Section~\ref{conv:lusztig}. Their inverses satisfy
\begin{equation}\label{d:inverse}
 \mathsf{T}_{i,B}^{-1}(E_i')=-(-1)^{p_i}K_i^{-1}F_i,\qquad
 \mathsf{T}_{i,B}^{-1}(F_i')=-E_iK_i.
\end{equation}

We define positive and negative root vectors via \eqref{conv:rootvectors} in the same increasing index order; Lemma~\ref{core:exchange-factors} exchanges their prescribed divided powers up to Laurent units, and Section~\ref{core:genericpbw} together with \eqref{d:hilbert} gives the generic PBW bases (using $[n]_{v_\beta}!$ at even roots and exponents $0,1$ at odd roots).

\subsubsection{Rescaling and rank-two subsystems: hypothesis (H1)}\label{d:local}
We fix the parity lift $\pt(\nu)=\nu_1+\nu_2+\nu_3$ (Section~\ref{conv:scaling}), with scaling exponent
\[
 \rho(\gamma)=\tfrac12(\pt(\gamma)+p(\gamma))\qquad(\gamma\in\Phi).
\]
For any root $\gamma$ of either sign, the prescribed divided powers \eqref{conv:prescribed} are
\begin{equation}\label{d:packet}
 P_{\gamma,n}=\{1\}^{n\rho(\gamma)}X_\gamma^{(n)},
\end{equation}
where $n\ge0$ at even roots and $n\in\{0,1\}$ at odd roots.

Every rank-two subsystem in $D(2,1;\alpha)$ falls into one of three cases:
\begin{itemize}[leftmargin=2em,itemsep=2pt]
\item \emph{Two connected isotropic roots $\alpha_i,\alpha_j$:} the parameter $q=b(\alpha_i,\alpha_j)$ is a Laurent monomial of infinite order in $\F$. Using \eqref{local:isotropic-factors}, Lemma~\ref{local:isotropic} gives integral multiplication, coproducts, and basis transitions over either coefficient ring.
\item \emph{An even simple root $a=\pm2w_t$ and a connected isotropic neighbour $x$:} set $q=v_t$. Then $b(a,a)=q^2$ and $b(a,x)=q^{-1}$. Since $\rho(a+x)=\rho(a)+\rho(x)$, Lemma~\ref{local:even-isotropic} gives the integral transitions.
\item \emph{Disconnected pairs:} the generators supercommute.
\end{itemize}

Fix any ordered simple system $B$. By Corollary~\ref{local:inverse-convention}, these rank-two transitions remain integral for the inverse maps $\mathsf{T}_{i,B}^{-1}$ in \eqref{conv:rootvectors}; Lemma~\ref{core:exchange-factors} transports them to the negative half (with unchanged parameters and factorials); and Lemma~\ref{ag:diagonal} shows that braid-related composites differ only by signs outside the braid interval. Proposition~\ref{core:word} therefore yields common PBW modules independent of the reduced expression $\mathbf{i}$:
\begin{equation}\label{d:commonhalves}
 L^\pm_\A(B,\mathbf{i})=L^\pm_\A(B).
\end{equation}
This proves (H1).

\subsubsection{The seed \texorpdfstring{$B_0$}{B0}: hypotheses (H2), (H3) and (H5)}\label{d:halves}
We take as seed the all-odd system $B_0$. Its three pairs of simple roots are connected isotropic pairs, whose sums are the three positive even roots, so the three pairs serve as Levi subsystems; the only remaining positive root is the odd root $x+y+z$.

At the all-odd simple system $B_0=(x,y,z)$, write $b_{ij}=b(\beta_i,\beta_j)$, so that $(b_{12},b_{13},b_{23})=(v_1,v_2,v_3)$. For $1\le i<j\le3$, define
\begin{equation}\label{d:seedpackets}
 \begin{gathered}
 e_i=\{1\}E_i,\qquad f_i=F_i,\\
 p_{ij}=\frac{e_ie_j+b_{ij}^{-1}e_je_i}{b_{ij}-b_{ij}^{-1}},\qquad
 n_{ij}=\frac{f_if_j+b_{ij}^{-1}f_jf_i}{b_{ij}-b_{ij}^{-1}},\\
 p_{ij}^{(n)}=p_{ij}^n/[n]_{b_{ij}}!,\qquad
 n_{ij}^{(n)}=n_{ij}^n/[n]_{b_{ij}}!.
 \end{gathered}
\end{equation}
Since $\pt$ takes values $1,2,3$ on the simple odd, even, and highest odd positive roots of $B_0$, respectively, these are Laurent-unit multiples of the prescribed divided powers \eqref{d:packet}.

Proposition~\ref{d:seedHopf}(i) is (H2) and (ii) is (H3).

\begin{proposition}[The integral form at the all-odd simple system]\label{d:seedHopf}
\leavevmode
\begin{enumerate}[label=\textup{(\roman*)},beginpenalty=10000]
\item The common module $L^+_\A(B_0)$ equals the $\A$-subalgebra of $U^+(B_0)$ generated by $e_1,e_2,e_3$ and $p_{ij}^{(n)}$ ($1\le i<j\le3$, $n\ge0$). Likewise, $L^-_\A(B_0)$ equals the $\A$-subalgebra of $U^-(B_0)$ generated by $f_1,f_2,f_3$ and $n_{ij}^{(n)}$. Both halves are $Q$-graded braided Hopf algebras over $\A$, connected for the nonnegative height grading.
\item Multiplication identifies $\bigoplus_{\mu\in Q}L^-_\A(B_0)1_\mu L^+_\A(B_0)$ with a free modified integral form $\dot\Dc_\A(B_0)$ whose coproduct maps and antipodes are integral.
\end{enumerate}
\end{proposition}
\begin{proof}
\emph{(i) The two halves.} Evaluating \eqref{conv:rootvectors} along the reduced expression $1213123$ yields the seven rescaled positive root vectors
\begin{equation}\label{d:seedcolumns}
 e_1,\quad v_1p_{12},\quad e_2,\quad
 v_2p_{13}e_2-e_2p_{13},\quad v_2p_{13},\quad v_3p_{23},\quad e_3.
\end{equation}
Each even root vector $v_ap_{ij}$ has $n$-th divided power $v_a^np_{ij}^{(n)}$, and the fourth root is isotropic with vector already polynomial in the generators; hence the generated algebra contains every PBW monomial for $1213123$, and therefore contains $L^+_\A(B_0)$.

Conversely, beginning a longest reduced expression at $B_0$ with a longest word on $\{i,j\}$ puts the integral algebra of Lemma~\ref{local:isotropic} (which contains $e_i,e_j$ and all $p_{ij}^{(n)}$) at the front (Section~\ref{d:local} and Corollary~\ref{local:inverse-convention}). Left multiplication by every generator therefore preserves $L^+_\A(B_0)$ \eqref{d:commonhalves}, and since $1\in L^+_\A(B_0)$, the generated algebra lies in $L^+_\A(B_0)$. The half-exchanging automorphism $\varpi_{\pt}$ satisfies $\varpi_{\pt}(e_i)=f_i$ and $\varpi_{\pt}(p_{ij})=n_{ij}$, yielding the negative statement in the same factor order. Finally, the coproducts of $e_i,f_i$ and \eqref{local:pairDelta} show that the braided coproducts are integral on all generators, and Lemma~\ref{uniform:antipode} gives the braided antipodes.

\medskip\noindent\emph{(ii) Multiplication and tensor structure.} At $B_0$, the mixed relations between simple generators are
\begin{equation}\label{d:oddmixed}
 e_if_j+f_je_i=\delta_{ij}(K_i-K_i^{-1}).
\end{equation}
The generic triangular decomposition \eqref{d:generictriangular} makes multiplication injective. By (i), it suffices to put products of the listed positive and negative generators into triangular order, which is supplied by Lemma~\ref{local:isotropic-mixed} in Appendix~\ref{local:section} (together with $\varpi_{\pt}$ for the opposite order). For the same even pair $(i,j)$, the Cartan coefficient in \eqref{ag:rankone} is $B^q_{2t-r-s,t}(K_iK_j)$ from \eqref{d:toralgauss}; since $K_iK_j=K_{2w_a}$ evaluates to $v_a^{\mu_a}$ at $\mu\in Q$, this coefficient evaluates to a Gaussian polynomial in $\A$. For distinct pairs, the correction coefficient in \eqref{d:PNdiv} is a Laurent unit (for instance, for $(i,j,k)=(1,2,3)$, the coefficient in $R_+$ of \eqref{ag:chain} is $-v_1^{-1}v_3^{-1}=-v_2$ since $v_1v_2v_3=1$), and the terms involving $R_\pm$ are ordered by \eqref{d:oddmixed} at distinct indices. Evaluating each Cartan coefficient at the shifted weight \eqref{dot:shifted-coefficient} and noting that every correction strictly lowers both root heights, Proposition~\ref{dot:closure} combined with (i) proves (ii).
\end{proof}

\paragraph{Rank-one integrality: hypothesis (H5).}
At an even simple root $\pm2w_a$ we have $q=v_a$, $\kappa^{\rm int}=v_a-v_a^{-1}$ and $(v_a^2-1)/(v_a-v_a^{-1})=v_a\in\A$, and $K_{2w_a}$ evaluates at $\mu\in Q$ to $b(2w_a,\mu)=v_a^{\mu_a}$, an integer power of $v_a$. There are no nonisotropic odd roots, so (H5) holds.

\paragraph{The integral forms.}\label{d:transport}
\begin{theorem}[The integral form in type $D(2,1;\alpha)$]\label{d:order}
Let $\alpha\in\C\setminus\{0,-1\}$. The hypotheses of the Construction Theorem~\ref{core:construction} hold for $D(2,1;\alpha)$. Hence for every ordered simple system $B$, the rescaled divided powers \eqref{d:packet} with weight idempotents indexed by $X=Q$ define a free modified integral form $\dot\Dc_\A(B)$ with integral coproduct maps and antipodes; every longest reduced expression gives a triangular PBW basis; and every reflection map \eqref{d:endpoint}--\eqref{d:oemap} and its inverse is integral.
\end{theorem}
\begin{proof}
Hypotheses (H1), (H2), (H3) and (H5) were verified above. For (H4), the even Weyl group consists of the coordinate sign changes, which preserve the bicharacter \eqref{d:bichar} and permute $X=Q$.
\end{proof}
\subsubsection{Specialization of the parameters}\label{d:basechange-section}
To distinguish the two-parameter ring from the single-parameter ring of a rational specialization, we temporarily rename the independent indeterminates to $t_1,t_2$ and write $\mathcal R=\Z[t_1^{\pm1},t_2^{\pm1}]$.

\begin{proposition}[Specialization of the two-parameter form]\label{d:basechange}
Let $\dot\Dc_{\mathcal R}(B)$ be the form of Theorem~\ref{d:order} over $\mathcal R=\Z[t_1^{\pm1},t_2^{\pm1}]$ with $(v_1,v_2,v_3)=(t_1,t_2,(t_1t_2)^{-1})$, and let $\alpha=a/b$ with $(a,b)=1$, $b>0$, and $a(a+b)\ne0$. For the ring homomorphism
\[
 \phi\colon\mathcal R\longrightarrow\Z[v^{\pm1}],\qquad
 t_1\longmapsto v^b,\quad t_2\longmapsto v^a,
\]
there is an isomorphism of modified algebras, compatible with the coproduct maps,
\begin{equation}\label{d:basechange-iso}
 \Z[v^{\pm1}]\otimes_{\phi,\mathcal R}\dot\Dc_{\mathcal R}(B)
                  \simeq\dot\Dc_{a/b}(B),
\end{equation}
where $\dot\Dc_{a/b}(B)$ denotes the one-parameter form for $\alpha=a/b$ on the same weight lattice $X=Q$. This isomorphism matches every prescribed root divided power and weight idempotent and intertwines the reflection isomorphisms in both directions.
\end{proposition}
\begin{proof}
We first verify that the denominator $\kappa_i=\{1\}$ at an odd simple root cancels completely from all formulas written in the rescaled generators. Denote this denominator temporarily by $\xi$, so that the rescaled root vector is $\xi^{\rho(\gamma)}X_\gamma$ and the scalar $c$ in \eqref{d:oemap} is $c_a=(v_a-v_a^{-1})/\xi$. Because $\rho(\gamma)+\rho(-\gamma)=1$ at an odd root, the simple isotropic mixed relation becomes $ef+fe=K-K^{-1}$, and the simple coproducts are likewise independent of $\xi$. In the reflection formulas \eqref{d:endpoint}--\eqref{d:oemap}, whenever one of the two target factors is even, the scaling exponents add; when both target factors are odd, the source neighbour is even and \eqref{d:oemap} introduces $c_a^{-1}$, whose net contribution in the rescaled generators is
\[
 \xi^{\rho(\gamma_1+\gamma_2)-\rho(\gamma_1)-\rho(\gamma_2)}c_a^{-1}
 =\xi^{-1}c_a^{-1}=(v_a-v_a^{-1})^{-1},
\]
where $\gamma_1,\gamma_2$ are the target factor degrees. On reflecting and disconnected generators, root degree is preserved directly. Hence \eqref{d:endpoint}--\eqref{d:oemap} (and their inverses by Lemma~\ref{core:inverse}) are independent of $\xi$.

Consequently, every prescribed root vector---expressed in the prescribed simple generators---and every prescribed divided power depends only on $v_1,v_2,v_3$, with denominators that are products of $v_a-v_a^{-1}$ and even factorials (none of which vanishes under $\phi$). Applying $\phi$ therefore sends the prescribed divided powers over $\mathcal R$ exactly to those of $\dot\Dc_{a/b}(B)$ (even though $\phi(t_1-t_1^{-1})=v^b-v^{-b}$ differs from $v-v^{-1}$), and specializes all local multiplication, coproduct, and toral-evaluation formulas $b(\nu,\mu)$ to those of $\dot\Dc_{a/b}(B)$. For each right weight $\mu\in Q$, the induced map takes the PBW basis on the left of \eqref{d:basechange-iso} bijectively to the PBW basis on the right, giving an isomorphism compatible with the coproduct maps, antipodes, and reflection isomorphisms. Note that this base change takes place directly over the Laurent rings, without passing to fraction fields or inverting $[b]_v$.
\end{proof}

\subsubsection{The root comparison at \texorpdfstring{$\alpha=1$}{alpha=1}}\label{d:osp-root-comparison}
Specializing to $v_1=v_2=v$ (that is, $\alpha=1$) identifies the root construction for $D(2,1;1)$ with that for $D(2,1)=\mathfrak{osp}(4|2)$ from Section~\ref{ag:acdf}. We record this identification here because Section~\ref{st:exceptional} uses it to determine the braid signs of $D(2,1;\alpha)$.

Set $\varepsilon_1=w_1+w_2$, $\varepsilon_2=w_1-w_2$, and $\delta=w_3$, and denote the resulting isomorphism of root lattices by $\mathbf{R}_D$. Under $\mathbf{R}_D$, the roots \eqref{d:roots} become precisely the roots \eqref{ag:cdroots} of $D(2,1)$, the bilinear form becomes $(\varepsilon_i,\varepsilon_j)=\delta_{ij}$ and $(\delta,\delta)=-1$, the bicharacters and generic doubles agree with $(v_1,v_2,v_3)=(v,v,v^{-2})$, and the all-odd system $B_0$ becomes $(\varepsilon_1-\delta,\varepsilon_2+\delta,-\varepsilon_2+\delta)$. On type $D(2,1)$, choosing the parity lift $\pt(\varepsilon_1)=2$, $\pt(\varepsilon_2)=0$, $\pt(\delta)=1$ matches the lift $\pt(\nu)=\nu_1+\nu_2+\nu_3$ used in \eqref{d:packet}, so all scaling factors agree.

For each ordered simple system $B$, let $\mathsf{R}_{D,B}$ be the induced isomorphism of generic doubles sending simple generators to those with the same indices and $K_\nu\mapsto K_{\mathbf{R}_D\nu}$. Since parities, bicharacters, and denominators $\kappa_i$ agree, both the coefficients in \eqref{conv:reflection-coefficients} and the negative images defined by $\Omega$ agree on both sides. Writing $\mathsf{T}^D$ for the maps \eqref{d:endpoint}--\eqref{d:oemap}, for $B'=\mathbf{r}_iB$ we obtain
\begin{equation}\label{d:osp-reflections}
 \mathsf{R}_{D,B'}\mathsf{T}^D_{i,B}=\mathsf{T}^{\mathrm{osp}}_{i,\mathbf{R}_D B}\mathsf{R}_{D,B}.
\end{equation}
Taking inverses and composing along any reduced expression identifies all positive and negative root vectors by \eqref{conv:rootvectors}; since scaling factors and factorials also agree, $\mathsf{R}_{D,B}$ identifies every prescribed divided power.
% ===============================================================
% ===============================================================
\section{Braid relations and the proof of the main theorem}\label{st:section}

The reflection isomorphisms $\mathsf{T}_{i,B}$ preserve the integral forms by the Construction Theorem, but their composites need not satisfy the braid relations strictly: by Lemma~\ref{ag:diagonal}, the two composites in a braid relation differ by a sign character of $Q$, and the sign can be nontrivial (Example~\ref{ag:signwitness}). Such a sign cannot be removed by conjugating all maps by automorphisms of the algebras $U(B)$, since both sides of a braid relation are conjugated in the same way. Instead we rescale each individual map by a sign character. The characters are determined by a single requirement: after fixing identifications of the classical Lie superalgebras at all simple systems, every rescaled map becomes the identity at $v=1$. This detects the braid defects because they are constant signs; an arbitrary Laurent unit $v^k$ would not be detected at $v=1$.

\begin{theorem}[Braid relations for the integral maps]\label{st:main}
For every family considered in this paper, there are characters $c_{i,B}\colon Q\to\{1,-1\}$ such that the normalized Lusztig isomorphisms $\Tnorm_{i,B}=\psi_{c_{i,B}}\mathsf{T}_{i,B}$ have the following properties.
\begin{enumerate}[label=\textup{(\roman*)}]
\item The two sides of every braid relation define the same algebra isomorphism between the prescribed source and target.
\item The composite attached to a reduced expression depends only on the corresponding Weyl-groupoid morphism. Together with their inverses, these isomorphisms define a functor from the Artin groupoid to the category of superalgebras.
\item Every $\Tnorm_{i,B}$ and its inverse preserve the integral forms and fix the weight idempotents. Root vectors defined with $\Tnorm_{i,B}$ in place of $\mathsf{T}_{i,B}$ in \eqref{conv:rootvectors} differ from the original ones by signs, so the integral forms, their coproduct maps and their specializations are unchanged.
\end{enumerate}
In the one-parameter families, $\Tnorm_{i,B}$ is the unique such rescaling of $\mathsf{T}_{i,B}$ whose classical limit is the identity with respect to the identifications $\Psi_B^{\mathrm{cl}}$ fixed in the proof of Proposition~\ref{st:classical}.
\end{theorem}
\begin{proof}
Part~(i) is Proposition~\ref{st:classical} for the one-parameter families and Proposition~\ref{st:d21} for $D(2,1;\alpha)$. The word theorem \cite[Theorem~29]{HY} then gives~(ii). For (iii), a sign character preserves every homogeneous integral form and commutes with degree-preserving maps (Lemma~\ref{st:characters}), and the integrality of $\mathsf{T}_{i,B}^{\pm1}$ is part~(c) of the Construction Theorem~\ref{core:construction}.
\end{proof}

\subsection{Characters of the root lattice}\label{st:chars-section}

\begin{lemma}[Correction by characters of $Q$]\label{st:characters}
For each edge $e\colon B\to B'$ of the reflection graph, let $\mathsf{T}_e\colon U(B)\to U(B')$ be an isomorphism preserving root degrees in the fixed lattice $Q$. Choose a character $c_e\colon Q\to\A^\times$ and set $\Tnorm_e=\psi_{c_e}\mathsf{T}_e$. For a path $\mathbf p=(e_1,\ldots,e_m)$, put $\mathsf{T}_{\mathbf p}=\mathsf{T}_{e_m}\circ\cdots\circ \mathsf{T}_{e_1}$ and $\Tnorm_{\mathbf p}=\Tnorm_{e_m}\circ\cdots\circ\Tnorm_{e_1}$. Then
\begin{equation}\label{st:characterproduct}
 \Tnorm_{\mathbf p}=\psi_{c_{\mathbf p}}\mathsf{T}_{\mathbf p},\qquad
 c_{\mathbf p}(\gamma)=\prod_{k=1}^m c_{e_k}(\gamma).
\end{equation}
If every $\mathsf{T}_e$ and $\mathsf{T}_e^{-1}$ preserves the homogeneous integral forms, then so do every $\Tnorm_e$ and $\Tnorm_e^{-1}$.
\end{lemma}
\begin{proof}
Because $\mathsf{T}_e$ preserves root degrees, $\mathsf{T}_e\psi_c=\psi_c\mathsf{T}_e$, and composition gives \eqref{st:characterproduct}. The diagonal automorphisms $\psi_{c_e}^{\pm1}$ preserve every homogeneous integral form (Section~\ref{conv:chars}).
\end{proof}

In particular, if two paths with the same source and target satisfy $\mathsf{T}_{\mathbf p}=\psi_\delta \mathsf{T}_{\mathbf p'}$, then $\Tnorm_{\mathbf p}=\psi_{\delta c_{\mathbf p}/c_{\mathbf p'}}\Tnorm_{\mathbf p'}$, and $\Tnorm_{\mathbf p}=\Tnorm_{\mathbf p'}$ if and only if $\delta c_{\mathbf p}=c_{\mathbf p'}$, since the simple roots generate $Q$ and the simple root vectors are nonzero.

\begin{example}[A braid sign]\label{ag:signwitness}
For $A(2,1)=\mathfrak{sl}(3|2)$, order the basis vectors as $(\varepsilon_1,\delta_1,\delta_2,\varepsilon_2,\varepsilon_3)$. The first three simple differences have parities $(1,0,1)$ and Gram matrix
\[
 \begin{pmatrix}0&1&0\\1&-2&1\\0&1&0\end{pmatrix}.
\]
The reflections at $1$ and $3$ commute on simple systems, with common target $B''=(-\alpha_1,\alpha_1+\alpha_2+\alpha_3,-\alpha_3,\alpha_3+\alpha_4)$. Writing $x=E_1^{B''}$, $y=E_2^{B''}$ and $z=E_3^{B''}$ (so $xz=-zx$), put $\mathsf{T}_{31}=\mathsf{T}_{3,\mathbf{r}_1B}\mathsf{T}_{1,B}$ and $\mathsf{T}_{13}=\mathsf{T}_{1,\mathbf{r}_3B}\mathsf{T}_{3,B}$. At the first step $d_2=-1$, and \eqref{ag:oddevenmap} gives $\mathsf{T}_{i,B}(E_2)=-(E_i'E_2'+v^{-1}E_2'E_i')$ for $i=1,3$; the root at $2$ is then odd, and the second step uses \eqref{ag:oddoddmap}. Expanding,
\[
\begin{aligned}
 \mathsf{T}_{31}(E_2)&=-xzy+v^{-1}xyz-v^{-1}zyx+v^{-2}yzx,\\
 \mathsf{T}_{13}(E_2)&=-zxy+v^{-1}zyx-v^{-1}xyz+v^{-2}yxz.
\end{aligned}
\]
Since $xz=-zx$, we get $\mathsf{T}_{31}(E_2)=-\mathsf{T}_{13}(E_2)\ne0$. Thus the two sides of a braid relation of length $2$ differ by a nontrivial sign.
\end{example}

\subsection{The classical normalization}\label{st:classical-section}
Let us first consider a one-parameter family, and in type $A$ the general linear algebra $\mathfrak{gl}(M|N)$ (the special-linear and projective forms use the same maps). By Appendix~\ref{uniform:formal-fibre}, for every ordered simple system $B$ there is a topologically free Hopf superalgebra $U_\hbar(B)$ over $\Q[[\hbar]]$, $\hbar=v-1$, with $U(B)\subset U_\hbar(B)[\hbar^{-1}]$ and $U_\hbar(B)/\hbar U_\hbar(B)\simeq U(\g)$. Write $\g_B$ for the Lie superalgebra of primitive elements of $U_\hbar(B)/\hbar U_\hbar(B)$, and $E_i^{\mathrm{cl}},F_i^{\mathrm{cl}}$ for the images of $E_i,F_i$; the Cartan subalgebra $\mathfrak h\subset\g_B$ is spanned by the images of the logarithmic Cartan generators $H_\lambda$ ($K_\lambda=\exp((\log v)H_\lambda)$), and does not depend on $B$. The reflection maps and their inverses extend to mutually inverse isomorphisms between the algebras $U_\hbar(B)$, and $\Omega_B$ extends to $U_\hbar(B)$ (Appendix~\ref{formal:transport}); we write $\mathsf{T}_{i,B}^{\mathrm{cl}}\colon\g_B\to \g_{\mathbf{r}_iB}$ and $\Omega_B^{\mathrm{cl}}$ for the induced maps at $\hbar=0$.

\begin{lemma}[The classical limit]\label{st:classical-limit}
\leavevmode
\begin{enumerate}[label=\textup{(\alph*)}]
\item The $Q$-grading of $U(B)$ induces a grading $\g_B=\mathfrak h\oplus\bigoplus_{\gamma\in\Phi}\g_{B,\gamma}$ with one-dimensional root spaces, and $E_i^{\mathrm{cl}},F_i^{\mathrm{cl}}$ span $\g_{B,\pm\alpha_i}$.
\item $[E_i^{\mathrm{cl}},F_i^{\mathrm{cl}}]$ is a nonzero element of $\mathfrak h$, and $\Omega_B^{\mathrm{cl}}(E_i^{\mathrm{cl}})=-F_i^{\mathrm{cl}}$, $\Omega_B^{\mathrm{cl}}(F_i^{\mathrm{cl}})=(-1)^{p_i+1}E_i^{\mathrm{cl}}$.
\item $\g_B$ is generated by $\mathfrak h$ and the $E_i^{\mathrm{cl}},F_i^{\mathrm{cl}}$.
\item Each $\mathsf{T}_{i,B}^{\mathrm{cl}}$ is a Lie superalgebra isomorphism preserving $Q$-degrees, fixing $\mathfrak h$ pointwise, and satisfying $\mathsf{T}_{i,B}^{\mathrm{cl}}\Omega_B^{\mathrm{cl}}=\Omega_{\mathbf{r}_iB}^{\mathrm{cl}}\mathsf{T}_{i,B}^{\mathrm{cl}}$.
\end{enumerate}
\end{lemma}
\begin{proof}
By Yamane's PBW theorem for the unscaled formal quantum supergroup $U_\hbar(B)$ (Appendices~\ref{formal:yamane}--\ref{formal:transport}, \cite{Yamane}), the root vectors and logarithmic Cartan generators reduce modulo $\hbar$ to a homogeneous basis of $\g$, which gives (a); here the root spaces of $\mathfrak{gl}(M|N)$ for the $Q$-grading are one-dimensional. By \eqref{conv:defining-relations}, $[E_i,F_i]=(K_i-K_i^{-1})/\kappa_i$ reduces to a nonzero multiple of $H_{\alpha_i}$ (namely $H_{\alpha_i}/d$ with $d=(\alpha_i,\alpha_i)/2$ at an even root, $H_{\alpha_i}$ at an isotropic root and $H_{\alpha_i}/2$ at a nonisotropic odd root), and $H_{\alpha_i}\ne0$ since the image of $\alpha_i$ in $\Lambda$ is nonzero; the formulas for $\Omega_B^{\mathrm{cl}}$ follow from \eqref{conv:omega} at $K_i=1$. For (c), every root vector is a noncommutative polynomial in the $E_i,F_i$ and $K_\lambda^{\pm1}$ with coefficients in $\Q[[\hbar]]$ (Appendix~\ref{formal:transport}), so $U(\g)$ is generated as an associative algebra by $\mathfrak h$ and the $E_i^{\mathrm{cl}},F_i^{\mathrm{cl}}$. If $\mathfrak l$ is the Lie subalgebra generated by these elements, then $U(\g)=U(\mathfrak l)$, and taking primitive elements (in characteristic zero) gives $\g=\mathfrak l$. For (d), the reflection formulas \eqref{conv:reflection} send each simple generator to $-F_iK_i$, to $(-1)^{p_i+1}K_i^{-1}E_i$, or to a braided commutator $r_{ij}\Sigma_m$ (or its image under $\Omega$) with $r_{ij}\in\Q[[\hbar]]$. Since $\chi(\gamma,\eta)\equiv(-1)^{p(\gamma)p(\eta)}\pmod \hbar$, braided commutators reduce to supercommutators, so $\mathsf{T}_{i,B}^{\mathrm{cl}}$ maps the generators of $\g_B$ into $\g_{\mathbf{r}_iB}$; by (c) it restricts to a Lie superalgebra homomorphism, which is bijective because the inverse map behaves in the same way. Finally, $\mathsf{T}_{i,B}$ preserves root degrees, fixes every $K_\lambda$ and hence every $H_\lambda$, and commutes with $\Omega$ by Lemma~\ref{ag:diagonal}.
\end{proof}

\begin{proposition}[Classical normalization]\label{st:classical}
In every one-parameter family, there are characters $c_{i,B}\colon Q\to\{1,-1\}$ such that the maps $\Tnorm_{i,B}=\psi_{c_{i,B}}\mathsf{T}_{i,B}$ satisfy every braid relation strictly on the quantum double.
\end{proposition}
\begin{proof}
Braid relations involve one connected component of the reflection graph at a time; fix such a component and a base point $B_0$ in it. For each $B$ in the component choose a path from $B$ to $B_0$, and let $\Psi_B^{\mathrm{cl}}\colon\g_B\to\g_{B_0}$ be the composite of the classical limits $\mathsf{T}^{\mathrm{cl}}$ of the uncorrected maps along it. By Lemma~\ref{st:classical-limit}(d), $\Psi_B^{\mathrm{cl}}$ preserves $Q$-degrees, fixes $\mathfrak h$ and intertwines $\Omega_B^{\mathrm{cl}}$ with $\Omega_{B_0}^{\mathrm{cl}}$.

For an edge $e\colon B\to B'=\mathbf{r}_iB$, the automorphism $A_e=\Psi_{B'}^{\mathrm{cl}}\mathsf{T}_{i,B}^{\mathrm{cl}}(\Psi_B^{\mathrm{cl}})^{-1}$ of $\g_{B_0}$ has the same three properties. By Lemma~\ref{st:classical-limit}(a), it acts on the simple root vectors of $B_0$ by $A_e(E_j^{\mathrm{cl}})=a_jE_j^{\mathrm{cl}}$ and $A_e(F_j^{\mathrm{cl}})=b_jF_j^{\mathrm{cl}}$. Applying $A_e$ to $[E_j^{\mathrm{cl}},F_j^{\mathrm{cl}}]\in\mathfrak h\setminus\{0\}$ gives $a_jb_j=1$, and applying $A_e\Omega^{\mathrm{cl}}=\Omega^{\mathrm{cl}} A_e$ to $E_j^{\mathrm{cl}}$ gives $a_j=b_j$. Hence $a_j=\pm1$. Let $c_e\colon Q\to\{1,-1\}$ be the character with $c_e(\alpha_j^{B_0})=a_j$ on the simple roots of $B_0$. Then $A_e$ and the diagonal automorphism $\psi_{c_e}^{\mathrm{cl}}$ agree on $\mathfrak h$ and on all $E_j^{\mathrm{cl}},F_j^{\mathrm{cl}}$, so $A_e=\psi_{c_e}^{\mathrm{cl}}$ by Lemma~\ref{st:classical-limit}(c). Put $\Tnorm_{i,B}=\psi_{c_e}\mathsf{T}_{i,B}$. Since $\Psi_B^{\mathrm{cl}}$ preserves degrees and $c_e^2=1$,
\[
 \Psi_{B'}^{\mathrm{cl}}\,\Tnorm_{i,B}^{\mathrm{cl}}\,(\Psi_B^{\mathrm{cl}})^{-1}
 =\psi_{c_e}^{\mathrm{cl}}A_e=\id_{\g_{B_0}}.
\]

Now let $\mathbf p,\mathbf p'$ be the two sides of a braid relation from $B$ to $B''$. By Lemmas~\ref{ag:diagonal} and~\ref{st:characters}, $\Tnorm_{\mathbf p}=\psi_\delta\Tnorm_{\mathbf p'}$ for a character $\delta\colon Q\to\{1,-1\}$. Composing the displayed identities along both paths gives
\[
 \id_{\g_{B_0}}
 =\Psi_{B''}^{\mathrm{cl}}\Tnorm_{\mathbf p}^{\mathrm{cl}}(\Psi_B^{\mathrm{cl}})^{-1}
 =\psi_\delta^{\mathrm{cl}}\,\Psi_{B''}^{\mathrm{cl}}\Tnorm_{\mathbf p'}^{\mathrm{cl}}(\Psi_B^{\mathrm{cl}})^{-1}
 =\psi_\delta^{\mathrm{cl}}.
\]
Since the root vectors $E_j^{\mathrm{cl}}$ of $\g_{B_0}$ are nonzero, $\delta$ is trivial on the simple roots of $B_0$, hence $\delta=1$ and $\Tnorm_{\mathbf p}=\Tnorm_{\mathbf p'}$.
\end{proof}

The classical limit used here is that of the \emph{unscaled} formal quantum supergroup. The degenerate specialization of Section~\ref{core:fibre} could not be used, since there odd--odd brackets vanish and the argument giving $a_jb_j=1$ breaks down at odd simple roots.

\begin{remark}[Compatibility with pure relabelling]\label{st:relabel-compat}
The normalizing sign characters $c_{i,B}$ of Proposition~\ref{st:classical} can be chosen compatibly with the pure relabelling isomorphisms $\mathsf{R}_{\pi,B}$ of Lemma~\ref{core:relabel}, in the sense that $c_{\pi(i),\pi B}=c_{i,B}$ and hence $\Tnorm_{\pi(i),\pi B}=\mathsf{R}_{\pi,\mathbf{r}_iB}\Tnorm_{i,B}\mathsf{R}_{\pi,B}^{-1}$. Indeed, first adjoin the relabelling edges $B\to\pi B$ to the reflection graph, and fix a base point $B_0$ in each connected component of this enlarged graph. For each underlying unordered simple system in the component, choose one ordering $B$ and define $\Psi_B^{\mathrm{cl}}\colon\g_B\to\g_{B_0}$ as the composite of the classical limits $\mathsf{T}^{\mathrm{cl}}$ and $\mathsf{R}^{\mathrm{cl}}$ along a path from $B$ to $B_0$; then define the identification for every other ordering $\pi B$ consistently by $\Psi_{\pi B}^{\mathrm{cl}}\,\mathsf{R}_{\pi,B}^{\mathrm{cl}}=\Psi_B^{\mathrm{cl}}$, where $\mathsf{R}_{\pi,B}^{\mathrm{cl}}\colon\g_B\to\g_{\pi B}$ is the classical limit of $\mathsf{R}_{\pi,B}$. Because $\mathsf{R}_{\pi,B}^{\mathrm{cl}}$ preserves $Q$-degrees, fixes $\mathfrak h$, and intertwines $\Omega^{\mathrm{cl}}$, every $\Psi_{\pi B}^{\mathrm{cl}}$ has the same three properties and common target $\g_{B_0}$, so the proof of Proposition~\ref{st:classical} applies verbatim. Since the uncorrected reflection maps satisfy $\mathsf{T}_{\pi(i),\pi B}=\mathsf{R}_{\pi,\mathbf{r}_iB}\mathsf{T}_{i,B}\mathsf{R}_{\pi,B}^{-1}$, the resulting classical automorphisms $A_e$ at $B$ and $\pi B$ coincide, and hence so do their sign characters. By Proposition~\ref{st:d21}, the same compatibility transfers to $D(2,1;\alpha)$.
\end{remark}

\subsection{The two-parameter family}\label{st:exceptional}

\begin{proposition}[Braid relations in type $D(2,1;\alpha)$]\label{st:d21}
For $D(2,1;\alpha)$, choose the characters $c_{i,B}$ of the corresponding maps for $\mathfrak{osp}(4|2)$ under the identification \eqref{d:osp-reflections}. Then the maps $\Tnorm_{i,B}=\psi_{c_{i,B}}\mathsf{T}_{i,B}$ satisfy every braid relation strictly, over the two-parameter ring and for every rational $\alpha$.
\end{proposition}
\begin{proof}
Work over the two-parameter ring $\mathcal R=\Z[t_1^{\pm1},t_2^{\pm1}]$ of Proposition~\ref{d:basechange}. For two sides $\mathbf p,\mathbf p'$ of a braid relation, Lemmas~\ref{ag:diagonal} and~\ref{st:characters} give $\Tnorm_{\mathbf p}=\psi_\delta\Tnorm_{\mathbf p'}$ for a sign character $\delta$. The base change $t_1,t_2\mapsto v$ of Proposition~\ref{d:basechange} (with $a=b=1$) is integral and intertwines the reflection maps; by \eqref{d:osp-reflections} it carries the maps $\Tnorm_{i,B}$ to the normalized $\mathfrak{osp}(4|2)$ maps of Proposition~\ref{st:classical}, which satisfy the braid relations. Hence $\psi_\delta$ becomes the identity after base change. Since base change maps the PBW basis to a PBW basis, every simple generator has nonzero image, so $\delta=1$. This proves strictness over $\mathcal R$, hence over $\F_{\mathrm{nr}}$, and the base change of Proposition~\ref{d:basechange} gives the rational cases.
\end{proof}

\subsection{Proof of the main theorem}\label{main:proof}
\begin{proof}[Proof of Theorem~\ref{main:theorem}]
For every family, the hypotheses of the Construction Theorem~\ref{core:construction} were verified in Section~\ref{fam:section}, and Proposition~\ref{dot:type-a} supplies the special-linear and projective weight data. The Construction Theorem gives independence of the reduced expression and part (i); it also shows that every $\psi_c\mathsf{T}_{i,B}$ with $c\colon Q\to\A^\times$ identifies the integral forms and fixes the weight idempotents, and that isotropic reflections relate the coproducts by the integral twist. Theorem~\ref{st:main} gives strictness, completing (ii). Part (iii) follows from \eqref{dot:idempotents}--\eqref{dot:coproduct} and Lemma~\ref{conv:lift-change}.
\end{proof}
\section{Graded duality}\label{dual:section}

The halves $L^\pm_\A(B)$ are spanned by divided powers, and at roots of unity their specializations are not generated by the simple root vectors. Their integral graded duals, realized inside the opposite generic halves by the skew pairing of Section~\ref{conv:pairing}, are forms of De Concini--Kac type, spanned by ordinary powers of normalized root vectors. They are used later as the source of the small quantum supergroup and of the Frobenius ideal (Section~\ref{fr:section}), through the canonical tensor $\Theta$, which gives the Drinfeld twist at $v=1$ (Section~\ref{core:evensection}) and controls the Frobenius coproduct, and in the comparison with pre-Nichols algebras (Section~\ref{dual:good}). For ordinary multiparameter quantum groups, integral duality between the divided-power and unrestricted halves is proved in \cite[Proposition~5.5.1 and Remark~5.5.2]{GG}; Angiono and Vay also construct their divided-power halves by integral duality \cite[Definition~3.1 and Proposition~3.2]{AV}.

\subsection{Integral graded duality and PBW bases}\label{dual:conventions}
Fix an ordered simple system $B$ and write $Q_+=Q^+(B)$ and $L^\pm=L^\pm_\A(B)$. Each root-degree component of $L^\pm$ has finite rank over $\A$ (retaining the full $Q$-grading in special-linear and projective type $A$). Following Section~\ref{conv:pairing}, we index the component of $U^-(B)$ of degree $-\eta$ by $\eta\in Q_+$, and define
\begin{equation}\label{dual:exact}
 R^-_\eta=\{y\in U^-_{-\eta}:\langle L^+_\eta,y\rangle\subset\A\},
 \qquad R^-=\bigoplus_{\eta\in Q_+}R^-_\eta,
\end{equation}
and $R^+$ analogously by pairing with $L^-$ in the second argument.

Choose a reduced expression of the longest morphism with source $B$, with root sequence $\beta_1,\ldots,\beta_t$, and let $X_j=X_{\beta_j}$ and $Y_j=X_{-\beta_j}$ be the root vectors of \eqref{conv:rootvectors}, obtained by applying the same composite of inverse reflections to $E_{i_j}$ and $F_{i_j}$. By Lemma~\ref{core:exchange-factors}, $[X_\beta,Y_\beta]=(K_\beta-K_{-\beta})/\kappa_\beta$, and the double relation identifies the coefficient $-1/\kappa_\beta$ of $K_{-\beta}$ with the pairing \cite[Lemma~6.4]{HYDouble}:
\begin{equation}\label{dual:opposite-root}
 \langle X_\beta,Y_\beta\rangle=-1/\kappa_\beta
\end{equation}
(in projective type $A$ we take this coefficient before the central quotient of Proposition~\ref{dot:type-a}, which leaves the root halves and their pairing unchanged). Recall from \eqref{conv:uniform-mixed} that $\kappa_\beta^{\rm int}=\{1\}^{-p(\beta)}\kappa_\beta$, and define the \emph{dual root generators}
\begin{equation}\label{dual:root-generators}
 z^-_\beta=\kappa^{\rm int}_\beta P_{-\beta,1}
          =\kappa_\beta\{1\}^{-\rho(\beta)}Y_\beta,
 \qquad
 z^+_\beta=\kappa^{\rm int}_\beta P_{\beta,1}
          =\kappa_\beta\{1\}^{-\rho(-\beta)}X_\beta.
\end{equation}

\begin{lemma}[PBW bases adapted to the pairing]\label{dual:paired-order}
Let $U^\pm_{\le j}$ be the subalgebras generated by the first $j$ root vectors in the two halves, with $U^\pm_{\le0}=\F$.
\begin{enumerate}[label=\textup{(\alph*)}]
\item For every $j$,
\begin{equation}\label{core:prefix-coproduct}
 \underline\Delta_+(X_j)-1\otimes X_j\in U^+\otimes U^+_{\le j-1},\qquad
 c_\chi \underline\Delta_-(Y_j)-1\otimes Y_j\in U^-\otimes U^-_{\le j-1}.
\end{equation}
\item With $p_i=p(\beta_i)$,
\[
 \langle X_1^{n_1}\cdots X_t^{n_t},Y_1^{m_1}\cdots Y_t^{m_t}\rangle
 =\delta_{\mathbf{n},\mathbf{m}}
 (-1)^{\sum_ip_i\binom{n_i}{2}+\sum_{i<j}p_ip_jn_in_j}
 \prod_i(n_i)_{\chi(\beta_i,\beta_i)}!\,(-\kappa_{\beta_i})^{-n_i}.
\]
\item In $U^-(B)$ the element dual to $P_{\beta,n}$ is
\begin{equation}\label{dual:rootbasis}
 Q_{\beta,n}=
 \frac{f_\beta(n)}{(-1)^{p(\beta)\binom n2}(n)_{\chi(\beta,\beta)}!}
 (-z^-_\beta)^n
 =\begin{cases}
 (-1)^nv_\beta^{-\binom n2}(z^-_\beta)^n,&\beta\text{ even},\\
 (-1)^n(z^-_\beta)^n,&\beta\text{ isotropic odd},\ n\in\{0,1\},\\
 (-1)^{n+\binom n2}v^{\binom n2}(z^-_\beta)^n,&\beta\text{ nonisotropic odd},
 \end{cases}
\end{equation}
and the $\A$-basis of $R^-$ dual to the PBW basis $\{P_{\beta_1,n_1}\cdots P_{\beta_t,n_t}\}$ of $L^+$ is
\begin{equation}\label{dual:PBW}
 Q_{\mathbf{n}}=(-1)^{\sum_{i<j}p_ip_jn_in_j}
           Q_{\beta_1,n_1}\cdots Q_{\beta_t,n_t}.
\end{equation}
In particular, ordered powers of the $z^-_\beta$ (with exponents in $\{0,1\}$ at isotropic roots) form an $\A$-basis of $R^-$. The same formulas with $z^-_\beta$ replaced by $z^+_\beta$ give the basis of $R^+$ dual to the PBW basis of $L^-$.
\end{enumerate}
\end{lemma}
\begin{proof}
(a) For the positive root vectors of Heckenberger and Schneider, \cite[Theorem~6.14, (6.10)]{HS} places the earlier roots in the first tensor factor (their decomposability hypothesis holds by \cite[Theorem~6.15]{HS}). By \eqref{dual:inverse-reflection}, our root vectors are obtained from theirs by word reversal up to scalars, and reversal swaps the two tensor factors by \eqref{core:reversal-coproduct}; this gives the first inclusion, and \eqref{conv:exchange-braided} with Lemma~\ref{core:exchange-factors} gives the second.

(b) Pair $x_0X_j^a$ with $y_0Y_j^b$, where $x_0,y_0$ are monomials in the earlier root vectors. By (a), every right tensor degree in $\underline\Delta_+(x_0X_j^a)$ has the form $k\beta_j+\eta$ with $0\le k\le a$ and $\eta\in\sum_{i<j}\N\beta_i$. Pairing with $Y_j^b$ via \eqref{dual:skew} requires $(b-k)\beta_j=\eta$. In the initial chamber this forces $b\ge k$; in the chamber immediately preceding $j$, $\beta_j$ is positive while all earlier roots are negative, forcing $b\le k$. Hence $b=k\le a$ and $\eta=0$, and interchanging the halves gives $a\le b$. When $a=b$, the power $X_j^a$ must lie in the right tensor factor, which reduces the pairing to $\langle x_0,y_0\rangle\langle X_j^a,Y_j^a\rangle$ up to the Koszul sign of \eqref{conv:tensor-pairing}. For the single-root pairing, by (a), the component of $\underline\Delta_+(X_\beta^n)$ in bidegree $((n-1)\beta,\beta)$ is $(n)_{\chi(\beta,\beta)} X_\beta^{n-1}\otimes X_\beta$, since any other contribution would express $\beta$ as a sum of earlier roots. Pairing with $Y_\beta^{n-1}\otimes Y_\beta$ introduces the sign $(-1)^{(n-1)p(\beta)}$, and induction on $n$ with \eqref{dual:opposite-root} gives $\langle X_\beta^n,Y_\beta^n\rangle =(-1)^{p(\beta)\binom n2}(n)_{\chi(\beta,\beta)}!(-\kappa_\beta)^{-n}$. Induction on $j$ proves (b), the sign $(-1)^{p_ip_jn_in_j}$ coming from tensor evaluation between distinct root factors.

(c) By (b) and \eqref{conv:prescribed}, $\langle P_{\beta,n},Q_{\beta,n}\rangle =(\{1\}^{p(\beta)}\kappa^{\rm int}_\beta/\kappa_\beta)^n=1$, and the displayed simplifications follow from $[n]_{q}!=q^{-\binom n2}(n)_{q^2}!$ and, at a nonisotropic odd root (where $v_\beta=v^{-1}$ and $\chi(\beta,\beta)=-v^{-2}$), $[n]^-_{v^{-1}}!=v^{\binom n2}(n)_{-v^{-2}}!$. Together with (b) this gives the dual basis \eqref{dual:PBW}, and each $Q_{\mathbf{n}}$ is a unit times an ordered product of powers of the $z^-_\beta$. For $R^+$, the same computation applies with the roles of the halves interchanged.
\end{proof}

\begin{theorem}[Perfect integral graded duality]\label{dual:perfect}
The lattice $R^\mp$ defined by \eqref{dual:exact} is a braided Hopf $\A$-algebra generated by the elements $z^\mp_\beta$ of \eqref{dual:root-generators}, with PBW basis \eqref{dual:PBW}, free of finite rank in each root degree. Under the braided coopposite convention \eqref{dual:skew}, the skew pairing induces mutually inverse graded dualities between $L^\pm$ and $R^\mp$.

Moreover, $R^\mp$ does not depend on the reduced expression, and for every ordinary commutative $\A$-algebra $A'$ (including nonflat scalar extensions) the specialized pairing is perfect in each degree, giving
\[
 A'\otimes_\A R^\mp
       \simeq\bigoplus_\eta
           \operatorname{Hom}_{A'}(A'\otimes_\A L^\pm_\eta,A'),
\]
where $\operatorname{Hom}$ is taken after forgetting parity and its $\eta$-summand is assigned parity $p(\eta)$.
\end{theorem}
\begin{proof}
By Theorem~\ref{main:theorem} and Lemma~\ref{uniform:antipode}, $L^\pm$ is a braided Hopf $\A$-algebra with bijective antipode and a finite PBW basis in each root degree. By \eqref{dual:exact}, the nondegenerate generic pairing identifies $R^\mp_\eta$ with $\operatorname{Hom}_\A(L^\pm_\eta,\A)$. In dual PBW bases, \eqref{dual:skew} transposes multiplication and coproduct; since braiding coefficients are units and each $\eta\in Q_+$ has finitely many decompositions $\eta=\eta_1+\eta_2$ in $Q_+$, the transposed coproduct lands in the algebraic tensor product. By \eqref{conv:paired-antipodes} the braided antipode of the opposite half and its inverse preserve $R^\mp$. Each finite free component identifies with its double dual, and its dual basis remains dual after arbitrary base change. By Lemma~\ref{dual:paired-order}(c), the $z^\mp_\beta$ generate $R^\mp$. Independence of the reduced expression follows from \eqref{dual:exact} and the independence of $L^\pm$.
\end{proof}

We call $R^\pm$ the \emph{De Concini--Kac forms} associated with the pairing (compare the unrestricted forms in \cite{DK}).

\begin{remark}
Scalar extension is applied to the free lattices themselves and need not preserve the inclusion $R^\mp\subset L^\mp$: at an even root, $(z^-_\beta)^N=(\kappa_\beta^{\rm int})^N[N]_{v_\beta}!\,P_{-\beta,N}$ may map to zero in $L^-$ after specialization while remaining a basis element of the specialized $R^-$. The matching of product orders in Lemma~\ref{dual:paired-order} is essential: for two connected isotropic simple roots with $\chi(\alpha_1,\alpha_2)=-q$, put $c=(q-q^{-1})/\{1\}$, $X=(E_2E_1+qE_1E_2)/c$ and $Y=-q^{-1}(F_2F_1+qF_1F_2)/c$; the bases $(E_1E_2,X)$ and $(F_1F_2,Y)$ of degree $\alpha_1+\alpha_2$ pair diagonally, but in the opposite product order one finds $\langle X,F_2F_1\rangle=q/\{1\}\ne0$.
\end{remark}
\subsection{The canonical tensor}\label{dual:canonical}
The dual PBW bases of Theorem~\ref{dual:perfect} assemble into the canonical tensor $\Theta$ (the quasi-$R$-matrix of $U(B)$) in the root-degree completion. Its intertwining identity with the coproduct is used both to build the Drinfeld twist at $v=1$ (Section~\ref{core:evensection}) and to control the Frobenius coproduct (Section~\ref{fr:small-image}).

Choose homogeneous dual $\A$-bases $\{a_{\gamma,t}\}$ of $L^+_\gamma$ and $\{a^*_{\gamma,t}\}$ of $R^-_\gamma$, and set
\begin{equation}\label{fr:canonical-tensor}
 \Theta_\gamma=(-1)^{p(\gamma)}
       \sum_t a_{\gamma,t}\otimes a^*_{\gamma,t},\qquad
 \Theta=\sum_{\gamma\in Q_+}\Theta_\gamma,\qquad \Theta_0=1,
\end{equation}
summed in the completion by the two root degrees. For homogeneous $x,y$ of root degrees $\gamma,\delta$, define the toral automorphism
\begin{equation}\label{fr:toral-conjugation}
 \mathsf C(x\otimes y)
   =b(\gamma,\delta)\,xK_\delta\otimes yK_\gamma.
\end{equation}
Toral commutation shows that $\mathsf C$ is an algebra automorphism preserving every integral weight component.

\begin{proposition}[Canonical tensor identity]\label{dual:canonical-prop}
In the root-degree completion of $U(B)\otimes U(B)$, the canonical tensor $\Theta$ satisfies
\begin{equation}\label{fr:canonical}
 \Theta\,\mathsf C^{-1}(\Delta x)=(c_{\mathrm s}\Delta x)\Theta
\end{equation}
for all $x\in U(B)$, and hence (after evaluation) on every integral weight component.
\end{proposition}
\begin{proof}
Since $\mathsf C^{-1}\circ\Delta$ and $c_{\mathrm s}\circ\Delta$ are algebra homomorphisms, the elements $x$ satisfying \eqref{fr:canonical} form a unital subalgebra of $U(B)$. It therefore suffices to check \eqref{fr:canonical} on the generators $K_\lambda$, $E_i$, and $F_i$. For $K_\lambda$ this holds because every $\Theta_\gamma$ has total root degree zero. On $E_i$ and $F_i$, \eqref{fr:toral-conjugation} gives
\[
 \mathsf C^{-1}(\Delta E_i)=E_i\otimes K_i^{-1}+1\otimes E_i,\qquad
 \mathsf C^{-1}(\Delta F_i)=F_i\otimes1+K_i\otimes F_i.
\]
Comparing homogeneous components of \eqref{fr:canonical} therefore reduces to the commutator identities
\[
 \begin{split}
 [1\otimes E_i,\Theta_\gamma]
  &=\Theta_{\gamma-\alpha_i}(E_i\otimes K_i^{-1})
      -(E_i\otimes K_i)\Theta_{\gamma-\alpha_i},\\
 [\Theta_\gamma,F_i\otimes1]
  &=(K_i^{-1}\otimes F_i)\Theta_{\gamma-\alpha_i}
      -\Theta_{\gamma-\alpha_i}(K_i\otimes F_i),
 \end{split}
\]
with $\Theta_\eta=0$ for $\eta\notin Q_+$. Pairing the first tensor factor of the first identity with an arbitrary element of $U^-_{-\gamma}$, and the second tensor factor of the second identity with an arbitrary element of $U^+_\gamma$, reduces the identities to the skew-pairing rules \eqref{dual:skew} and the mixed relations of the double. Nondegeneracy in the paired root degree proves both identities. This is the dual-basis calculation of \cite[Lemma~3.3]{AYR}, with the tensor pairing \eqref{conv:tensor-pairing}. Summing over $\gamma\in Q_+$ proves \eqref{fr:canonical}.
\end{proof}
% ===============================================================
\section{Specialization at one and parameter signs}\label{core:fibre}

This section proves Theorem~\ref{intro:A}(3)--(4). Over $R=\Z[1/2]$ we identify the specialization of $\dot\Dc_\A(B)$ at one with the modified Kostant form of $\gdeg$, with coproducts related by an explicit finite Drinfeld twist (Theorem~\ref{core:pbwfibre}); independently, directly over $\A$, we compare $v$ and $-v$ by a semilinear isomorphism and a diagonal twist (Theorem~\ref{dot:sign}).
\subsection{The classical integral form}\label{core:kostant}
We first describe the classical object that will turn out to be the specialization. Keep the weight lattice $X$ of Section~\ref{conv:bg} fixed (no change of weight data is needed for specialization at one). It determines the classical Cartan lattice $\mathfrak h_\Z=X^*=\operatorname{Hom}_\Z(X,\Z)$, where $h\in\mathfrak h_\Z$ acts on weight $\mu\in X$ by the integer $h(\mu)$, the even coroots lie in $\mathfrak h_\Z$, and each root $\gamma\in Q$ has weight $j(\gamma)\in X$. Using the split rational form of $\g_{\bar0}$ and its standard odd module from Table~\ref{main:pairs}, fix a Chevalley basis of $\g_{\bar0}$ and a standard lattice in each irreducible summand of $\g_{\bar1}$ stable under the even root divided powers; denote its extension to $R=\Z[1/2]$ by $V_R$.

Let $\mathcal K_R(\gdeg)\subset U(\gdeg_\Q)$ be the $R$-subalgebra generated by the even root divided powers, $V_R$, and the binomial Cartan algebra
\begin{equation}\label{core:binomial-cartan}
 \operatorname{Bin}_R(\mathfrak h_\Z)
 =R\left[\binom hn:h\in\mathfrak h_\Z,\ n\ge0\right]
 \subset U(\mathfrak h_\Q).
\end{equation}
This is the Kostant form for our weight data (compare \cite[Definition~4.1.3 and Remark~4.1.4]{FG}; note that $X^*$ need not coincide with the even coroot lattice). Its PBW basis consists of even divided powers, odd factors with exponents $0,1$, and Cartan binomials, and its coproduct is primitive on $\gdeg_\Q$.

Its modified form $\dot{\mathcal K}_R(\gdeg)\subset\dot U(\gdeg_\Q)$ carries the same weight idempotents $1_\mu$ ($\mu\in X$) and root-shift relations as in Section~\ref{conv:bg}, with Cartan relations
\begin{equation}\label{core:kostant-weights}
 \binom hn1_\mu=\binom{h(\mu)}n1_\mu
 \qquad(h\in\mathfrak h_\Z,\ n\ge0,\ \mu\in X).
\end{equation}
Equivalently, $\dot{\mathcal K}_R(\gdeg)$ is the $R$-span of the corresponding root PBW monomials with a weight idempotent between the negative and positive factors; after extending scalars to $\Q$ or $\C$, it is the usual modified enveloping superalgebra $\dot U(\gdeg)$.

\begin{theorem}[The Kostant specialization]\label{core:pbwfibre}
Set $R=\Z[1/2]$ and $\dot\Dc_{1,R}(B)=R\otimes_{\varphi_1,\A}\dot\Dc_\A(B)$. There is a $Q$-graded superalgebra isomorphism
\begin{equation}\label{core:kostant-isomorphism}
 \dot\Dc_{1,R}(B)\simeq\dot{\mathcal K}_R(\gdeg)
\end{equation}
fixing the weight idempotents and Cartan action. It becomes compatible with the coproduct, counit, and antipode after applying a Drinfeld twist $F$ on the left. Explicitly, put $x_\beta=\overline{P_{\beta,1}}$ and $y_\beta=\overline{P_{-\beta,1}}$ for each positive odd root $\beta\in\Phi^+_{\bar1}$, and set
\begin{equation}\label{dot:finite-twist}
 \begin{split}
 c_\beta^{\mathrm{cl}}&=\varphi_1(\kappa_\beta^{\rm int}),\qquad
 r_0=\sum_{\beta\in\Phi^+_{\bar1}}c_\beta^{\mathrm{cl}} x_\beta\otimes y_\beta,\\
 F&=\exp(r_0/2)
   =\prod_{\beta\in\Phi^+_{\bar1}}
       \left(1+\frac{c_\beta^{\mathrm{cl}}}{2}x_\beta\otimes y_\beta\right),
 \end{split}
\end{equation}
where $\kappa_\beta^{\rm int}$ is defined in \eqref{conv:uniform-mixed} (so $c_\beta^{\mathrm{cl}}=1$ at isotropic roots and $c_\beta^{\mathrm{cl}}=2$ at nonisotropic odd roots). Here the root operators act as multiplier families on weight modules; in particular, $F$ acts by a finite sum on every tensor product of weight modules, and $F=1$ in the purely even case.
\end{theorem}

\paragraph{Plan of the proof.}
The proof of Theorem~\ref{core:pbwfibre} proceeds in five stages:
\begin{enumerate}[label=\textup{(\arabic*)},leftmargin=2.2em,itemsep=2pt]
\item At a nonisotropic odd root $\beta$, $\overline{P_{\beta,1}}^{\,2}=0$ while $\overline{P_{\beta,2}}$ supplies the even divided powers at $2\beta$ (Section~\ref{core:nonisotropicsection}).
\item Drinfeld's prime construction bounds the $\hbar$-adic orders of scaled brackets and coproducts, showing that at $\hbar=0$ odd--odd brackets vanish, even--even brackets agree with those of $\g_{\bar0}$ modulo quadratic expressions in odd generators, and the coproduct defect of an even generator lies in the tensor square of the odd span (Sections~\ref{core:brackets-section}--\ref{uniform:direct-rho}).
\item Freeness of the PBW bases descends these bounds to $R$ and identifies the integral root lattices with the classical ones (Section~\ref{core:integral-roots}).
\item The antipode correction $x^\sharp=(x-Sx)/2$ removes the quadratic odd error in even--even brackets without changing the integral form, and makes the coproduct defect antisymmetric (Section~\ref{core:antipode-section}).
\item At $v=1$ the canonical tensor becomes $\Theta_1=\exp(r_0)$, and $F=\exp(r_0/2)$ cancels this antisymmetric defect (Section~\ref{core:evensection}).
\end{enumerate}
Inversion of $2$ is used in stage~(3) (odd-string products), in stage~(4) (the average $(x-Sx)/2$ and the divided-power correction formulas), and in stage~(5) (the factor $1/2$ in $F$).

\subsection{A nonisotropic odd root and its double}
\label{core:nonisotropicsection}
This is stage (1) of the proof. At a nonisotropic odd root the first divided power squares to $\{1\}$ times the second, so after specialization the odd generator squares to zero while the second divided power survives as an even generator at $2\beta$. We use the divided powers of \eqref{conv:divided} for both signs in types $B(m,n)$ and $G(3)$. For $j\ge0$, set
\[
 O_j=\frac{v^{2j+1}+v^{-2j-1}}{v+v^{-1}}
     =\sum_{r=0}^{2j}(-1)^r v^{2j-2r}.
\]
By Section~\ref{conv:qnumbers}, $[2j]^-_{v^{-1}}=\{1\}\,[j]_{v^2}$ and $[2j+1]^-_{v^{-1}}=O_j$; in particular, $[2]^-_{v^{-1}}=\{1\}$ and $O_j(1)=1$.

\begin{lemma}[The even root $2\beta$]\label{core:nonisotropic}
For all $k\ge0$ and $a\in\{0,1\}$,
\begin{equation}\label{core:factorial}
 [2k+a]^-_{v^{-1}}!=\{1\}^k\,[k]_{v^2}!
       \prod_{j=0}^{k-1+a}O_j.
\end{equation}
Suppose an integral form contains the signed divided powers $X^{[n]}=X^n/[n]^-_{v^{-1}}!$ ($n\ge0$) of an element $X$ (in applications, $X=P_{\beta,1}$ at a nonisotropic odd root $\beta$), and set $C=X^{[2]}=X^2/\{1\}$. Writing bars for images after specialization at $v=1$ over a torsion-free $\Z$-algebra, we have
\begin{equation}\label{core:classical-doubled-powers}
 k!\,\overline{X^{[2k+a]}}
     =\overline C^{\,k}\overline X^{\,a},
 \qquad \overline X^2=0.
\end{equation}
In the rational extension, this identifies $\overline{X^{[2k]}}$ with $\overline C^{\,(k)}$ and $\overline{X^{[2k+1]}}$ with $\overline C^{\,(k)}\overline X$; hence the specialized PBW factors are the even divided powers at $2\beta$ followed by an odd factor of exponent $0$ or $1$.
\end{lemma}
\begin{proof}
Separating even and odd factors via $[2j]^-_{v^{-1}}=\{1\}[j]_{v^2}$ and $[2j+1]^-_{v^{-1}}=O_j$ yields \eqref{core:factorial}. From $X^2=\{1\}C$, we obtain the integral identity
\[
 [k]_{v^2}!\left(\prod_{j=0}^{k-1+a}O_j\right)
           X^{[2k+a]}=C^kX^a,
\]
whose specialization at $v=1$ gives \eqref{core:classical-doubled-powers}, while $X^2=\{1\}C$ specializes to $\overline X^2=0$. Division by $k!$ occurs only in the rational extension; the integral divided power is the specialized PBW element itself.
\end{proof}

\subsection{Controlling brackets and coproducts}\label{core:brackets-section}
This subsection and the next carry out stage (2). To determine which terms in the brackets and coproducts survive after scaling root vectors by $\{1\}^{\rho(\gamma)}$ and specializing at $1$, we adapt Drinfeld's prime construction and the estimates of \cite[Lemma~2.5, Proposition~2.6 and Lemma~3.3]{GavQDP} to the super setting. All completions in this subsection are $\hbar$-adic.

\begin{lemma}[A bound from iterated coproducts]\label{uniform:prime}
Let $k$ be a field of characteristic zero and $H$ a topologically free Hopf $k[[\hbar]]$-superalgebra such that $H/\hbar H\simeq U(\g)$ as Hopf $k$-superalgebras. Write $\varepsilon$ for the counit, $1\varepsilon$ for the map $a\mapsto\varepsilon(a)1$, and $\Delta^{(j)}$ for the $j$-fold coproduct, and define
\[
 \delta_j=(\id-1\varepsilon)^{\otimes j}\Delta^{(j)},\qquad
 H'=\{a:\delta_j(a)\in \hbar^jH^{\widehat\otimes j}
                       \text{ for all }j\ge1\}.
\]
Then $H'$ is an $\hbar$-adically closed $k[[\hbar]]$-subalgebra of $H$ satisfying $[H',H']\subset \hbar H'$.

Suppose further that counit-zero homogeneous elements $\xi_1,\ldots,\xi_d$ reduce to a basis of $\g$, their ordered super PBW monomials $\xi^{\mathbf{a}}=\xi_1^{a_1}\cdots\xi_d^{a_d}$ ($a_i\in\N$ for even $\xi_i$, $a_i\in\{0,1\}$ for odd $\xi_i$) form a topological $k[[\hbar]]$-basis of $H$, and $\hbar\xi_i\in H'$ for every $i$. With PBW length $|\mathbf{a}|=\sum_i a_i$, we have
\[
 H'=\left\{\sum_{\mathbf{a}}b_{\mathbf{a}}\xi^{\mathbf{a}}:
                         b_{\mathbf{a}}\in \hbar^{|\mathbf{a}|}k[[\hbar]]\right\},
\]
where all sums are restricted (having finite PBW support modulo each $\hbar^n$). Every generator---including an even generator at a doubled odd root---has PBW length $1$. In particular, the coefficient of a monomial of length $l$ in $[\xi_i,\xi_j]$ (or in any $Y$ with $\hbar Y\in H'$) has $\hbar$-adic order at least $l-1$, and the coefficient of $\xi^{\mathbf{a}}\otimes\xi^{\mathbf{b}}$ in $\Delta(\xi_i)$ has $\hbar$-adic order at least $|\mathbf{a}|+|\mathbf{b}|-1$.
\end{lemma}
\begin{proof}
For $a,b\in H'$, expand $\delta_j(ab)$ over subsets $I,J$ of tensor positions receiving an augmentation-ideal factor from $a,b$. Since $I\cup J$ covers all $j$ positions, each term has $\hbar$-adic order at least $|I|+|J|\ge j$, so $H'$ is an algebra. In the supercommutator $[a,b]$, the terms with $I\cap J=\varnothing$ cancel and every remaining term has order at least $j+1$; the $j=1$ case allows division by $\hbar$, and torsion-freeness yields $[H',H']\subset \hbar H'$. Clearly $H'$ is $\hbar$-adically closed.

Let $D$ denote the displayed set of restricted PBW series. Products of the elements $\hbar\xi_i$ and $\hbar$-adic closure give $D\subset H'$. Conversely, in the classical enveloping superalgebra $U(\g)$ with PBW filtration $F_r$, we have $\ker\delta_{r+1}=F_r$: on the associated graded supersymmetric algebra, multiplication after $\delta_j$ acts in degree $l$ by the number of surjections from an $l$-element set onto a $j$-element set (the two Koszul signs cancel), which is nonzero for $l\ge j$ while $\delta_j$ vanishes in degrees below $j$. Now take $a\in H'$ and subtract its scalar reduction; if $a-b_{r-1}=\hbar^rc$ with $b_{r-1}\in D$, the condition on $\delta_{r+1}$ forces $\bar c\in F_r$, so choosing a PBW lift $z_r$ of degree at most $r$ gives $\hbar^rz_r\in D$ and improves the approximation modulo $\hbar^{r+1}$. Completeness gives $a\in D$. Applying $[H',H']\subset \hbar H'$ to $\hbar\xi_i,\hbar\xi_j$ and dividing by $\hbar$ shows $\hbar[\xi_i,\xi_j]\in H'$, yielding the coefficient bounds from $D$.

For the coproduct bound, put $\delta_0=\varepsilon$ and consider the condition $(\delta_r\otimes\delta_s)(a)\in \hbar^{r+s}$ for all $r,s\ge0$ on a tensor $a$. The same approximation argument in two tensor factors shows this holds precisely when the coefficient of $\xi^{\mathbf{a}}\otimes\xi^{\mathbf{b}}$ has order at least $|\mathbf{a}|+|\mathbf{b}|$ (classically, the intersection of kernels with $r+s>n$ is the total PBW filtration of degree at most $n$). By coassociativity, $(\delta_r\otimes\delta_s)\Delta(a)=\delta_{r+s}(a)$; applying this to $a=\hbar\xi_i$ proves the bound for $\Delta(\xi_i)$.
\end{proof}

\subsection{The scaled classical algebra}\label{uniform:direct-rho}
By Appendix~\ref{uniform:formal-fibre}, for each one-parameter family there is a topologically free Hopf superalgebra $U_\hbar(B)$ over $\Q[[\hbar]]$ ($\hbar=v-1$), obtained from Yamane's formal quantum supergroup \cite{Yamane}, such that $U_\hbar(B)/\hbar U_\hbar(B)\simeq U(\g)$ and $U(B)$ embeds into $U_\hbar(B)[\hbar^{-1}]$ (with reflection maps and $\Omega$ extending to $U_\hbar(B)$). We apply Lemma~\ref{uniform:prime} to $H=U_\hbar(B)$ (first in the one-parameter families, and then for $D(2,1;\alpha)$ at the end of the subsection) to obtain the rational bracket and coproduct support at $v=1$.

Take logarithmic primitive Cartan generators $H_a$ defined by $K_\lambda=\exp((\log v)H_\lambda)$. Together with the unscaled root vectors and the vectors $X_\beta^2$ at doubled odd roots, they form a finite homogeneous list $(\xi_i)$ reducing to a basis of the split rational form of $\g$, whose ordered super PBW monomials form a topological $\Q[[\hbar]]$-basis of $H$. We have $\hbar H_a,\hbar E_i,\hbar F_i,K_\lambda^{\pm1}\in H'$, and for homogeneous $a,b\in H'$ with $u\equiv(-1)^{p(a)p(b)}\pmod \hbar$,
\[
 \frac{ab-uba}{\hbar}
 =\frac{[a,b]}{\hbar}-\frac{u-(-1)^{p(a)p(b)}}{\hbar}\,ba\in H'.
\]
Since reflection strings use this operation, multiplication, and regular scalar coefficients (and $\hbar F_iK_i$ at the reflecting node, with inverse reflections reversing strings with the same signs modulo $\hbar$), induction along a reduced expression gives $\hbar X_\gamma\in H'$ for every root vector of either sign, as well as $\hbar X_\beta^2=[\hbar X_\beta,\hbar X_\beta]/(2\hbar)\in H'$ at nonisotropic odd roots.

Now put $x_i=\{1\}^{\rho(\gamma_i)}\xi_i$ (where $\gamma_i=|\xi_i|$, $p_i=p(\xi_i)$, and $\rho(0)=0$ on the Cartan). For a monomial with $e$ even and $o$ odd factors, additivity of $\pt$ shifts the scaling exponent by $(p_i+p_j-o)/2$ in $[x_i,x_j]$ and by $(p_i-o)/2$ in $\Delta(x_i)$, so Lemma~\ref{uniform:prime} gives the $\hbar$-adic order lower bounds
\begin{equation}\label{dot:classical-orders}
 \begin{array}{ll}
 [x_i,x_j]:&e+(o+p_i+p_j)/2-1,\\
 \Delta(x_i):&e+(o+p_i)/2-1,
 \end{array}
\end{equation}
counting factors across both tensor legs in the second row.

In each fixed total $Q$-degree, take the restricted $\Q[[\hbar]]$-span of ordered monomials in the $x_i$ with polynomial Cartan factors (finite PBW support modulo each $\hbar^n$). Because the number of odd factors is bounded in a fixed degree, only finitely many shifts of $\hbar$-adic order occur, so this span embeds in $H[\hbar^{-1}]$. The first bound in \eqref{dot:classical-orders} makes it an algebra: modulo $\hbar$, assigning even generators degree $1$ and odd generators degree $0$, every commutation correction lowers filtration degree while a leading swap lowers inversions; modulo $\hbar^{n+1}$, remaining terms carry an extra factor of $\hbar$, giving closure by induction on $n$. Likewise, the second bound in \eqref{dot:classical-orders} gives an integral coproduct.

Let $\mathcal C$ be the reduction at $\hbar=0$, with Cartan subalgebra $\Q[H_a]$, odd span $V$, and even root-and-Cartan span $L_0$. Scalar terms in commutators vanish by the counit. The first bound in \eqref{dot:classical-orders} leaves precisely
\begin{equation}\label{core:finitebrackets}
 [V,V]=0,\qquad [L_0,V]\subset V,\qquad
 [L_0,L_0]\subset L_0+\bigwedge^2V,
\end{equation}
where the surviving linear coefficients are the classical ones (having scaling exponent zero); hence $(L_0+\bigwedge^2V)/\bigwedge^2V=\g_{\bar0,\Q}$ with its usual action on $V=\g_{\bar1,\Q}$. Because each reduced coproduct term has a nonconstant factor in each leg, the second bound allows an order-zero term only when $x$ is even and both factors are odd, giving
\begin{equation}\label{dot:classical-coproducts}
 \Delta(u)=u\otimes1+1\otimes u\quad(u\in V),
 \qquad
 \Delta(x)-x\otimes1-1\otimes x\in V\otimes V\quad(x\in L_0),
\end{equation}
with all original Cartan generators remaining primitive.

To recover the modified specialization, place Cartan factors on the right and impose $H_a1_\mu=\mu(H_a)1_\mu$ ($\mu\in X$). Since even factorials are units in $\Q[[\hbar]]$ and Lemma~\ref{core:nonisotropic} handles nonisotropic odd roots via $P_{\beta,2}=\{1\}^{\rho(2\beta)}X_\beta^2$, the completion agrees with the completed PBW span $\dot\Dc_\A(B)1_\mu$ of Theorem~\ref{main:theorem} over $\Q[[\hbar]]$; reducing modulo $\hbar$ gives
\begin{equation}\label{dot:classical-evaluation}
 \Q\otimes_{\varphi_1,\A}\dot\Dc_\A(B)=\dot{\mathcal C},
 \qquad H_a1_\mu=\mu(H_a)1_\mu,
\end{equation}
retaining the full $Q$-grading (including when distinct root degrees share a projective weight).

For $D(2,1;\alpha)$, Proposition~\ref{d:basechange} identifies the specialization at $v_1=v_2=v_3=1$ with that obtained via $(v_1,v_2,v_3)=(v,v,v^{-2})$, which Section~\ref{d:osp-root-comparison} identifies with $\mathfrak{osp}(4|2)$ (matching the bicharacter \eqref{d:bichar}, root strings, divided powers, and weight evaluations $\operatorname{ev}_\mu(K_{2w_a})=v_a^{\mu_a}$). Applying the formal calculation above therefore proves \eqref{core:finitebrackets}--\eqref{dot:classical-evaluation} for $D(2,1;\alpha)$ as well.

\subsection{Integral root normalizations}\label{core:integral-roots}
This is stage (3). We now pass from $\Q$ to $R=\Z[1/2]$. Set $L^\pm_{1,R}=R\otimes_{\varphi_1,\A}L^\pm_\A(B)$. Because the specialized braiding is the super sign, $\underline\Delta_\pm$ make $L^\pm_{1,R}$ Hopf superalgebras over $R$, embedded in their rational extensions via their free PBW bases. Let $V_R^\pm$ be the $R$-spans of the odd root generators and set $V_R^{\rm PBW}=V_R^-\oplus V_R^+$. For every even root $\gamma$, write $x_\gamma=\overline{P_{\gamma,1}}$ if $\gamma$ is reduced and $x_\gamma=\overline{P_{\beta,2}}$ if $\gamma=2\beta$ with $\beta$ odd (Lemma~\ref{core:nonisotropic} identifies the specialized factors at $2\beta$ with the divided powers of $x_{2\beta}$).

Because the root PBW spans and their tensor products are free over $R$ and the coproduct maps are integral (Theorem~\ref{main:theorem}), any coefficient vanishing over $\Q$ vanishes over $R$; hence the support statements \eqref{core:finitebrackets} and \eqref{dot:classical-coproducts} hold over $R$ (for a linear Cartan term, its evaluations on $X$ determine an element of $R\otimes\mathfrak h_\Z$).

\begin{lemma}[Comparison with the classical root lattices]
\label{core:chevalley-normalization}
The quotient of $L^\pm_{1,R}$ by the ideal generated by its odd root generators is the corresponding positive or negative Kostant form of $\g_{\bar0}$. Under this identification, each $x_\gamma$ maps to a Chevalley root vector up to a unit of $R$. Moreover, the action of the even part identifies $V_R^{\rm PBW}$ with the standard odd lattice $V_R$ of Section~\ref{core:kostant}.
\end{lemma}
\begin{proof}
We first reorder the PBW basis of each half to place odd factors before even factors. For an even root operator $x$, set $C(x)=\Delta x-x\otimes1-1\otimes x$. Writing $\operatorname{mult}\colon a\otimes b\mapsto ab$ for multiplication, the antipode axiom gives $Sx=-x+\operatorname{mult}C(x)$. Because $C(x)$ is a tensor of odd vectors and odd vectors anticommute, the Hopf adjoint action of $x$ on an odd vector $u$ equals $[x,u]$. The adjoint action of $x^{(n)}$ is integral and equals $(\ad x)^n/n!$ over $\Q$, mapping $u$ into the rational span of the odd root generators and hence into $V_R^\pm$ by PBW freeness. Thus the reordering identity
\begin{equation}\label{core:odd-reordering}
 x^{(n)}u=\sum_{a=0}^n\frac{(\ad x)^a(u)}{a!}\,x^{(n-a)}
\end{equation}
has coefficients in $R$, giving an invertible triangular change to an odd-first PBW basis. By \eqref{core:finitebrackets}, multiplication never decreases the number of odd factors, so the ideal generated by the odd vectors is precisely the span of monomials containing an odd factor, and the quotient is free on the even divided-power PBW basis.

We identify this quotient on generators. At an even simple root, the rank-one relation gives the usual coroot; at the sum of two connected isotropic roots, \eqref{ag:PN} gives the Chevalley pair $\overline p_{ij},-\overline n_{ij}$. At a doubled odd root $2\beta$, take paired root vectors $e=P_{\beta,1}$, $f=P_{-\beta,1}$, and $K=K_\beta$ (from the same reduced expression), and use $\{1\}=v-v^{-1}$ and $[2]=v+v^{-1}$, with normalized relation $ef+fe=(K-K^{-1})/[2]$. Setting $E=e^2/\{1\}$, $G=f^2/\{1\}$, and $A_K=(vK+v^{-1}K^{-1})/[2]$, the rank-one relations give
\[
 [E,G]=\frac{A_K(K-K^{-1})}{\{1\}[2]}-\frac{K-K^{-1}}{[2]}\,fe.
\]
On weight $\mu$ (where if $K$ acts by $v^{-2b}$ then $h_{2\beta}(\mu)=b$), this specializes to $-h_{2\beta}(\mu)$, giving the Chevalley pair $\overline E,-\overline G$ and identifying the coroot action at every weight.

By the generator lists in Sections~\ref{ag:seed}, \ref{b:seed}, \ref{ag:g3allobjects}, and~\ref{d:halves}, the quotient contains all ordinary simple even divided powers (connected isotropic pairs supply the missing even simple roots in types $A,C,D$; $x+y,a,x+z,y+z$ in $F(4)$; the rank-two Levi subsystems including the short and doubled odd roots in type $B$; $\alpha_2,\alpha_3,2\delta$ in $G(3)$; and the three sums of pairs of odd simple roots in $D(2,1;\alpha)$), with signs fixed by the rank-one formulas above and \eqref{local:short-cross}. Thus the quotient and the ordinary Kostant half are subalgebras of the same rational enveloping algebra generated by the same simple divided powers, so they coincide. For any nonsimple even root, both the PBW root line in the quotient and the Chevalley root line equal the intersection with the same rational primitive root space, so their generators differ by a unit of $R$. Integral reflection isomorphisms and their inverses preserve the odd ideal by parity and transport this conclusion to every simple system.

Finally, the same adjoint calculation on modified weight components shows that the even divided powers preserve $V_R^{\rm PBW}$. Each irreducible odd summand in Table~\ref{main:pairs} has one-dimensional root-degree spaces, and its simple even root strings have highest weight $m\le2$. On a string of highest weight $m$, adjacent raising and lowering coefficients have product $(a+1)(m-a)\in\{1,2\}\subset R^\times$, both in $V_R^{\rm PBW}$ and in $V_R$. Any rational module isomorphism is diagonal on root-degree spaces with unit ratios between adjacent entries; since the root-string graph of each irreducible summand is connected, rescaling on one root line makes it an $R$-linear isomorphism (treating the two summands in types $A,C$ separately and keeping the full $Q$-grading in projective type $A$).
\end{proof}

\subsection{Correcting the even generators}\label{core:antipode-section}
This is stage (4). We now remove the quadratic odd error in the even--even brackets via the antipode. Inside the rational algebra $\mathcal C$ of Section~\ref{uniform:direct-rho}, let $L_R$ be the $R$-span of the even root operators $x_\gamma$ and the Cartan lattice $R\otimes\mathfrak h_\Z$, and set $\mathfrak m_R=\bigwedge^2V_R$ and $\mathfrak w_R=L_R+\mathfrak m_R$. By Lemma~\ref{core:chevalley-normalization} and \eqref{core:finitebrackets}, we have a short exact sequence of even Lie algebras over $R$,
\[
 0\longrightarrow \mathfrak m_R\longrightarrow \mathfrak w_R
    \longrightarrow\g_{\bar0,R}\longrightarrow0,
\]
where $\g_{\bar0,R}$ has Chevalley root vectors and Cartan $R\otimes\mathfrak h_\Z$, and the ideal $\mathfrak m_R$ is abelian and centralizes $V_R$.

\begin{lemma}[The even generators defined by the antipode]
\label{core:antipode-section-lemma}
For $\xi\in\g_{\bar0,R}$, choose any lift $x\in \mathfrak w_R$. The assignment
\begin{equation}\label{core:antipode-correction}
 \begin{split}
 \g_{\bar0,R}&\longrightarrow \mathfrak w_R,\\
 \xi&\longmapsto x^\sharp=\frac{x-Sx}{2}
              =x-\frac12\operatorname{mult}C(x)
 \end{split}
\end{equation}
is independent of the lift and defines a Lie algebra splitting of $\mathfrak w_R\to\g_{\bar0,R}$ that fixes the Cartan and preserves the action on $V_R$. Its reduced coproduct is
\begin{equation}\label{core:corrected-coproduct}
 \Delta(x^\sharp)-x^\sharp\otimes1-1\otimes x^\sharp
                   =\frac{C(x)-C(x)^{21}}{2},
\end{equation}
where $21$ denotes the super flip.
\end{lemma}
\begin{proof}
Since odd vectors are primitive, $S=-1$ on $V_R$ and $S=1$ on $\mathfrak m_R$. For $x\in L_R$, the antipode axiom gives $Sx=-x+\operatorname{mult}C(x)$, so $S^2=1$ on $\mathfrak w_R$. Because $\mathfrak w_R$ is purely even, $-S$ is an involutive Lie algebra automorphism acting as $1$ on $\mathfrak w_R/\mathfrak m_R$ and as $-1$ on $\mathfrak m_R$. Its fixed Lie subalgebra therefore projects isomorphically onto $\mathfrak w_R/\mathfrak m_R$, with inverse given by averaging any lift to $(x-Sx)/2$; this proves lift independence and the Lie homomorphism property. Cartan elements are primitive and hence fixed, and the correction lies in $\mathfrak m_R$, which centralizes $V_R$. Finally, for any tensor of odd primitive vectors, the reduced coproduct of its product is the tensor plus its super flip; applying this to $C(x)$ gives \eqref{core:corrected-coproduct}.
\end{proof}

Formula~\eqref{core:antipode-correction} is applied to a root operator before restricting to a weight component; since $S(x1_\mu)=S(x)1_{-\mu-j(\gamma)}$ for $|x|=\gamma$ (Section~\ref{conv:bg}), the component formula is
\begin{equation}\label{core:correction-component}
 x^\sharp1_\mu=\frac{x1_\mu-S(x1_{-\mu-j(\gamma)})}{2}.
\end{equation}
For a positive or negative root, the quadratic correction lies in the same root half. We next check that this correction preserves all divided powers over $R$.

\begin{lemma}[Divided powers after the correction]\label{core:all-divided-powers}
Let $x=x_\gamma$ be an even root operator, set $m=x^\sharp-x\in\bigwedge^2V_R$, and put $N=[x,m]$. With $z^{(a)}=z^a/a!$ in the rational algebra, we have
\begin{equation}\label{core:divided-correction}
 \begin{split}
 (x+m)^{(n)}
   &=\sum_{a+b+2c=n}x^{(a)}m^{(b)}(-N/2)^{(c)},\\
 x^{(n)}
   &=\sum_{a+b+2c=n}(x+m)^{(a)}(-m)^{(b)}(N/2)^{(c)}.
 \end{split}
\end{equation}
Every exterior divided power on the right belongs to $\Lambda_R(V_R)$; hence the original and corrected even divided powers, together with the odd vectors, generate the same integral root algebras.
\end{lemma}
\begin{proof}
By Table~\ref{main:pairs}, the weights of every even coroot on the odd module lie in $[-2,2]$, hence on $\bigwedge^2V_R$ in $[-4,4]$. Because $m$ has root degree $\gamma$ and coroot weight $2$, we have $[x,[x,m]]=0$ (which would have coroot weight $6$), while $[m,N]=0$ since even exterior elements commute. The two-step exponential identity therefore gives $\exp(t(x+m))=\exp(tx)\exp(tm-t^2N/2)$, and comparing coefficients yields the first formula in \eqref{core:divided-correction}; applying it to $x+m$ and $-m$ gives the second.

For integrality, write any quadratic exterior element as $z=\sum_{i<j}z_{ij}u_iu_j$ in an $R$-basis of $V_R$. The summands commute and have square zero, so $\exp(tz)=\prod_{i<j}(1+tz_{ij}u_iu_j)$ has every coefficient $z^{(a)}$ in $\Lambda_R(V_R)$. Applying this to $m$ and $N/2$ proves both inclusions.
\end{proof}

\paragraph{Proof of the algebra isomorphism in Theorem~\ref{core:pbwfibre}.}
Lemma~\ref{core:antipode-section-lemma} produces the even Lie algebra $\g_{\bar0,R}$ with its standard action on $V_R$, and Lemma~\ref{core:all-divided-powers} places all its divided powers in the specialized integral form and gives the inverse expressions, while the Cartan action \eqref{core:kostant-weights} is unchanged. Replacing each $x_\gamma$ by $x_\gamma^\sharp$ thus defines an invertible triangular change of PBW basis inside the rational algebra \eqref{dot:classical-evaluation} (each correction replaces one even factor by two odd factors, with inverse given by the second identity in \eqref{core:divided-correction}), proving the $Q$-graded superalgebra isomorphism \eqref{core:kostant-isomorphism}.

\subsection{The twist from the canonical tensor}\label{core:evensection}
This is stage (5). After the correction of Section~\ref{core:antipode-section}, the coproduct of each even generator differs from the primitive one by the antisymmetric tensor \eqref{core:corrected-coproduct}. The canonical tensor, which compares the coproduct with its opposite, specializes to an explicit exponential, and its square root removes exactly this defect.

\paragraph{Proof of the coproduct assertion in Theorem~\ref{core:pbwfibre}.}
At parameter $1$, every even dual root generator $z^-_\beta=\kappa^{\rm int}_\beta P_{-\beta,1}$ vanishes, because $\varphi_1(v_\beta-v_\beta^{-1})=0$, while at an odd root $\beta\in\Phi^+_{\bar1}$ the dual generator specializes to $c_\beta^{\mathrm{cl}} y_\beta$ with square zero. The signs in \eqref{dual:PBW} and \eqref{fr:canonical-tensor} match the Koszul signs for multiplying tensors of odd vectors, so
\begin{equation}\label{core:canonical-at-one}
 \Theta_1=\prod_{\beta\in\Phi^+_{\bar1}}
                (1+c_\beta^{\mathrm{cl}} x_\beta\otimes y_\beta)=\exp(r_0),
\end{equation}
where the factors commute and their augmentation terms $c_\beta^{\mathrm{cl}} x_\beta\otimes y_\beta$ have square zero. Hence $F=\exp(r_0/2)$ in \eqref{dot:finite-twist} is defined over $R$ and satisfies $F^2=\Theta_1$.

Because the odd vectors are primitive and each summand $c_\beta^{\mathrm{cl}} x_\beta\otimes y_\beta$ of $r_0$ is even (with pairwise anticommuting odd factors), $(r_0)_{12}$, $(r_0)_{13}$, and $(r_0)_{23}$ commute in the tensor cube of the exterior algebra. Thus $F$ is counital and satisfies the Drinfeld twist cocycle equation
\[
 (F\otimes1)(\Delta\otimes\id)F=(1\otimes F)(\id\otimes\Delta)F
\]
(compare \cite[Proposition~3.4.1]{AEG}); the product formula in \eqref{dot:finite-twist} ensures integrality over $R$ with only powers of $2$ in the denominators.

At parameter $1$, the toral automorphism $\mathsf C$ of \eqref{fr:toral-conjugation} specializes to the identity, so Proposition~\ref{dual:canonical-prop} gives $\Theta_1\Delta(x)\Theta_1^{-1}=\Delta^{\rm op}(x)$. For an even root operator $x$, set $D_x=x\otimes1+1\otimes x$. Since $r_0$ commutes with $C(x)$ and higher commutators vanish, $\exp(\ad r_0)(D_x+C(x))=D_x+C(x)+[r_0,D_x]=D_x+C(x)^{21}$, which yields
\begin{equation}\label{core:canonical-defect}
 [D_x,r_0]=C(x)-C(x)^{21}.
\end{equation}
Because $x^\sharp-x\in\bigwedge^2V_R$ commutes with $r_0$ in both tensor factors, combining \eqref{core:canonical-defect} with \eqref{core:corrected-coproduct} gives
\[
 F\Delta(x^\sharp)F^{-1}=x^\sharp\otimes1+1\otimes x^\sharp.
\]
The odd and Cartan generators remain primitive; hence the usual enveloping coproduct holds on all divided powers and Cartan binomials (valid over $\Q$, with all coefficients lying in the free $R$-forms already identified). The counits agree, and antipode compatibility follows from the antipode axioms. Finally, every summand of $r_0$ has total root degree zero, so $F$ preserves total weight. This completes the proof of Theorem~\ref{core:pbwfibre}.

\begin{remark}
The untwisted specialized coproduct need not be super-cocommutative. For example, at a nonisotropic odd simple root $\beta$ with $x=P_{\beta,1}$ and $K=K_\beta$, the relations $x^2=\{1\}P_{\beta,2}$ and $Kx=v^{-2}xK$ give $\Delta(P_{\beta,2})=P_{\beta,2}\otimes1+K^2\otimes P_{\beta,2} +v^{-1}xK\otimes x$, whose difference from its super flip at $v=1$, $K=1$ is $2\bar x\otimes\bar x\ne0$.
\end{remark}

\begin{corollary}[Parameter independence for $D(2,1;\alpha)$]\label{main:parameterindependence}
For $D(2,1;\alpha)$, the specialization at one over $R=\Z[1/2]$, including its tensor structure up to the twist $F$ of Theorem~\ref{core:pbwfibre}, is independent of $\alpha\in\C\setminus\{0,-1\}$. Its even Lie algebra is $\mathfrak{sl}_{2,R}^{\oplus3}$ and its odd module is $R^2\otimes_R R^2\otimes_R R^2$.
\end{corollary}
\begin{proof}
This follows directly from Theorem~\ref{core:pbwfibre} and the $D(2,1;\alpha)$ specialization identification at the end of Section~\ref{uniform:direct-rho}.
\end{proof}

\subsection{Changing the sign of the parameter}\label{dot:sign-section}
For ordinary quantum groups, Lusztig compares the modified algebras at $v=-1$ and $v=1$ in \cite[Proposition~33.2.3]{L}. Here we compare $v$ and $-v$ directly over $\A$ (requiring no inversion of $2$): on each integral weight, the eigenvalues of the group-like elements $K_\lambda$ change only by signs, which produce a semilinear isomorphism of the modified forms and a diagonal twist relating their coproducts.

Let $\iota(v)=-v$ (in the two-parameter ring of $D(2,1;\alpha)$, we may independently negate $v_1$ and $v_2$, determining the sign change of $v_3=(v_1v_2)^{-1}$). Let $Y$ denote the weight lattice $X$---or, in type $\mathfrak{sl}(M|N)$ with $M-N$ even, the two-fold weight-label cover $\widehat X=P/(2\Z\gamma)$ of \eqref{dot:sign-cover} below with weight evaluations pulled back from $X$---and keep $j\colon Q\to Y$ for the root-shift map. Suppose a sign bicharacter $\vartheta\colon Y\times Y\to\{1,-1\}$ satisfies
\begin{equation}\label{dot:sign-condition}
 \vartheta(j\gamma,\mu)\vartheta(\mu,j\gamma)
 =\frac{\iota(\operatorname{ev}_\mu(K_\gamma))}
        {\operatorname{ev}_\mu(K_\gamma)}
 \qquad(\gamma\in Q,\ \mu\in Y),
\end{equation}
and define diagonal weight operators on weight modules and their tensor products by
\[
 \mathsf{a}_\gamma1_\mu=\vartheta(j\gamma,\mu)1_\mu,\qquad
 \mathsf{b}_\gamma1_\mu=\vartheta(\mu,j\gamma)1_\mu,\qquad
 J(1_\mu\otimes1_\nu)=\vartheta(\mu,\nu)\,1_\mu\otimes1_\nu.
\]
We first prove the comparison assuming such a $\vartheta$, and then construct $\vartheta$ family by family after the proof; the construction explains why the cover $\widehat X$ is needed.

\begin{theorem}[Parameter-sign symmetry]\label{dot:sign}
For weight labels $Y$ admitting a sign bicharacter $\vartheta$ as in \eqref{dot:sign-condition}, there is an $\iota$-semilinear isomorphism $\Psi_{-}$ of the modified integral form, fixing every $1_\mu$ ($\mu\in Y$), such that
\begin{equation}\label{dot:sign-coproduct}
 (\Psi_{-}\otimes\Psi_{-})\Delta=J\Delta\Psi_{-} J^{-1}.
\end{equation}
It sends each root divided power $P_{\gamma,n}$ of \eqref{conv:prescribed} to a sign times the same divided power followed by a diagonal sign operator. For every specialization $\varphi$, it induces an isomorphism between the specialized algebras at $\varphi\circ\iota$ and $\varphi$, intertwining their coproducts up to the diagonal twist $J$.
\end{theorem}
\begin{proof}
\emph{Step 1: Algebra isomorphism over $\F$.} Set $\sigma_i=\kappa_i/\iota(\kappa_i)\in\{1,-1\}$, and define the $\iota$-semilinear map on generators by
\begin{equation}\label{dot:sign-generators}
 \Psi_{-}(E_i)=E_i \mathsf{a}_{\alpha_i},\qquad
 \Psi_{-}(F_i)=\sigma_i\vartheta(j\alpha_i,j\alpha_i)F_i \mathsf{b}_{\alpha_i},\qquad
 \Psi_{-}(K_\lambda)1_\mu=\iota(\operatorname{ev}_\mu(K_\lambda))1_\mu,
\end{equation}
where $\mathsf{a}_{\alpha_i}$ and $\mathsf{b}_{\alpha_i}$ act on the right (at the input weight). Commuting sign operators past root vectors gives
\[
 [E_i \mathsf{a}_{\alpha_i},F_j \mathsf{b}_{\alpha_j}]
 =\vartheta(j\alpha_i,j\alpha_j)[E_i,F_j]\mathsf{a}_{\alpha_i}\mathsf{b}_{\alpha_j},
\]
which together with \eqref{dot:sign-condition} verifies all mixed and Cartan relations. On a positive word $E_{i_1}\cdots E_{i_r}$, moving the diagonal operators to the right multiplies by $\prod_{k<l}\vartheta(j\alpha_{i_k},j\alpha_{i_l})$; on a negative word $F_{i_1}\cdots F_{i_r}$, it multiplies by $\bigl(\prod_k \sigma_{i_k}\vartheta(j\alpha_{i_k},j\alpha_{i_k})\bigr) \prod_{k<l}\vartheta(j\alpha_{i_l},j\alpha_{i_k})$ (using the transposed bicharacter $\vartheta^{\mathsf t}(\lambda,\mu)=\vartheta(\mu,\lambda)$ together with a factor depending only on the total root degree). Because $\vartheta$ takes values in $\{1,-1\}$, condition \eqref{dot:sign-condition} shows that $\vartheta$ and $\vartheta^{\mathsf t}$ intertwine the braidings and quantum symmetrizers before and after $\iota$ on the positive and negative halves, respectively, and hence identify the Nichols ideals in both halves \cite[Proposition~3.9 and Remark~3.10]{AS}. Since $\Psi_{-}^2=\id$, $\Psi_{-}$ is an $\iota$-semilinear algebra isomorphism.

\medskip\noindent\emph{Step 2: Preservation of the integral divided-power lattices.} In the one-parameter families,
\[
 \delta(\gamma)=(-1)^{(\gamma,\gamma)/2+p(\gamma)}
                         \vartheta(j\gamma,j\gamma)
\]
is a character of $Q$ (its two polarization factors cancel by \eqref{dot:sign-condition}), and checking on generators gives $\Psi_{-}\Omega=\Omega\Psi_{-}\psi_\delta$. An $m$-fold reflection string at $i,j$ acquires the factor $\vartheta(j\alpha_i,j\alpha_j)^m\vartheta(j\alpha_i,j\alpha_i)^{m(m-1)/2}$, and every coefficient in \eqref{conv:reflection-coefficients} changes by a sign. Thus for any reflection $\mathsf{T}\colon U(B')\to U(B)$, we have $\Psi_{-,B}\mathsf{T}=\mathsf{T}\Psi_{-,B'}\psi_z$ for a sign character $z$ (matching on negative generators via $\Psi_{-}\Omega=\Omega\Psi_{-}\psi_\delta$), and since $\mathsf{T}$ preserves root degree, $\Psi_{-,B'}\mathsf{T}^{-1}=\mathsf{T}^{-1}\Psi_{-,B}\psi_z$. Induction in \eqref{conv:rootvectors} proves the root-vector assertion for every reduced expression.

In type $D(2,1;\alpha)$, writing $\nu=(\nu_1,\nu_2,\nu_3)\in Q$ in the basis $w_1,w_2,w_3$ of Section~\ref{d:coefficient-ring} (where $\nu_1\equiv\nu_2\equiv\nu_3\pmod 2$, so both $\nu_1^2-\nu_3^2$ and $\nu_2^2-\nu_3^2$ are divisible by $4$), set
\[
 q(\nu)=v_1^{(\nu_1^2-\nu_3^2)/4}v_2^{(\nu_2^2-\nu_3^2)/4},
\]
whose polarization is $b$. Replacing $(-1)^{(\nu,\nu)/2+p(\nu)}$ in $\delta$ by $(\iota(q(\nu))/q(\nu))(\iota(\{1\})/\{1\})^{p(\nu)}$ covers any sign change (including one fixing $v$). For rational $\alpha=a/b$, the involution $v\mapsto-v$ is induced by $v_1\mapsto(-1)^bv_1$ and $v_2\mapsto(-1)^av_2$; these sign changes commute with the base change of Proposition~\ref{d:basechange}, where the odd denominator cancels in root divided powers, so the argument applies to rational $\alpha$ as well.

Using $[n]_{-q}!=(-1)^{\binom n2}[n]_q!$ and $[n]^-_{-q}!=(-1)^{\binom n2}[n]^-_q!$, while taking $n$-th powers of $X_\gamma \mathsf{a}_\gamma$ contributes $\vartheta(j\gamma,j\gamma)^{\binom n2}$, together with $\iota(\{1\})/\{1\}\in\{1,-1\}$, shows that $\Psi_{-}$ preserves every prescribed divided-power lattice (also when $\rho(\gamma)<0$, and up to unit ratios for any independent Laurent-unit rescaling of root vectors). Because all statements hold over $\A$ before specialization, no vanishing factorial is ever divided out.

\medskip\noindent\emph{Step 3: Coproduct twist and specialization.} Bilinearity makes $J$ a counital twist with $J^2=1$. For homogeneous $x$ of root degree $\gamma$,
\[
 J(x\otimes1)J=x\otimes \mathsf{a}_\gamma,
 \qquad J(1\otimes x)J=\mathsf{b}_\gamma\otimes x,
\]
and inserting these into \eqref{conv:generator-coproducts} yields \eqref{dot:sign-coproduct}, whence the counits agree and $\Psi_{-}$ intertwines the antipodes after the target coproduct is twisted by $J$. Since every coefficient in the integral PBW bases is a sign, $\Psi_{-}$ and $J$ specialize at every nonzero parameter value.
\end{proof}

\paragraph{Construction of $\vartheta$ and the weight-label cover.}
We verify \eqref{dot:sign-condition} for every family:
\begin{itemize}[leftmargin=2em,itemsep=2pt]
\item \emph{Types $B,C,D,F(4),G(3)$, and $D(2,1;\alpha)$:} here $X=Q$, and the right-hand side of \eqref{dot:sign-condition} is a sign bicharacter with diagonal values $1$; taking an upper-triangular bilinear form whose symmetrization is its exponent modulo $2$ and exponentiating by $(-1)$ yields $\vartheta$ (in type $B$, every toral exponent is even, so $\vartheta=1$ and $J=1$ suffice).
\item \emph{Types $\mathfrak{gl}(M|N)$ and $\mathfrak{psl}(M|M)$:} recall from Proposition~\ref{dot:type-a} that $P=\bigoplus_{i=1}^{M+N}\Z w_i$ with $(w_i,w_j)=s_i\delta_{ij}$, $Q=\{\sum c_iw_i:\sum c_i=0\}$, and $\gamma=\sum_{i=1}^{M+N}s_iw_i$. On $P/2P$, set $\ell(\sum n_iw_i)=\sum n_i$ and $C(\lambda,\mu)=(\lambda,\mu)+\ell(\lambda)\ell(\mu)$; this is alternating and agrees with the required form on $Q\times P$, so an upper-triangular half of $C$ gives $\vartheta$ for $\mathfrak{gl}(M|N)$. For $\mathfrak{psl}(M|M)$, the invariant form descends to the even lattice $Q/\Z\gamma$, so the first construction applies (retaining $Q$ for parity).
\item \emph{Type $\mathfrak{sl}(M|N)$ ($d=M-N\ne0$):} if $d$ is odd, the map
\[
 X/2X\longrightarrow\ker(\ell\colon P/2P\to\Z/2),\qquad
 [\mu]\longmapsto\bar\mu+\ell(\mu)\bar\gamma
\]
is an isomorphism, transporting the alternating form on the right to yield \eqref{dot:sign-condition} on $X=P/\Z\gamma$. If $d$ is even, we pass instead to the two-fold weight-label cover
\begin{equation}\label{dot:sign-cover}
 \widehat X=P/(2\Z\gamma)\longrightarrow P/\Z\gamma=X,
\end{equation}
where $C$ defines the required signs (adding one $\Z/2$-label to each weight with toral evaluations pulled back from $X$, to which all modified constructions apply without change).
\end{itemize}

\begin{remark}[Necessity of the cover $\widehat X$]
The cover \eqref{dot:sign-cover} cannot be avoided within an idempotent-preserving, root-diagonal tensor comparison when $d=M-N$ is even: the commutator of any diagonal two-cocycle is an alternating bicharacter, which coproduct compatibility would force to take value $(-1)^{(\alpha,x)}$ on $(x,j(\alpha))$. Choosing any coordinate basis vector $w_L$ with $s_L=(w_L,w_L)\in\{1,-1\}$, set $x=[w_L]\in X$ and $\alpha=\gamma-dw_L\in Q$. Then $j(\alpha)=-dx$, whereas $(\gamma,w_L)=s_L^2=1$ gives $(\alpha,w_L)=1-ds_L$, which is odd; yet an alternating bicharacter evaluates to $1$ on $(x,-dx)$, a contradiction. Thus \eqref{dot:sign-cover} is necessary even if arbitrary complex diagonal twists are allowed.
\end{remark}

By Theorems~\ref{dot:sign} and~\ref{core:pbwfibre}, the specializations at $1$ and $-1$ over $R=\Z[1/2]$ share the same modified Kostant description up to twists (on $X$, or $\widehat X$ when $M-N$ is even): under the map from the $-1$ specialization to the $1$ specialization, the coproduct is first $\Delta_1^J=J\Delta_1J^{-1}$, and the further twist to the standard enveloping coproduct is $FJ^{-1}$ with $F$ from Theorem~\ref{core:pbwfibre}.

% ===============================================================
\section{Unital forms and their Cartan algebras}\label{core:torus}
We now construct a unital Hopf integral form $\Dc_\A(B)=L^-_\A(B)\T_\A(B)L^+_\A(B)$ from the positive and negative parts already obtained. The Cartan algebra $\T_\A(B)$ must contain every coefficient that appears when products of positive and negative divided powers are put in triangular order, and it must be preserved by the weight shifts \eqref{dot:shift}. As in Lusztig's setting, the Laurent algebra $\A[\Lambda]$ is too small for this: the rank-one formula of Lemma~\ref{local:rankone} already produces toral Gaussian coefficients such as \eqref{d:toralgauss}, which take values in $\A$ at every integral weight but do not lie in $\A[\Lambda]$. For the lattice constructions, the natural candidate is therefore the algebra of Laurent polynomials that are integer-valued at the relevant weights, and Newton interpolation provides a basis for it. Once $\Dc_\A(B)$ is constructed, its modules may carry arbitrary characters of $\T_\A(B)$, while evaluation at integral weights recovers the modified form $\dot\Dc_\A(B)$.

\subsection{The general reconstruction criterion}\label{unital:criterion-section}
\begin{proposition}[Reconstruction of a unital Hopf form]\label{unital:criterion}
Let $\T\subset\F[\Lambda]$ be a free Hopf $\A$-form containing $\A[\Lambda]$ and preserved by every weight shift \eqref{dot:shift}. Suppose that the Cartan coefficients obtained by putting products of positive and negative integral root generators in triangular order belong to $\T$. Then
\[
 \Dc_\T=L^-_\A \T L^+_\A
\]
is a free Hopf $\A$-form of $U(B)$, and multiplication identifies it with $L^-_\A\otimes_\A \T\otimes_\A L^+_\A$. If every $\operatorname{ev}_\mu$ \textup{($\mu\in X$)} takes $\T$ into $\A$, then the modified form of $\Dc_\T$ on $X$ is $\dot\Dc_\A(B)$.
\end{proposition}
\begin{proof}
As in \cite[Lemma~2.16]{L90}, the commutation formulas and weight shifts put every product in triangular order, proving closure under multiplication. The generic triangular decomposition gives linear independence of the tensor product of the three free bases. Because the braided coproducts on $L^\pm_\A(B)$ are integral and the Borel coproducts insert only group-like factors $K_\lambda\in \T$, we have $\Delta(\Dc_\T)\subseteq\Dc_\T\otimes_\A\Dc_\T$. Likewise, the braided antipodes are integral by Lemma~\ref{uniform:antipode}, the additional group-like factors in the Borel antipodes lie in $\T$, and the Cartan antipode is integral by assumption. Hence $\Dc_\T$ is a Hopf $\A$-form. Finally, in the modified form we have $t1_\mu=\operatorname{ev}_\mu(t)1_\mu$ for $t\in \T$, so the remaining PBW monomials form precisely the basis of $\dot\Dc_\A(B)1_\mu$.
\end{proof}

For one-parameter root data we take $\T=\T(\Lambda,X)$, with the pairing and lattices in Table~\ref{conv:cartantable}. For example, in type $B$, the matrix $(B_{ij}/2)$ in \eqref{b:gram} is unimodular, so all evaluation tuples $(v^{2z_1},\ldots,v^{2z_N})$ occur and we have
\begin{equation}\label{b:torus}
 \T_N=\bigotimes_{i=1}^N I_{v^2,\A}(K_i).
\end{equation}
In type $D(2,1;\alpha)$ we instead use the Cartan algebra $\T_Q$ constructed next. It has the same integral-weight evaluations, but permits an additional Cartan component in the specialization at one.

\subsection{Newton interpolation in one variable}\label{torus:onevariable}

Lusztig's quantum-binomial basis for the ordinary integral Cartan algebra is given in \cite[Proposition~2.14 and Lemma~2.21]{L90}. We construct the Cartan algebras needed here by extending the interpolation argument for quantum integer-valued polynomials in \cite{HH} to Laurent polynomials.

Let $\A$ be a domain with fraction field $\F$, and let $q\in\A^\times$ have infinite multiplicative order. Set
\[
 I_{q,\A}(K)=\{f\in\F[K^{\pm1}]:f(q^b)\in\A
                    \text{ for every }b\in\Z\},
\]
writing $I_q(K)$ when the coefficient ring is understood. We interpolate at the points $q^{a_r}$, where
\[
 a_0=0,\qquad a_{2s-1}=s,\qquad a_{2s}=-s\quad(s\ge1),
 \qquad m_r=\lfloor r/2\rfloor.
\]
The corresponding Laurent polynomials are
\begin{equation}\label{torus:newton}
 J_r(K;q)=\frac{K^{-m_r}\prod_{j<r}(K-q^{a_j})}
 {q^{-a_rm_r}\prod_{j<r}(q^{a_r}-q^{a_j})},\qquad J_0=1.
\end{equation}
They satisfy $J_r(q^{a_j};q)=\delta_{rj}$ for $0\le j\le r$. Cancelling common factors gives, for $s\ge0$ and $b\in\Z$,
\begin{align}
 J_{2s}(q^b;q)&=q^{s(s+1-b)}\binom{b+s-1}{2s}_q,\label{torus:evaleven}\\
 J_{2s+1}(q^b;q)&=q^{s(s+1-b)}\binom{b+s}{2s+1}_q.\label{torus:evalodd}
\end{align}
These values lie in $\Z[q^{\pm1}]$, with the Gaussian convention of Section~\ref{conv:qnumbers}, also when the upper index is negative.

\begin{lemma}[The Newton basis]\label{torus:newtonlemma}\leavevmode
\begin{enumerate}[label=\textup{(\arabic*)}]
\item The elements $J_r(K;q)$ \textup{($r\ge0$)} form an $\A$-basis of $I_{q,\A}(K)$.
\item The formulas $\Delta K=K\otimes K$, $\varepsilon(K)=1$, and $S(K)=K^{-1}$ make $I_{q,\A}(K)$ a Hopf $\A$-form of $\F[K^{\pm1}]$, with $I_{q,\A}(K)\cap\F=\A$.
\item For every $c\in\Z$, the weight shift $f(K)\mapsto f(q^cK)$ preserves $I_{q,\A}(K)$.
\item Let $\varphi\colon\A\to\Bbbk$ take values in a field of characteristic zero, and suppose that $\zeta_q=\varphi(q)$ has finite order $L$. Let $H_L$ denote the image of $(K^L-1)/(q^L-1)\in I_{q,\A}(K)$ in the specialized algebra $\Bbbk\otimes_{\varphi,\A}I_{q,\A}(K)$. Then
\begin{equation}\label{torus:finite-fibre}
 \Bbbk\otimes_{\varphi,\A}I_{q,\A}(K)
 =\Bbbk[K^{\pm1},H_L]/(K^L-1).
\end{equation}
Here $K$ is group-like and $H_L$ is primitive. After specialization, the shift in \textup{(3)} sends $K$ to $\zeta_q^cK$ and $H_L$ to $H_L+c$. In particular, for $\zeta_q=1$, the specialized algebra is $\Bbbk[H_1]$.
\end{enumerate}
Let $\mathcal B=\Z[z^{\pm1}]$. The ring homomorphism $\mathcal B\to\A$ sending $z$ to $q$ induces the Hopf $\A$-algebra isomorphism
\begin{equation}\label{torus:universal}
\begin{split}
 \A\otimes_{z\mapsto q,\,\mathcal B}I_{z,\mathcal B}(K)
 &\xrightarrow{\ \sim\ } I_{q,\A}(K),\\
 1\otimes J_r(K;z)&\longmapsto J_r(K;q),
\end{split}
\end{equation}
which commutes with the weight shifts in \textup{(3)}.
\end{lemma}
\begin{proof}
\emph{Basis.} The Laurent supports of $J_{2s}$ and $J_{2s+1}$ are $[-s,s]$ and $[-s,s+1]$, respectively. Each successive polynomial introduces one new Laurent monomial with nonzero coefficient, alternately a positive and a negative power of $K$, so the $J_r$ form an $\F$-basis of $\F[K^{\pm1}]$. For a finite expansion $f=\sum_r c_rJ_r$, successive evaluation at $K=q^{a_k}$ gives
\[
 c_k=f(q^{a_k})-\sum_{r<k}c_rJ_r(q^{a_k};q).
\]
By \eqref{torus:evaleven}--\eqref{torus:evalodd}, $f$ takes all its values at $q^b$ ($b\in\Z$) in $\A$ if and only if every $c_r$ lies in $\A$. This proves (1).

\medskip\noindent\emph{Hopf structure, weight shifts, and base change.} In two variables, we expand in the $\F$-basis $J_r(K;q)J_s(L;q)$ and compute the coefficients by the recursion for $c_k$ above, first in $K$ and then in $L$. The coefficients lie in $\A$ precisely when all values at $(q^a,q^b)$ do, so the integral-valued Laurent polynomials in two variables form $I_{q,\A}(K)\otimes_\A I_{q,\A}(L)$. In particular, $f(KL)$ belongs to this tensor product. Inversion $K\mapsto K^{-1}$, evaluation at $1$, and the weight shifts $K\mapsto q^cK$ all preserve the evaluation condition, and constants take integral values precisely when they lie in $\A$. This proves (2) and (3). Applying the same recursion for $c_k$ over $\mathcal B$ expresses the structure constants of multiplication, coproduct, antipode, and weight shifts on the basis $J_r(K;z)$ as Laurent polynomials in $z$; substituting $z\mapsto q$ yields the corresponding structure constants for $J_r(K;q)$, proving that \eqref{torus:universal} is a Hopf algebra isomorphism commuting with the shifts in (3).

\medskip\noindent\emph{Specialization at roots of unity.} By \eqref{torus:universal}, it suffices for (4) to work with the indeterminate $z$ over $\Bbbk$. Put $\mathcal O=\Bbbk[z^{\pm1}]_{(z-\zeta_q)}$ and $a=z^L-1$, which is a uniformizer of $\mathcal O$. The element $H=(K^L-1)/a$ belongs to $\mathcal O\otimes_{\mathcal B}I_{z,\mathcal B}(K)$ because its value at $K=z^b$ is a Laurent geometric sum in $\mathcal B$. We claim that
\begin{equation}\label{torus:local-newton}
 \mathcal O\otimes_{\mathcal B}I_{z,\mathcal B}(K)=\mathcal O[K^{\pm1},H].
\end{equation}
Up to sign, the differences $a_r-a_j$ for $0\le j<r$ are $1,\ldots,r$. Since $\operatorname{char}\Bbbk=0$, the factor $z^d-1$ has a simple zero at $\zeta_q$ precisely when $L$ divides $d$; hence the denominator of $J_r$ has $(z-\zeta_q)$-adic valuation $\lfloor r/L\rfloor$. On the other hand, the exponents $a_0,\ldots,a_{r-1}$ form an interval of $r$ consecutive integers, which decomposes into $\lfloor r/L\rfloor$ disjoint blocks of length $L$ together with a remainder. For each block of length $L$,
\[
 \prod_{j=c}^{c+L-1}(K-z^j)\equiv K^L-1\pmod{a\mathcal O[K]},
\]
so its quotient by $a$ lies in $H+\mathcal O[K]$, while the remaining denominator factors are units in $\mathcal O$. Thus every $J_r$ lies in $\mathcal O[K^{\pm1},H]$; the reverse inclusion follows from evaluation, establishing \eqref{torus:local-newton}.

The algebra $\mathcal O[K^{\pm1},H]$ has presentation $\mathcal O[K^{\pm1},T]/(K^L-1-aT)$. Indeed, before inverting $K$, division by the monic relation reduces any polynomial to $\sum_{j=0}^{L-1}K^jf_j(T)$; substituting $T=(K^L-1)/a$ separates the summands by their exponent classes modulo $L$, so a nonzero $f_j$ cannot cancel. This proves injectivity, and remains valid after inverting $K$. Reducing modulo $z-\zeta_q$ yields \eqref{torus:finite-fibre}. Finally,
\[
 \Delta H=H\otimes K^L+1\otimes H,\qquad
 S(H)=-K^{-L}H,\qquad
 H(z^cK)=z^{Lc}H+\frac{z^{Lc}-1}{z^L-1},
\]
and specializing at $z=\zeta_q$ gives the stated Hopf operations and shift action.
\end{proof}

\begin{corollary}[Integral specialization at one]\label{torus:binomial-at-one}
Let $\varphi_1\colon\A\to\Z$ be a ring homomorphism with $\varphi_1(q)=1$, and put $H=\overline{J_1(K;q)}$. There is a Hopf algebra isomorphism
\begin{equation}\label{torus:integral-at-one}
 \Z\otimes_{\varphi_1,\A}I_{q,\A}(K)
       \simeq\operatorname{Bin}_\Z(\Z H)
       =\Z\left[\binom Hn:n\geq0\right].
\end{equation}
Under this isomorphism $K=1$, $H$ is primitive, and
\begin{equation}\label{torus:classical-newton-basis}
 \overline{J_{2s}}=\binom{H+s-1}{2s},\qquad
 \overline{J_{2s+1}}=\binom{H+s}{2s+1}.
\end{equation}
The weight shift $K\mapsto q^cK$ becomes $H\mapsto H+c$.
\end{corollary}
\begin{proof}
At $q=1$, the evaluations \eqref{torus:evaleven}--\eqref{torus:evalodd} agree with the values of the displayed binomial polynomials at $H=b$. By the binomial addition formula, the change of basis between these polynomials and $\binom Hn$ is integral and triangular with diagonal entries $1$, giving an isomorphism of free abelian groups. Since a polynomial is determined by its values at all integers $b$ (and a two-variable polynomial by its values at all pairs $(a,b)$), the formulas for multiplication, coproduct, antipode, and shifts specialize to those of $\operatorname{Bin}_\Z(\Z H)$. Finally, $K-1=(q-1)J_1(K;q)$ gives $K=1$, and the coproduct of $J_1$ makes $H$ primitive.
\end{proof}

\begin{remark}[Gaussian toral elements]
The Gaussian element $B^q_{c,t}(K)$ of \eqref{d:toralgauss} belongs to $I_{q,\A}(K)$ because its values at $K=q^n$ are $\qbin{n+c}{t}_q\in\Z[q^{\pm1}]$.
\end{remark}

\subsection{Lattice Cartan algebras and type \texorpdfstring{$D(2,1;\alpha)$}{D(2,1;alpha)}}\label{torus:lattices}
\subsubsection{Several variables and lattice pairings}
For independent variables $K_1,\ldots,K_r$ and infinite-order units $q_1,\ldots,q_r\in\A^\times$, successive interpolation gives
\begin{equation}\label{torus:producttorus}
 \{f\in\F[K_1^{\pm1},\ldots,K_r^{\pm1}]:
   f(q_1^{b_1},\ldots,q_r^{b_r})\in\A\text{ for all }b\in\Z^r\}
 =\bigotimes_{j=1}^r I_{q_j,\A}(K_j).
\end{equation}
Applying the recursion for $c_k$ in the proof of Lemma~\ref{torus:newtonlemma} one variable at a time establishes \eqref{torus:producttorus} and yields the $\A$-basis $\prod_{j=1}^r J_{n_j}(K_j;q_j)$ ($n_1,\ldots,n_r\ge0$). Multiplication, coproduct, counit, and antipode are computed factorwise. By \eqref{torus:universal}, these formulas remain valid after any change of coefficient ring, even when the parameters $q_j$ satisfy algebraic relations. If all $q_1,\ldots,q_r$ specialize to $1$ over a characteristic-zero field, the specialized algebra is a polynomial ring in $r$ variables and every $K_j$ becomes $1$.

We now reformulate these integrality conditions using a pair of lattices. For this lattice-pairing construction, take $\A=\Z[v^{\pm1}]$ and $\F=\Q(v)$. Let $\Lambda$ and $X$ be lattices and let $\langle\cdot,\cdot\rangle\colon\Lambda\times X\to\Z$ be a nondegenerate bilinear pairing, so that $\Lambda$ and $X$ have the same rank $r$. Here $\Lambda$ indexes the basis elements $K_\lambda$ of the group algebra $\F[\Lambda]$, while $X$ indexes the evaluations: for $\mu\in X$, let $\operatorname{ev}_\mu\colon\F[\Lambda]\to\F$ be the algebra homomorphism defined by $\operatorname{ev}_\mu(K_\lambda)=v^{\langle\lambda,\mu\rangle}$, and put
\begin{equation}\label{torus:evaluation-algebra}
 \T(\Lambda,X)=\{f\in\F[\Lambda]:
 \operatorname{ev}_\mu(f)\in\A\text{ for all }\mu\in X\}.
\end{equation}
For $\eta\in\Lambda$ and $d>0$, the assignment $K\mapsto K_\eta$ sends $I_{v^d}(K)$ into $\T(\Lambda,X)$ whenever $\langle\eta,X\rangle\subseteq d\Z$, since every evaluation of $K_\eta$ is then a power of $v^d$; for negative $d$ we use $I_{v^{-d}}(K)=I_{v^d}(K)$.

\begin{corollary}[The Cartan algebra associated with a lattice pairing]\label{torus:lattice}
There exist bases $\lambda_1,\ldots,\lambda_r$ of $\Lambda$ and $\mu_1,\ldots,\mu_r$ of $X$ such that $\langle\lambda_i,\mu_j\rangle=\delta_{ij}d_j$ with $d_j>0$. For any such bases,
\[
 \T(\Lambda,X)=\bigotimes_{j=1}^r I_{v^{d_j}}(K_{\lambda_j}).
\]
In particular, the products of the one-variable Newton basis elements in the variables $K_{\lambda_j}$ form an $\A$-basis of $\T(\Lambda,X)$.
\end{corollary}
\begin{proof}
The Smith normal form of the pairing matrix, applied with independent changes of basis in $\Lambda$ and $X$, produces the required bases; nondegeneracy ensures every elementary divisor is nonzero, and signs can be absorbed into the $\mu_j$. For $\mu=\sum_jb_j\mu_j$, the map $\operatorname{ev}_\mu$ sends $K_{\lambda_j}$ to $(v^{d_j})^{b_j}$, so the defining condition of $\T(\Lambda,X)$ coincides with \eqref{torus:producttorus} for the variables $K_{\lambda_j}$ and parameters $q_j=v^{d_j}$.
\end{proof}

By Lemma~\ref{torus:newtonlemma} applied to each tensor factor, $\T(\Lambda,X)$ is a Hopf $\A$-form of $\F[\Lambda]$ with $\T(\Lambda,X)\cap\F=\A$. It is preserved by the shifts $K_\lambda\mapsto v^{\langle\lambda,\mu\rangle}K_\lambda$ for $\mu\in X$, since $\operatorname{ev}_{\mu'}$ composed with this shift equals $\operatorname{ev}_{\mu+\mu'}$. In particular, if $\mu_\gamma\in X$ satisfies $b(\lambda,\gamma)=v^{\langle\lambda,\mu_\gamma\rangle}$ for all $\lambda\in\Lambda$, then $\operatorname{ev}_\mu\circ\operatorname{sh}_\gamma=\operatorname{ev}_{\mu-\mu_\gamma}$, so the weight shift $\operatorname{sh}_\gamma$ preserves $\T(\Lambda,X)$.

\begin{corollary}[The classical Cartan lattice]\label{torus:classical-lattice}
For the weight lattice $X$ and the pairing defining $\T(\Lambda,X)$, evaluation at one gives a canonical Hopf algebra isomorphism
\begin{equation}\label{torus:classical-lattice-map}
 \Z\otimes_{\varphi_1,\A}\T(\Lambda,X)
                  \simeq\operatorname{Bin}_\Z(X^*),
\end{equation}
which identifies the specialized weight evaluations with the binomial evaluations in \eqref{core:kostant-weights}.
\end{corollary}
\begin{proof}
Choose Smith bases as in Corollary~\ref{torus:lattice}, with $\langle\lambda_i,\mu_j\rangle=d_i\delta_{ij}$. Corollary~\ref{torus:binomial-at-one} identifies the specialization with the tensor product of binomial algebras on $H_i=\overline{J_1(K_{\lambda_i};v^{d_i})}$. For $\mu=\sum_jb_j\mu_j$, the evaluation of $H_i$ at $\mu$ is $b_i$, so $H_i\in X^*$ is dual to $\mu_i$. Because a rational polynomial is determined by its integer weight evaluations, this identification is independent of the choice of Smith bases.
\end{proof}

\subsubsection{The Cartan algebra for \texorpdfstring{$D(2,1;\alpha)$}{D(2,1;alpha)}}\label{d:toral-construction}
Recall the root parameters $v_a$ from Section~\ref{d:coefficient-ring}; each is a unit of infinite multiplicative order in $\A$. Put $\theta=w_1+w_2+w_3$. The chosen Cartan algebra $\T_\A(B)$ is the algebra $\T_Q$ defined inside $\F[Q]$ by
\begin{equation}\label{d:TQ}
 \T_{\rm ev}=\bigotimes_{a=1}^3 I_{v_a,\A}(K_{2w_a}),\qquad
 \T_Q=\T_{\rm ev}\oplus K_\theta\T_{\rm ev},\qquad
 K_\theta^2=K_{2w_1}K_{2w_2}K_{2w_3},
\end{equation}
where the direct sum reflects the two cosets $2P$ and $\theta+2P$ of $2P$ in $Q$.

\begin{proposition}[The integral Cartan algebra $\T_Q$]\label{d:torus}
The algebra $\T_Q$ is a free Hopf $\A$-form of $\F[Q]$, with basis
\begin{equation}\label{d:torusbasis}
 K_\theta^k\prod_{a=1}^3J_{n_a}(K_{2w_a};v_a),
 \qquad k\in\{0,1\},\quad n_a\geq0.
\end{equation}
It contains every $K_\nu$ \textup{($\nu\in Q$)} and every $B^{v_a}_{c,t}(K_{\pm2w_a})$. Weight shifts and coordinate sign changes preserve $\T_Q$. Moreover, $\T_Q\cap\F=\A$, and each $\A K_\nu$ is a direct summand of $\T_Q$.
\end{proposition}
\begin{proof}
By Lemma~\ref{torus:newtonlemma}, each Newton factor is a free Hopf $\A$-algebra. The square relation in \eqref{d:TQ} defines multiplication on the direct sum, and linear independence follows from the disjoint Laurent supports in $2P$ and $\theta+2P$. Because $K_\theta$ is group-like with inverse $K_\theta(K_{2w_1}K_{2w_2}K_{2w_3})^{-1}$, the coproduct, counit, and antipode are integral; the displayed basis spans $\F[Q]$ over $\F$.

For $\mu\in Q$, the weight shift $\operatorname{sh}_\mu$ of \eqref{dot:shift} sends $K_{2w_a}$ to $v_a^{-\mu_a}K_{2w_a}$ and $K_\theta$ to $b(\theta,\mu)^{-1}K_\theta$. By Lemma~\ref{torus:newtonlemma}(3), $\operatorname{sh}_\mu$ preserves each Newton factor and multiplies $K_\theta$ by a unit of $\A$. Changing the sign of $w_a$ inverts $K_{2w_a}$ and sends $K_\theta$ to $K_\theta K_{2w_a}^{-1}$, so coordinate sign changes also preserve $\T_Q$. The counit yields $\T_Q\cap\F=\A$, and the map $t\mapsto\varepsilon(K_{-\nu}t)K_\nu$ provides the required retraction onto $\A K_\nu$.
\end{proof}

\begin{lemma}[The Cartan algebra at one]\label{d:toralfibre}
Put $R=\Z[1/2]$, and let $h_a\in Q^*$ be the coordinate function $h_a(\mu)=\mu_a$. For the specialization $\varphi_1$ of Lemma~\ref{d:character},
\begin{equation}\label{d:integral-cartan-at-one}
 R\otimes_{\varphi_1,\A}\T_Q
   \simeq R[\Z/2\Z]\otimes\operatorname{Bin}_R(Q^*),
\end{equation}
where the nontrivial group element corresponds to $\overline{K_\theta}$ and $\overline{J_1(K_{2w_a};v_a)}$ corresponds to $h_a$. The quotient by all $K_\nu-1$ \textup{($\nu\in Q$)} sets $\overline{K_\theta}=1$ and is $\operatorname{Bin}_R(Q^*)$.
\end{lemma}
\begin{proof}
By Corollary~\ref{torus:binomial-at-one}, the three Newton factors specialize to $\operatorname{Bin}_R(Y_0)$, where $Y_0=\Z h_1\oplus\Z h_2\oplus\Z h_3$. The basis \eqref{d:torusbasis} and the relation $K_\theta^2=K_{2w_1}K_{2w_2}K_{2w_3}$ yield the factor $R[\Z/2\Z]$. Since $Q$ consists of triples whose coordinates share the same parity, its dual $Q^*$ has basis
\[
 (h_1-h_3)/2,\qquad (h_2-h_3)/2,\qquad h_3,
\]
so $[Q^*:Y_0]=4$. We claim that $\operatorname{Bin}_R(Y_0)=\operatorname{Bin}_R(Q^*)$. For any power of two $d$, the power series $A(t)$ satisfying $A(t)^d=1+t$ and $A(0)=1$ has coefficients in $R=\Z[1/2]$, determined recursively by division by $d$. The identity
\[
 (1+t)^{h/d}=\sum_{n\geq0}\binom hn(A(t)-1)^n
\]
therefore places every $\binom{h/d}{n}$ in $R[\binom hk:k\geq0]$. Together with the binomial addition formula, this proves the claim. Finally, since every $\nu\in Q$ lies in $2P$ or $\theta+2P$, the toral quotient by all $K_\nu-1$ imposes exactly $\overline{K_\theta}=1$.
\end{proof}

\subsection{Unital integral forms and their properties}\label{unital:reconstruction}
Set $\T_\A(B):=\T(\Lambda,X)$ as in \eqref{torus:evaluation-algebra} for the one-parameter families, and $\T_\A(B):=\T_Q$ as in \eqref{d:TQ} for type $D(2,1;\alpha)$.

\subsubsection{Unital integral forms}
\begin{theorem}[The unital integral forms]\label{unital:main}
For these choices of $\T_\A(B)$, the triangular product
\[
 \Dc_\A(B)=L^-_\A(B)\T_\A(B)L^+_\A(B)
\]
is a free Hopf $\A$-form of $U(B)$, whose modified form on $X$ is $\dot\Dc_\A(B)$. Both the integral reflection isomorphisms and the normalized Lusztig isomorphisms preserve the unital forms.
\end{theorem}
\begin{proof}
\emph{Step 1: One-parameter families.} For $\T_\A(B)=\T(\Lambda,X)$, the scalar commutation calculations in the family constructions show that every Cartan coefficient takes values in $\A$ at all $\mu\in X$, which is precisely the defining condition \eqref{torus:evaluation-algebra} of $\T(\Lambda,X)$. By Corollary~\ref{torus:lattice}, $\T(\Lambda,X)$ is a free Hopf $\A$-form preserved by the weight shifts, so Proposition~\ref{unital:criterion} applies.

\medskip\noindent\emph{Step 2: Type $D(2,1;\alpha)$ at the all-odd system.} At the all-odd simple system, the commutation relations use the isotropic-pair formulas, whose Cartan coefficients are Laurent monomials and the Gaussian elements $B^{v_a}_{c,t}(K_{\pm2w_a})$. Proposition~\ref{d:torus} places all of these in $\T_Q$ and verifies the remaining hypotheses of Proposition~\ref{unital:criterion}, giving the unital form at the all-odd system.

\medskip\noindent\emph{Step 3: Invariance under reflections and normalized Lusztig maps.} In the reflection proof of Proposition~\ref{ag:endpoint}, we retain the Cartan coefficients in $\T_\A(B)$ instead of evaluating them at a weight. The complementary root factors are unchanged, while at the reflecting root the rank-one formulas have their Gaussian coefficients in $\T_\A(B)$; furthermore, both the weight shifts and the labelled reflection maps preserve $\T_\A(B)$. The same proof therefore yields equality of the unital forms across every reflection. For the coproduct comparison we use the integral twist $J$ in \eqref{core:odd-twist}, which transports the Hopf-form property to every simple system. Finally, the normalized Lusztig isomorphisms differ from the integral reflections by unit rescalings, so they preserve the unital forms as well.
\end{proof}

Angiono and Vay prove the corresponding Hopf property, triangular decomposition, and stability under Lusztig isomorphisms for their integral forms in \cite[Corollary~3.5 and Theorem~3.16]{AV}.

\subsubsection{Weight modules and classical specialization}
We now make the relation between the unital and modified representation categories explicit. Let $R$ be a commutative $\A$-algebra, and write $\Dc_R(B)=R\otimes_\A\Dc_\A(B)$, with analogous notation for $\dot\Dc_R(B)$ and $\T_R(B)$. An \emph{$X$-weight $\Dc_R(B)$-module} is a supermodule equipped with a decomposition $M=\bigoplus_{\mu\in X}M_\mu$ such that
\[
 t m=\operatorname{ev}_\mu(t)m,\qquad
 x M_\mu\subseteq M_{\mu+j(\gamma)}
 \qquad
 (m\in M_\mu,\ t\in\T_R(B),\ x\in\Dc_R(B)_\gamma),
\]
where $\operatorname{ev}_\mu$ is extended $R$-linearly and morphisms preserve parity and weights. Following \cite[\S23.1.4 and \S31.1.5]{L}, we call a $\dot\Dc_R(B)$-module $M$ \emph{unital} if $M=\bigoplus_{\mu\in X}1_\mu M$.

\begin{corollary}[Equivalence of weight modules]\label{unital:weight-modules}
The category of $X$-weight $\Dc_R(B)$-modules is tensor equivalent to the category of unital $\dot\Dc_R(B)$-modules. The equivalence keeps the underlying supermodule and makes $1_\mu$ act as the projection onto $M_\mu$.
\end{corollary}
\begin{proof}
Given an $X$-weight $\Dc_R(B)$-module $M$, set $(x1_\mu)m=xm_\mu$, where $m_\mu$ is the weight-$\mu$ component of $m$. Conversely, given a unital $\dot\Dc_R(B)$-module $M$, set $M_\mu=1_\mu M$ and define $xm=(x1_\mu)m$ for $m\in M_\mu$. Theorem~\ref{unital:main} identifies the modified form of $\Dc_\A(B)$ with $\dot\Dc_\A(B)$, so these actions are well defined after base change to $R$, are mutually inverse, and identify morphisms. Because the coproduct maps \eqref{dot:coproduct} are induced by the coproduct of $\Dc_R(B)$, the equivalence preserves tensor products and the unit object.
\end{proof}

\begin{corollary}[The unital Kostant specialization]\label{unital:classical}
Let $R=\Z[1/2]$ and take the Cartan algebra $\T_\A(B)$ of Theorem~\ref{unital:main}. With the twist $F$ in \eqref{dot:finite-twist}, there is a Hopf superalgebra isomorphism
\begin{equation}\label{unital:kostant}
 \left(
 \frac{R\otimes_{\varphi_1,\A}\Dc_\A(B)}
      {(K_\lambda-1:\lambda\in\Lambda)}
 \right)^F\simeq\mathcal K_R(\gdeg).
\end{equation}
For the lattice Cartan algebras, $K_\lambda=1$ already holds in the specialization; for $\T_Q$, these relations remove the involution $\overline{K_\theta}$ of Lemma~\ref{d:toralfibre}.
\end{corollary}
\begin{proof}
Corollary~\ref{torus:classical-lattice} and Lemma~\ref{d:toralfibre} identify the augmented Cartan specialization with $\operatorname{Bin}_R(X^*)$, while the positive and negative PBW factors agree with those of the modified form. The antipode correction \eqref{core:antipode-correction} and the divided-power identities \eqref{core:divided-correction} hold prior to weight evaluation; they fix the Cartan part and induce an isomorphism of the unital integral PBW spans, with inverse given by the second divided-power formula. The tensor $F$ is a finite element of the tensor square of this unital form, and Section~\ref{core:evensection} shows that conjugation by $F$ makes the corrected even generators primitive while keeping the odd and Cartan generators primitive. This proves \eqref{unital:kostant}.
\end{proof}

\subsection{Changing the Cartan algebra of an integral form}
\label{core:cartan-changes}

Starting from a Hopf integral form $\Dc=L^-\T L^+$, we now describe how to enlarge or restrict its Cartan algebra, or pass to a central quotient, while keeping the positive and negative parts $L^\pm$ and their PBW bases unchanged.

Let $\A$ be a domain with fraction field $\F$, and let $U$ be a generic quantum double with Cartan algebra $\F[\Lambda]$. Suppose that $\Dc$ is a Hopf $\A$-form of $U$ with subalgebras $L^-$, $\T$, and $L^+$ such that $\T$ is a free Hopf $\A$-form of $\F[\Lambda]$, $L^\pm$ have homogeneous $\A$-bases consisting of the prescribed PBW monomials, and multiplication gives an isomorphism
\[
 L^-\otimes_\A\T\otimes_\A L^+\xrightarrow{\ \sim\ }\Dc.
\]

\begin{proposition}[Changes of the Cartan algebra]
\label{core:cartan-change}\leavevmode
\begin{enumerate}[label=\textup{(\roman*)}]
\item \emph{Enlargement.} Let $\widetilde U\supseteq U$ be a generic double with the same root halves and Cartan algebra $\F[\widetilde\Lambda]\supseteq\F[\Lambda]$ (possibly $\widetilde U=U$), and let $\widetilde\T\supseteq\T$ be a free Hopf $\A$-form of $\F[\widetilde\Lambda]$ containing $\A[\widetilde\Lambda]$ and preserved by the weight shifts $\operatorname{sh}_\gamma$. Then
\[
 \widetilde\Dc=L^-\widetilde\T L^+
\]
is a free Hopf $\A$-form of $\widetilde U$, generated by $\Dc$ and $\widetilde\T$.

\item \emph{Restriction.} Suppose $\A=\Z[v^{\pm1}]$ and $\T=\T(\Lambda,X)$ for the lattice pairing of Section~\ref{torus:lattices}. Let $\Lambda_0\subseteq\Lambda$ be a sublattice such that the generic subalgebra $U_0$ with the same positive and negative parts and Cartan algebra $\F[\Lambda_0]$ is a Hopf subalgebra of $U$. Put $\T_0=\T\cap\F[\Lambda_0]$. Then
\[
 \Dc\cap U_0=L^-\T_0L^+
\]
is a free Hopf $\A$-form of $U_0$.

\item \emph{Central quotient.} Let $\mathcal Z\subseteq\T$ be a Hopf subalgebra central in $\Dc$, and put $\mathcal Z^+=\ker(\varepsilon|_{\mathcal Z})$. If $\overline\T=\T/\T\mathcal Z^+$ is free over $\A$, then $\overline\Dc=\Dc/\Dc\mathcal Z^+$ is a free Hopf $\A$-form of the corresponding generic central quotient.
\end{enumerate}
In each case, multiplication is an $\A$-module isomorphism from the tensor product of $L^-$, the new Cartan algebra, and $L^+$ onto the new form.
\end{proposition}
\begin{proof}
For (i), Proposition~\ref{unital:criterion} applies to $\widetilde U$ and $\widetilde\T$, since the Cartan coefficients of mixed products lie in $\T\subseteq\widetilde\T$; the weight shifts and multiplication in $\Dc$ put every word in $\Dc$ and $\widetilde\T$ into triangular order, so $\widetilde\Dc$ is the subalgebra they generate.

For (ii), restrict the evaluation lattice by setting
\[
 X_0=\{\langle\,\cdot\,,\mu\rangle|_{\Lambda_0}:
                    \mu\in X\}
 \subseteq\operatorname{Hom}_{\Z}(\Lambda_0,\Z).
\]
By \eqref{torus:evaluation-algebra}, $\T_0=\T(\Lambda_0,X_0)$. The induced pairing is nondegenerate because restriction of linear functionals is surjective over $\Q$, so Corollary~\ref{torus:lattice} gives a free Newton basis for $\T_0$. Applying the same evaluation argument to both Cartan tensor factors yields
\[
 (\T\otimes_\A\T)\cap\F[\Lambda_0\oplus\Lambda_0]
                 =\T_0\otimes_\A\T_0.
\]
Comparing coefficients of the root PBW monomials first in $U$ and then in $U\otimes_\F U$ gives
\[
 \Dc\cap U_0=L^-\T_0L^+,\qquad
 (\Dc\otimes_\A\Dc)\cap(U_0\otimes_\F U_0)
        =(\Dc\cap U_0)\otimes_\A(\Dc\cap U_0).
\]
For $x\in\Dc\cap U_0$, the coproduct $\Delta(x)$ lies in both $\Dc\otimes_\A\Dc$ and $U_0\otimes_\F U_0$, hence in $(\Dc\cap U_0)\otimes_\A(\Dc\cap U_0)$. Multiplication, counit, and antipode also restrict to $\Dc\cap U_0$, making it a Hopf $\A$-subalgebra. For the simple-generator coproducts used here, the Hopf-subalgebra hypothesis on $U_0$ holds whenever $K_i^{\pm1}\in\F[\Lambda_0]$ for every simple root.

For (iii), centrality of $\mathcal Z$ and the triangular decomposition identify $\Dc\mathcal Z^+$ with $L^-\otimes_\A(\T\mathcal Z^+)\otimes_\A L^+$, so the quotient has the stated free basis. Because $\mathcal Z^+$ is a coideal stable under the antipode, $\Dc\mathcal Z^+$ is a Hopf ideal, and localization at $\A\setminus\{0\}$ identifies the generic quotient.
\end{proof}

\begin{corollary}[Compatibility with Lusztig isomorphisms]
\label{core:cartan-maps}
Suppose a Lusztig isomorphism and its inverse preserve the original integral forms. They induce isomorphisms of the new forms if they preserve the enlarged Cartan algebras in \textup{(i)}, the generic subalgebras $U_0$ in \textup{(ii)}, or the central augmentation ideals in \textup{(iii)}. If two composites agree on the original integral forms (and, in \textup{(i)} with $\widetilde U\ne U$, on the group-like elements of $\widetilde\T$), their induced maps agree on the new forms.
\end{corollary}
\begin{proof}
The preservation assertions follow from the generators in (i), the intersection in (ii), and the quotient in (iii), and similarly for the inverse. Equal composites on the original forms agree over $\F$, hence on the new forms in (i) and (ii), and equalities also descend to the quotients in (iii).
\end{proof}

\subsection{Special-linear and projective forms}\label{a:typea}
We apply Proposition~\ref{core:cartan-change} to the form for $\mathfrak{gl}(M|N)$, where $M=m+1$, $N=n+1$, and $L=M+N$. In the ordered basis $w_1,\ldots,w_L$ of $P$, let $s_i=(w_i,w_i)\in\{1,-1\}$. The root lattice and a basis for it are
\[
 Q=\left\{\sum_i c_iw_i:\sum_i c_i=0\right\},\qquad
 \nu_i=w_i-w_L\quad(i<L).
\]
We retain this $Q$-grading and the same parity lift on both root halves. Because the pairing on $P$ is unimodular and $Q$ is primitive in $P$, restriction maps $P$ onto the dual lattice $Q^*=\operatorname{Hom}_\Z(Q,\Z)$ with kernel $\Z\gamma$, where $\gamma=\sum_i s_iw_i$; this identifies $Q^*$ with $P/\Z\gamma$, as in Table~\ref{conv:cartantable}. Hence $\T(P,P)\cap\F[Q]=\T(Q,P/\Z\gamma)$, and we set
\begin{equation}\label{a:slorder}
 \T(Q,P/\Z\gamma)=\bigotimes_{i<L}I_v(K_{\nu_i}),\qquad
 \Dc_{\rm sl}=L^-\T(Q,P/\Z\gamma)L^+.
\end{equation}
For $M=N=r\ge2$, put
\[
 \gamma=\sum_{i=1}^r\varepsilon_i-\sum_{a=1}^r\delta_a
        =\sum_i s_iw_i\in Q,\qquad \T_\gamma=I_v(K_\gamma).
\]
Since $(\gamma,Q)=0$, the subalgebra $\T_\gamma$ is central in $\Dc_{\rm sl}$. With $\T_\gamma^+=\ker(\varepsilon|_{\T_\gamma})$, define
\begin{equation}\label{a:pslorder}
 \Dc_{\rm psl}=\Dc_{\rm sl}/\Dc_{\rm sl}\T_\gamma^+.
\end{equation}

\begin{corollary}[Restriction and central quotient]\label{a:psl}
The algebra $\Dc_{\rm sl}$ is a free triangular Hopf $\A$-form of the quantum $\mathfrak{sl}(M|N)$ algebra with toral lattice $Q$. For $M=N=r\ge2$, $\Dc_{\rm psl}$ is a free triangular Hopf $\A$-form of the quantum $\mathfrak{psl}(r|r)$ algebra with toral lattice $Q/\Z\gamma$, whose PBW basis has Newton index zero in the $\gamma$-direction. The Lusztig maps and their inverses restrict or descend to these forms. In each case, for the corresponding Lie superalgebra $\g$, the specialization at $v=1$ over $\Q$ is isomorphic to $U(\g_{\bar0}\ltimes\g_{\bar1}^{\rm ab})$ as a Hopf superalgebra after the twist of Corollary~\ref{unital:classical}.
\end{corollary}
\begin{proof}
Proposition~\ref{core:cartan-change}(ii) yields the special-linear Hopf form $\Dc_{\rm sl}$. At $v=1$, the Cartan vector attached to $\lambda=\sum_i c_iw_i$ is $H_\lambda=\sum_i s_ic_iE_{ii}$, of supertrace $\sum_i c_i$, so $Q$ cuts out precisely the supertrace-zero Cartan subspace. Extending Corollary~\ref{unital:classical} to $\Q$ gives the specialization, since the antipode correction of the even root generators fixes the entire Cartan subspace.

In the balanced case $M=N=r\ge2$, the coefficients of $\gamma$ in the basis $\{\nu_i\}$ are $\pm1$, so $Q=\Z\gamma\oplus Q'$ for a complement $Q'$, giving $\T(Q,P/\Z\gamma)=\T_\gamma\otimes_{\A}\T(Q',Q'^*)$. The quotient map identifies $Q'$ with $Q/\Z\gamma$, so augmenting $\T_\gamma$ yields $\T(Q/\Z\gamma,(Q/\Z\gamma)^*)$. Under $Q^*\simeq P/\Z\gamma$, the functionals vanishing on $\gamma$ are represented by $Q/\Z\gamma$ since $(\gamma,\sum_i c_iw_i)=\sum_i c_i$, identifying $(Q/\Z\gamma)^*$ with $Q/\Z\gamma$ and producing the Cartan algebra $\T(Q/\Z\gamma,Q/\Z\gamma)$ of Table~\ref{conv:cartantable}. Proposition~\ref{core:cartan-change}(iii) then yields $\Dc_{\rm psl}$ and its PBW basis. Generically this quotient imposes $K_\gamma=1$; over $\A$ the full augmentation $\T_\gamma^+$ is required, since $K_\gamma=1$ alone would leave $(v-1)J_1(K_\gamma;v)=0$. After specialization at $v=1$ over $\Q$, the central augmentation kills $H_\gamma=I_{2r}$, giving the asserted specialization of the projective form.

Finally, the reflection maps fix the toral labels, and coordinate permutations preserve $Q$ (and the central direction $\Z\gamma$ in the balanced case), so Corollary~\ref{core:cartan-maps} applies to the reflection maps and their inverses; unit characters of $Q$ fix the Cartan algebra, so the same holds for the normalized maps. Note that the full $Q$-grading continues to distinguish PBW vectors even when their projective Cartan weights coincide, as can occur for $r=2$.
\end{proof}

\subsection{The Cartan algebra for rational parameters}\label{d:cartanchoices}
For rational $\alpha$ in type $D(2,1;\alpha)$, we now enlarge the Cartan algebra $\T_Q$ of \eqref{d:TQ} to $\T(Q,Q)$ over the same coefficient ring while keeping both root parts unchanged. The original algebra $\T_Q$ is obtained by the same parameter specializations as the root parts in Proposition~\ref{d:basechange} (for the Cartan algebra this follows from \eqref{torus:universal}). At $v=1$, the two specializations agree over $\Z[1/2]$ after imposing $K_\theta=1$ on the original form (Corollary~\ref{d:latfibre}); at roots of unity their finite tori differ, and Corollary~\ref{fr:dlat} relates the resulting small quantum supergroups.

\begin{proposition}[An enlargement of the Cartan algebra]\label{d:enlargements}
Let $\alpha=a/b\in\Q$, and let $\T^{\rm lat}=\T(Q,Q)$ for the integral form $(w_i,w_j)=\delta_{ij}d_i^{\mathrm D}/2$. Then $\T_Q\subsetneq\T^{\rm lat}$, and
\[
 \Dc^{\rm lat}_\A(B)=L^-_\A(B)\T^{\rm lat}L^+_\A(B)
\]
is a free triangular Hopf $\A$-form. Every Lusztig isomorphism and its inverse preserves these forms.
\end{proposition}
\begin{proof}
In the basis $(x,y,z)$ of \eqref{d:frames}, the Gram matrix is
\[
 \begin{pmatrix}0&b&a\\b&0&-a-b\\a&-a-b&0\end{pmatrix},
 \qquad \det=-2ab(a+b)\ne0.
\]
Corollary~\ref{torus:lattice} shows that $\T^{\rm lat}$ is a free Hopf $\A$-form. At any weight $\mu\in Q$, the variable $K_{2w_a}$ evaluates to $v_a^{\mu_a}$, so each Newton factor of $\T_{\rm ev}$ lies in $\T^{\rm lat}$, as does every $K_\nu$ ($\nu\in Q$). Weight shifts preserve the evaluation set, and coordinate sign changes preserve both the form and $Q$.

Proposition~\ref{core:cartan-change}(i) therefore yields the free triangular Hopf form $\Dc^{\rm lat}_\A(B)$. Because each reflection and its inverse preserves the original form and fixes every $K_\lambda$, Corollary~\ref{core:cartan-maps} gives the integral maps on the enlarged forms.

Finally, the inclusion $\T_Q\subset\T^{\rm lat}$ is strict: the element
\[
 H_\theta=\frac{K_\theta-1}{v-1}
\]
belongs to $\T^{\rm lat}$ because $(\theta,Q)\subseteq\Z$, whereas if $H_\theta$ belonged to $\T_Q$, specializing $(v-1)H_\theta=K_\theta-1$ at $v=1$ would force $\overline{K_\theta}=1$, contradicting the linear independence of $1$ and $\overline{K_\theta}$ in Lemma~\ref{d:toralfibre}.
\end{proof}

\begin{remark}[Obstruction for nonrational $\alpha$]
For nonrational $\alpha$, no $\A$-subalgebra $\mathcal T\subset\F[Q]$ stable under weight shifts with $\mathcal T\cap\F=\A$ can contain $H_\theta=(K_\theta-1)/(v-1)$. Indeed, $b(\theta,2w_2)=u$, so $\operatorname{sh}_{-2w_2}(K_\theta)=uK_\theta$ and
\[
 \operatorname{sh}_{-2w_2}(H_\theta)-uH_\theta=\frac{u-1}{v-1}\notin\A;
\]
adjoining $H_\theta$ would therefore require enlarging the coefficient ring.
\end{remark}

\begin{proposition}[Comparison with $\mathfrak{osp}(4|2)$]\label{d:ospcomparison}
At $\alpha=1$, identify the roots and parity lifts as in Section~\ref{d:osp-root-comparison}. For every ordered simple system $B$, the form $\Dc^{\rm lat}_\A(B)$ of Proposition~\ref{d:enlargements} agrees with the $\mathfrak{osp}(4|2)$ unital form obtained from Section~\ref{ag:acdf} by Theorem~\ref{unital:main}, over the same Laurent ring. The form $\Dc_\A(B)$ has the same two root subalgebras and a strictly smaller Cartan subalgebra.
\end{proposition}
\begin{proof}
Section~\ref{d:osp-root-comparison} identifies the bicharacters, root vectors, parity lifts, and divided powers at $\alpha=1$ (using the Lie superalgebra isomorphism $\mathfrak d(2,1;1)\simeq\mathfrak{osp}(4|2)$; see \cite[Introduction and Section~3.1]{IG}). Both integral forms share the generic toral lattice $Q$ and enlarged Cartan algebra $\T(Q,Q)$, so the triangular unital forms coincide. Strictness follows from Proposition~\ref{d:enlargements}.
\end{proof}

\begin{corollary}[Specialization with the enlarged Cartan algebra]\label{d:latfibre}
For rational $\alpha$, the specialization $R\otimes_{\varphi_1,\A}\Dc^{\rm lat}_\A(B)$, with $R=\Z[1/2]$, is isomorphic to $\mathcal K_R(\gdeg)$ as a Hopf superalgebra after the twist in \eqref{dot:finite-twist}. No further toral quotient is needed.
\end{corollary}
\begin{proof}
By Corollary~\ref{torus:classical-lattice}, the enlarged Cartan algebra $\T(Q,Q)$ specializes to $\operatorname{Bin}_R(Q^*)$, with all $K_\nu$ specializing to $1$. Lemma~\ref{d:toralfibre} gives the same algebra for $\T_Q$ after toral augmentation. Because both identifications match evaluation on $Q$, the inclusion $\T_Q\hookrightarrow\T(Q,Q)$ specializes to the identity on $\operatorname{Bin}_R(Q^*)$. Since the root PBW factors are unchanged, the inclusion of unital forms induces an isomorphism after specialization and toral augmentation, and Corollary~\ref{unital:classical} applies.
\end{proof}

% ===============================================================
% ===============================================================
\section{Quantum Frobenius}\label{fr:section}
For every specialization of the parameters to roots of unity we construct quantum Frobenius as the quotient of the specialized unital form by the ideal generated by the image of the De Concini--Kac forms in low degrees (Theorem~\ref{fr:general}). The argument has four steps: the finite image $u_\varphi$ of the dual forms and the quotient PBW basis (Section~\ref{fr:small-image}); braided cocommutativity of the quotient from the canonical tensor, followed by primitivity of the surviving root factors using the triangular PBW coproduct; a rank-one computation of the opposite-root brackets (Lemma~\ref{fr:rankone}); and comparison of PBW bases. The modified version (Theorem~\ref{dot:fr-main}) follows by restricting to weights (Section~\ref{dot:fr-target}). At admissible odd orders the target is $U(\g_{\bar0})$ (Theorem~\ref{fr:main}), and the dual forms are distinguished pre-Nichols algebras (Proposition~\ref{dual:recognition}).
\subsection{The rescaled roots}\label{fr:rescaled-roots}
At a root of unity, a divided power $P_{\beta,n}$ at a nonisotropic root survives under Frobenius only when $n$ is a multiple of the order $N_\beta$ of the specialized self-braiding (compare the quantum Lucas formula \eqref{fr:lucas}). The surviving root vectors therefore have degrees $N_\beta\beta$, and we first show that these degrees form a root system, the root system of the Frobenius target. Let $\varphi\colon\A\to\C$ send every Laurent parameter to a root of unity, and put $\Dc_\varphi=\C\otimes_{\varphi,\A}\Dc_\A(B)$ and $\dot\Dc_\varphi=\C\otimes_{\varphi,\A}\dot\Dc_\A(B)$. Write $L=\operatorname{ord}(\varphi(v))$. We write $P^\pm_{\beta,n}=P_{\pm\beta,n}$ and use the same notation for their specialized images. For a nonisotropic reduced root $\beta$, set
\begin{equation}\label{fr:general-period}
 \eta_\beta=(-1)^{p(\beta)},\qquad \zeta_\beta=\varphi(v_\beta),
 \qquad N_\beta=\operatorname{ord}(\eta_\beta \zeta_\beta^2),
 \qquad \beta^*=N_\beta\beta.
\end{equation}
For an isotropic root we put $N_\beta=2$; it does not contribute a target root. Set
\begin{equation}\label{fr:general-roots}
 \Phi_\varphi=\{\beta^*:\beta\in\Phi^{\rm red}
                         \text{ nonisotropic}\},\qquad
 Q_\varphi=\Z\Phi_\varphi.
\end{equation}
The positive roots are those obtained from the positive reduced roots of $B$, and their indecomposable elements form a simple system $\Pi_\varphi$. For $\beta^*,\gamma^*\in\Pi_\varphi$, the Cartan matrix is given in terms of the ordinary coroot pairing $\langle\beta^\vee,\gamma\rangle=2(\beta,\gamma)/(\beta,\beta)$ by
\begin{equation}\label{fr:general-cartan}
 c^*_{\beta\gamma}
 =\frac{N_\gamma}{N_\beta}\langle\beta^\vee,\gamma\rangle.
\end{equation}

\begin{lemma}[The rescaled roots]\label{fr:rootdata}
The set $\Phi_\varphi$ is a reduced finite root system. Moreover,
\begin{equation}\label{fr:residual-signs}
 b_\varphi(2Q,Q_\varphi)=1,\qquad
 \chi_\varphi(\gamma,\delta)=\chi_\varphi(\delta,\gamma)
       \in\{1,-1\},\qquad
 \chi_\varphi(\gamma,\gamma)=1
 \qquad(\gamma,\delta\in Q_\varphi).
\end{equation}
\end{lemma}
\begin{proof}
For a nonisotropic root $\beta$, we have $\zeta_\beta^{2N_\beta}=\eta_\beta^{N_\beta}$ and $b_\varphi(\alpha,\beta)=\zeta_\beta^{\langle\beta^\vee,\alpha\rangle}$. The coroot pairings are integers, and are even when $\beta$ is nonisotropic odd; this proves the first identity in \eqref{fr:residual-signs}. Symmetry of $b$ then yields the second, and $\chi_\varphi(\beta^*,\beta^*)=(\eta_\beta \zeta_\beta^2)^{N_\beta^2}=1$, so multiplicativity gives the last identity on $Q_\varphi$.

An even root with $v_\beta=v^d$ has period $L/\gcd(L,2d)$, while a nonisotropic odd root has $v_\beta=v^{-1}$ and period
\[
 N_{\rm odd}=
 \begin{cases}
  2L,&L\text{ odd},\\
  L,&L\equiv2\pmod4,\\
  L/2,&L\equiv0\pmod8,\\
  L/4,&L\equiv4\pmod8.
 \end{cases}
\]
In an even $B_r$ or $C_r$ component, the ratio of the short-root period to the long-root period is $1$ if $4\nmid L$ and $2$ otherwise. For the component with odd short roots in $B(m,n)$, that ratio is $1$ when $L\equiv4\pmod8$ and $2$ otherwise. In $G_2$ it is $1$ if $3\nmid L$ and $3$ if $3\mid L$. Each such rescaling produces either the original root system or its dual; the $A$ and $D$ components are rescaled uniformly, and all remaining components are $A_1$. Hence $\Phi_\varphi$ is a reduced finite root system for every root-of-unity specialization, including $L=1,2$, with Cartan matrix \eqref{fr:general-cartan}.
\end{proof}
\subsection{Cartan specializations at roots of unity}\label{dfr:section}
We first describe the root-of-unity specializations of the integral Cartan algebras from Lemma~\ref{torus:newtonlemma}(4). Each specialization decomposes as the tensor product of a finite group algebra $\C[\Gamma_\varphi]$ and a polynomial algebra on primitive Cartan elements (for the ordinary Lusztig Cartan algebra, see \cite[Theorem~4.1]{Len} and \cite[Theorem~3.10]{AAVHopf}). Throughout, we write $M_j$ for the orders of the specialized Cartan Newton parameters; these need not equal the root self-braiding orders $N_\beta$ of \eqref{fr:general-period}.

\paragraph{One variable.}
For a Laurent monomial parameter $q$, let $I_{q,\A}(K)$ be the Newton algebra obtained by base change from its one-variable construction, and fix $\varphi\colon\A\to\C$ such that $\zeta_q=\varphi(q)$ has finite order $M$. By Lemma~\ref{torus:newtonlemma}(4) and the base-change identity \eqref{torus:universal},
\begin{equation}\label{dfr:rankoneiso}
 \C\otimes_{\varphi,\A}I_{q,\A}(K)
 \simeq\C[K^{\pm1}]/(K^M-1)\otimes\C[H],\qquad
 H=\frac1M\overline{\frac{K^M-1}{q^M-1}}.
\end{equation}
Here $K$ is group-like and $H$ is primitive (also when $M=1$). Note that $H=H_M/M$ in the notation of Lemma~\ref{torus:newtonlemma}(4), so the weight shift $K\mapsto q^cK$ sends $H$ to $H+c/M$. For $a\in\Z$, evaluation at $K=q^{Ma}$ before specialization induces the character of the specialized algebra with $K=1$ and $H=a$.

\paragraph{Lattice Cartan algebras.}
Choose Smith bases $\lambda_j,\mu_j$ with $\langle\lambda_i,\mu_j\rangle=\delta_{ij}d_j$ and set $q_j=v^{d_j}$ as in Corollary~\ref{torus:lattice}. For a root of unity $v=\zeta$, put $M_j=\operatorname{ord}(\zeta^{d_j})$. Then
\begin{equation}\label{fr:torus}
 \T_\varphi=\C[\Gamma_\varphi]\otimes\C[H_1,\ldots,H_r],\qquad
 \Gamma_\varphi=\Lambda/\sum_j\Z M_j\lambda_j,\qquad
 H_j=\frac1{M_j}\overline{\frac{K_{\lambda_j}^{M_j}-1}{q_j^{M_j}-1}}.
\end{equation}
Equivalently, $\Gamma_\varphi=\Lambda/\Lambda_\varphi$, where
\[
 \Lambda_\varphi=\{\lambda\in\Lambda:
   \varphi(v^{\langle\lambda,\mu\rangle})=1
   \text{ for every }\mu\in X\}=\sum_j\Z M_j\lambda_j.
\]
All $H_j$ are primitive. If $K_{\lambda_j}X_\beta K_{\lambda_j}^{-1}=v^{b_{j\beta}}X_\beta$, the Newton shift formula yields
\begin{equation}\label{fr:toralweights}
 [H_j,P_{\beta,n}]=\frac{n b_{j\beta}}{M_jd_j}P_{\beta,n},
\end{equation}
obtained by specializing $(v^{M_j n b_{j\beta}}-1)K_{\lambda_j}^{M_j}/(M_j(q_j^{M_j}-1))$.

For the projective form, we specialize the central quotient of Corollary~\ref{a:psl}: choosing $\lambda_1=\gamma$ in the special-linear toral lattice $Q$ gives $q_1=v$, and augmenting $I_v(K_\gamma)$ sets both its finite group coordinate to $1$ and $H_1$ to $0$. Omitting this coordinate in \eqref{fr:torus} leaves $r=2M-2$ for $\mathfrak{psl}(M|M)$.

\paragraph{Type $D(2,1;\alpha)$.}
\begin{proposition}[The specialized Cartan algebra]\label{dfr:torus}
Suppose that each $\varphi(v_a)$ has finite order $M_a$. Then
\begin{equation}\label{dfr:fulltorus}
 \T_{Q,\varphi}\simeq
 \C[Q/\sum_{a=1}^3 2M_a\Z w_a]\otimes\C[H_1,H_2,H_3],
 \qquad
 H_a=\frac1{M_a}\overline{\frac{K_{2w_a}^{M_a}-1}{v_a^{M_a}-1}}.
\end{equation}
The finite group has order $2M_1M_2M_3$, and the $H_a$ are primitive.
\end{proposition}
Here $M_a=\operatorname{ord}(\varphi(v_a))$ determines the Cartan factor, whereas the Frobenius rescaling of $2w_a$ uses $N_{2w_a}=\operatorname{ord}(\varphi(v_a)^2)$ from \eqref{fr:general-period}.
\begin{proof}
Applying \eqref{dfr:rankoneiso} to the three Newton factors of \eqref{d:TQ} yields the finite group $2P/\sum_a2M_a\Z w_a$. Adjoining $K_\theta$ with its square relation replaces $2P$ by $Q$ without changing the polynomial variables. The basis \eqref{d:torusbasis} gives the tensor-product decomposition, and its group order follows from $[Q:2P]=[P:2P]/[P:Q]=8/4=2$.
\end{proof}

\subsection{The finite image of the dual forms and the Frobenius ideal}\label{fr:small-image}
Write $\T_\varphi=\C[\Gamma_\varphi]\otimes \operatorname{Sym}(\mathfrak h_\varphi)$ for the specialized Cartan algebra of Section~\ref{dfr:section}, where $\mathfrak h_\varphi$ is the space of its primitive elements. To construct the finite subalgebra (compare \cite[Theorem~5.6, \S5.8, and \S5.12]{L90}), set
\[
 U_\A^{\rm DK}(B)=R^-\A[\Lambda]R^+\subset\Dc_\A(B),\qquad
 u_\varphi=\operatorname{im}
   \bigl(\C\otimes_{\varphi,\A}U_\A^{\rm DK}(B)\longrightarrow\Dc_\varphi\bigr).
\]

\begin{lemma}[The finite image of the dual forms]\label{fr:smallpbw}
The module $U_\A^{\rm DK}(B)$ is a Hopf $\A$-superalgebra with triangular PBW basis. Its image $u_\varphi$ is a finite-dimensional Hopf superalgebra with basis
\[
 \left(\prod_\beta P^-_{\beta,r_\beta}\right)
 K_\lambda
 \left(\prod_\beta P^+_{\beta,s_\beta}\right),
 \qquad 0\le r_\beta,s_\beta<N_\beta,\quad
 \lambda\in\Gamma_\varphi.
\]
Every integral Lusztig isomorphism and its inverse identify the corresponding forms $U_\A^{\rm DK}(B)$ and their finite images.
\end{lemma}
\begin{proof}
Since $R^+\subset L^+$ pairs integrally with $R^-$, the multiplication formulas of the double have coefficients in $\A[\Lambda]$; Theorem~\ref{dual:perfect} gives the coproduct and antipodes, and the generic triangular decomposition yields the free basis. By \eqref{dual:root-generators}, $(z^\pm_\beta)^n=(\kappa^{\rm int}_\beta)^nf_\beta(n)P^\pm_{\beta,n}$. For $N_\beta>1$ the coefficient $\varphi((\kappa^{\rm int}_\beta)^n f_\beta(n))$ is nonzero precisely when $n<N_\beta$, while for $N_\beta=1$ it vanishes for every $n>0$ (then $\varphi(\kappa^{\rm int}_\beta)=0$); at an isotropic root the exponents are $0,1$ and $\kappa^{\rm int}_\beta=1$. Since the image of $\A[\Lambda]$ in $\T_\varphi$ is $\C[\Gamma_\varphi]$, the triangular PBW basis of $\Dc_\varphi$ yields the stated basis.

For reflection invariance, choose the two reduced expressions in \eqref{core:reflection-words}: complementary root factors map to one another, the reflecting factor passes to the opposite half up to a toral monomial and a unit, and the factors $\kappa_\beta^{\rm int}$ at the same root agree up to a unit. Hence every PBW generator maps into the target form, and applying the inverse gives equality, integrally and after specialization.
\end{proof}

Let $C_\varphi$ be the image of $2Q$ in $\Gamma_\varphi$, and set
\begin{equation}\label{fr:residual-group}
 G_\varphi=\Gamma_\varphi/C_\varphi,\qquad
 g_\lambda=\text{the image of }K_\lambda\text{ in }G_\varphi.
\end{equation}
Killing the root generators of $u_\varphi$ and sending $K_\lambda$ to $g_\lambda$ defines a Hopf surjection $u_\varphi\to\C[G_\varphi]$; we write $\mathfrak a_\varphi$ for its kernel. Indeed, setting the root generators to zero in the generic double is an algebra map when $K_\alpha^2=1$ for all $\alpha\in Q$, its restriction to $U_\A^{\rm DK}(B)$ is integral, and the PBW basis of Lemma~\ref{fr:smallpbw} shows that it factors through $u_\varphi$. Quotienting by $C_\varphi$ is forced: at an isotropic simple root, or a nonisotropic simple root with $N_i>1$, killing the positive and negative generators forces $K_i^2=1$ by their commutator, while for $N_i=1$ the equality $K_i^2=1$ already holds in the specialized Newton Cartan algebra.

\begin{lemma}[The Frobenius ideal and the quotient PBW basis]\label{fr:free}\label{fr:mixedideal}
The products $\mathfrak a_\varphi\Dc_\varphi =\Dc_\varphi\mathfrak a_\varphi$ coincide, and this ideal is a Hopf ideal. Let $H_1,\ldots,H_r$ be the primitive Cartan basis in \eqref{fr:torus} or \eqref{dfr:fulltorus}. The algebra $\Dc_\varphi$ is free over $u_\varphi$ on either side, with basis
\[
 \left(\prod_\beta P^-_{\beta,N_\beta a_\beta}\right)
 H_1^{c_1}\cdots H_r^{c_r}
 \left(\prod_\beta P^+_{\beta,N_\beta b_\beta}\right),
\]
where the products run over the nonisotropic positive reduced roots and all exponents are nonnegative. Consequently, $\overline\Dc_\varphi=\Dc_\varphi/(\mathfrak a_\varphi\Dc_\varphi)$ has the corresponding triangular PBW basis with a factor $g\in G_\varphi$ inserted between the negative and Cartan factors.
\end{lemma}
\begin{proof}
\emph{Step 1: Two-sidedness.} The quantum Lucas formula \cite[Lemma~34.1.2]{L}, applied with Gaussian parameter $\eta_\beta \zeta_\beta^2$, gives for either sign and $0\leq r<N=N_\beta$
\begin{equation}\label{fr:lucas}
 P^\pm_{\beta,Na}P^\pm_{\beta,r}
 =\zeta_\beta^{-Nar}P^\pm_{\beta,Na+r},\qquad
 P^\pm_{\beta,Na}P^\pm_{\beta,Nb}
 =\zeta_\beta^{-N^2ab}\binom{a+b}{a}P^\pm_{\beta,N(a+b)}.
\end{equation}
Hence $\Dc_\varphi$ is generated by $u_\varphi$, $\T_\varphi$ and the first surviving divided powers $P^\pm_{\beta,N_\beta}$ at nonisotropic roots. Let $z^-_\gamma$ be a generator of $R^-$ at a positive reduced root $\gamma$. The multiplication formula of the double, before specialization, gives
\begin{equation}\label{fr:general-mixed}
 P^+_{\alpha_i,N_i}z^-_\gamma
 -(-1)^{N_ip_ip(\gamma)}z^-_\gamma P^+_{\alpha_i,N_i}
 \in\sum_{0\leq a<N_i}
 (R^-\cap U^-_{-\gamma+(N_i-a)\alpha_i})
                    \A[\Lambda]P^+_{\alpha_i,a}.
\end{equation}
Here the subtracted term comes from pairing only degree-zero coproduct factors; every remaining term carries a positive factor $P^+_{\alpha_i,a}$ with $0\le a<N_i$ and has integral coefficients from pairings with coproduct factors of $R^-$. For $0<a<N_i$ the term contains a nonconstant factor in $u_\varphi$; for $a=0$ its negative degree is nonzero unless $\gamma=N_i\alpha_i$, which forces $N_i=1$, and then $z^-_{\alpha_i}$ has zero image. The same holds with the signs interchanged. For factors of the same sign we use the complementary root factors of \eqref{core:reflection-words}: a reflection moves the factor at $\alpha_i$ to the opposite half, preserves the complementary half, and preserves $u_\varphi$ and $\mathfrak a_\varphi$ (Lemma~\ref{fr:smallpbw}); the mixed calculation then applies, while a root factor commutes with its own divided powers. Transporting any nonisotropic root to a simple root, we see that the surviving divided powers normalize $\mathfrak a_\varphi\Dc_\varphi$. Primitive Cartan elements shift root factors in $u_\varphi$ by scalars, and by \eqref{fr:residual-signs} the surviving divided powers commute with $K_c$ for $c\in C_\varphi$, so $\mathfrak a_\varphi\Dc_\varphi$ is two-sided. The bijective antipode exchanges the two products, and the Hopf-ideal properties follow from those of $\mathfrak a_\varphi$.

\emph{Step 2: Freeness.} Write each nonisotropic root exponent uniquely as $N_\beta a_\beta+r_\beta$ with $0\le r_\beta<N_\beta$; by \eqref{fr:lucas} the product of the corresponding small and large divided powers is a nonzero multiple of the divided power with exponent $N_\beta a_\beta+r_\beta$. Multiply a PBW monomial of $u_\varphi$ by one of the displayed monomials and straighten, filtering first by total positive and negative height, then by Cartan degree, and finally by the convex PBW order in each half. Commuting opposite signs lowers the first degree, moving $H_j$ past a root factor adds a scalar and lowers the Cartan degree, and the leading term has nonzero coefficient by \eqref{fr:lucas}. Uniqueness of Euclidean division shows that these leading terms run through the PBW basis of $\Dc_\varphi$ exactly once. Placing the small monomial on the right gives right freeness, and dividing by $\mathfrak a_\varphi$ replaces $u_\varphi$ by $\C[G_\varphi]$.
\end{proof}

\paragraph{Coinvariants and braided cocommutativity.}
There is a Hopf projection $\pi\colon\overline\Dc_\varphi\to\C[G_\varphi]$ killing all root factors and primitive Cartan elements. To see this, evaluate the generic double at zero root generators and a character of $G_\varphi$: on a local Newton factor whose parameter has specialized order $M$, the toral value is a constant $\omega$ with $\omega^M=1$, evaluation at $K=\omega$ sends $(K^M-1)/(q^M-1)$ to zero before specialization, and \eqref{torus:local-newton} makes the evaluation regular while killing the primitive Cartan variable; since each root toral value has square $1$, setting the root generators to zero respects the mixed relations. Let
\[
 \mathcal H_\varphi=\{x\in\overline\Dc_\varphi:(\id\otimes\pi)\Delta(x)=x\otimes1\}
\]
be the right coinvariant subalgebra. Since $\pi$ is split by the inclusion of $\C[G_\varphi]$, the Radford--Majid biproduct construction \cite[Section~5]{RS} in super vector spaces equips $\mathcal H_\varphi$ with the braided coproduct $\underline\Delta_{\mathcal H}(x)=\sum x_{(1)}S(\pi(x_{(2)}))\otimes x_{(3)}$. Multiplying a negative element of degree $-\gamma$ by $g_\gamma$ makes it right coinvariant, so the quotient PBW basis identifies $\mathcal H_\varphi$ with the product of these adjusted negative factors, $\operatorname{Sym}(\mathfrak h_\varphi)$, and the positive factors; the coaction in degree $\gamma$ is $g_\gamma\otimes x$, the toral action is $b_\varphi(\lambda,\gamma)$, and $\Delta(x)=\sum x_{(1)}g_{|x_{(2)}|}\otimes x_{(2)}$ for $\underline\Delta_{\mathcal H}(x)=\sum x_{(1)}\otimes x_{(2)}$.

By Lemma~\ref{fr:smallpbw}, the image of $R^-$ in $\Dc_\varphi$ has PBW exponents $0\le a_\beta<N_\beta$, so only finitely many degrees contribute to the specialized canonical tensor $\Theta$ of \eqref{fr:canonical-tensor}, and every positive-degree contribution has second factor in $\mathfrak a_\varphi$. Hence Proposition~\ref{dual:canonical-prop} gives $\mathsf C^{-1}\Delta=c_{\mathrm s}\Delta$ on $\overline\Dc_\varphi$. On $\mathcal H_\varphi$, where every $K_{2\gamma}$ is $1$, toral commutation and the super sign turn this into
\begin{equation}\label{fr:braided-cocommutativity}
 \underline\Delta_{\mathcal H}=c_{\chi^*}\underline\Delta_{\mathcal H},\qquad
 \chi^*=\chi_\varphi|_{Q_\varphi\times Q_\varphi},
\end{equation}
where by \eqref{fr:residual-signs} $\chi^*$ is a symmetric sign bicharacter with $\chi^*(\gamma,\gamma)=1$.

\begin{lemma}[The surviving root factors]\label{fr:primitives}
The elements $\overline{P^+_{\beta,N_\beta}}$ and $\overline{P^-_{\beta,N_\beta}}g_{\beta^*}$ are primitive for $\underline\Delta_{\mathcal H}$, and the primitive space of $\mathcal H_\varphi$ consists of $\mathfrak h_\varphi$ and these root lines.
\end{lemma}
\begin{proof}
Choose the root sequence $\beta_1,\ldots,\beta_t$ of Lemma~\ref{dual:paired-order}. By \eqref{core:prefix-coproduct}, the second factor of $\underline\Delta_+(P_{\beta_j,n})-1\otimes P_{\beta_j,n}$ involves only the first $j$ roots, with exponent at $\beta_j$ less than $n$; this holds integrally by comparison in the tensor PBW basis. For $n=N_j$, all nonzero remainders at $\beta_j$ vanish in the quotient, and \eqref{fr:braided-cocommutativity} places both factors of the reduced coproduct in the span of monomials in surviving root factors of index less than $j$. Their total degree cannot be $N_j\beta_j$, because in the chamber preceding $j$ all earlier roots are negative while $\beta_j$ is positive; hence the reduced coproduct vanishes. The second inclusion in \eqref{core:prefix-coproduct} gives the same for the negative factors. The Cartan variables are primitive by \eqref{fr:torus} and \eqref{dfr:fulltorus}. Ordered PBW monomials in these primitive elements identify the coalgebra of $\mathcal H_\varphi$ with the $\chi^*$-symmetric coalgebra; twisting by a bicharacter $\sigma$ with $\sigma(\gamma,\delta)\sigma(\delta,\gamma)^{-1}=\chi^*(\gamma,\delta)$ converts it to the ordinary symmetric coalgebra, whose primitives in characteristic zero have degree one.
\end{proof}
\subsection{The target and quantum Frobenius at arbitrary order}\label{fr:unital-section}
By the first identity in \eqref{fr:residual-signs}, $b_\varphi(\lambda,\gamma)$ descends to a character of $G_\varphi$ for every $\gamma\in Q_\varphi$. Take the Cartan weight of $P_{\beta,N_\beta}$ as the linear functional $\beta^*$ on $\mathfrak h_\varphi$, and for each nonisotropic $\beta$ define its coroot by
\begin{equation}\label{fr:cartanroot}
 H_\beta=
 \overline{\frac{K_\beta^{2N_\beta}-1}
 {N_\beta((\eta_\beta v_\beta^2)^{N_\beta}-1)}},
\end{equation}
computed in the local Newton algebra before specialization (regularity and weights are verified in Lemma~\ref{fr:rankone}). These data define an ordinary reductive Lie algebra $\mathfrak g_\varphi$ with Cartan subalgebra $\mathfrak h_\varphi$, root system $\Phi_\varphi$, and centre the common kernel of the roots. Ordering the simple roots of $\Phi_\varphi$, define a bicharacter $\sigma$ on $Q_\varphi$ by
\begin{equation}\label{fr:sign-bicharacter}
 \sigma(\alpha_i,\alpha_j)=
 \begin{cases}\chi^*(\alpha_i,\alpha_j),&i>j,\\1,&i\leq j.\end{cases}
\end{equation}
Multiplying the product of $U(\mathfrak g_\varphi)$ on homogeneous degrees $\gamma,\delta$ by $\sigma(\gamma,\delta)$ yields an algebra $U_{\chi^*}(\mathfrak g_\varphi)$ with the same PBW basis and twisted bracket $[x,y]_{\chi^*}=xy-\chi^*(|x|,|y|)yx$. The target is
\begin{equation}\label{fr:general-target}
 \mathcal U_\varphi=
 U_{\chi^*}(\mathfrak g_\varphi)\rtimes\C[G_\varphi],
\end{equation}
with toral action $g_\lambda xg_\lambda^{-1}=b_\varphi(\lambda,|x|)x$ and coproduct
\begin{equation}\label{fr:unital-target-coproduct}
 \Delta(g)=g\otimes g,\quad
 \Delta(h)=h\otimes1+1\otimes h,\quad
 \Delta(e_\alpha)=e_\alpha\otimes1+g_\alpha\otimes e_\alpha,
 \quad
 \Delta(f_\alpha)=f_\alpha\otimes1+g_{-\alpha}\otimes f_\alpha.
\end{equation}
Because $(-1)^{p(\gamma)p(\delta)}b_\varphi(\gamma,\delta) =\chi^*(\gamma,\delta)$, these formulas define a Hopf superalgebra; a root vector of degree $\gamma$ retains its parity $p(\gamma)$, and since $2Q$ is killed, $g_{-\alpha}=g_\alpha$ for $\alpha\in Q_\varphi$. Set
\begin{equation}\label{fr:root-scalar}
 c_\beta^{\mathrm{Fr}}=\eta_\beta^{N_\beta(N_\beta+1)/2}\zeta_\beta^{N_\beta^2}.
\end{equation}

\begin{theorem}[Quantum Frobenius at arbitrary order]\label{fr:general}
For every specialization $\varphi\colon\A\to\C$ sending the Laurent parameters to roots of unity, there is a surjective map of unital Hopf superalgebras
\begin{equation}\label{fr:general-map}
 \operatorname{Fr}_\varphi\colon\Dc_\varphi\longrightarrow
       \mathcal U_\varphi,\qquad
 \ker\operatorname{Fr}_\varphi
    =\Dc_\varphi\mathfrak a_\varphi
    =\mathfrak a_\varphi\Dc_\varphi.
\end{equation}
Its kernel is the ideal generated by the elements $K_{2\gamma}-1$ ($\gamma\in Q$), the isotropic root vectors $P^\pm_{\gamma,1}$, and the divided powers $P^\pm_{\beta,r}$ with $0<r<N_\beta$ at nonisotropic roots. The map sends $K_\lambda$ to $g_\lambda$ and is the identity on $\mathfrak h_\varphi$. For a nonisotropic root, put $\xi_\beta^\pm=\operatorname{Fr}_\varphi(P^\pm_{\beta,N_\beta})$; then for $a\ge0$ and $0\le r<N_\beta$,
\begin{equation}\label{fr:general-rootmap}
 \operatorname{Fr}_\varphi(P^\pm_{\beta,N_\beta a+r})=
 \begin{cases}
 \zeta_\beta^{N_\beta^2\binom a2}(\xi_\beta^\pm)^a/a!,&r=0,\\
 0,&0<r<N_\beta.
 \end{cases}
\end{equation}
For $\beta^*\in\Pi_\varphi$, we have $\xi_\beta^+=e_{\beta^*}$ and $\xi_\beta^-=c_\beta^{\mathrm{Fr}} f_{\beta^*}g_{\beta^*}$. The normalized Lusztig isomorphisms $\Tnorm_{i,B}$ descend to the quotients and continue to satisfy the braid relations strictly.
\end{theorem}

The target uses the rescaled root datum as in Lusztig's construction \cite[Theorem~35.1.9 and \S35.5.2]{L}; at even and small orders it also retains the signs $\chi^*$ and the finite group $G_\varphi$.

\begin{lemma}[The rank-one Cartan coefficient]\label{fr:rankone}
Let $\beta$ be nonisotropic, and abbreviate $N=N_\beta$, $\eta=\eta_\beta$, $q=v_\beta$ and $q_0=\varphi(q)$. Put $e=\overline{P^+_{\beta,N}}$, $f=\overline{P^-_{\beta,N}}$ and $g=g_{\beta^*}$. Then $H_\beta$ in \eqref{fr:cartanroot} is well defined, primitive, and
\begin{equation}\label{fr:general-bracket}
 ef-\eta^Nfe=c_\beta^{\mathrm{Fr}} g^{-1}H_\beta,\qquad
 [e,fg]_{\chi^*}=c_\beta^{\mathrm{Fr}} H_\beta.
\end{equation}
For another nonisotropic root $\gamma$,
\begin{equation}\label{fr:cartanmatrix}
 [H_\beta,\overline{P^+_{\gamma,N_\gamma}}]
 =\frac{N_\gamma}{N_\beta}
     \langle\beta^\vee,\gamma\rangle
      \overline{P^+_{\gamma,N_\gamma}}.
\end{equation}
\end{lemma}
\begin{proof}
\emph{Step 1: Regularity, primitivity, and Cartan coordinates.} The vectors $E=P_{\beta,1}$ and $F=P_{-\beta,1}$ satisfy $[E,F]=(K_\beta-K_{-\beta})/d$ with $d=q-\eta q^{-1}$, and have common factorial $q^{-\binom n2}(n)_{\eta q^2}!$. Put $k=1$ for $\eta=1$ and $k=2$ for $\eta=-1$. For an independent Laurent variable $K$, work first in $I_{q^k,\A}(K)$: the divisibility criterion of Section~\ref{torus:lattices} sends $K\mapsto K_\beta$ into each lattice Cartan algebra (in type $D(2,1;\alpha)$ into one of the three Newton factors of \eqref{d:TQ}, and in projective type $A$ via the central augmentation), so we prove the Cartan identities in this auxiliary algebra and take their images.

Write $z=\eta q^2$ and $M=\operatorname{ord}(q_0^k)$; then $M\mid2N$. The local Newton presentation gives $K^M=1$ after specialization and a primitive element $\overline{(K^M-1)/(q^{kM}-1)}$. Factoring $K^{2N}-1$ by $K^M-1$ yields
\[
 H_\beta=\frac{k}{N}\,\overline{\frac{K^M-1}{q^{kM}-1}},
\]
since $(q^{kM}-1)/(z^N-1)$ is regular at $q_0$ with value $kM/(2N)$ while the remaining geometric sum in $K^M$ has value $2N/M$. This proves regularity and primitivity of $H_\beta$, including when $N=1$ and $d$ vanishes. For a lattice Cartan algebra \eqref{fr:torus}, writing $\beta=\sum_jm_j\lambda_j$ and $v_\beta=v^{d_\beta}$, we obtain
\begin{equation}\label{fr:cartan-coordinates}
 H_\beta=\sum_j\frac{m_jd_jM_j}{N d_\beta}H_j.
\end{equation}
Indeed, integrality of the coroot pairing (and evenness for nonisotropic odd $\beta$) gives $M_j\mid2Nm_j$; expanding $K_\beta^{2N}=\prod_j(K_{\lambda_j}^{M_j})^{2Nm_j/M_j}$ to first order in $v-\zeta$ and using \eqref{fr:torus} together with $\bigl((v^{d_jM_j}-1)/(z^N-1)\bigr)|_{v=\zeta}=d_jM_j/(2Nd_\beta)$ yields \eqref{fr:cartan-coordinates} (omitting the central coordinate in projective type $A$). For the Cartan algebra \eqref{dfr:fulltorus}, the rank-one identity gives $H_{2w_a}=(M_a/N_{2w_a})H_a$.

\emph{Step 2: The rank-one bracket.} By Lemma~\ref{local:rankone} with $a=b=N$, the commutator of the $N$-th divided powers of $E$ and $F$ has Cartan term
\[
 A_N(K)=\eta^{\binom N2}q^{N(N-1)}
        \frac{\prod_{j=1}^N(z^{1-j}K-K^{-1})}{d^N(N)_z!},
 \qquad
 A_N(q^m)=\eta^{N(N+1)/2}q^{N(N-m)}\binom mN_z,
\]
the second identity holding for every $m\in k\Z$; all other terms of the commutation formula contain a factor $P^\pm_{\beta,r}$ with $0<r<N$ and vanish in the quotient. The values place $A_N(K)$ in $I_{q^k,\A}(K)$. At $K=q^{Nm}$ ($Nm\in k\Z$), quantum Lucas (also for $N=1$, with $z_0=\varphi(z)$ of order $N$) evaluates its specialization to
\[
 \eta^{N(N+1)/2}q_0^{N^2(1-m)}\binom{Nm}{N}_{z_0}
 =c_\beta^{\mathrm{Fr}} q_0^{-N^2m}m.
\]
On these evaluations $H_\beta=m$ and $K^{-N}=q_0^{-N^2m}$. To identify the coefficient in the quotient by $K^2-1$, it suffices to test infinitely many values of $H_\beta$ on each component $K=\varepsilon$ with $\varepsilon^M=\varepsilon^2=1$. If $\eta=-1$ and $N$ is odd, then $(-q_0^2)^N=1$ forces $q_0^{2N}=-1$ and $m$ must be even, so $K=q_0^{Nm}=(-1)^{m/2}$; the classes $m\equiv0,2\pmod4$ realize both signs with infinitely many values of $H_\beta=m$. Otherwise $m$ is arbitrary and $q_0^N\in\{1,-1\}$ realizes all eligible values of $K$. Thus $A_N(K)=c_\beta^{\mathrm{Fr}} K^{-N}H_\beta$ in the auxiliary quotient. Taking its image (where $K^{-N}=g^{-1}$) proves the first identity in \eqref{fr:general-bracket}, and since $ge=\eta^Neg$ and $\chi^*(\beta^*,-\beta^*)=1$, multiplying by $g$ gives the second.

\emph{Step 3: Action on root vectors.} Writing $K_{\lambda_j}X_\gamma K_{\lambda_j}^{-1}=v^{b_{j\gamma}}X_\gamma$, the Newton shift formula gives $[H_j,P_{\gamma,n}]=nb_{j\gamma}P_{\gamma,n}/(M_jd_j)$, by specializing $(v^{M_jnb_{j\gamma}}-1)K_{\lambda_j}^{M_j}/(M_j(q_j^{M_j}-1))$. With \eqref{fr:cartan-coordinates} this yields \eqref{fr:cartanmatrix}, because $\sum_jm_jb_{j\gamma}=d_\beta\langle\beta^\vee,\gamma\rangle$. In type $D(2,1;\alpha)$, the Newton shift formula, $b(2w_a,2w_b)=v_a^{2\delta_{ab}}$ and $H_{2w_a}=(M_a/N_{2w_a})H_a$ give the same identity.
\end{proof}

\begin{proof}[Proof of Theorem~\ref{fr:general}]
Lemma~\ref{fr:free} constructs the Hopf quotient $\overline\Dc_\varphi=\Dc_\varphi/(\mathfrak a_\varphi\Dc_\varphi)$ with its PBW basis, and the description of $\mathfrak a_\varphi$ by its PBW basis gives the stated generators of the kernel. By Lemma~\ref{fr:primitives}, the primitive space of $\mathcal H_\varphi$ is $\mathfrak h_\varphi$ together with one-dimensional root lines in the degrees $\Phi_\varphi$, and by \eqref{fr:braided-cocommutativity} it is closed under the $\chi^*$-bracket. For simple target roots $\beta^*$ put $e_{\beta^*}=\overline{P^+_{\beta,N_\beta}}$ and $f_{\beta^*}=(c_\beta^{\mathrm{Fr}})^{-1}\overline{P^-_{\beta,N_\beta}}g_{\beta^*}$; Lemma~\ref{fr:rankone} gives $[e_{\beta^*},f_{\beta^*}]_{\chi^*}=H_\beta$ and the Cartan matrix \eqref{fr:general-cartan}. For distinct simple target roots, the difference of the roots and the degrees of the Serre expressions are not primitive degrees, so these brackets and Serre expressions, being primitive, vanish. This gives a homomorphism $U_{\chi^*}(\mathfrak g_\varphi)\to \mathcal H_\varphi$. After untwisting by $\sigma$, the kernel on the semisimple part of $\mathfrak g_\varphi$ is a sum of simple ideals. No simple factor of the semisimple part is killed, since each has a nonzero root image by the PBW basis. The map is also the identity on $\mathfrak h_\varphi$, so it is injective on $\mathfrak g_\varphi$; its root spaces exhaust the primitive root lines, and comparing PBW bases identifies $\mathcal H_\varphi$ with $U_{\chi^*}(\mathfrak g_\varphi)$. Adjoining $\C[G_\varphi]$ gives \eqref{fr:general-target}--\eqref{fr:unital-target-coproduct}.

Iterating the second identity in \eqref{fr:lucas} yields the nonzero case of \eqref{fr:general-rootmap}, while the first factors every nonzero remainder through $P^\pm_{\beta,r}\in\mathfrak a_\varphi$. Reflection stability of $u_\varphi$ (Lemma~\ref{fr:smallpbw}) and of $C_\varphi$ gives descent of the normalized Lusztig maps, whose strict braid relations descend from Theorem~\ref{st:main}.
\end{proof}
\subsection{Modified quantum Frobenius}\label{dot:fr-target}
By Theorem~\ref{fr:general}, the kernel of the unital Frobenius map contains $K_{2\gamma}-1$ for every $\gamma\in Q$, so only the weights on which every $K_{2\gamma}$ acts trivially survive:
\begin{equation}\label{dot:fr-weights}
 X_{\Fr}=\{\mu\in X:\operatorname{ev}_{\mu,\varphi}(K_{2\gamma})=1
                         \text{ for every }\gamma\in Q\}.
\end{equation}
By \eqref{fr:residual-signs}, addition of $j(Q_\varphi)$ preserves $X_{\Fr}$. For a nonisotropic root $\beta$ write $\operatorname{ev}_\mu(K_\beta)=v_\beta^{m_\beta(\mu)}$: in one parameter $m_\beta(\mu)=2(\beta,\mu)/(\beta,\beta)$, and in type $D(2,1;\alpha)$ $m_{2w_a}(\mu)=\mu_a$. These are integer-valued additive functions on $X$, taking even values when $\beta$ is odd. On $X_{\Fr}$ the equality $\zeta_\beta^{2m_\beta(\mu)}=1$ implies $N_\beta\mid m_\beta(\mu)$, so we may put
\begin{equation}\label{dot:fr-coroot}
 h_\beta(\mu)=\frac{m_\beta(\mu)}{N_\beta}.
\end{equation}

Each $\mu\in X_{\Fr}$ defines the character $\operatorname{ev}_{\mu,\varphi}$ of $\T_\varphi$, which kills $K_c-1$ for $c\in C_\varphi$ and hence factors through $\C[G_\varphi]\otimes \operatorname{Sym}(\mathfrak h_\varphi)$. Its restriction to $\mathfrak h_\varphi$ is additive in $\mu$, so it defines a linear map from $\mathfrak h_\varphi$ to $\mathfrak h_{\varphi,X}=\operatorname{Hom}_\Z(X_{\Fr},\C)$. This map is an isomorphism, since on a Newton variable \eqref{fr:torus} or \eqref{dfr:fulltorus} it is given by the nondegenerate evaluation pairing between $\Lambda$ and $X$; by \eqref{fr:cartanroot} it sends $H_\beta$ to $h_\beta$. Transporting $\mathfrak g_\varphi$ along it gives a reductive Lie algebra $\mathfrak g_{\varphi,X}$ with Cartan subalgebra $\mathfrak h_{\varphi,X}$, roots $j(\beta^*)$ and coroots $h_\beta$. Let $\dot{\mathcal U}_\varphi$ be the modified form of $U_{\chi^*}(\mathfrak g_{\varphi,X})$ on $X_{\Fr}$: here $h1_\mu=h(\mu)1_\mu$, a root vector of degree $\gamma$ shifts $\mu$ to $\mu+j(\gamma)$ and has parity $p(\gamma)$, the toral multiplier $K_\lambda$ acts on $1_\mu$ by $\operatorname{ev}_{\mu,\varphi}(K_\lambda)$, and for simple target roots $\alpha=\beta^*$ the coproduct maps are determined by
\begin{equation}\label{dot:fr-target-coproduct}
 \Delta e_\alpha=e_\alpha\otimes1+K_\alpha\otimes e_\alpha,
 \qquad
 \Delta f_\alpha=f_\alpha\otimes1+K_{-\alpha}\otimes f_\alpha.
\end{equation}

\begin{theorem}[Modified quantum Frobenius]\label{dot:fr-main}
For every specialization of the parameters to roots of unity, there is a surjective homomorphism
\[
 \dot\Fr_\varphi\colon\dot\Dc_\varphi(B)\longrightarrow
                         \dot{\mathcal U}_{\varphi}
\]
compatible with the coproduct maps and antipodes. It sends $1_\mu$ to $1_\mu$ for $\mu\in X_{\Fr}$ and to zero otherwise. Its kernel is generated by the idempotents outside $X_{\Fr}$, the isotropic root vectors $P^\pm_{\gamma,1}1_\mu$, and the divided powers $P^\pm_{\beta,r}1_\mu$ with $0<r<N_\beta$ at nonisotropic roots. Writing $\xi_\beta^\pm1_\mu=\dot\Fr_\varphi(P^\pm_{\beta,N_\beta}1_\mu)$, for $\mu\in X_{\Fr}$, $a\geq0$ and $0\leq r<N_\beta$,
\begin{equation}\label{dot:fr-rootmap}
 \dot\Fr_\varphi(P^\pm_{\beta,N_\beta a+r}1_\mu)=
 \begin{cases}
 \zeta_\beta^{N_\beta^2\binom a2}(\xi_\beta^\pm)^a1_\mu/a!,&r=0,\\
 0,&0<r<N_\beta,
 \end{cases}
\end{equation}
and for $\beta^*\in\Pi_\varphi$ we have $\xi_\beta^+=e_{\beta^*}$ and $\xi_\beta^-=c_\beta^{\mathrm{Fr}} f_{\beta^*}K_{\beta^*}$. The normalized Lusztig isomorphisms descend to these quotients.
\end{theorem}
\begin{proof}
Since the weight shifts preserve $\T_\A(B)$, we have $\T_\A(B)L^+_\A(B)=L^+_\A(B)\T_\A(B)$, so $\Dc_\A(B)$ is a free right $\T_\A(B)$-module on the PBW monomials of $L^-_\A(B)L^+_\A(B)$. By Theorem~\ref{unital:main}, $\dot\Dc_\A(B)1_\mu=\Dc_\A(B)\otimes_{\T_\A(B)}\A_\mu$, where $\T_\A(B)$ acts on $\A_\mu=\A$ through $\operatorname{ev}_\mu$, and after base change $\dot\Dc_\varphi1_\mu=\Dc_\varphi\otimes_{\T_\varphi}\C_\mu$. The map $\operatorname{Fr}_\varphi$ of Theorem~\ref{fr:general} is a map of right $\T_\varphi$-modules, so by right exactness it induces a surjection $\dot\Dc_\varphi1_\mu\to\mathcal U_\varphi\otimes_{\T_\varphi}\C_\mu$ whose kernel is the image of $(\ker\operatorname{Fr}_\varphi)1_\mu$. If $\mu\notin X_{\Fr}$, some $K_{2\gamma}-1$, which maps to zero in $\mathcal U_\varphi$, acts on $\C_\mu$ by a nonzero scalar, so the target vanishes. If $\mu\in X_{\Fr}$, the character factors through $\C[G_\varphi]\otimes \operatorname{Sym}(\mathfrak h_\varphi)$, and $\mathcal U_\varphi\otimes_{\T_\varphi}\C_\mu =U_{\chi^*}(\mathfrak g_\varphi)\otimes_{\operatorname{Sym}(\mathfrak h_\varphi)}\C_\mu$ is identified with $\dot{\mathcal U}_\varphi1_\mu$ by the isomorphism $\mathfrak h_\varphi\simeq\mathfrak h_{\varphi,X}$ above. These identifications are compatible with the products $(x1_\mu)(y1_\nu)$, with the coproduct maps \eqref{dot:coproduct}, which are induced by the unital coproducts, and with the antipodes. The generators of $\ker\operatorname{Fr}_\varphi$ in Theorem~\ref{fr:general} give the asserted generators, since $(K_{2\gamma}-1)1_\mu=(\operatorname{ev}_{\mu,\varphi}(K_{2\gamma})-1)1_\mu$ vanishes for every $\gamma$ precisely when $\mu\in X_{\Fr}$; the remaining assertions follow from Theorem~\ref{fr:general}, since $g_{\beta^*}$ acts on $1_\mu$ as $K_{\beta^*}$.
\end{proof}

At parameter one all weights in $X$ survive; under the isomorphism of Theorem~\ref{core:pbwfibre} (extended to $\C$), $\dot\Fr_{\varphi_1}$ is induced by the map $\gdeg\to\g_{\bar0}$ killing the odd part, and the twist \eqref{dot:finite-twist} maps to $1$. Table~\ref{fr:target-types} lists the isomorphism types of $\mathfrak g_{\varphi,X}$, including their centres; here $A_r,B_r,C_r,D_r$ denote ordinary complex Lie algebras, $\mathfrak{gl}_1$ denotes a one-dimensional abelian summand, and factors of rank zero are omitted.
\begin{table}[ht]
\centering\small
\renewcommand{\arraystretch}{1.2}
\setlength{\arrayrulewidth}{0.3pt}
\begin{tabular}{l|c|c|c}
\hline
$\mathfrak g$ & $4\nmid L$ & $L\equiv4\pmod8$ & $8\mid L$\\
\hline
$\mathfrak{gl}(M|N)$
 & \multicolumn{3}{c}{$\mathfrak{gl}_M\oplus\mathfrak{gl}_N$}\\
\hline
$A(m,n),\ m\ne n$
 & \multicolumn{3}{c}{$A_m\oplus A_n\oplus\mathfrak{gl}_1$}\\
\hline
$A(m,m)$ & \multicolumn{3}{c}{$A_m\oplus A_m$}\\
\hline
$B(m,n)$ & $B_m\oplus C_n$ & $C_m\oplus B_n$ & $C_m\oplus C_n$\\
\hline
$C(n)$ & $\mathfrak{gl}_1\oplus C_{n-1}$
 & \multicolumn{2}{c}{$\mathfrak{gl}_1\oplus B_{n-1}$}\\
\hline
$D(m,n)$ & $D_m\oplus C_n$
 & \multicolumn{2}{c}{$D_m\oplus B_n$}\\
\hline
$F(4)$ & $B_3\oplus A_1$
 & \multicolumn{2}{c}{$C_3\oplus A_1$}\\
\hline
$G(3)$ & \multicolumn{3}{c}{$G_2\oplus A_1$}\\
\hline
$D(2,1;\alpha)$ & \multicolumn{3}{c}{$A_1^{\oplus3}$}\\
\hline
\end{tabular}
\caption{The reductive Lie algebra $\mathfrak g_{\varphi,X}$, with
$L=\operatorname{ord}(\varphi(v))$.}\label{fr:target-types}
\end{table}
\FloatBarrier

For example, in type $B(m,n)$ at $L=4$, the periods are $N_{\varepsilon_i}=2$, $N_{\varepsilon_i\pm\varepsilon_j}=1$, $N_{\delta_a}=1$, and $N_{\delta_a\pm\delta_b}=1$, so the rescaled roots form $C_m\sqcup B_n$ as in the middle column; at an admissible odd order $L$, the corresponding periods are $L,L,2L,L$, giving $B_m\sqcup C_n$. In the $G(3)$ row, $3\mid L$ replaces $G_2$ by its dual, which has the same Lie algebra type. The $D(2,1;\alpha)$ row also applies to the two-parameter ring, where the three root pairs are $\pm2N_j w_j$ with $N_j=\operatorname{ord}(\varphi(v_j)^2)$ (not necessarily equal).
\subsection{Admissible specializations}\label{dual:good}
At the odd orders defined below, the target of quantum Frobenius is the enveloping algebra of $\g_{\bar0}$ (Section~\ref{fr:even-target}), and outside the $\mathfrak{gl}(1|1)$ case the specialized dual forms are distinguished pre-Nichols algebras (Section~\ref{fr:prenichols}).
\begin{definition}[Admissible specializations]\label{fr:good}
Outside type $D(2,1;\alpha)$, we call the specialization $\varphi_\zeta\colon\A\to\C$, $v\mapsto\zeta$, \emph{admissible} if $\zeta$ has order $\ell$ satisfying
\begin{equation}\label{fr:orders}
 \ell>3,\qquad \ell\text{ odd},\qquad (\ell,3)=1.
\end{equation}
In type $D(2,1;\alpha)$, we use the specializations of Definition~\ref{dfr:safe}.
\end{definition}

The condition $3\nmid\ell$ ensures that both the long-root parameter $\zeta^3$ in $G(3)$ and the Cartan parameter $\zeta^6$ from the Smith factor $6$ in $F(4)$ have order $\ell$.

\begin{definition}[Admissible specializations in type $D(2,1;\alpha)$]\label{dfr:safe}
Let $\zeta$ have odd order $\ell>3$ with $3\nmid\ell$. For rational $\alpha=a/b\in\Q$ in lowest terms with $b>0$, an \emph{admissible specialization} is $v\mapsto\zeta$ with
\[
 \gcd(\ell,ab(a+b))=1.
\]
For nonrational $\alpha$, choose $r\in\Z$ with $\gcd(\ell,r(r+1))=1$ and set
\begin{equation}\label{dfr:curve}
 \varphi_\zeta(v)=\zeta,\qquad \varphi_\zeta(u)=\zeta^r.
\end{equation}
Write $\zeta_a=\varphi_\zeta(v_a)$; each $\zeta_a$ then has order $\ell$.
\end{definition}

For the lattice Cartan algebras of Section~\ref{dfr:section}, recall that $d_j$ are the Smith invariants of the lattice pairing and $M_j=\operatorname{ord}(\zeta^{d_j})$. The type-$A$ pairings in Table~\ref{conv:cartantable} are unimodular ($d_j=1$); in type $B(m,n)$ all $d_j=2$; in types $C(n)$ and $D(m,n)$ the root lattice has index $2$ in the unimodular coordinate lattice by \eqref{ag:cdroots}; and the Gram determinants in $F(4)$ and $G(3)$ have absolute values $12$ and $6$. Hence at an admissible specialization of order $\ell$, every $d_j$ is coprime to $\ell$, so $M_j=\ell$ for all $j$ and $\Gamma_\varphi=\Lambda/\ell\Lambda$, while all even root self-braidings likewise have order $\ell$.

For the remainder of this section fix an admissible specialization, and put
\[
 L_\zeta^\pm=\C\otimes_{\varphi_\zeta,\A}L_\A^\pm,
 \qquad R_\zeta^\pm=\C\otimes_{\varphi_\zeta,\A}R_\A^\pm.
\]
Here we specialize the free lattices themselves as in Theorem~\ref{dual:perfect}. Outside the $\mathfrak{gl}(1|1)$ case, $R_\zeta^\pm$ is infinite dimensional; in every case, its image in $L_\zeta^\pm$ is the finite-dimensional subalgebra $u_\zeta^\pm$ studied in Sections~\ref{fr:even-target}--\ref{fr:consequences}. The $\mathfrak{gl}(1|1)$ case is described in Lemma~\ref{dual:isolated}.

An \emph{exact sequence} of ordinary Hopf algebras over a field $k$, $k\to\mathcal K\xrightarrow{\iota}\mathcal H\xrightarrow{\pi}\mathcal L\to k$, means that $\iota$ is injective, $\pi$ is surjective, $\ker\pi=\mathcal H\iota(\mathcal K^+)=\iota(\mathcal K^+)\mathcal H$ (with $\mathcal K^+=\ker\varepsilon_{\mathcal K}$), and
\[
 \iota(\mathcal K)=\{x:(\id\otimes\pi)\Delta(x)=x\otimes1\}
         =\{x:(\pi\otimes\id)\Delta(x)=1\otimes x\}.
\]
The same convention applies to Hopf superalgebras and to braided Hopf algebras, with tensor operations in the respective category.
\subsection{The even target at admissible odd orders}\label{fr:even-target}
Write $\varphi=\varphi_\zeta$, $\Dc_\zeta=\Dc_\varphi$, $u_\zeta=u_\varphi$, $\Gamma=\Gamma_\varphi$, and $u_\zeta^{\rm aug}=\ker(\varepsilon|_{u_\zeta})$ for the augmentation ideal of $u_\zeta$. Here $N_\beta=\ell$ at an even root and $N_\beta=2\ell$ at a nonisotropic odd root, so dividing the rescaled roots by $\ell$ gives
\begin{equation}\label{fr:rescaledroots}
 \{(N_\beta/\ell)\beta:\beta\text{ nonisotropic reduced}\}
       =\Phi_{\bar0}.
\end{equation}
The residual bicharacter and toral action are trivial, and $g_{N_\beta\beta}=1$ for every surviving root, so the target of Theorem~\ref{fr:general} is $U(\mathfrak g_{\bar0})\otimes\C[G_\varphi]$. Composing with the finite-group augmentation yields
\[
 \Fr=(\id\otimes\varepsilon)\circ\Fr_\varphi\colon
 \Dc_\zeta(B)\longrightarrow U(\mathfrak g_{\bar0}),
\]
which acts as the identity on the primitive Cartan space (including its centre).

\begin{theorem}[The even Frobenius quotient]\label{fr:main}
There is an exact sequence of Hopf superalgebras
\begin{equation}\label{fr:map}
 \C\longrightarrow u_\zeta\longrightarrow\Dc_\zeta(B)
 \xrightarrow{\operatorname{Fr}}U(\mathfrak g_{\bar0})
 \longrightarrow\C,
\end{equation}
where $u_\zeta=u_\varphi$ is normal and equals both coinvariant subalgebras. The kernel of $\operatorname{Fr}$ is
\begin{equation}\label{fr:kernel}
 \ker\operatorname{Fr}
 =\Dc_\zeta u_\zeta^{\rm aug}
 =u_\zeta^{\rm aug}\Dc_\zeta
 =(K_\lambda-1:\lambda\in\Lambda).
\end{equation}
The map sends every $K_\lambda$ to $1$ and kills every isotropic root factor, while \eqref{fr:general-rootmap} reduces to
\begin{equation}\label{fr:rootmap}
 \operatorname{Fr}(P^\pm_{\beta,N_\beta a+r})=
 \begin{cases}(\xi_\beta^\pm)^a/a!,&r=0,\\0,&0<r<N_\beta.\end{cases}
\end{equation}
Its opposite-root bracket is
\begin{equation}\label{fr:sign-coefficient}
 [\xi_\beta^+,\xi_\beta^-]=\eta_\beta H_\beta,\qquad
 \eta_\beta=(-1)^{p(\beta)}=
 \begin{cases}1,&\beta\text{ even},\\
 -1,&\beta\text{ nonisotropic odd}.
 \end{cases}
\end{equation}
Finally,
\begin{equation}\label{fr:dimension}
 \dim u_\zeta=|\Gamma_\varphi|\prod_{\beta\in\Phi^{\rm red}\cap\Phi^+(B)}N_\beta^2,
\end{equation}
which equals $2^{\dim\mathfrak g_{\bar1}}\ell^{\dim\mathfrak g_{\bar0}}$ for the lattice Cartan algebras $\T(\Lambda,X)$, and $2^9\ell^9$ for the Cartan algebra $\T_Q$ in type $D(2,1;\alpha)$, where
\begin{equation}\label{fr:d21group}
 \Gamma_\varphi=Q/(2\ell P),\qquad|\Gamma_\varphi|=2\ell^3.
\end{equation}
\end{theorem}
\begin{proof}
Composing the map of Theorem~\ref{fr:general} with $\id\otimes\varepsilon$ gives the Hopf surjection $\operatorname{Fr}$, its PBW quotient, and the first two equalities in \eqref{fr:kernel}, since $u_\zeta^{\rm aug}$ is spanned by $\mathfrak a_\varphi$ and the elements $K_\lambda-1$.

For the last equality, let $I$ be the ideal generated by the $K_\lambda-1$; clearly $I\subseteq\Dc_\zeta u_\zeta^{\rm aug}$. By Lemma~\ref{fr:smallpbw}, $u_\zeta^{\rm aug}$ is spanned by the elements $K_\lambda-1$ and PBW monomials with a factor $P^\pm_{\beta,r}$, $0<r<N_\beta$ (with $r=1$ at isotropic roots). Since $P_{\pm\beta,1}^r=f_\beta(r)P_{\pm\beta,r}$ and $\varphi(f_\beta(r))\ne0$ for $r<N_\beta$, it suffices to show $P^\pm_{\beta,1}\in I$ for every positive reduced root $\beta$. If $\lambda\in\Lambda$ satisfies $\varphi(b(\lambda,\beta))\ne1$, then modulo $I$ we have $P^\pm_{\beta,1}=K_\lambda P^\pm_{\beta,1}K_\lambda^{-1} =\varphi(b(\lambda,\beta))^{\pm1}P^\pm_{\beta,1}$, so $P^\pm_{\beta,1}\in I$. Such a $\lambda$ exists: for a nonisotropic $\beta$ take $\lambda=\beta$, since $\varphi(v_\beta^2)\ne1$; in type $D(2,1;\alpha)$ take $\lambda=2w_a$ with $\beta_a\ne0$, since $b(2w_a,\beta)=v_a^{\beta_a}$ and $\varphi(v_a)$ has order $\ell$; for $\mathfrak{gl}(1|1)$ take $\lambda=\varepsilon_1$. Otherwise $\beta$ is isotropic and is a simple root of some ordered simple system (it occurs as $(B^{(k-1)})_{i_k}$ in a reduced expression), where it has a connected neighbour $\alpha_j$; take $\lambda=\alpha_j$. In the one-parameter families $0<|(\alpha_j,\beta)|\le3$: this is clear from the coordinate descriptions in types $A$--$D$ and $F(4)$ (where every pairing of an odd root with a root lies in $\{0,\pm1,\pm2,\pm3\}$), and from \eqref{ag:g3-gram-matrices} in type $G(3)$. Since $\ell$ is prime to $6$, $\varphi(b(\alpha_j,\beta))\ne1$.

Since $\zeta_\beta^{N_\beta^2}=1$, \eqref{fr:rootmap} follows from \eqref{fr:general-rootmap}. In Lemma~\ref{fr:rankone}, $c_\beta^{\mathrm{Fr}}$ equals $1$ at an even root ($N_\beta=\ell$ odd) and $-1$ at a nonisotropic odd root ($N_\beta=2\ell$), which gives \eqref{fr:sign-coefficient}.

To verify the coinvariant property, put $\pi=\operatorname{Fr}$ and $H=\Dc_\zeta$. The canonical map
\[
 H\otimes_{u_\zeta}H\longrightarrow H\otimes U(\mathfrak g_{\bar0}),
 \qquad
 a\otimes b\longmapsto\sum ab_{(1)}\otimes\pi(b_{(2)})
\]
has inverse $a\otimes\pi(b)\mapsto\sum aS(b_{(1)})\otimes_{u_\zeta}b_{(2)}$: balancing over $u_\zeta$ and the antipode identity show that this assignment vanishes on $\ker\pi$, and the two antipode identities show that the maps are mutually inverse. The free $u_\zeta$-basis of Lemma~\ref{fr:free} (which contains $1$) implies that $x\otimes_{u_\zeta}1=1\otimes_{u_\zeta}x$ holds precisely when $x\in u_\zeta$, identifying the right coinvariants with $u_\zeta$. The bijective antipode gives the left coinvariants, and stability of the coinvariants under the adjoint actions proves normality. Finally, \eqref{fr:dimension}--\eqref{fr:d21group} follow from Lemma~\ref{fr:smallpbw} and the Cartan group orders.
\end{proof}
Under the hypotheses of \cite[\S2, in particular~(2.21)]{AV}, Angiono and Vay obtain a similar Frobenius extension with an enveloping-algebra quotient \cite[Proposition~4.9 and Theorem~4.10]{AV}, and show that the Lusztig isomorphisms descend to these quotients \cite[Theorem~4.15]{AV}.
\subsection{Comparison with pre-Nichols algebras}\label{fr:prenichols}
\begin{lemma}[The $\mathfrak{gl}(1|1)$ case]\label{dual:isolated}
For the $\mathfrak{gl}(1|1)$ form, let $\alpha$ be the unique positive root and put $P_\pm=P_{\pm\alpha,1}$, with $\kappa=\{1\}$ in \eqref{conv:generic-mixed}. Then $L_\A^\pm=\Lambda_\A(P_\pm)$, and its graded dual is the exterior algebra on $z_\alpha^\mp$. At an admissible specialization, the Frobenius sequence on either half is
\[
 \C\longrightarrow\bigwedge(P_\pm)
 \xrightarrow{\ \id\ }\bigwedge(P_\pm)
 \xrightarrow{\ \varepsilon\ }\C\longrightarrow\C.
\]
\end{lemma}
\begin{proof}
The relations $E^2=F^2=0$ and $\langle P_+,z_\alpha^-\rangle=-1$ yield dual exterior bases over $\A$, hence after specialization, and Frobenius on each half is the counit.
\end{proof}

Write $\chi_\zeta=\varphi_\zeta\circ\chi$ and $\chi_{ij}=\chi_\zeta(\alpha_i,\alpha_j)$. A vertex $i$ is a \emph{Cartan vertex} if $\chi_{ii}^{c_{ij}}=\chi_{ij}\chi_{ji}$ for all $j\ne i$, where $c_{ij}=c_{ij}(\chi_\zeta)$ are the generalized Cartan entries defined in Section~\ref{conv:doubles}. A \emph{Cartan root} at $B$ is the image of a simple root at a Cartan vertex under a Weyl groupoid morphism ending at $B$ \cite[(20)]{AngPre}, with the Cartan-vertex condition tested at the source. For every reduced root $\beta$, put $N_\beta=\operatorname{ord}\chi_\zeta(\beta,\beta)$. For a finite-dimensional Nichols algebra, the distinguished pre-Nichols algebra retains the Cartan-root powers while imposing the remaining Nichols relations and the Serre relations of \cite[Definition~3.1 and Theorem~3.6]{AngPre}.

At an isolated isotropic vertex this condition is vacuous and the distinguished pre-Nichols algebra has underlying ordinary algebra $\C[x]$ ($x$ odd), which is not supercommutative, whereas Lemma~\ref{dual:isolated} imposes $x^2=0$. We therefore exclude $\mathfrak{gl}(1|1)$ from the next proposition; every other isotropic vertex considered here has a nontrivial neighbour ($A(0,0)$ is not among our basic classical Lie superalgebras).

\begin{proposition}[Identification of the two halves]
\label{dual:recognition}
At an admissible specialization (Section~\ref{dual:good}), excluding the $\mathfrak{gl}(1|1)$ case of Lemma~\ref{dual:isolated}, $R_\zeta^\mp$ is the distinguished pre-Nichols algebra for the braiding of that half ($\chi_\zeta$ for $R_\zeta^+$ and $\chi_\zeta^{-1}$ for $R_\zeta^-$), and its Lusztig algebra is $L_\zeta^\pm$, namely its graded dual in the conventions of Section~\ref{dual:conventions}. The simple generators differ by the normalization factors in \eqref{conv:prescribed} and \eqref{dual:root-generators}. These identifications match the specialized root vectors with those in the pre-Nichols and Lusztig algebras, and on the corresponding doubles our reflection maps and their normalized versions specialize by the formulas of Sections~\ref{conv:lusztig}, \ref{b:maps}, and~\ref{st:section}.
\end{proposition}
\begin{proof}
\emph{Step 1: Reduction to a one-variable local ring.} For nonrational $\alpha$, admissibility excludes $0,-1\pmod\ell$, so we may take $1\le r\le\ell-2$ in \eqref{dfr:curve}; the specialization then factors through $u=v^r$. Proposition~\ref{d:basechange} with $(a,b)=(r,1)$ identifies the integral PBW bases of both halves under $u\mapsto v^r$, and the perfect pairing of Theorem~\ref{dual:perfect} identifies their degreewise duals after the same base change. Thus we may work over $\C[v^{\pm1}]_{(v-\zeta)}$ in every case.

\medskip\noindent\emph{Step 2: Units in the local ring, Cartan entries, and generation.} In this local ring, all relevant $\{1\}^{\rho(\beta)},\kappa_\beta,\hbar,\{1\},[2]$, and quantum integers of indices $2$ and $3$ in the reflection formulas are units. At each reflected system we also need to invert
\[
 1-\chi(\alpha_i,\alpha_i)^s
          \chi(\alpha_i,\alpha_j)\chi(\alpha_j,\alpha_i),
                 \qquad 0\le s<m_{ij}.
\]
For disconnected nodes $m_{ij}=0$ and the list is empty. At a connected nonisotropic vertex $i$, the residues are $1-\chi_{ii}^{s-m_{ij}}$; the order of $\chi_{ii}$ is $\ell$ for even $i$ and $2\ell$ for odd $i$, both exceeding $m_{ij}\le3$. At a connected isotropic vertex, $m_{ij}=1$ and $\chi_{ij}\chi_{ji}$ has odd order greater than $1$. The relation defining each Cartan entry persists (including $1+(-1)=0$ in the isotropic case), so the Cartan entries and Weyl groupoid are unchanged, and the localization in \cite[(5.1)]{AAYPoisson} maps to $\C[v^{\pm1}]_{(v-\zeta)}$.

The reflection formulas express each $z^-_\beta\in R^-$ over the local ring as a linear combination of words in the simple generators and toral monomials. Moving the $E_i$ to the right via \eqref{conv:defining-relations} and using generic triangular decomposition identifies $z^-_\beta\in U^-$ with the sum of negative words having toral monomial $1$ and no positive generators. Since each simple $z^-_{\alpha_i}$ is a unit multiple of $F_i$, $R^-$ over the local ring is generated by the $F_i$, and symmetrically $R^+$ is generated by the $E_i$.

\medskip\noindent\emph{Step 3: Cartan roots, Serre relations, and comparison with \cite{AAYPoisson}.} At every reflected system, the nonisotropic vertices satisfy the Cartan-vertex condition, whereas at an isotropic vertex that condition would force the edge label at a neighbour to be $-1$ (of order $2$); hence the Cartan roots are precisely the nonisotropic reduced roots. Because the toral bicharacter takes values in the $\ell$-th roots of unity and $N_\beta=2\ell$ at nonisotropic odd roots, $\chi_\zeta(N_\beta\beta,\gamma)=1$ for every Cartan root $\beta$ and every $\gamma\in Q$, matching \cite[(4.26)]{AAYPoisson}. The extra Serre relation of \cite[Definition~3.1]{AngPre} arises only when $\chi_{ii}^{c_{ij}}=\chi_{ij}\chi_{ji}=\chi_{ii}$, which is excluded: at a nonisotropic vertex it would force $\operatorname{ord}(\chi_{ii})\mid(m_{ij}+1)\le4$, and at an isotropic vertex it would force $\chi_{ij}\chi_{ji}=-1$ despite its odd order.

Take the braiding matrix of \cite{AAYPoisson} to be $(\chi(\alpha_i,\alpha_j))_{i,j}$ (permitted by \cite[Section~4.1 and Remark~A.2]{AAYPoisson}), sending their positive simple generators to $E_i$ (and using the inverse matrix sending them to $F_i$ on the negative half). By Step~2, the localized algebras match these presentations. The corresponding diagrams and root lists are those of \cite[Appendix~A.1--A.2]{AAYPoisson}: for $B(0,n)$ ($n\ge1$), the diagram has Cartan type $B_n$ with parameter $-v^{-2}$ of specialized order $2\ell$; the unit check above holds on a common open neighbourhood of $\zeta$ (finitely many systems and factors), so the same reflection formulas give both generic and specialized root lists \cite[Section~4.1 and Appendix~A]{AAYPoisson}. In type $D(2,1;\alpha)$, the exponents of $(v_1,v_2,v_3)$ in $v$ are $(b,a,-a-b)$ or, on \eqref{dfr:curve}, $(1,r,-1-r)$; choosing two exponents $m,n$ of the same sign, the corresponding even roots are simple together at one of the systems in \eqref{d:frames}, with vertex labels $v^{2m},v^{2n}$ and edge labels their inverses, matching the $D(2,1;\alpha)$ row of \cite[Appendix~A.2, Table~2]{AAYPoisson} (parameter $v$ for $m,n>0$ and $v^{-1}$ for $m,n<0$; formula~(A.9) lists the rescaled simple roots). Finiteness of the root list and self-braiding orders gives a finite-dimensional Nichols algebra, and disconnected data are handled by braided tensor products.

By \cite[Lemma~5.3, Proposition~5.4, and Theorem~5.7]{AAYPoisson}, $R_\zeta^\mp$ is the distinguished pre-Nichols algebra (including the higher relations), and Theorem~\ref{dual:perfect} identifies its Lusztig algebra with $L_\zeta^\pm$ by graded duality; the braided opposite multiplication $\operatorname{mult}^{\rm op}=\operatorname{mult}\circ c^{-1}$ in \cite[Proposition~5.9]{AAYPoisson} (where $\operatorname{mult}$ is multiplication and $c$ is the braiding) transposes to our braided coopposite convention. Since all reflection coefficients are regular in $\C[v^{\pm1}]_{(v-\zeta)}$ and the normalizing characters of Section~\ref{st:section} take values in $\A^\times$, the root vectors and reflection maps specialize as claimed.
\end{proof}

\begin{corollary}[Generation by simple root vectors]\label{fr:generation}
At an admissible specialization, put $u_\zeta^\pm=u_\zeta\cap L_\zeta^\pm$. Then $u_\zeta^\pm$ is the Nichols algebra of the corresponding specialized diagonal braiding, generated by the specialized simple root vectors. In particular, $u_\zeta$ is generated by the specialized simple root generators and the group-like elements $K_\lambda$ \textup{($\lambda\in\Gamma_\varphi$)}.
\end{corollary}
\begin{proof}
For $\mathfrak{gl}(1|1)$ this is Lemma~\ref{dual:isolated}. Otherwise, $u_\zeta^\pm$ is the image of $R_\zeta^\pm$ in $L_\zeta^\pm$, and Step~2 of the proof of Proposition~\ref{dual:recognition} shows that $R^\pm$ is generated over the local ring by the simple root generators; hence $u_\zeta^\pm$ is generated in degree one. Its primitive elements lie in degree one, because $L_\zeta^\pm$ is the graded dual of $R_\zeta^\mp$, which is generated in degree one. A graded braided Hopf algebra generated by its degree-one part, whose primitive elements lie in degree one, is the Nichols algebra of that part. The last assertion follows from the triangular basis of Lemma~\ref{fr:smallpbw}.
\end{proof}
\subsection{Consequences at admissible orders}\label{fr:consequences}

\subsubsection{Cocentrality and half-algebra Frobenius sequences}
\begin{corollary}[Cocentrality of the Frobenius map]
\label{fr:cocentral}
Frobenius is cocentral in super vector spaces:
\begin{equation}\label{fr:cocentral-equation}
 (\Fr\otimes\id)\Delta
  =(\Fr\otimes\id)c_{\mathrm s}\Delta,
 \qquad c_{\mathrm s}(a\otimes b)=(-1)^{p(a)p(b)}b\otimes a.
\end{equation}
Equivalently, the analogous identity holds with $\id\otimes\operatorname{Fr}$. Thus the usual super flip between a Frobenius pullback and any $\Dc_\zeta(B)$-module is $\Dc_\zeta(B)$-linear.
\end{corollary}
\begin{proof}
Apply $\id\otimes\operatorname{Fr}$ to the canonical-tensor identity \eqref{fr:canonical}. Every nonconstant term of $\Theta$ has its second factor in the augmentation ideal of $R^-$, whose image lies in $u_\zeta^{\rm aug}$, so $(\id\otimes\operatorname{Fr})(\Theta)=1$ (see Section~\ref{fr:small-image}).

Recall $Q_\varphi=\Z\{N_\beta\beta:\beta\text{ nonisotropic}\}$. At admissible specializations, $b_\varphi(Q,Q_\varphi)=1$ and $K_\delta=1$ in $\Dc_\zeta$ for all $\delta\in Q_\varphi$ (for lattice Cartan algebras by $Q_\varphi\subset\ell\Lambda$ and \eqref{fr:torus}; in type $D(2,1;\alpha)$ by $Q_\varphi=2\ell P$ and \eqref{fr:d21group}). Hence for homogeneous $x,y$ of root degrees $\gamma,\delta$,
\[
 (\id\otimes\operatorname{Fr})
 \bigl(\mathsf C^{-1}(x\otimes y)\bigr)
 =x\otimes\operatorname{Fr}(y),
\]
because by \eqref{fr:toral-conjugation} the left side is $b_\varphi(\gamma,\delta)^{-1}x K_{-\delta} \otimes\operatorname{Fr}(y)$ and a nonzero image requires $\delta\in Q_\varphi$. Equation~\eqref{fr:canonical} therefore yields $(\id\otimes\operatorname{Fr})\Delta=(\id\otimes\operatorname{Fr})c_{\mathrm s}\Delta$; applying the super flip gives \eqref{fr:cocentral-equation}, whose action on a tensor product yields the last assertion.
\end{proof}

Let $\mathfrak n_0^\pm$ be the nilradicals of the opposite Borel subalgebras of $[\mathfrak g_{\bar0},\mathfrak g_{\bar0}]$ determined by the even positive roots, and write $(u_\zeta^\pm)^{\rm aug}=\ker(\varepsilon|_{u_\zeta^\pm})$. Give $U(\mathfrak n_0^\pm)$ the $Q$-grading in which $\xi_\beta^\pm$ has degree $\pm N_\beta\beta$.

\begin{corollary}[Frobenius on the positive and negative parts]
\label{dual:half-frobenius}
The restrictions $\operatorname{Fr}^\pm$ fit into exact sequences of braided Hopf algebras
\[
 \C\longrightarrow u_\zeta^\pm\longrightarrow L_\zeta^\pm
 \xrightarrow{\operatorname{Fr}^\pm}U(\mathfrak n_0^\pm)
 \longrightarrow\C.
\]
Here $u_\zeta^\pm$ is the Nichols algebra of the corresponding specialized diagonal space; it is normal and equals both coinvariant subalgebras. The kernel is
\[
 \ker\operatorname{Fr}^\pm
 =L_\zeta^\pm(u_\zeta^\pm)^{\rm aug}
 =(u_\zeta^\pm)^{\rm aug}L_\zeta^\pm.
\]
The ordered monomials $\prod_\beta P^\pm_{\beta,N_\beta a_\beta}$ \textup{($a_\beta\ge0$, $\beta$ nonisotropic positive reduced)} form both a left and a right $u_\zeta^\pm$-basis of $L_\zeta^\pm$, and
\[
 \dim u_\zeta^\pm=2^{|\Phi_{\bar1}^+|}\ell^{|\Phi_{\bar0}^+|}.
\]
The negative sequence uses the convention \eqref{dual:skew}.
\end{corollary}
\begin{proof}
Corollary~\ref{fr:generation} identifies $u_\zeta^\pm$ with the finite Nichols halves. Because $\operatorname{Fr}(K_\lambda)=1$, the restrictions $\operatorname{Fr}^\pm$ are braided Hopf maps. By \eqref{fr:rootmap}, the displayed monomials map to a PBW basis of $U(\mathfrak n_0^\pm)$, proving surjectivity; the half-algebra argument of Lemma~\ref{fr:free} gives the two free bases, and since $\operatorname{Fr}^\pm|_{u_\zeta^\pm}=\varepsilon$, these bases also determine the kernels.

Write $\underline\Delta_+(x)=\sum x_{(1)}\otimes x_{(2)}$ and $\underline\Delta_-(y)=\sum y_{(1)}\otimes y_{(2)}$ for the braided coproducts; their coproducts in the full algebra are
\[
 \begin{aligned}
 \Delta(x)&=\sum x_{(1)}K_{|x_{(2)}|}\otimes x_{(2)},
       &&x\in L_\zeta^+,\\
 \Delta(y)&=\sum y_{(1)}\otimes K_{|y_{(1)}|}y_{(2)},
       &&y\in L_\zeta^-.
 \end{aligned}
\]
Applying $\operatorname{Fr}$ in the first factor of the first formula identifies the left coinvariants with $L_\zeta^+\cap u_\zeta=u_\zeta^+$, and applying it in the second factor of the second formula identifies the right coinvariants with $L_\zeta^-\cap u_\zeta=u_\zeta^-$. The bijective braided antipodes yield the remaining coinvariants, stability under the adjoint actions gives normality, and the dimension is the product of the PBW periods in Lemma~\ref{fr:smallpbw}.
\end{proof}

For quantum covering groups, the Frobenius--Lusztig homomorphism on the half algebra was constructed in \cite[Theorem~4.7]{CSW}.

\subsubsection{Dual central subalgebras}
We next describe the central subalgebras of $R_\zeta^\mp$ obtained by dualizing $\operatorname{Fr}^\pm$; we write them $Z_0^\mp$, by analogy with the central subalgebra $Z_0$ of \cite{DK}. For $\delta\in Q_\varphi$, we have $p(\delta)=0$, $\chi_\zeta(\delta,Q)=1$, and $K_\delta=1$; by the coproduct formulas in the proof of Corollary~\ref{dual:half-frobenius}, Corollary~\ref{fr:cocentral} implies that $\operatorname{Fr}^\pm$ are cocentral for the braided coproducts. Writing $(-)^\circ$ for the degreewise dual in each root degree, set
\[
 Z_0^\mp=\operatorname{im}\bigl((\operatorname{Fr}^\pm)^\circ\colon
 U(\mathfrak n_0^\pm)^\circ\longrightarrow R_\zeta^\mp\bigr).
\]
The dual PBW bases \eqref{dual:PBW} identify $Z_0^\mp$ with the subalgebra generated by $(z^\mp_\beta)^{N_\beta}$ for the nonisotropic positive reduced roots. Dualizing cocentrality shows that $Z_0^\mp$ is central, and linear independence of its ordered root-power monomials makes it a polynomial Hopf algebra. Graded duality yields an exact sequence
\[
 \C\longrightarrow Z_0^\mp\longrightarrow R_\zeta^\mp
 \longrightarrow(u_\zeta^\pm)^\circ\longrightarrow\C.
\]
By the pairing identities, either coinvariant condition for the last map is equivalent to annihilating $\ker\operatorname{Fr}^\pm$ and hence cuts out $Z_0^\mp$, while the PBW monomials of exponents less than $N_\beta$ show that the kernel of $R_\zeta^\mp\to(u_\zeta^\pm)^\circ$ is generated by the augmentation ideal of $Z_0^\mp$. In the cases of Proposition~\ref{dual:recognition}, the quotient is the Nichols quotient, so its coinvariants identify $Z_0^\mp$ with the subalgebra of \cite[Theorems~4.10 and~4.13]{AngPre} (and the dual extension is that of \cite[Proposition~3.2]{AARLie}); in particular, $Z_0^\mp$ is independent of the reduced expression. Under the induced identification $U(\mathfrak n_0^\pm)=(Z_0^\mp)^\circ$, equation~\eqref{dual:rootbasis} gives, for nonisotropic positive reduced roots $\beta,\gamma$,
\[
 \xi_\beta^\pm\bigl((z^\mp_\gamma)^{N_\gamma}\bigr)=-\delta_{\beta\gamma}.
\]

\subsubsection{The case \texorpdfstring{$\mathfrak{gl}(1|1)$}{gl(1|1)} and the enlarged Cartan algebra}
\begin{remark}[The full Frobenius map for $\mathfrak{gl}(1|1)$]\label{fr:isolated}
For the form of Lemma~\ref{dual:isolated}, the even Lie algebra is $\mathfrak{gl}_1\oplus\mathfrak{gl}_1$ and the Frobenius quotient is $\C[H_1,H_2]$: the map sends $K_\mu$ to $1$, kills $E,F$ by the weight relations, and retains the two primitive Cartan generators. The small algebra has basis $F^aK_\gamma E^b$ with $a,b\in\{0,1\}$ and $\gamma\in(\Z/\ell)^2$, hence dimension $4\ell^2$.
\end{remark}

\begin{corollary}[Frobenius for the enlarged rational Cartan algebra]\label{fr:dlat}
For rational $\alpha$ and an admissible specialization $v\mapsto\zeta$, the form $\Dc^{\rm lat}_\A(B)$ of Proposition~\ref{d:enlargements} satisfies the conclusions of Theorem~\ref{fr:main} and Corollary~\ref{fr:cocentral}. The specialized toral monomials $K_\lambda$ are indexed by $Q/\ell Q$, and the dimension of its small quantum supergroup is $2^8\ell^9$. More precisely, the inclusion of the two integral forms induces
\[
 u_\zeta^{\rm lat}\simeq u_\zeta/(K_{\ell\theta}-1),
 \qquad \theta=w_1+w_2+w_3,
\]
where $K_{\ell\theta}$ is a central group-like element of order two.
\end{corollary}
\begin{proof}
Since the Gram determinant is $-2ab(a+b)$, admissibility forces every Smith evaluation parameter to have order $\ell$, so Lemma~\ref{torus:newtonlemma}(4) gives the Cartan algebra $\C[Q/\ell Q]\otimes\C[Z_1,Z_2,Z_3]$. Choose Smith bases $\lambda_j,\mu_j$ and integers $d_j$ as in Corollary~\ref{torus:lattice}, write $2w_a=\sum_jm_{aj}\lambda_j$, recall $v_a=v^{d_a^{\mathrm{D}}}$, and set
\[
 Z_j=\frac1\ell\overline{\frac{K_{\lambda_j}^{\ell}-1}{v^{d_j\ell}-1}},
 \qquad
 H_a=\frac1\ell\overline{\frac{K_{2w_a}^{\ell}-1}{v_a^\ell-1}}.
\]
By the Newton formulas, $H_a=\sum_j(m_{aj}d_j/d_a^{\mathrm{D}})Z_j$, and this transition matrix is invertible because the $2w_a$ form a basis of $Q\otimes_\Z\Q$ and all $d_j,d_a^{\mathrm{D}}$ are nonzero. Hence the rank-one Gaussian identities and Cartan weights of Theorem~\ref{fr:main} remain valid, while the root subalgebras, the periods $N_\beta$, and the mixed root relations are unchanged.

The PBW freeness, ideal, and coinvariant arguments of Theorem~\ref{fr:main} therefore apply with $\Gamma=Q/\ell Q$, giving the Frobenius map onto $U(\mathfrak{sl}_2^{\oplus3})$, its kernel, and both coinvariant subalgebras; the PBW dimension count is $\ell^3(2^4\ell^3)^2=2^8\ell^9$. On the finite tori, the inclusion induces the surjection $Q/(2\ell P)\twoheadrightarrow Q/\ell Q$ with kernel $\ell Q/(2\ell P)\simeq Q/2P$, generated by the class of $\ell\theta$. Admissibility yields $\varphi_\zeta(b(\ell\theta,\gamma))=1$ for every root $\gamma$, so $K_{\ell\theta}$ is central; since the inclusion preserves the root PBW factors, the induced map $u_\zeta\to u_\zeta^{\rm lat}$ is surjective with kernel $(K_{\ell\theta}-1)$ by comparison of PBW bases. Finally, all nonzero Frobenius degrees lie in $\ell Q$, whose toral elements equal $1$, so the proof of Corollary~\ref{fr:cocentral} gives cocentrality.
\end{proof}
% ===============================================================
\section{The Xu--Zhang correspondence}\label{xz:section}
We prove that the Xu--Zhang correspondence is compatible with the modified integral forms of $B(m,n)$ and $B(n,m)$. After a diagonal rescaling, it matches their root divided powers, while the Xu--Zhang parity change and coproduct twist provide compatibility with tensor products. On integral weight modules, the finite group $G$ in the correspondence is realized by weight-dependent signs.

The extension to unital forms requires a common enlargement of the Cartan algebra: adjoining $G$ alone does not make the Cartan map integral (Section~\ref{xz:cartan-section}).

\subsection{The modified correspondence}\label{xz:hopf-structure}
\subsubsection{Parameters, weights, and the generic correspondence}
Let $N=m+n>0$ and let $s=(s_1,\ldots,s_N)$ be the coordinate signs of Section~\ref{b:normalization}. Put
\[
 \A_v^\circ=\Z[\mathrm i,v^{\pm1}],\qquad
 \A_t^\circ=\Z[\mathrm i,t^{\pm1}],\qquad \mathrm i^2=-1,
\]
with fraction fields $\F_v^\circ=\Q(\mathrm i,v)$ and $\F_t^\circ=\Q(\mathrm i,t)$, and identify the coefficient rings via
\begin{equation}\label{xz:parameter}
 \iota(v)=\mathrm i/t,\qquad\iota(\mathrm i)=\mathrm i.
\end{equation}
Primes denote the target with sign sequence $-s$ and parameter $t$; corresponding reduced expressions for $s$ and $-s$ use the same sequence of node indices. Write $\dot\Dc_v(s)=\A_v^\circ\otimes_\A\dot\Dc_\A(B)$ at the simple system encoded by $s$, and $\dot\Dc_t(-s)$ for the target form, with generic algebras $U(s)$ over $\F_v^\circ$ and $U(-s)$ over $\F_t^\circ$. Let $M_s=(B_{ij}/2)$ be the unimodular matrix of \eqref{b:gram} associated with $s$. We label a weight $\mu\in Q$ by $z=M_s\mu\in\Z^N$ and write $1_z$ for the corresponding weight idempotent $1_\mu$. Then
\begin{equation}\label{xz:weight-operators}
 K_i1_z=v^{2z_i}1_z,\qquad \mathsf{z}_i1_z=(-1)^{z_i}1_z.
\end{equation}
The commuting involutions $\mathsf{z}_i$ are even diagonal operators generating $G=(\Z/2\Z)^N$, and satisfy
\begin{equation}\label{xz:group}
 \mathsf{z}_i e_j\mathsf{z}_i^{-1}=(-1)^{(M_s)_{ij}}e_j,
 \qquad \mathsf{z}_i f_j\mathsf{z}_i^{-1}=(-1)^{(M_s)_{ij}}f_j.
\end{equation}
On weight modules, the action of $G$ is determined by the weight; since $M_{-s}=-M_s$, the corresponding target weight is $-z$.

The source and target root parities differ at the terminal simple root. Accordingly, on a weight module we change parity by
\begin{equation}\label{xz:parity-change}
 p'(m_z)=p(m_z)+p_s(z),
 \qquad p_s(z)=(M_s^{-1}z)_N\pmod2,
\end{equation}
which shifts the parity of a root operator of degree $\gamma$ by $\gamma_N$. We use the coordinate parity lifts of Section~\ref{b:maps} throughout this section. Put $\mathsf{Z}_i=\prod_{k=i}^N\mathsf{z}_k$ and $\widetilde{\mathsf{Z}}_i=\prod_{k\ge0}\mathsf{z}_{i+2k}$ (omitting indices larger than $N$). Write $p_i=p(\alpha_i)$ and $I_{\bar1}(s)=\{i:p_i=1\}$, and set
\begin{equation}\label{xz:dressings}
 \mathsf{A}_i=\begin{cases}\mathsf{Z}_{i+1},&i\notin I_{\bar1}(s),\\
                 \widetilde{\mathsf{Z}}_{i+2},&i\in I_{\bar1}(s),
      \end{cases}
 \qquad \mathsf{B}_i=\mathsf{A}_i\mathsf{z}_i.
\end{equation}
The elements $\mathsf{A}_i,\mathsf{B}_i\in G$ are the same for $s$ and $-s$; at the terminal index, $\mathsf{A}_N=1$ and $\mathsf{B}_N=\mathsf{z}_N$.

We first formulate the correspondence with $G$ adjoined formally as the smash product $U(s)\rtimes G$, with multiplication $(x\mathsf{g})(y\mathsf{h})=x(\mathsf{g}\cdot y)\mathsf{g}\mathsf{h}$ and action \eqref{xz:group} (denoted $U(s)\mathbin{\sharp}\F_v^\circ[G]$ in \cite[Definition~2.6]{XZ}). Define
\begin{equation}\label{xz:current-generators}
 \begin{gathered}
 \Psi_s(e_i)=\mathsf{A}_ie_i',\qquad
 \Psi_s(K_i)=\mathsf{z}_iK_i',\qquad \Psi_s(\mathsf{z}_i)=\mathsf{z}_i,\\
 \Psi_s(f_i)=
 \begin{cases}\mathsf{B}_if_i',&i<N,\\
               \mathrm i s_N\mathsf{z}_Nf_N',&i=N.
 \end{cases}
 \end{gathered}
\end{equation}
The map \eqref{xz:current-generators} is an $\iota$-semilinear isomorphism of the underlying ordinary algebras, with the terminal root changing parity. It is obtained from the inverse map \cite[(3.3) in Theorem~3.1]{XZ} by a diagonal rescaling (Section~\ref{conv:chars}): Xu and Zhang normalize their first coordinate to have squared length $1$, so their parameters on the two sides are $q=v^{2s_1}$ and $q'=t^{-2s_1}$, whence \eqref{xz:parameter} gives $q'=-q$. Writing the coefficients of Xu and Zhang's map in our generators as $a_i^+,a_i^-$, postcomposing with $e_i'\mapsto(a_i^+)^{-1}e_i'$, $f_i'\mapsto a_i^+f_i'$ normalizes the coefficient of $\mathsf{A}_ie_i'$ to $1$. The mixed relation between the positive and negative generators then gives
\[
 a_i^+a_i^-=\mathsf{B}_i(\alpha_i)
       \frac{(\kappa_i^{\rm int})'}{\iota(\kappa_i^{\rm int})}
       =\begin{cases}1,&i<N,\\ \mathrm i s_N,&i=N,\end{cases}
\]
where $\mathsf{g} e_i'\mathsf{g}^{-1}=\mathsf{g}(\alpha_i)e_i'$; thus each $\mathsf g\in G$ acts on root degree $\gamma$ by a sign $\mathsf g(\gamma)\in\{1,-1\}$, multiplicative in $\gamma$, and $\kappa_i^{\rm int}$ is given by \eqref{b:native}. This rescaling of the target generators is a generic Hopf superalgebra automorphism (the two coefficients have product $1$, preserving the mixed relations and simple coproducts, while all other defining relations are homogeneous in root degree). The inverse of $\Psi_s$ is obtained by replacing $s$ by $-s$ and using $t=\mathrm i/v$, since the two terminal coefficients have product $1$.

\subsubsection{The tensor structure}
The parity change must be accompanied by a change of coproduct. As in \cite[Definition~4.1 and (4.4)--(4.6)]{XZ}, put
\[
 \mathsf{h}_i=\widetilde{\mathsf{Z}}_1\widetilde{\mathsf{Z}}_{i+1},\qquad
 \mathsf{u}_1=\prod_{i\in I_{\bar1}(s)}\mathsf{h}_i,\qquad \mathsf{u}_2=\widetilde{\mathsf{Z}}_1\mathsf{u}_1.
\]
In $U(s)\rtimes G$, conjugation by $\mathsf{u}_1$ acts on a root element $x$ by $(-1)^{p(x)}$ and conjugation by $\mathsf{u}_2$ acts by $(-1)^{p'(x)}$. For a coproduct term $a\otimes b$ homogeneous for both parities, the modified coproduct $\widetilde\Delta$ replaces that term by $a \mathsf{u}_1^{p(b)}\mathsf{u}_2^{p'(b)}\otimes b$. On the modified form $\dot\Dc_v(s)$, write $\mathsf g1_z=(-1)^{\mathsf g[z]}1_z$ for $\mathsf g\in G$, with $\mathsf g[z]\in\Z/2\Z$; since $\mathsf g[\cdot]$ is additive, $\mathsf g(\gamma)=(-1)^{\mathsf g[M_s\gamma]}$. Then $p_s(z)=\mathsf u_1[z]+\mathsf u_2[z]$. For two weight modules regraded by \eqref{xz:parity-change}, the map
\[
 m_z\otimes n_w\longmapsto
 (-1)^{p_s(w)(p(m_z)+\mathsf{u}_1[z])}
 m_z\otimes n_w
\]
identifies their tensor product for $\widetilde\Delta$ with the regrading of their original tensor product (verified by applying a homogeneous root operator and using \eqref{xz:group}).

The remaining twist is the diagonal operator
\begin{equation}\label{xz:twist}
 J_s(1_z\otimes1_w)=(-1)^{\sum_i \mathsf{h}_i[z]\mathsf{A}_i[w]}1_z\otimes1_w,
 \qquad \Delta^{\rm corr}=J_s^{-1}\widetilde\Delta J_s.
\end{equation}
Because its coefficient is a bicharacter in $z,w$, $J_s$ satisfies the cocycle and counit identities and $J_s^{-1}=J_s$. All coefficients are integral signs: the projectors $(1\pm \mathsf{h}_i)/2$ in the unital formula of \cite{XZ} act here as $0$ or $1$, so we do not invert $2$ in the coefficient ring. We denote the modified form equipped with this parity and tensor structure by the superscript $\mathrm{corr}$.

\subsubsection{The integral correspondence and its consequences}
\begin{theorem}[Integral quantum correspondence]\label{xz:main}
The formulas \eqref{xz:current-generators}, together with $1_z\mapsto1'_{-z}$, define an $\iota$-semilinear isomorphism
\begin{equation}\label{xz:integraliso}
 \Psi_s\colon\dot\Dc_v(s)^{\rm corr}\xrightarrow{\ \sim\ }
                  \dot\Dc_t(-s)
\end{equation}
compatible with the coproduct maps and antipodes. For corresponding reduced expressions, each root divided power is sent to $a\mathsf{g}P'$, where $a\in(\A_t^\circ)^\times$, $\mathsf{g}\in G$ is a diagonal sign operator, and $P'$ is the corresponding target divided power; when $\mathsf{g}$ is placed on the left, its sign is evaluated at the output weight of $P'1'_{-z}$.
\end{theorem}
\begin{proof}
The toral formula respects the weights because $(-1)^{z_i}t^{-2z_i}=\iota(v^{2z_i})$ on $1'_{-z}$, and the parity and coproduct compatibilities are those of \cite[Theorem~1.2 and Lemma~4.8]{XZ} acting on the specified weight components. It remains to show that $\Psi_s$ identifies the root divided powers. Construct the root vectors using the inverse reflection maps $\widehat{\mathsf{T}}_{i,s}^{-1}$ of \eqref{b:rootmaps}; by Lemma~\ref{b:generic-comparison}, their divided powers differ from the prescribed ones only by Laurent units.

\medskip\noindent\emph{Step 1: One-reflection comparison.} We extend each reflection map with lattice map $\mathbf{R}$ to $G=Q/2Q$ by $\mathsf{z}_\lambda\mapsto\mathsf{z}_{\mathbf{R}\lambda}$, where $\mathsf{z}_{\sum_j n_j\alpha_j}=\prod_j\mathsf{z}_j^{n_j}$; compatibility with the smash-product relations is verified in the proof of Lemma~\ref{xz:cartan-lemma}. Set
\[
 \Psi_{\mathrm L}=\Psi_s\widehat{\mathsf{T}}_{i,s}^{-1},\qquad
 \Psi_{\mathrm R}=\widehat{\mathsf{T}}_{i,-s}^{-1}\Psi_{\mathbf{r}_is},
\]
both of which are isomorphisms of underlying ordinary algebras from $U(\mathbf{r}_is)\rtimes G$ to $U(-s)\rtimes G$. Write $\lambda_{ij}^s$ for the coefficients in \eqref{b:rootmap-coefficients}--\eqref{b:terminal-coefficient} at the system $s$ (taking $\lambda_{ij}=1$ when $i$ and $j$ are not joined by an edge). From the definition of $\mathsf{A}_i$,
\[
 \iota(\chi_{ij}^s)=\mathsf{A}_j(\alpha_i)\mathsf{A}_i(\alpha_j)\chi_{ij}^{-s}.
\]
Consequently, after moving all factors in $G$ to the left and removing them, the two images of $e_j$ are proportional as polynomials in the target generators, since the displayed identity produces the same coefficient ratio in both terms of each braided commutator in \eqref{b:rootmaps}. For $j\ne i$ with $k=-c_{ij}$, the ratio is
\begin{equation}\label{xz:reflection-coefficient}
 \frac{\iota(\lambda_{ij}^s)}{\lambda_{ij}^{-s}}
  \mathsf{A}_i(\alpha_j)^k\mathsf{A}_i(\alpha_i)^{\binom{k}{2}},
\end{equation}
where \eqref{b:rootmap-coefficients}--\eqref{b:terminal-coefficient} give
\[
 \frac{\iota(\lambda_{ij}^s)}{\lambda_{ij}^{-s}}=
 \begin{cases}
 \mathrm i(-1)^{p_N},&i=N-1,\ j=N,\ p_i=1,\\
 \mathrm i s_N(-1)^{p_{N-1}},&i=N,\ j=N-1,\\
 1,&\text{otherwise}.
 \end{cases}
\]
At the reflecting root, the ratio is $1$ for $i<N$ and $-\mathrm i s_N$ for $i=N$. Every ratio is a unit in $\A_t^\circ$. For the negative generators, \eqref{b:omega} reverses words and replaces $v$ by $v^{-1}$, so $\iota(\lambda_{ij}^s(v^{-1}))/\lambda_{ij}^{-s}(t^{-1})$ is given by the same table with $\mathrm i$ replaced by $-\mathrm i$; since the coefficients of $\Psi_s(f_j)$ and the signs from moving $\mathsf{B}_j$ to the left are units, the negative images are proportional with unit ratios as well.

\medskip\noindent\emph{Step 2: Degreewise action of $\Psi_{\mathrm R}^{-1}\Psi_{\mathrm L}$ and induction.} The automorphism $\Psi_{\mathrm R}^{-1}\Psi_{\mathrm L}$ fixes $K_i^{\pm1}$ and $\mathsf{z}_i$, since $\Psi_{\mathrm L}$ and $\Psi_{\mathrm R}$ agree on them. The one-reflection comparison gives its action on the root generators:
\[
 e_j\longmapsto c_j\mathsf{g}_je_j,\qquad
 f_j\longmapsto c_j^{-1}\mathsf{g}_j(\alpha_j)\mathsf{g}_jf_j,
 \qquad c_j\in(\A_v^\circ)^\times,\quad \mathsf{g}_j\in G,
\]
where the mixed relation between $e_j$ and $f_j$ forces the same $\mathsf{g}_j\in G$ and the displayed negative coefficient, and the relations between $e_j$ and $f_k$ ($j\ne k$) yield $\mathsf{g}_j(\alpha_k)=\mathsf{g}_k(\alpha_j)$. Writing $\mathsf{g}_j(\alpha_k)=(-1)^{d_{jk}}$, on the homogeneous component of degree $\gamma=\sum_j n_j\alpha_j$, $\Psi_{\mathrm R}^{-1}\Psi_{\mathrm L}$ acts as left multiplication by
\[
 \left(\prod_j c_j^{n_j}\right)
 (-1)^{\sum_j\binom{n_j}{2}d_{jj}+
                 \sum_{j<k}n_jn_kd_{jk}}
 \prod_j \mathsf{g}_j^{n_j}.
\]
This follows by multiplying the generator images and holds for negative $n_j$ as well (for example, in degree $-\alpha_j$, $n_j=-1$ and $\binom{-1}{2}=1$ recover $c_j^{-1}\mathsf{g}_j(\alpha_j)\mathsf{g}_j$). Conjugation by a Lusztig isomorphism preserves this form because it acts by the same lattice map on root degrees and on $G$. Induction along a reduced expression therefore establishes the root-vector comparison.

\medskip\noindent\emph{Step 3: Divided powers and restriction to the modified forms.} Let $f_\beta(r;v)$ be the prescribed factorial. Multiplying the identities
\[
 [j]_{-t^{-2}}=(-1)^{j-1}[j]_{t^2},\qquad
 [j]_{\mathrm i/t}=(-\mathrm i)^{j-1}[j]^-_{t^{-1}},\qquad
 [j]^-_{-\mathrm i t}=\mathrm i^{j-1}[j]_t
\]
yields the factorial ratios
\begin{equation}\label{xz:factorials}
 \begin{array}{c|c|c}
 \text{source root}&\text{target root}&
          \iota(f_\beta(r;v))/f_\beta'(r;t)\\\hline
 \text{long even}&\text{long even}&(-1)^{\binom r2}\\
 \text{short even}&\text{short odd}&(-\mathrm i)^{\binom r2}\\
 \text{short odd}&\text{short even}&\mathrm i^{\binom r2}.
 \end{array}
\end{equation}
At isotropic roots only exponents $0$ and $1$ occur. Since $(\mathsf{g}x)^r=\mathsf{g}(\beta)^{\binom r2}\mathsf{g}^rx^r$ for $\mathsf{g}\in G$ and $x$ of root degree $\beta$, the divided powers correspond up to multiplication by units in $\A_t^\circ$ and elements of $G$. The PBW decompositions then give equality of the integral forms; moving each factor in $G$ to the right lets it act on $1'_{-z}$ by a sign, so $\Psi_s$ restricts to the stated isomorphism.
\end{proof}

\begin{corollary}[Lusztig isomorphisms]\label{xz:strict-maps}
Conjugating the normalized Lusztig isomorphisms $\Tnorm_{i,B}$ by $\Psi_s$ gives integral superalgebra isomorphisms of the target modified forms, with the same strict braid relations.
\end{corollary}
\begin{proof}
The integral map and its inverse preserve the root divided powers and weight idempotents, and signed coordinate permutations preserve the target parity. In any composite, adjacent factors $\Psi_s^{-1}\Psi_s$ cancel, so the strict braid equalities persist.
\end{proof}

\begin{corollary}[Compatibility with Frobenius]\label{xz:frobenius}
For every root of unity $\zeta$ and $t_0=\mathrm i/\zeta$, $\Psi_{s,\zeta}$ identifies the modified Frobenius ideals and induces an isomorphism $\overline\Psi_{s,\zeta}$ of their targets, compatible with the corrected tensor structures, such that
\[
 \overline\Psi_{s,\zeta}\dot\Fr_\zeta^{\rm corr}
                   =\dot\Fr_{t_0}\Psi_{s,\zeta}.
\]
\end{corollary}
\begin{proof}
In these coordinates, \eqref{dot:fr-weights} reads $z\in\operatorname{ord}(\zeta^4)\Z^N$; since $t_0^4=\zeta^{-4}$, the map $z\mapsto-z$ preserves this weight set. Corresponding diagonal braiding coefficients, and hence the periods $N_\beta$, agree under $\iota$. Theorem~\ref{xz:main} identifies the isotropic generators and the nonisotropic divided powers with $0<a<N_\beta$ up to units and invertible signs, so $\Psi_{s,\zeta}$ identifies the generators of the kernels listed in Theorem~\ref{dot:fr-main}. Because the coproduct twist is diagonal on weight components, it and its inverse restrict to the surviving weights $X_{\Fr}$, and passing to quotients preserves the coproduct comparison.
\end{proof}

\subsection{Unital forms and additional Cartan characters}\label{xz:cartan-section}
To allow additional Cartan characters, we now construct a unital form of the smash product $U(s)\rtimes G$ of Section~\ref{xz:hopf-structure}. A common Cartan enlargement makes $\Psi_s$ in \eqref{xz:current-generators} integral on the full smash products while retaining the same root divided powers.

Recall the original Cartan algebra $\T_N=\bigotimes_i I_{v^2}(K_i)$ from \eqref{b:torus}. Adjoining $G$ alone does not make $\A_v^\circ[G]\T_N$ stable under $K\mapsto\mathsf{z} K'$, $v=\mathrm i/t$: for instance,
\[
 \frac{K-1}{v^2-1}\longmapsto
       -t^2\frac{\mathsf{z} K'-1}{t^2+1},
\]
whose value at $K'=1$, $\mathsf{z}=-1$ is $2t^2/(t^2+1)\notin\A_t^\circ$. By contrast, for the correlated evaluations $K'=t^{2z}$ and $\mathsf{z}=(-1)^z$, the numerator becomes $(-t^2)^z-1$, which is divisible by $t^2+1$. We therefore use these correlated characters to define the enlarged Cartan algebra. For $z\in\Z^N$, define the character $\operatorname{ev}_z$ of $\F_v^\circ[G][K_1^{\pm1},\ldots,K_N^{\pm1}]$ by
\[
 \operatorname{ev}_z(K_i)=v^{2z_i},\qquad
 \operatorname{ev}_z(\mathsf{z}_i)=(-1)^{z_i},
\]
adding a superscript $v$ or $t$ when the parameter needs emphasis, and set
\begin{equation}\label{xz:enlarged-cartan}
 \widetilde\T_v=
 \{f\in\F_v^\circ[G][K_1^{\pm1},\ldots,K_N^{\pm1}]:
   \operatorname{ev}_z(f)\in\A_v^\circ
   \text{ for every }z\in\Z^N\}.
\end{equation}
Define $\widetilde\T_t$ analogously. These characters are compatible with $K_i\mapsto\mathsf{z}_iK_i'$ since $(-1)^{z_i}t^{2z_i}=\iota(v^{-2z_i})$.

\begin{lemma}[The enlarged Cartan algebra]\label{xz:cartan-lemma}
The algebra $\widetilde\T_v$ is a free Hopf $\A_v^\circ$-form of $\F_v^\circ[G][K_1^{\pm1},\ldots,K_N^{\pm1}]$. It contains $\A_v^\circ[G]\T_N$ and is preserved by the weight shifts of all root elements and by the extended Lusztig isomorphisms.
\end{lemma}
\begin{proof}
For $\boldsymbol\epsilon\in\{0,1\}^N$, put
\[
 e_{\boldsymbol\epsilon}=\prod_i\frac{1+(-1)^{\epsilon_i}\mathsf{z}_i}{2}.
\]
Under $\operatorname{ev}_z$, $e_{\boldsymbol\epsilon}$ evaluates to $1$ if $z\equiv\boldsymbol\epsilon\pmod2$ and $0$ otherwise, so $e_{\boldsymbol\epsilon}\in\widetilde\T_v$; these are mutually orthogonal idempotents summing to $1$. On the $e_{\boldsymbol\epsilon}$-component, the evaluation indices are $z=\boldsymbol\epsilon+2a$ ($a\in\Z^N$), so Lemma~\ref{torus:newtonlemma} gives
\begin{equation}\label{xz:cartan-components}
 \widetilde\T_v=
 \bigoplus_{\boldsymbol\epsilon\in\{0,1\}^N}
 e_{\boldsymbol\epsilon}\bigotimes_i I_{v^4,\A_v^\circ}(v^{-2\epsilon_i}K_i),
\end{equation}
with $\A_v^\circ$-basis
\begin{equation}\label{xz:cartan-basis}
 e_{\boldsymbol\epsilon}\prod_i J_{n_i}(v^{-2\epsilon_i}K_i;v^4),\qquad n_i\ge0.
\end{equation}
Every element of $\A_v^\circ[G]\T_N$ takes values in $\A_v^\circ$ at all $\operatorname{ev}_z$, so $\A_v^\circ[G]\T_N\subseteq\widetilde\T_v$.

The tensor version of Newton interpolation identifies $\widetilde\T_v\otimes_{\A_v^\circ}\widetilde\T_v$ with the functions taking values in $\A_v^\circ$ at every pair $\operatorname{ev}_z\otimes\operatorname{ev}_w$. Since
\[
 (\operatorname{ev}_z\otimes\operatorname{ev}_w)\Delta
       =\operatorname{ev}_{z+w},\qquad
 \operatorname{ev}_zS=\operatorname{ev}_{-z},\qquad
 \varepsilon=\operatorname{ev}_0,
\]
the coproduct, counit, and antipode are integral. If $x$ has root degree $\gamma\in\Z^N$, the weight shift $\operatorname{sh}_\gamma$ defined by $xf=\operatorname{sh}_\gamma(f)x$ satisfies $\operatorname{ev}_z(\operatorname{sh}_\gamma(f))=\operatorname{ev}_{z-M_s\gamma}(f)$ by \eqref{xz:group} and the toral weight relations, so all weight shifts preserve $\widetilde\T_v$. Finally, an integral change of basis $\mathbf{R}$ acts on both $K_\lambda$ and $\mathsf{z}_\lambda$ by the same lattice map, pulling back characters by the bijection $z\mapsto \mathbf{R}^{\mathsf t}z$ of $\Z^N$; for a reflection, $\mathbf{R}^{\mathsf t}M_{\rm target}\mathbf{R}=M_{\rm source}$ verifies the smash-product relations for this extension to $G$, so Lusztig isomorphisms and their inverses preserve $\widetilde\T_v$.
\end{proof}

Write $L_v^\pm(s)=\A_v^\circ\otimes_\A L_\A^\pm(s)$ and define
\begin{equation}\label{xz:enlarged-form}
 \widetilde\Dc_v(s)=L_v^-(s)\widetilde\T_v L_v^+(s).
\end{equation}
By Lemma~\ref{xz:cartan-lemma}, $\widetilde\T_v$ is a Hopf $\A_v^\circ$-algebra containing $\T_N$ and preserved by the weight shifts $\operatorname{sh}_\gamma$. Since root vectors commute past $\widetilde\T_v$ via these shifts and the halves $L_v^\pm(s)$ satisfy triangular closure over $\T_N\subset\widetilde\T_v$, the product $\widetilde\Dc_v(s)$ is closed under multiplication, comultiplication, and the antipode (by the same triangular-decomposition argument as in Proposition~\ref{core:cartan-change}(i)), and is generated by $(\A_v^\circ\otimes_\A\Dc_\A(s))\rtimes G$ and $\widetilde\T_v$. Triangular decomposition in $U(s)\rtimes G$ together with the $\A_v^\circ$-basis \eqref{xz:cartan-basis} of $\widetilde\T_v$ shows that $\widetilde\Dc_v(s)$ is a free Hopf integral form of $U(s)\rtimes G$, with PBW basis given by the original negative and positive root monomials and a Cartan factor \eqref{xz:cartan-basis} between them.

\begin{theorem}[The unital correspondence]\label{xz:unital-main}
The map $\Psi_s$ restricts to an $\iota$-semilinear Hopf superalgebra isomorphism
\[
 (\widetilde\Dc_v(s))^{\rm corr}\xrightarrow{\ \sim\ }
                   \widetilde\Dc_t(-s).
\]
Here the new parity is given by conjugation with $\mathsf{u}_2$, and the coproduct is $J_s^{-1}\widetilde\Delta J_s$ as in \eqref{xz:twist}, where
\[
 J_s=\prod_i\left(\frac{1+\mathsf{h}_i}{2}\otimes1+
                       \frac{1-\mathsf{h}_i}{2}\otimes \mathsf{A}_i\right).
\]
The integral Lusztig maps extend to these forms, and their conjugates by $\Psi_s$ satisfy the same strict braid relations.
\end{theorem}
\begin{proof}
The toral formulas give $\operatorname{ev}_z^t(\Psi_s(f))=\iota(\operatorname{ev}_{-z}^v(f))$, identifying $\widetilde\T_v$ with $\widetilde\T_t$. Since the divided-power comparison in the proof of Theorem~\ref{xz:main} was performed in $U(s)\rtimes G$, it identifies the unital forms via their PBW bases. The projectors $(1\pm \mathsf{h}_i)/2$ are sums of the idempotents $e_{\boldsymbol\epsilon}$ in \eqref{xz:cartan-components}, so $J_s$ and $J_s^{-1}$ are integral without inverting $2$; the parity change uses only $\mathsf{u}_1,\mathsf{u}_2\in G$, so the corrected coproduct and antipode are integral, and the coproduct compatibility of \cite{XZ} restricts to these integral forms.

Extending each Lusztig map to $G=Q/2Q$ by its lattice map, Lemma~\ref{xz:cartan-lemma} and Corollary~\ref{core:cartan-maps} establish integrality in both directions. Because both sides of a braid relation induce the same labelled lattice map on $G$, the strict braid equalities extend and are preserved under conjugation by $\Psi_s$ as in Corollary~\ref{xz:strict-maps}.
\end{proof}

\subsection{Specialization and Frobenius}\label{xz:specialization}

Let $\zeta\in\C^\times$ have finite order and put $d=\operatorname{ord}(\zeta^2)$. Write $\Dc_\zeta(s)$ and $\widetilde\Dc_\zeta(s)$ for the complex specializations of $\Dc_\A(s)$ and \eqref{xz:enlarged-form} at $v=\zeta$, with $\mathrm i$ sent to the chosen square root of $-1$. The integral inclusion induces a Hopf map
\[
 j_\zeta\colon\Dc_\zeta(s)\rtimes G\longrightarrow
                                          \widetilde\Dc_\zeta(s).
\]

\begin{proposition}[Specialization of the Cartan enlargement]\label{xz:cartan-specialization}
The map $j_\zeta$ is surjective. If $d$ is odd, it is an isomorphism. If $d$ is even, its kernel is generated by
\[
 K_i^{d/2}-\mathsf{z}_i,\qquad 1\le i\le N,
\]
and these relations identify $\widetilde\Dc_\zeta(s)$ with $\Dc_\zeta(s)$ as a Hopf superalgebra.
\end{proposition}
\begin{proof}
Put $r=\operatorname{ord}(\zeta^4)$ and work first in a single Cartan component $e_\epsilon$, setting $Z=v^{-2\epsilon}K$. By Lemma~\ref{torus:newtonlemma}(4), $Z^r=1$ after specialization, with polynomial generator given by the image of
\[
 \widetilde H=\frac{Z^r-1}{v^{4r}-1}.
\]
In the specialization of the original Cartan algebra, $K^d=1$ and the primitive generator is the image of $H=(K^d-1)/(v^{2d}-1)$. Using $\widetilde H$ and $H$ also for their specialized images, the inclusion induces
\begin{equation}\label{xz:primitive-comparison}
 H\longmapsto 2\widetilde H+\epsilon.
\end{equation}
Indeed, if $d$ is odd then $r=d$ and $H=v^{2\epsilon d}(1+v^{2d})\widetilde H+\epsilon$, while if $d$ is even then $r=d/2$ and $H=v^{2\epsilon d}\bigl(2\widetilde H+(v^{2d}-1)\widetilde H^2\bigr)+\epsilon$; both specialize to \eqref{xz:primitive-comparison}. For odd $d$, the finite toral relation remains $K^d=1$, whereas for even $d$ it becomes $K^{d/2}=(-1)^\epsilon=\mathsf{z}$. Because $2$ is invertible in $\C$, the map is surjective on each component with precisely the asserted kernel; taking tensor products across the $N$ coordinates and keeping the unchanged root PBW factors gives the full-algebra statement.

When $d$ is even, $K_i^{d/2}$ acts on root degree $\gamma$ by $(-1)^{(M_s\gamma)_i}$, matching the action of $\mathsf{z}_i$; hence $K_i^{d/2}\mathsf{z}_i$ is a central group-like involution, and the assignment $x\mapsto x$, $\mathsf{z}_i\mapsto K_i^{d/2}$ identifies the quotient of $\Dc_\zeta(s)\rtimes G$ with $\Dc_\zeta(s)$.
\end{proof}

At $v=1$ ($d=1$), the odd-$d$ case applies, so the enlarged form specializes to $\Dc_1(s)\rtimes G$ and the identification of $\Dc_1(s)$ in Corollary~\ref{unital:classical} (extended to $\C$) is unchanged. More generally, if $\zeta$ has odd order $\ell$ and $t_0=\mathrm i/\zeta$, then $d=\ell$ on the source while $d'=2\ell$ on the target, so the integral correspondence specializes to
\begin{equation}\label{xz:odd-specialization}
 (\Dc_\zeta(s)\rtimes G)^{\rm corr}
                           \xrightarrow{\ \sim\ }\Dc_{t_0}(-s),
\end{equation}
where the target parity operators are realized by $\mathsf{z}_i=(K_i')^\ell$.

We now apply Theorem~\ref{fr:general} to these specializations, writing $\mathcal U_\zeta$ for its target at $v=\zeta$. Let $\operatorname{Fr}_\zeta\rtimes G$ be the $G$-equivariant extension of $\operatorname{Fr}_\zeta$ (with $G$ acting on root degree $\gamma$ by the same sign \eqref{xz:group}; equivariance follows from homogeneity of $\ker\operatorname{Fr}_\zeta$). It induces the surjection
\begin{equation}\label{xz:enlarged-frobenius}
 \widetilde{\operatorname{Fr}}_\zeta\colon
 \widetilde\Dc_\zeta(s)\longrightarrow
 \widetilde{\mathcal U}_\zeta(s)
 :=(\mathcal U_\zeta\rtimes G)/(\operatorname{Fr}_\zeta\rtimes G)(\ker j_\zeta),
\end{equation}
whose kernel is the image of $\bigoplus_{\mathsf{g}\in G}(\ker\operatorname{Fr}_\zeta)\mathsf{g}$ under $j_\zeta$. For odd $d$, this is the original smash-product Frobenius map; for even $d$, it is the original Frobenius map, using Proposition~\ref{xz:cartan-specialization} on the source and $\mathsf{z}_i=\operatorname{Fr}_\zeta(K_i)^{d/2}$ on the target.

\begin{corollary}[Compatibility with quantum Frobenius]\label{xz:unital-frobenius}
Let $\zeta$ be a root of unity and put $t_0=\mathrm i/\zeta$. The specialization $\Psi_{s,\zeta}$ of $\Psi_s$ identifies the kernels of \eqref{xz:enlarged-frobenius} on the two sides and induces a Hopf isomorphism
\[
 \overline\Psi_{s,\zeta}\colon
 (\widetilde{\mathcal U}_\zeta(s))^{\rm corr}
        \xrightarrow{\ \sim\ }\widetilde{\mathcal U}_{t_0}(-s)
\]
satisfying
\[
 \overline\Psi_{s,\zeta}(\widetilde{\operatorname{Fr}}_\zeta)^{\rm corr}
   =\widetilde{\operatorname{Fr}}_{t_0}\Psi_{s,\zeta}.
\]
\end{corollary}
\begin{proof}
By Lemma~\ref{fr:smallpbw} and Theorem~\ref{fr:general}, $\ker\operatorname{Fr}_\zeta$ is generated by $K_i^2-1$, the isotropic root generators, and the divided powers $P_{\beta,a}^\pm$ with $0<a<N_\beta$ at each nonisotropic root; the same generators describe its image under $j_\zeta$. Since $\iota(\chi^s(\beta,\beta))=\chi^{-s}(\beta,\beta)$, the corresponding periods $N_\beta$ agree. Theorem~\ref{xz:main} identifies the prescribed divided powers up to units in $\A_t^\circ$ and elements of $G$, and $\Psi_s(K_i^2-1)=(K_i')^2-1$, so $\Psi_{s,\zeta}$ identifies the two kernel ideals. If $\pi$ denotes the source quotient map, the coproduct twist descends to $(\pi\otimes\pi)(J_s)$ with inverse $(\pi\otimes\pi)(J_s^{-1})$, yielding the commutative square and Hopf isomorphism with the corrected coproduct.
\end{proof}

\begin{remark}[Admissible odd-order composite]
At an admissible source specialization of odd order $\ell$, the identification \eqref{xz:odd-specialization} yields the composite
\[
 \Dc_{t_0}(-s)
 \xrightarrow{\ \Psi_{s,\zeta}^{-1}\ }
 (\Dc_\zeta(s)\rtimes G)^{\rm corr}
 \xrightarrow{\ (\operatorname{Fr}\rtimes\id_G)^{\rm corr}\ }
 \bigl(U(\mathfrak{so}_{2m+1}\oplus\mathfrak{sp}_{2n})
                   \rtimes G\bigr)^{\rm corr},
\]
where $s$ has type $B(m,n)$ and $G=(\Z/2\Z)^{m+n}$, and the kernel is generated by the transported image of $u_\zeta^{\rm aug}$ as in Theorem~\ref{fr:main}.
\end{remark}

% ===============================================================
\appendix
\section{Rank-one and rank-two divided-power calculations}\label{local:section}
This appendix proves the local facts summarized in Section~\ref{core:local-summary} and Table~\ref{core:rank-two-table}: the rank-one commutation formula (Lemma~\ref{local:rankone}), used for (H5); for each of the three rank-two types with an isotropic simple root, the integral algebra, the transition between the two convex PBW bases and the braided coproduct, used for (H1), and for the two non-generated types the mixed commutation formulas, used for (H3); and compatibility with the convention \eqref{conv:rootvectors} (Corollary~\ref{local:inverse-convention}). Throughout, we use the generator conventions of Section~\ref{conv:section} ($E,F,K$ in rank one; rescaled simple generators $e_i,f_i$ and toral elements $K_i$ in rank two). We compute first in the generic algebra over $\F$ and then check that the coefficients, or their evaluations at the relevant weights, lie in $\A$.

\subsection{Rank-one and general commutation formulas}\label{local:rankone-section}
For $c\in\Z$ and $t\ge0$, we use Lusztig's Gaussian binomial element \cite[Proposition~2.19(e)]{L90}:
\begin{equation}\label{d:toralgauss}
 B^q_{c,t}(K)=\prod_{j=1}^t
       \frac{Kq^{c-j+1}-K^{-1}q^{-c+j-1}}{q^j-q^{-j}}.
\end{equation}
At $K=q^m$ ($m\in\Z$), its value is $\qbin{m+c}{t}_q$, which is a Laurent polynomial in $q$. In the next lemma, $E$ and $F$ represent opposite root vectors (up to scalar normalization), and $K$ is the corresponding toral element.

\begin{lemma}[Rank-one commutation]\label{local:rankone}
Let us fix $\eta\in\{1,-1\}$, $d\in\F^\times$, and $q\in\A^\times$ of infinite multiplicative order in $\F$. Consider elements $E,F,K$ of an associative $\F$-algebra, with $K$ invertible, satisfying $KEK^{-1}=q^2E$, $KFK^{-1}=q^{-2}F$, and $EF-\eta FE=(K-K^{-1})/d$. Set $z=\eta q^2$, $c_r=q^{-\binom r2}(r)_z!$, $E^{\langle r\rangle}=E^r/c_r$, and $F^{\langle r\rangle}=F^r/c_r$; thus $c_r=[r]_q!$ if $\eta=1$ and $c_r=[r]^-_q!$ if $\eta=-1$ (Section~\ref{conv:qnumbers}). Then for all $a,b\ge0$,
\begin{align}\label{local:rankoneformula}
 E^{\langle a\rangle}F^{\langle b\rangle}
 &=\sum_{j=0}^{\min(a,b)}
 \eta^{j+ab+\binom j2}q^{j(a+b-j-1)}
 F^{\langle b-j\rangle}G_{a,b,j}(K)E^{\langle a-j\rangle},\\
\intertext{where}
 G_{a,b,j}(K)
 &=\frac{\prod_{l=1}^j(z^{2j-a-b-l+1}K-K^{-1})}
          {d^j(j)_z!}.\notag
\end{align}
Furthermore, if $(z-1)/d\in\A$, then $G_{a,b,j}(q^{2k})\in\A$ for every $k\in\Z$ and either value of $\eta$; if $\eta=1$, we also have $G_{a,b,j}(q^k)\in\A$ for every $k\in\Z$.

In particular, fix an ordered simple system $B$, a reduced expression, and a positive nonisotropic reduced root $\gamma$ (using the same reduced expression on both halves). Setting
\[
 E=P_{\gamma,1},\quad F=P_{-\gamma,1},\quad K=K_\gamma,\quad
 \eta=(-1)^{p(\gamma)},\quad q=v_\gamma,\quad
 d=\kappa_\gamma^{\mathrm{int}}
\]
satisfies the hypotheses by \eqref{core:opposite-pair}, \eqref{conv:prescribed}, and \eqref{conv:uniform-mixed}, giving $E^{\langle r\rangle}=P_{\gamma,r}$, $F^{\langle r\rangle}=P_{-\gamma,r}$, and $(z-1)/d=\eta q\in\A^\times$. Rescaling $E$ and $F$ by $u,w\in\F^\times$ simply replaces $d$ by $\kappa_\gamma^{\mathrm{int}}/(uw)$.
\end{lemma}
\begin{proof}
For $\eta=1$ and $d=q-q^{-1}$, \eqref{local:rankoneformula} reduces to \cite[\S2.3(h2)]{L90}. In general, commuting $E$ past $b$ factors of $F$ gives
\[
 EF^b=\eta^bF^bE+\eta^{b-1}(b)_zF^{b-1}(z^{1-b}K-K^{-1})/d.
\]
Writing $E^aF^b=\sum_jd^{-j}F^{b-j}C_{a,b,j}(K)E^{a-j}$ with $C_{0,b,0}=1$ and $C_{a,b,j}=0$ outside $0\le j\le\min(a,b)$, the preceding identity and $Ef(K)=f(q^{-2}K)E$ yield the recurrence
\[
\begin{split}
 C_{a+1,b,j}(K)=\eta^{b-j}\bigl(&C_{a,b,j}(q^{-2}K)\\
 &{}+(b-j+1)_z(z^{j-b}K-K^{-1})C_{a,b,j-1}(K)\bigr).
\end{split}
\]
Using $c_r/c_{r-1}=q^{1-r}(r)_z$ and $(r+1)_z=(r)_z+z^r$, one checks that the coefficient asserted in \eqref{local:rankoneformula}, multiplied by $c_ac_b/(c_{a-j}c_{b-j})$ and stripped of $d^{-j}$, satisfies this recurrence with initial value $1$, proving \eqref{local:rankoneformula} by induction on $a$.

For integrality, evaluating at $K=q^{2k}$ gives
\[
 G_{a,b,j}(q^{2k})=q^{-2kj}
       \left(\frac{z-1}{d}\right)^j
           \binom{2k+2j-a-b}{j}_z,
\]
and for $\eta=1$, evaluating at $K=q^k$ gives
\[
 G_{a,b,j}(q^k)=q^{-kj}
       \left(\frac{z-1}{d}\right)^j
           \binom{k+2j-a-b}{j}_z.
\]
The Gaussian coefficients are Laurent polynomials in $z$ for every integer upper index; since $(z-1)/d\in\A$, both evaluations lie in $\A$.
\end{proof}

The next lemma records two elementary $q$-binomial identities used in the rank-two calculations below: \eqref{local:stringformula} commutes a generator past powers of a root vector (for mixed commutation formulas), and \eqref{local:nilpotentgauss} expands powers of a three-term sum (for computing braided coproducts of divided powers).

\begin{lemma}[Commutation formulas]\label{local:commutations}
Let $X,Y,C,Z$ belong to an associative $\F$-algebra and let $q_0,q_1,b,c\in\F$ with $q_0\ne0$. If $YX=q_0XY+cC$, $CX=q_0q_1XC+bZ$, and $ZX=q_0q_1^2XZ$, then for every $n\ge0$,
\begin{equation}\label{local:stringformula}
 YX^n=q_0^nX^nY+cq_0^{n-1}(n)_{q_1}X^{n-1}C
             +cbq_0^{n-2}\binom n2_{q_1}X^{n-2}Z,
\end{equation}
where terms with negative exponents are zero. Reversing all products gives the corresponding identity for commuting $Y$ in the opposite direction.

Likewise, let $A,B,C,Z$ belong to an associative $\F$-algebra and let $q\in\F$. If $BA=qAB$, $CA=qAC$, $BC=qCB+qZ$, $BZ=q^2ZB$, and $C^2=Z^2=CZ=ZC=0$, then
\begin{equation}\label{local:nilpotentgauss}
 (A+B+C)^n=\sum_{k+l=n}\binom nk_q A^k
  \bigl(B^l+(l)_qCB^{l-1}+q\binom l2_q ZB^{l-2}\bigr).
\end{equation}
\end{lemma}
\begin{proof}
Multiplying \eqref{local:stringformula} on the right by $X$ and applying the three commutation relations turns the coefficients of $X^{n+1}Y$, $X^nC$, and $X^{n-1}Z$ into the Gaussian recurrence, proving \eqref{local:stringformula} by induction from $n=0$. For \eqref{local:nilpotentgauss}, expand first with respect to $A$ using $(B+C)A=qA(B+C)$. The relation $BC=qCB+qZ$ gives $B^jC=q^jCB^j+q^j(j)_qZB^{j-1}$; every term with two factors of $C$ vanishes since $C^2=CZ=ZC=0$. Summing over the position of the single $C$ gives the inner expression, and the $A$-expansion supplies the outer Gaussian coefficient.
\end{proof}

In the three rank-two cases below, we work in the positive halves $U^+(B)$ of the corresponding rank-two quantum supergroups, whose height grading is connected (its degree-$0$ component is $\F\cdot1$) and whose braiding $\chi$ is symmetric with values in $\A^\times$; recall from Section~\ref{conv:doubles} that $\underline\Delta_+$ denotes the braided coproduct on $U^+(B)$, on which the simple generators are primitive.

\subsection{Two connected isotropic roots}\label{local:isotropic-section}
We first work in the positive half $U^+(B)$ (and then the full quantum supergroup $U(B)$) of type $A(1,0)$ with two connected isotropic odd simple roots $B=(\alpha_1,\alpha_2)$ (Dynkin diagram $\otimes\!\text{---}\!\otimes$). Set $e_i=P_{\alpha_i,1}$, $q=b(\alpha_1,\alpha_2)$, and $\gamma=\alpha_1+\alpha_2$. In the notation of Lemma~\ref{local:isotropic} below, \eqref{conv:rootvectors} and Lemma~\ref{core:inverse} give $P_{\gamma,n}=q^n P^{(n)}$ for a reduced expression starting at $1$, and $P_{\gamma,n}=q^n P'{}^{(n)}$ for one starting at $2$. Up to the units $q^n$, the two convex PBW bases of \eqref{conv:rootvectors} are therefore $e_1^a P^{(n)}e_2^b$ and $e_2^b P'{}^{(n)}e_1^a$, which differ from the bases in \eqref{local:pairmatrix} only by reversing the order of factors.

\begin{lemma}[Two connected isotropic roots]\label{local:isotropic}
In $U^+(B)$, let $e_1,e_2$ be the rescaled simple generators of root degrees $\alpha_1,\alpha_2$, where $\chi(\alpha_1,\alpha_1)=\chi(\alpha_2,\alpha_2)=-1$ and $\chi(\alpha_1,\alpha_2)=\chi(\alpha_2,\alpha_1)=-q$ with $q\in\A^\times$ of infinite order in $\F$. Set
\[
 P=\frac{e_1e_2+q^{-1}e_2e_1}{q-q^{-1}},\qquad
 P'=\frac{e_2e_1+q^{-1}e_1e_2}{q-q^{-1}},\qquad
 P^{(n)}=P^n/[n]_q!,\quad P'{}^{(n)}=P'^n/[n]_q!.
\]
The two sets of monomials $e_2^b P^{(n)}e_1^a$ and $e_1^a P'{}^{(n)}e_2^b$ ($b,a\in\{0,1\}$, $n\ge0$) are bases of the same connected graded braided Hopf $\A$-algebra with bijective antipode. For $n\ge1$, the two bases of the component of root degree $n(\alpha_1+\alpha_2)$ are related by
\begin{equation}\label{local:pairmatrix}
 (P'{}^{(n)},e_1P'{}^{(n-1)}e_2)
 =(P^{(n)},e_2P^{(n-1)}e_1)
 \begin{pmatrix}q^{-n}&q^n-q^{-n}\\q^{-n}&-q^{-n}\end{pmatrix},
\end{equation}
while the remaining nonzero homogeneous components satisfy $P'{}^{(n)}e_2=e_2P^{(n)}$ and $e_1P'{}^{(n)}=P^{(n)}e_1$. The braided coproduct is
\begin{align}
 \underline\Delta_+(P^{(n)})={}&\sum_{a+b=n}q^{ab}P^{(a)}\otimes P^{(b)}
 \label{local:pairDelta}\\
 &{}-\sum_{a+b=n-1}q^{ab+a+b}P^{(a)}e_2\otimes e_1P^{(b)}.\notag
\end{align}
\end{lemma}
\begin{proof}
Here $U^+(B)\simeq\F\langle e_1,e_2\rangle/(e_1^2,e_2^2)$, with alternating words as a basis. Direct multiplication gives
\begin{equation}\label{local:pair-relations}
 e_1P=q^{-1}Pe_1,\qquad Pe_2=q^{-1}e_2P,\qquad
 e_1e_2=(q-q^{-1})P-q^{-1}e_2e_1.
\end{equation}
Putting $J=e_2e_1$, we have $PJ=JP$, $J^2=q(q-q^{-1})PJ$, and $P'=q^{-1}P+q^{-1}J$. Expanding $P'^n$ and dividing by $[n]_q!$ yields the first column of \eqref{local:pairmatrix}; multiplying by $e_1$ and $e_2$ gives the second column and the remaining component identities. The transition matrix has determinant $-1$. Closure under multiplication follows from \eqref{local:pair-relations} and Gaussian multiplication of divided powers, and linear independence follows from alternating words.

Since $e_1,e_2$ are primitive for $\underline\Delta_+$, we compute $\underline\Delta_+P=P\otimes1+1\otimes P-e_2\otimes e_1$. Setting $A=P\otimes1$, $C=-e_2\otimes e_1$, and $B=1\otimes P$, we have $CA=q^2AC$, $BA=q^2AB$, $BC=q^2CB$, and $C^2=0$; expanding $(A+B+C)^n/[n]_q!$ gives \eqref{local:pairDelta}. Lemmas~\ref{uniform:antipode} and~\ref{core:reversal} then give the bijective antipode.
\end{proof}

We now pass from the positive half to the full quantum supergroup $U(B)$ for an ambient simple system $B$ containing two connected isotropic simple roots $\alpha_i,\alpha_j$ ($i<j$, diagram $\otimes\!\text{---}\!\otimes$), or two connected pairs sharing an isotropic simple root (as in alternating systems of $\mathfrak{gl}(M|N)$ or the all-odd system $B_0$ of $D(2,1;\alpha)$). In $U(B)$, the generators $e_i,f_i$ below represent the rescaled simple root vectors $P_{\pm\alpha_i,1}$, and $p_{ij},n_{ij}$ represent the nonsimple even root vectors at $\pm(\alpha_i+\alpha_j)$ (up to the units in \eqref{local:isotropic-factors}). The next lemma records the commutation formulas among the divided powers of $p_{ij},n_{ij}$ and the simple generators $f_k$ needed to verify triangular closure over $\A$.

\begin{lemma}[Mixed commutation for isotropic pairs]
\label{local:isotropic-mixed}
Suppose that odd elements $e_i,f_i$ and commuting even invertible elements $K_i$ in an $\F$-superalgebra satisfy
\[
 e_i^2=f_i^2=0,\qquad
 e_if_j+f_je_i=\delta_{ij}(K_i-K_i^{-1}),
\]
\[
 K_ie_jK_i^{-1}=b_{ij}e_j,\qquad
 K_if_jK_i^{-1}=b_{ij}^{-1}f_j,
 \qquad b_{ii}=1,\quad b_{ij}=b_{ji}\in\A^\times.
\]
For an ordered pair $i<j$ with $q=b_{ij}$ of infinite order, set
\[
 p_{ij}=\frac{e_ie_j+q^{-1}e_je_i}{q-q^{-1}},\qquad
 n_{ij}=\frac{f_if_j+q^{-1}f_jf_i}{q-q^{-1}},
\]
writing $p_{ij}^{(r)}=p_{ij}^r/[r]_q!$ and $n_{ij}^{(s)}=n_{ij}^s/[s]_q!$ for their divided powers, and put $C_i=-e_jK_i$ and $C_j=-q^{-1}e_iK_j^{-1}$. Then
\begin{equation}\label{ag:PF}
 \begin{gathered}
 [p_{ij},f_i]=C_i,\qquad [p_{ij},f_j]=C_j,\qquad
 [p_{ij},f_k]=0\quad(k\notin\{i,j\}),\\
 p_{ij}C_i=q^{-2}C_ip_{ij},\qquad
 p_{ij}C_j=q^2C_jp_{ij},\\
 [p_{ij}^{(r)},f_i]=q^{-(r-1)}C_ip_{ij}^{(r-1)},\qquad
 [p_{ij}^{(r)},f_j]=q^{r-1}C_jp_{ij}^{(r-1)}\quad(r\ge1).
 \end{gathered}
\end{equation}
With $K=K_iK_j$, one has
\begin{equation}\label{ag:PN}
 [p_{ij},n_{ij}]=-q^{-1}\frac{K-K^{-1}}{q-q^{-1}}.
\end{equation}
Hence $p=p_{ij}$, $-qn=-qn_{ij}$, and $K$ satisfy the ordinary quantum rank-one relations; applying Lemma~\ref{local:rankone} with $\eta=1$ and $d=q-q^{-1}$ yields
\begin{equation}\label{ag:rankone}
 p^{(r)}(-qn)^{(s)}=
 \sum_{t=0}^{\min(r,s)}(-qn)^{(s-t)}
 \prod_{l=1}^t\frac{Kq^{2t-r-s+1-l}-K^{-1}q^{-2t+r+s-1+l}}
                         {q^l-q^{-l}}\ p^{(r-t)}.
\end{equation}

For distinct ordered pairs, $p_{ij}$ and $n_{kl}$ commute whenever their index sets are disjoint or share the same endpoint ($i=k$ or $j=l$). For $i<j<k$, the remaining commutators are
\begin{equation}\label{ag:chain}
 R_+=[p_{ij},n_{jk}]=-b_{ij}^{-1}b_{jk}^{-1}e_iK_j^{-1}f_k,
 \qquad
 R_-=[p_{jk},n_{ij}]=e_kK_jf_i.
\end{equation}
For $(p,n,R,\epsilon)=(p_{ij},n_{jk},R_+,1)$ or $(p_{jk},n_{ij},R_-,-1)$, denoting the parameters of $p,n$ by $q_p,q_n$, we have
\begin{equation}\label{d:Rrelations}
 R^2=0,\qquad pR=q_p^{2\epsilon}Rp,\qquad
 nR=q_n^{-2\epsilon}Rn,
\end{equation}
and for all $r,s\ge1$,
\begin{equation}\label{d:PNdiv}
 p^{(r)}n^{(s)}=n^{(s)}p^{(r)}+
 q_p^{\epsilon(r-1)}q_n^{-\epsilon(s-1)}
 Rn^{(s-1)}p^{(r-1)}.
\end{equation}
In the notation of \eqref{d:toralgauss}, the Cartan factors in \eqref{ag:PN} and \eqref{ag:rankone} are $B^q_{0,1}(K)$ and $B^q_{2t-r-s,t}(K)$, respectively; all remaining nonzero coefficients are signed Laurent monomials in the $b_{ij}$.
\end{lemma}
\begin{proof}
Expanding $p_{ij}$ and applying the mixed relations between $e_i$ and $f_j$ yields the commutators with $f_k$, while the toral weights and isotropic squares give the commutations with $C_i,C_j$. Thus
\[
 [p^r,f_i]=(r)_{q^{-2}}C_ip^{r-1},\qquad
 [p^r,f_j]=(r)_{q^2}C_jp^{r-1}.
\]
Since $(r)_{q^{2\epsilon}}=q^{\epsilon(r-1)}[r]_q$ for $\epsilon=\pm1$, dividing by $[r]_q!$ proves \eqref{ag:PF}.

Applying the first line of \eqref{ag:PF} to the two terms of $n_{kl}$ and cancelling the denominator in $n_{kl}$ gives \eqref{ag:PN}, \eqref{ag:chain}, and the vanishing commutators. For $p=p_{ij}$, $n=n_{ij}$, and $K=K_iK_j$, we have $KpK^{-1}=q^2p$ and $KnK^{-1}=q^{-2}n$, matching Lemma~\ref{local:rankone}. The relations \eqref{d:Rrelations} follow from the toral weights and isotropic squares. Putting $a=q_p^{2\epsilon}$ and $b=q_n^{-2\epsilon}$, terms with two factors of $R$ vanish because $R^2=0$ and $R$ $q$-commutes with $p,n$; summing the remaining geometric progressions gives
\[
 [p^r,n^s]=(r)_a(s)_b Rn^{s-1}p^{r-1},
\]
and dividing by $[r]_{q_p}![s]_{q_n}!$ proves \eqref{d:PNdiv}.
\end{proof}

In our main construction, for two connected isotropic simple roots $\alpha_i,\alpha_j$ ($i<j$), put $\gamma:=\alpha_i+\alpha_j$, $q:=b(\alpha_i,\alpha_j)$, $e_i:=P_{\alpha_i,1}$, and $f_i:=P_{-\alpha_i,1}$ (and similarly at $j$). For a reduced expression beginning with $(i,j)$ (where the second index $j$ labels the root $\gamma=\mathbf{r}_i(\alpha_j)=\alpha_i+\alpha_j$ in $\mathbf{r}_iB$), definitions \eqref{conv:rootvectors} and \eqref{conv:prescribed} give
\begin{equation}\label{local:isotropic-factors}
 P_{\gamma,1}=q p_{ij},\qquad P_{-\gamma,1}=-n_{ij}.
\end{equation}
Here the positive identity is the one recorded above Lemma~\ref{local:isotropic}, and the negative identity follows from $Y_\gamma=-\Omega(X_\gamma)K_{-\gamma}$ (Lemma~\ref{core:exchange-factors}). Local Laurent-unit multiples span the same divided-power modules.

\subsection{An even root and an isotropic root}\label{local:even-isotropic-section}
We next work in the positive half $U^+(B)$ of the rank-two quantum supergroup of type $A(1,0)$, where $B=(\alpha_1,\alpha_2)$ has $\alpha_1$ even and $\alpha_2$ isotropic odd (Dynkin diagram $\circ\!\text{---}\!\otimes$), using the same generator convention $(e_1,e_2,P,P')$ as in Lemma~\ref{local:isotropic}. Set $e_i=P_{\alpha_i,1}$, $q=v_{\alpha_1}$, $b(\alpha_1,\alpha_2)=q^{-1}$, and $\gamma=\alpha_1+\alpha_2$. Then $e_1^{(n)}=P_{\alpha_1,n}$, while \eqref{conv:rootvectors} gives $P_{\gamma,1}=P'$ for a reduced expression starting at $1$ and $P_{\gamma,1}=P$ for one starting at $2$. The two convex PBW bases of \eqref{conv:rootvectors} are thus $e_1^{(n)}P'^b e_2^a$ and $e_2^a P^b e_1^{(n)}$, again reversing the order of factors in \eqref{local:evenoddmatrix}.

\begin{lemma}[An even root and an isotropic root]\label{local:even-isotropic}
In $U^+(B)$, let $e_1,e_2$ be the rescaled simple generators of root degrees $\alpha_1,\alpha_2$, where $\alpha_1$ is even, $\alpha_2$ is isotropic odd, $\chi(\alpha_1,\alpha_1)=q^2$, $\chi(\alpha_2,\alpha_2)=-1$, and $\chi(\alpha_1,\alpha_2)=\chi(\alpha_2,\alpha_1)=q^{-1}$ with $q\in\A^\times$ of infinite order in $\F$. Set
\[
 P=e_1e_2-q^{-1}e_2e_1,\qquad P'=e_2e_1-q^{-1}e_1e_2,\qquad
 e_1^{(n)}=e_1^n/[n]_q!.
\]
The two sets of monomials $e_1^{(n)}P^b e_2^a$ and $e_2^a P'^b e_1^{(n)}$ ($n\ge0$, $b,a\in\{0,1\}$) are bases of the same connected graded braided Hopf $\A$-algebra with bijective antipode. For $n\ge1$,
\begin{equation}\label{local:evenoddmatrix}
 (e_2e_1^{(n)},P'e_1^{(n-1)})
 =(e_1^{(n)}e_2,e_1^{(n-1)}P)
 \begin{pmatrix}q^n&q^{-1}(q^{2n}-1)\\-q&-q^n\end{pmatrix},
 \qquad e_2P'e_1^{(n-1)}=e_1^{(n-1)}Pe_2.
\end{equation}
\end{lemma}
\begin{proof}
In $U^+(B)$, we have
\begin{equation}\label{local:EOrelations}
 e_2^2=P^2=0,\qquad e_1P=qPe_1,\qquad e_2P=-qPe_2,\qquad
 e_1e_2=P+q^{-1}e_2e_1.
\end{equation}
Induction using the last relation gives the first column of \eqref{local:evenoddmatrix}, and $P'=e_2e_1-q^{-1}e_1e_2$ gives the second; the matrix has determinant $-1$. The identity $e_2P'=Pe_2$ handles the components with two odd factors. Closure under multiplication follows from \eqref{local:EOrelations} and Gaussian multiplication, and linear independence follows from the generic PBW theorem. Finally, the braided coproduct is integral because $e_1,e_2$ are primitive, $\underline\Delta_+(P)=P\otimes1+1\otimes P+(1-q^{-2})e_1\otimes e_2$, and $\underline\Delta_+(e_1^{(n)})$ is given by Gaussian expansion. Lemmas~\ref{uniform:antipode} and~\ref{core:reversal} then give the bijective antipode.
\end{proof}

\subsection{An isotropic root and a short root}\label{local:short-section}
Finally, we treat the rank-two quantum supergroup of type $B(1,1)$ (which also occurs as a rank-two subsystem in $B(m,n)$ and $G(3)$): an isotropic odd simple root $\alpha_1$ adjacent to a short simple root $\alpha_2$ of parity $p_2\in\{0,1\}$ (Dynkin diagram $\otimes\!\Longrightarrow\!\circ$ if $p_2=0$, or $\otimes\!\Longrightarrow\!\bullet$ if $p_2=1$).

\begin{lemma}[An isotropic root adjacent to a short root]\label{local:short}
Let $p_2\in\{0,1\}$, $\eta_2=(-1)^{p_2}$, $q=v^{\eta_2}$, and $z=\eta_2 q^2$. Consider the positive half $U^+(B)$ of the rank-two quantum supergroup of type $B(1,1)$ whose simple roots $B=(\alpha_1,\alpha_2)$ have parities $(1,p_2)$ and Gram matrix
\[
 \begin{pmatrix}0&-2\eta_2\\-2\eta_2&2\eta_2\end{pmatrix}.
\]
Write $e_1,e_2$ for its rescaled simple generators and use the factorials $f_\gamma(n)$ of \eqref{conv:prescribed}. Define the nonsimple positive root vectors $U$ (at $\alpha_1+\alpha_2$) and $W$ (at $\alpha_1+2\alpha_2$) by
\[
 a=f_{\alpha_2}(2)=q^{-1}(1+z),\qquad
 b=f_{\alpha_1+\alpha_2}(2)=q(1-z^{-1}),\qquad ab=\{2\}=z-z^{-1},
\]
\[
 U=(e_1e_2-z^{-1}e_2e_1)/a,\qquad W=Ue_2-e_2U,
\]
noting that $z-z^{-1}=\eta_2(v^{2\eta_2}-v^{-2\eta_2})=v^2-v^{-2}=\{2\}$ for both values of $\eta_2$. For $n\ge0$, write $e_2^{\{n\}}=e_2^n/f_{\alpha_2}(n)$ and $U^{\{n\}}=U^n/f_{\alpha_1+\alpha_2}(n)$. Then the monomials $e_1^iU^{\{m\}}W^je_2^{\{n\}}$ ($i,j\in\{0,1\}$, $m,n\ge0$) form a basis of a connected graded braided Hopf $\A$-algebra with bijective antipode. They span the same module as the monomials for the opposite convex order, with nonsimple root vectors
\[
 \check U=(e_2e_1-z^{-1}e_1e_2)/a,\qquad \check W=e_2\check U-\check Ue_2.
\]
For each set of root vectors, the divided-power monomials in its convex order and in the reverse order span the same module. For any parity lift, \eqref{conv:rootvectors} gives $P_{\alpha_1+\alpha_2,1}=\check U$ and $P_{\alpha_1+2\alpha_2,1}=\check W$ for the reduced expression $1212$, and $P_{\alpha_1+2\alpha_2,1}=W$, $P_{\alpha_1+\alpha_2,1}=U$ for $2121$, with convex PBW bases $e_1^i\check U^{\{m\}}\check W^je_2^{\{n\}}$ and $e_2^{\{n\}}W^jU^{\{m\}}e_1^i$.
\end{lemma}
\begin{proof}
The braiding parameters on $(e_1,e_2)$ are $(-1,z^{-1},z^{-1},z)$. Expanding $U,W$ in terms of $e_1,e_2$ inside the quantum shuffle algebra (using $ab=z-z^{-1}$; the longest words have length $6$) yields
\begin{equation}\label{local:short-rules}
\begin{gathered}
 e_1^2=W^2=0,\quad Ue_1=-ze_1U,\quad WU=-zUW,\\
 We_1=-z^2e_1W-az(1+z)U^2,\quad e_2e_1=ze_1e_2-azU,\\
 e_2U=Ue_2-W,\qquad e_2W=z^{-1}We_2.
\end{gathered}
\end{equation}
Linear independence of the ordered monomials follows from the generic PBW theorem.

Induction from \eqref{local:short-rules} gives
\begin{align}
 e_2^nU^m&=U^me_2^n-(n)_{z^{-1}}(m)_{-z}U^{m-1}We_2^{n-1},\notag\\
 e_2^ne_1&=z^ne_1e_2^n-az(n)_zUe_2^{n-1}
             +az^{3-n}\binom n2_zWe_2^{n-2}.\label{local:short-powers}
\end{align}
The factorial identities of Section~\ref{conv:qnumbers} give
\[
 f_{\alpha_2}(n)=q^{-\binom n2}(n)_z!,\qquad
 f_{\alpha_1+\alpha_2}(n)=(-\eta_2)^{\binom n2}q^{-\binom n2}(n)_{-z}!.
\]
Dividing \eqref{local:short-powers} by these factorials (using $a/(1+z)=q^{-1}$ and $b/(1-z^{-1})=q$) yields
\begin{align}
 e_2^{\{n\}}U^{\{m\}}
 &=U^{\{m\}}e_2^{\{n\}}
 -\eta_2^{n-1}(-\eta_2)^{m-1}q^{m-n}
             U^{\{m-1\}}We_2^{\{n-1\}},\notag\\
 e_2^{\{n\}}e_1
 &=z^ne_1e_2^{\{n\}}-azq^{n-1}Ue_2^{\{n-1\}}
             +\eta_2^{n-1}q^2We_2^{\{n-2\}},
 \label{local:short-divided}
\end{align}
with negative-index terms understood as zero. Let $L$ be the $\A$-span of the ordered monomials; \eqref{local:short-divided} and Gaussian multiplication for the divided powers of $U$ and $e_2$ show that $L$ is an $\A$-algebra. Since the leading coefficients in \eqref{local:short-rules} belong to $\A^\times$, Lemma~\ref{core:reorder} shows that the reversed products $e_2^{\{n\}}W^jU^{\{m\}}e_1^i$ also form an $\A$-basis of $L$.

For the braided coproduct, we compute on the four root vectors:
\begin{align}
 \underline\Delta_+e_1&=e_1\otimes1+1\otimes e_1,&
 \underline\Delta_+e_2&=e_2\otimes1+1\otimes e_2,\notag\\*
 \underline\Delta_+U&=U\otimes1+1\otimes U+\lambda e_1\otimes e_2,
 &\lambda&=(1-z^{-2})/a,\notag\\*
 \underline\Delta_+W&=W\otimes1+1\otimes W+\{2\}U\otimes e_2+\mu e_1\otimes e_2^2,
 &\mu&=b(1-z^{-1})/z.
 \label{local:short-coproduct}
\end{align}
Both $\lambda$ and $\mu$ lie in $\A$. Applying \eqref{local:nilpotentgauss} with parameter $-z^{-1}$ and
\[
 A=U\otimes1,\quad B=1\otimes U,\quad
 C=\lambda e_1\otimes e_2,\quad Z=\lambda e_1\otimes W,
\]
and dividing by $f_{\alpha_1+\alpha_2}(n)=q^{\binom n2}(n)_{-z^{-1}}!$, we obtain
\begin{align*}
 \underline\Delta_+(U^{\{n\}})={}&\sum_{k+l=n}q^{-kl}U^{\{k\}}\otimes U^{\{l\}}\\
 &{}+\lambda\sum_{\substack{k+l=n\\l\ge1}}
       q^{-kl-l+1}U^{\{k\}}e_1\otimes e_2U^{\{l-1\}}\\
 &{}-\sum_{\substack{k+l=n\\l\ge2}}
       q^{-kl-2l}U^{\{k\}}e_1\otimes WU^{\{l-2\}},
\end{align*}
where $k,l\ge0$ (the last coefficient uses $-\lambda z^{-1}/(1-z^{-1})=-q^{-3}$, from $\lambda/(1-z^{-1})=\eta_2 q^{-1}$ and $z=\eta_2 q^2$). All coefficients lie in $\A$, so $\underline\Delta_+(U^{\{n\}})\in L\otimes_\A L$, and Gaussian expansion gives the same for $e_2^{\{n\}}$. Connectedness of the height grading then yields $\underline S_+(L)\subseteq L$ by Lemma~\ref{uniform:antipode}.

Finally, Lemma~\ref{core:reversal} implies that $\underline S_+^{-1}$ and ordinary word reversal preserve $L$. Reversal fixes $e_1,e_2$ and the scalars, while sending $U\mapsto\check U$ and $W=Ue_2-e_2U\mapsto\check W$; with $\check U^{\{m\}}=\check U^m/f_{\alpha_1+\alpha_2}(m)$, the images of the two bases are
\[
 e_2^{\{n\}}\check W^j\check U^{\{m\}}e_1^i
 \qquad\text{and}\qquad
 e_1^i\check U^{\{m\}}\check W^je_2^{\{n\}}.
\]
\end{proof}

We next compute the mixed products of positive and negative divided powers in the full rank-two quantum supergroup $U(B)$ of type $B(1,1)$, uniformly for both parities $p_2\in\{0,1\}$ of the short root.

\begin{lemma}[Mixed commutation for an isotropic root and a short root]
\label{local:short-mixed}
Use the root data and notation of Lemma~\ref{local:short}. In the corresponding quantum supergroup $U(B)$, let $e_1,e_2$ be the rescaled simple generators at $\alpha_1,\alpha_2$, and $f_1,f_2$ those at $-\alpha_1,-\alpha_2$. Put $K_1=K_{\alpha_1}$ and $K_2=K_{\alpha_2}$, so that the simple mixed relations \eqref{conv:uniform-mixed} are
\[
 [e_1,f_1]=K_1-K_1^{-1},\qquad [e_2,f_2]=(K_2-K_2^{-1})/b,\qquad
 [e_1,f_2]=[e_2,f_1]=0.
\]
Define the nonsimple negative root vectors $V$ (at $-(\alpha_1+\alpha_2)$) and $Z$ (at $-(\alpha_1+2\alpha_2)$) and their toral elements by
\[
 V=(f_2f_1-zf_1f_2)/a,\qquad Z=f_2V-Vf_2,\qquad
 K_U=K_1K_2,\quad K_W=K_1K_2^2,
\]
so that under the reduced expression $2121$, Lemma~\ref{core:exchange-factors} gives $P_{-(\alpha_1+\alpha_2),1}=\eta_2 V$ and $P_{-(\alpha_1+2\alpha_2),1}=\eta_2 Z$, and use the factorials $f_{\alpha_2}(n)$ and $f_{\alpha_1+\alpha_2}(n)$ for the divided powers of $f_2$ and $V$, respectively. Then every product of positive and negative divided powers expands in triangular order (negative factors first, Cartan factors second, positive factors last): for the pairs $(U,V)$ and $(e_2,f_2)$ the Cartan coefficients are those of Lemma~\ref{local:rankone}, and all other coefficients belong to $\A[K_1^{\pm1},K_2^{\pm1}]$.
\end{lemma}
\begin{proof}
The half-exchanging automorphism $\varpi_{\pt}$ of \eqref{conv:exchange} acts by
\[
 \varpi_{\pt}(e_1)=f_1,\quad \varpi_{\pt}(U)=-z^{-1}V,\quad
 \varpi_{\pt}(W)=z^{-1}Z,\quad \varpi_{\pt}(e_2)=f_2,
\]
so the divided-power monomials in the order $f_1,V,Z,f_2$ form a basis of the negative integral half obtained from Lemma~\ref{local:short}.

Writing $C_d(K)=(K-K^{-1})/d$ for $d\in\F^\times$, direct expansion using the simple mixed relations and the Gram matrix of Lemma~\ref{local:short} gives the table of supercommutators $[A,B]$ (row $A$, column $B$):
\begin{equation}\label{local:short-cross}
\begin{array}{c|cccc}
 &f_1&V&Z&f_2\\\hline
e_1&K_1-K_1^{-1}&-q^2bf_2K_1&q^3b^2f_2^2K_1&0\\
U&-q^{-2}bK_1^{-1}e_2&C_{\eta_2 a}(K_U)&-\eta_2 bf_2K_U&\eta_2 K_2e_1\\
W&-\eta_2 q^{-3}b^2K_1^{-1}e_2^2&-\eta_2 bK_U^{-1}e_2&\eta_2(K_W-K_W^{-1})&aK_2U\\
e_2&0&\eta_2 f_1K_2^{-1}&aVK_2^{-1}&C_b(K_2)
\end{array}
\end{equation}
The entries containing $e_2^2,f_2^2$ are integral because $f_{\alpha_2}(2)=a$. For powers of $(U,V)$ and $(e_2,f_2)$, we apply Lemma~\ref{local:rankone} with parameters
\[
 \begin{array}{c|ccc}
 \text{pair}&\eta&\text{parameter}&d\\\hline
 (U,V)&-\eta_2&q^{-1}&\eta_2 a\\
 (e_2,f_2)&\eta_2&q&b
 \end{array}
\]
and toral variables $K_U,K_2$, respectively; the quotients required by Lemma~\ref{local:rankone} are integral:
\[
 \frac{-\eta_2 q^{-2}-1}{\eta_2 a}=-q^{-1},\qquad
 \frac{\eta_2 q^2-1}{b}=\eta_2 q.
\]

For a divided power and an isotropic vector, we apply \eqref{local:stringformula}. In the notation $A\Xi=q_0\Xi A+B$, $B\Xi=q_0q_1\Xi B+C$, $C\Xi=q_0q_1^2\Xi C$, it reads
\[
 A\Xi^n=q_0^n\Xi^nA+q_0^{n-1}(n)_{q_1}\Xi^{n-1}B
              +q_0^{n-2}\binom n2_{q_1}\Xi^{n-2}C.
\]
The six required cases are listed below: rows marked $R$ use the formula above; rows marked $L$ reverse the products of the symbols $A,\Xi,B,C$ (while keeping the printed order inside the expressions for $B,C$), giving
\[
 \Xi^nA=q_0^nA\Xi^n+q_0^{n-1}(n)_{q_1}B\Xi^{n-1}
                 +q_0^{n-2}\binom n2_{q_1}C\Xi^{n-2}.
\]
\begin{equation}\label{local:short-ores}
\begin{array}{c|cc|c|c}
 \text{side}&A&\Xi&(q_0,q_1)&(B,C)\\\hline
 R&e_1&V&(-\eta_2,-z)&(-q^2bf_2K_1,-q^4bZK_1)\\
 L&f_1&U&(-\eta_2,-z^{-1})&(-q^{-2}bK_1^{-1}e_2,-q^{-4}bK_1^{-1}W)\\
 L&Z&U&(-\eta_2,-z)&(-\eta_2 bf_2K_U,-q^2bK_We_1)\\
 R&W&V&(-\eta_2,-z^{-1})&(-\eta_2 bK_U^{-1}e_2,-bK_U^{-1}f_1K_2^{-1})\\
 R&W&f_2&(\eta_2,z^{-1})&(aK_2U,\eta_2 aK_2^2e_1)\\
 L&Z&e_2&(\eta_2,z)&(aVK_2^{-1},\eta_2 af_1K_2^{-2})
\end{array}
\end{equation}
For example, in the first row the first correction is integral because
\[
 \frac{(-\eta_2)^{n-1}(n)_{-z}}{f_{\alpha_1+\alpha_2}(n)}
 =\frac{q^{n-1}}{f_{\alpha_1+\alpha_2}(n-1)}\qquad(n\ge1),
\]
and the factorial identities in the proof of Lemma~\ref{local:short} give the same cancellation in the other rows. The second corrections use the integral quotients (for rows $(1,3)$, $(2,4)$, $5$, and $6$, respectively)
\[
 \frac b{1-z}=-\eta_2 q^{-1},\quad
 \frac b{1-z^{-1}}=q,\quad
 \frac a{1+z^{-1}}=\eta_2 q,\quad
 \frac a{1+z}=q^{-1}.
\]

It remains to commute powers of $U$ with powers of $f_2$, and powers of $e_2$ with powers of $V$. Set $B_1=\eta_2 K_2e_1$ and $B_2=\eta_2 f_1K_2^{-1}$. By \eqref{local:short-cross} and the Cartan relations,
\[
 UB_1=-zB_1U,\quad B_1f_2=z^{-1}f_2B_1,\quad
 e_2B_2=zB_2e_2,\quad B_2V=-z^{-1}VB_2,
\]
together with $Uf_2=f_2U+B_1$, $e_2V=Ve_2+B_2$, and $B_1^2=B_2^2=0$. Induction yields
\begin{align}\label{local:short-lastcross}
 U^rf_2^t&=f_2^tU^r+(r)_{-z}(t)_{z^{-1}}f_2^{t-1}B_1U^{r-1},\\
 e_2^rV^t&=V^te_2^r+(r)_z(t)_{-z^{-1}}V^{t-1}B_2e_2^{r-1}.\notag
\end{align}
Dividing by the factorials leaves the coefficients $(-1)^{(1-p_2)(r-1)+p_2(t-1)}q^{r-t}$ on $B_1$ and $q^{r-t}$ on $B_2$. This covers all pairs of positive and negative divided powers; since every correction term lowers both root heights while the leading term interchanges the two factors, induction on the heights and then on the number of inversions yields the triangular expansions.
\end{proof}

\subsection{Compatibility with inverse reflections}\label{local:inverse-section}
\begin{corollary}[Rank-two bases for the inverse maps]\label{local:inverse-convention}
For the inverse maps $\mathsf{T}_{i,B}^{-1}$ in \eqref{conv:rootvectors}, the two convex rank-two PBW bases in each of Lemmas~\ref{local:isotropic}, \ref{local:even-isotropic}, and~\ref{local:short} span the same integral algebra, both in increasing root order.
\end{corollary}
\begin{proof}
Each of the three lemmas produces a braided Hopf $\A$-algebra, which is preserved by ordinary word reversal (Lemma~\ref{core:reversal}). By \eqref{dual:inverse-reflection}, $\mathsf{T}_{i,B}^{-1}=\anti_B\mathsf{T}_{i,\mathbf{r}_iB}\anti_{\mathbf{r}_iB}$, and on positive words $\anti$ is ordinary word reversal. Reversing the rank-two PBW monomials therefore yields products of the divided powers defined via $\mathsf{T}_{i,B}^{-1}$ (up to Laurent units) in reversed order. Their root vectors are in convex order and span the integral algebra of the corresponding lemma, so Lemma~\ref{core:reorder} puts the factors back into increasing order; hence both resulting bases span the same algebra.
\end{proof}

\section{Formal quantum supergroups}\label{uniform:formal-fibre}
For each ordered simple system $B$ we need a formal quantum supergroup $U_\hbar(B)$ over $\Q[[\hbar]]$ ($\hbar=v-1$) that specializes to $U(\g)$ at $\hbar=0$, such that our generic quantum double $U(B)$ embeds into its localization $U_\hbar(B)[\hbar^{-1}]$. We use $U_\hbar(B)$ in two places: in Section~\ref{st:section} to compare reflection signs at $\hbar=0$, and in Section~\ref{core:fibre} to identify the classical limit at $v=1$.

For all one-parameter families (Sections~\ref{ag:acdf}--\ref{ag:g3}), the existence of such a formal quantum supergroup is due to Yamane \cite[Theorems~10.5.1 and~10.5.8]{Yamane}; we record here the dictionary connecting our generic double $U(B)$ to Yamane's presentation. In the two-parameter family $D(2,1;\alpha)$ of Section~\ref{d:section}, the braid-sign and classical-limit checks instead specialize to $\alpha=1$, where the isomorphism $D(2,1;1)\simeq\mathfrak{osp}(4|2)$ reduces to the type $D(2,1)$ case of Section~\ref{ag:acdf} (Sections~\ref{d:osp-root-comparison} and~\ref{uniform:direct-rho}).

\subsection{Comparison with Yamane's formal quantum supergroup}\label{formal:yamane}
Let $\g$ be a split basic classical Lie superalgebra over $\Q$, and consider Yamane's formal quantum supergroup over $\C[[\hbar_Y]]$ at one simple system, with generators $E_i^Y,F_i^Y,H_\lambda^Y$ and mixed-relation denominators $\kappa_i^Y$ (we descend to $\Q[[\hbar]]$ below so that the $\hbar=0$ specialization in Section~\ref{core:fibre} directly produces the rational form $\g_\Q$ before descending to $\Z[1/2]$). If our bilinear form $(\cdot,\cdot)$ is $a\in\Q^\times$ times Yamane's bilinear form, set
\[
 \hbar_Y:=a\log v\quad(\log v=\log(1+\hbar)\in \hbar\Q[[\hbar]]),\qquad
 H_\lambda^Y:=a^{-1}H_\lambda,\qquad
 K_\lambda:=\exp((\log v)H_\lambda),
\]
and match the simple generators by
\[
 E_i\longmapsto E_i^Y,\qquad
 F_i\longmapsto\frac{\kappa_i^Y}{\kappa_i}F_i^Y,
\]
where Appendix~\ref{ag:formal} verifies that $\kappa_i^Y/\kappa_i\in\Q[[\hbar]]^\times$.

This assignment identifies the bicharacter and the simple and toral pairings on both sides, hence identifies the skew pairings on the tensor Borel algebras and their radicals (all higher Nichols relations). For rational defining data, the PBW isomorphism at each finite level $\Q[[\hbar]]/(\hbar^n)$ descends from $\C$ to $\Q$ by faithful flatness of $\Q\subset\C$. Passing to the inverse limit yields a topologically free Hopf $\Q[[\hbar]]$-superalgebra $U_\hbar(B)$ with two properties:
\begin{enumerate}[label=\textup{(\arabic*)},leftmargin=2.2em,itemsep=2pt]
\item $U_\hbar(B)/\hbar U_\hbar(B)\simeq U(\g)$ as a Hopf superalgebra, and every element of $U_\hbar(B)$ has finite PBW support modulo each $\hbar^n$.
\item $U(B)$ embeds into $U_\hbar(B)[\hbar^{-1}]$: generic PBW independence separates root monomials, while the Vandermonde determinant shows that the exponentials $\exp((\log v)H_\lambda)$ ($\lambda\in\Lambda$) are linearly independent over $\Q((\hbar))$.
\end{enumerate}

\subsection{\texorpdfstring{Transport to all simple systems and $\Omega$}{Transport to all simple systems and Omega}}\label{formal:transport}
Direct inspection of the reflection formulas \eqref{conv:reflection}--\eqref{conv:reflection-coefficients} and the inverse formulas of Lemma~\ref{core:inverse} shows that all coefficients lie in $\Q[[\hbar]]$ (with no poles at $\hbar=0$): even factorials $[m]_{v_i}!$ specialize to $m!$, $[2]^{-1}$ specializes to $1/2$, the quotient $\{1\}/\{s\}$ ($b_{ij}=v^s$, $s\ne0$) for two connected isotropic roots specializes to $1/s$, and all remaining scalar factors lie in $\Q[[\hbar]]^\times$. Thus the reflections and their inverses give mutually inverse isomorphisms between the complete algebras $U_\hbar(B)$ at adjacent simple systems, reducing at $\hbar=0$ to Lie superalgebra isomorphisms on $\g$ (each presentation retaining its own continuous coproduct and antipode). Likewise, \eqref{conv:omega} and its inverse
\[
 \Omega^{-1}(E_i)=(-1)^{p_i+1}K_i^{-1}F_i,\qquad
 \Omega^{-1}(F_i)=-E_iK_i,\qquad
 \Omega^{\pm1}(H_\lambda)=-H_\lambda
\]
have regular coefficients and preserve these formal quantum supergroups.
% ===============================================================

\subsection{The denominator ratios family by family}\label{ag:formal}
To apply Appendix~\ref{formal:yamane} we must identify our bilinear form with a multiple of Yamane's and check that each denominator ratio $\kappa_i^Y/\kappa_i$ is a unit of $\Q[[\hbar]]$. We record this for each family.

\paragraph{Types $A$, $C$, $D$ and $F(4)$.}
In types $A,C,D$, Yamane's coordinate bilinear form agrees with ours. Writing $d_i^Y$ for the entries of his diagonal matrix $D$ \cite[Section~2.1]{Yamane}, we have $d_i^Y=1$ in type $A$ and in the fork presentation, and $(d_i^Y)=(1,\ldots,1,2)$ in a $C$ presentation (in general these are not the signed half-squared root lengths). Thus $\hbar_Y=\log v$, and the denominator ratio $\kappa_i^Y/\kappa_i$ is the sign of the squared length at an even node and $1$ at an isotropic node \cite[Section~3.1, pp.~43--44]{Yamane}.

For $F(4)$, Yamane's orthogonal coordinates correspond to $(\delta,\varepsilon_1,\varepsilon_2,\varepsilon_3)$ with the negative of our bilinear form, and his distinguished node ordering is
\[
 \left(\varepsilon_1-\varepsilon_2,
 \frac{\delta-\varepsilon_1-\varepsilon_2-\varepsilon_3}{2},
 \varepsilon_3,\varepsilon_2-\varepsilon_3\right),
 \qquad(d_i^Y)=(2,1,1,2).
\]
Here $\hbar_Y=-\log v$, and all four denominator ratios equal $-1$ \cite[Section~3.1, p.~45]{Yamane}.

\paragraph{The general linear case $\mathfrak{gl}(M|N)$.}
When $M\ne N$, we retain the extra primitive central Cartan direction in the formal quantum supergroup for $\mathfrak{sl}(M|N)$. When $M=N=r$, we embed $\mathfrak{gl}(r|r)$ into $\mathfrak{gl}(r|r+1)$ by adjoining one final odd coordinate. Restricting the quantum symmetrizers to tensors in the original generators recovers their Nichols ideal \cite[Section~1.7, after Proposition~1.8]{AAY}. In the positive half, every new root has positive coefficient at the added node, so the PBW monomials with exponent zero on those roots span the original positive half; the same holds separately in the negative half. Retaining the $2r$ toral directions of the original coordinates (with $\Lambda=P$) and the corresponding $2r$ logarithmic Cartan directions in the formal quantum supergroup, the coproducts and antipodes of the original simple generators involve only these generators and their $K_{\alpha_i}^{\pm1}$. Thus they generate a Hopf subalgebra of the $\mathfrak{gl}(r|r+1)$ formal quantum supergroup whose specialization at $v=1$ is $U(\mathfrak{gl}(r|r))$. Finally, the purely even case is the ordinary construction, and the case of a single isotropic root follows directly from exterior halves and the mixed relation in \eqref{conv:defining-relations}.

\paragraph{Type $B(m,n)$.}
Our coordinate bilinear form is twice Yamane's, so in Appendix~\ref{uniform:formal-fibre} we take $\hbar_Y=2\log v$ and $H_\lambda^Y=H_\lambda/2$. His diagonal entries are $d_i^Y=1$ ($i<N$) and $d_N^Y=1/2$ \cite[Section~3.1, p.~44]{Yamane}. On the generic generators of Section~\ref{conv:doubles}, the comparison sends $E_i\mapsto E_i^Y$ and $F_i\mapsto(\kappa_i^Y/\kappa_i)F_i^Y$, where
\[
\begin{array}{c|cccc}
 \text{node}&i<N,\ p_i=0&i<N,\ p_i=1&i=N,\ p_i=0&i=N,\ p_i=1\\\hline
 \kappa_i^Y/\kappa_i&s_i&[2]&1&[2]^{-1}.
\end{array}
\]
All ratios are units in $\Q[[v-1]]$.

\paragraph{Type $G(3)$.}
Yamane's orthogonal coordinates are $(\delta,2\alpha_2+\alpha_3,\alpha_3)$, of squared lengths $(-2,2,6)$. In his original node numbering, the diagonal matrix is $D_Y=\operatorname{diag}(1,3,1)$ \cite[Section~3.1, p.~45]{Yamane}. His node order $(1,3,2)$ corresponds to our $(1,2,3)$, so the diagonal entries in our order are $(1,1,3)$. Thus $\hbar_Y=\log v$ and, after this relabelling, all simple denominator ratios $\kappa_i^Y/\kappa_i$ equal $1$.

\bigskip
\begingroup\small
\noindent\textsc{Michael Finkelberg}\\
Einstein Institute of Mathematics, The Hebrew University of Jerusalem, Edmond J.\ Safra Campus, Giv'at Ram, Jerusalem 91904, Israel;
National Research University Higher School of Economics\\
\textit{Email address:} \texttt{fnklberg@gmail.com}

\medskip\noindent\textsc{Roman Travkin}\\
Skolkovo Institute of Science and Technology, Moscow, Russia\\
\textit{Email address:} \texttt{roman.travkin2012@gmail.com}

\medskip\noindent\textsc{Jinkui Wan}\\
School of Mathematical Science, Shenzhen University,
Shenzhen 518060, P.R.\ China\\
\textit{Email address:} \texttt{wjk302@hotmail.com}

\medskip\noindent\textsc{Ruotao Yang}\\
Academy of Mathematics and Systems Science, Chinese Academy of Sciences,
Beijing 100190, P.R.\ China\\
\textit{Email address:} \texttt{yruotao@gmail.com}
\endgroup
\end{document}